\documentclass[11pt,reqno]{amsart}
\usepackage{amssymb, amsthm}
\usepackage{mathrsfs}
\usepackage[colorlinks, linkcolor=red, anchorcolor=green, citecolor=blue]{hyperref}
\usepackage{amsmath}   
\allowdisplaybreaks[4]
\newtheorem{theorem}{Theorem}[section]
\newtheorem{proposition}{Proposition}[section]

\newtheorem{lemma}{Lemma}[section]

\theoremstyle{definition}

\newtheorem{definition}{Definition}[section]
\newtheorem{remark}{Remark}[section]
\numberwithin{equation}{section}
\DeclareMathOperator{\diver}{\mathrm{div}}
\newcommand{\tI}{\mathcal{I}}
\newcommand{\fr}{\frac}

\def\tilde{\widetilde}

\newcommand{\beq}{\begin{equation}}
\newcommand{\eeq}{\end{equation}}

\newcommand{\cR}{\mathcal{R}}

\begin{document}
\title[Navier--Stokes--Poisson equations]{Global well-posedness of classical  solutions to the
compressible Navier--Stokes--Poisson equations  with  far-field  vacuum  and large data of spherical symmetry}

\author{Yue Cao}
\address[Yue Cao]{School of Mathematics, East China University of Science and Technology, Shanghai, 200237, China.}
\email{\tt cao\_yue12@ecust.edu.cn}

\author{Hao Li}
\address[Hao Li]{School of Mathematical Sciences, Zhejiang Normal University, Zhejiang,  321004, China.}
\email{\tt hao\_li@zjnu.edu.cn}

\author{Shengguo Zhu }
\address[Shengguo Zhu]{School of Mathematical Sciences,  CMA-Shanghai,   and MOE-LSC,   Shanghai Jiao Tong University, Shanghai 200240, P. R. China.}
 \email{\tt  zhushengguo@sjtu.edu.cn}

\begin{abstract}

We consider  the   Cauchy problem of the compressible Navier--Stokes--Poisson equations  with degenerate viscosity coefficients for both self-gravitating viscous gaseous stars and plasmas in $\mathbb{R}^3$. For the spherically symmetric barotropic motion,  we establish the  global well-posedness   of  classical   solutions with  large   data  and  far-field  vacuum.  It is noteworthy that the solutions we obtained have the conserved total  mass, and the   density   keeps positive in $\mathbb{R}^3$  but decays to zero in the far-field. 
Moreover,   for    viscous gaseous stars,
the global-in-time energy estimates established here  are uniform with respect to the gravitational constant, which leads to  the strong convergence from  classical solutions of the  compressible Navier--Stokes--Poisson equations with far-field  vacuum  to that of the compressible Navier--Stokes equations with far-field   vacuum  for arbitrarily large time as the  gravitational constant  tends to zero. 
The similar convergence in the analysis for plasmas can also be verified.
Our framework developed here is applicable to the same
problem for other physical dimensions via some minor modifications.

\end{abstract}

\date{\today}

\maketitle
\addtolength{\abovedisplayskip}{0pt minus 1pt}
\addtolength{\belowdisplayskip}{0pt minus 1pt}

%\tableofcontents

\section{Introduction}\label{eq:1sec}

We are concerned with the global existence and uniqueness of regular solutions to the three-dimensional (3-D)
compressible Navier--Stokes--Poisson equations (\textbf{NSP}).  \textbf{NSP}  governs the motion of viscous gaseous stars or plasmas under a self-consistent gravitational field or an electric field, which takes the following  form:
\begin{equation}
\label{eq:1.1}
\begin{cases}
\rho_t+\diver (\rho \boldsymbol{U})=0,\\[4pt]
(\rho \boldsymbol{U})_t+\diver (\rho \boldsymbol{U}\otimes \boldsymbol{U})
  +\nabla P +\rho \nabla \Phi  =\diver \mathbb{T},\\[4pt]
   \Delta\Phi=4\pi G\rho.
\end{cases}
\end{equation}
Here $t\geqslant 0$, $\boldsymbol{x}=(x_1,x_2,x_3)^\top\in \mathbb{R}^3$, $\rho\geqslant 0$  denotes the   density,  $\boldsymbol{U}=(U_1,U_2,U_3)^\top\in \mathbb{R}^3$   the velocity field, and  $P$ the pressure. $\Phi$  represents  the gravitational potential of gaseous stars if the constant $G$ is positive, and the plasma electric field potential if the constant $G$ is negative.  
The pressure-density  relation considered in this paper  is given by
\begin{equation}
\label{eq:1.2}
P=A\rho^{\gamma}, \quad A>0,\quad  \gamma> 1,
\end{equation}
where $A$ is  a  constant and  $\gamma$ is the adiabatic exponent. $\mathbb{T}$ denotes the viscous stress tensor with the  form
\begin{equation}
\label{eq:1.3}
\begin{aligned}
&\mathbb{T}=\mu(\rho)\big(\nabla \boldsymbol{U}+(\nabla \boldsymbol{U})^\top\big)+\lambda(\rho)\diver \boldsymbol{U}\,\mathbb{I}_3,
\end{aligned}
\end{equation}
 where $\mathbb{I}_3$ is the $3\times 3$ identity matrix,
\begin{equation}
\label{fandan}
\mu(\rho)=\alpha  \rho^\delta,\quad \lambda(\rho)=\beta  \rho^\delta,
\end{equation}
for some  constant $\delta\geqslant 0$,
 $\mu(\rho)$ is the shear viscosity coefficient, $\lambda(\rho)+\frac{2}{3}\mu(\rho)$ is the bulk viscosity coefficient,  $\alpha$ and $\beta$ are both constants satisfying
 \begin{equation}\label{10000}\alpha>0,\quad \text{and} \quad   2\alpha+3\beta\geqslant 0.
 \end{equation}
For simplicity, we denote
\[
\medmuskip=3mu\thickmuskip=4mu
Q(\boldsymbol U)=\alpha\big(\nabla\boldsymbol U+(\nabla\boldsymbol U)^\top\big)+\beta\diver\boldsymbol U\,\mathbb I_3, \quad L\boldsymbol U=-\diver Q(\boldsymbol U)=-\alpha\Delta\boldsymbol U-(\alpha+\beta)\nabla\diver\boldsymbol U.
\]
We refer the reader to \cite{Chan, MRS} for more details of the related background on \textbf{NSP}.

If one ignores the gravitational field or the electric field, then $\textbf{NSP}$ will be reduced  to the compressible Navier--Stokes equations.  In the theory of gas dynamics,    the compressible Navier--Stokes equations can be derived  from the Boltzmann equations through the Chapman--Enskog expansion, cf. Chapman--Cowling \cite{chap}.
Under proper physical assumptions,  $(\mu,\lambda)$  and the thermal  conductivity coefficient $\kappa$ are not constants but functions of the absolute temperature $\theta$ such as:
\begin{equation}
\label{eq:1.5g}
\begin{aligned}
\mu(\theta)=&a_1 \theta^{\frac{1}{2}}F(\theta),\quad  \lambda(\theta)=a_2 \theta^{\frac{1}{2}}F(\theta), \quad \kappa(\theta)=a_3 \theta^{\frac{1}{2}}F(\theta)
\end{aligned}
\end{equation}
for some   constants $a_i$ $(i=1,2,3)$. Actually, for the cut-off inverse power force models, if the intermolecular potential varies as $\ell ^{-\varkappa}$ ($ \ell $: intermolecular distance),  then in (\ref{eq:1.5g}):
 $F(\theta)=\theta^{b}$ with $ b=\frac{2}{\varkappa} \in [0,\infty)$. 
  In particular (see \S 10 of \cite{chap}), for Maxwellian molecules,
$\varkappa = 4$;
 for rigid elastic spherical molecules,
$\varkappa=\infty$; while for  ionized gas, $\varkappa=1$.
For isentropic and polytropic fluids,  by the laws of Boyle--Mariotte,  Charles, and Gay--Lussac:
\begin{equation*}
P=\cR\rho \theta=A\rho^\gamma \quad \text{for constant } \cR>0,
\end{equation*}
\textit{i.e.}, $\theta=A\cR^{-1}\rho^{\gamma-1}$, one finds that $(\mu,\lambda)$ become functions of $\rho$ taking   the form $(\ref{fandan})$.  
%Note that there exist other  physical models satisfying the density-dependent viscosities  assumption \eqref{fandan}, such as the Korteweg system, the shallow water equations, the lake equations,   the quantum Navier--Stokes system, and so on (see \cite{ bd3,gp,jun}).

In this paper, we establish the global existence and uniqueness of spherically symmetric regular solutions with far-field vacuum of the form
\begin{equation*}
\displaystyle
(\rho,\boldsymbol{U},\Phi)(t,\boldsymbol{x})
=(\rho(t,|\boldsymbol{x}|),u(t,|\boldsymbol{x}|) \frac{\boldsymbol{x}}{|\boldsymbol{x}|},  \Phi(t,|\boldsymbol{x}|))
\end{equation*}
to system
\eqref{eq:1.1}--\eqref{10000} in $[0,T]\times \mathbb{R}^3$  with the initial  data:
\begin{equation}\label{eqs:CauchyInit}
(\rho,\boldsymbol{U})(0,\boldsymbol{x})=(\rho_0,\boldsymbol{U}_0)(\boldsymbol{x})=(\rho_0(|\boldsymbol{x}|),u_0(|\boldsymbol{x}|)\frac{\boldsymbol{x}}{|\boldsymbol{x}|}) 
\qquad \text{for $\,\boldsymbol{x} \in \mathbb{R}^3$},
\end{equation}
and the far-field behavior:
\begin{equation}\label{e1.3}
\begin{aligned}
\displaystyle
(\rho,\boldsymbol{U},\Phi)(t,\boldsymbol{x})
\to (0,\boldsymbol{0},0)
\qquad \text{as $|\boldsymbol{x}|\to \infty\,$  for $\,t\geqslant 0$}.
\end{aligned}
\end{equation}
For initial data satisfying \eqref{th78}--\eqref{th78zx}, our results hold without any restriction on the size of $(\rho_0,\boldsymbol{U}_0)$. For $G>0$, we assume that the viscosity exponent $\delta\in(\frac{13}{18},1)$ and the adiabatic exponent $\gamma\in(\frac43,6\delta-3)$. For $G<0$, we assume either $\delta\in(\frac{23}{32},\frac34]$ and $\gamma\in(\frac{21}{16},6\delta-3)$, or $\delta\in(\frac34,1)$ and $\gamma\in(1,6\delta-3)$.
%, where $0<\mathrm{\epsilon}\ll \frac16$ and
%\begin{equation}\label{cang3}
%\gamma_{\mathrm{\epsilon}}(\delta)=\frac{(1+\delta)(21-6\delta)}{4\delta+19}+ \mathrm{\epsilon}<\frac43,\quad \delta_{\mathrm{\epsilon}}=\frac{-87+4\mathrm{\epsilon}+\sqrt{16929+1584\mathrm{\epsilon}+16\mathrm{\epsilon}^2}}{60}<\frac{13}{18}. 
%\end{equation}
For an example of such initial data, see Remark \ref{r2}. Moreover, $(\mu(\rho),\lambda(\rho))$ satisfy the Bresch--Desjardins (BD)  constraint (see \cite{bd3}):
\begin{equation}\label{coeff}
\lambda(\rho)=2(\rho \mu'(\rho)-\mu(\rho)).
\end{equation}
For fixed $(\delta,\gamma)$ and the same initial data, the energy estimates on any finite time interval are uniform as $G$ tends to zero in the Poisson equation $\eqref{eq:1.1}_3$. This yields the strong convergence of regular solutions of \textbf{NSP} with far-field vacuum to those of the compressible Navier--Stokes equations on the same time interval.

Generally vacuum will at least  appear in the far-field  under some physical requirements
such as finite total mass and total energy in the whole space, and causes the degeneracy of the time evolution in momentum equations of the hydrodynamical models for compressible flows, which poses substantial challenges to the analysis of global well-posedness for large solutions; see, for example, \cite{ CZZ1,CZZ3,CZZ2, fu3, lions,MPI} and the references therein.
In fact, when $(\mu,\lambda,\kappa)$  are all constants,  several  counterintuitive behaviors of solutions with vacuum have been observed for the compressible Navier--Stokes equations, which include  the non-conservation of momentum \cite{zz2}, the failure of continuous dependence on the initial data \cite{hoffserre}, among others. 
These singular  behaviors  can be attributed to the un-physical assumption  that $(\mu,\lambda,\kappa)$  are all constants  when one utilizes such kind of hydrodynamical models to deal with the vacuum problems in fluids, which makes that   the vacuum exerts a force on the fluid at the interface that separates the vacuum and the fluid. Thus, viscous compressible  fluids near vacuum should be better modeled by the hydrodynamical equations  with degenerate  viscosity and thermal  conductivity coefficients, as was mentioned in \eqref{fandan} for barotropic flows or  \eqref{eq:1.5g} for non-isentropic flows.

In fact, the   compressible Navier--Stokes equations with degenerate viscosity coefficients as shown in \eqref{fandan} for  barotropic flows have received extensive 
attention in recent years. When  vacuum appears, 
the momentum equations  are degenerate both in the 
time evolution and spatial dissipation,  which makes it formidable to establish the propagation and mollification mechanisms of the regularity of solutions.
In the multi-dimensional (\text{M-D}) spaces, if $(\mu,\lambda)$ satisfy \eqref{coeff},
the well-known BD entropy was introduced by  
 Bresch--Desjardins \cite{bd3},  which 
plays an important role in the development of the global existence of 
M-D weak solutions with finite energy  of  such  degenerate systems;
see   Bresch--Vasseur--Yu \cite{bvy},  Li--Xin \cite{lz}, 
Vasseur--Yu \cite{vayu}, and the references therein. 
Recently, based on the analysis of the intrinsic degenerate-singular structures of the momentum equations, Chen--Zhang--Zhu \cite{CZZ1,CZZ2} have established the global existence and uniqueness of spherically symmetric regular solutions with large data for $\delta\in(7-2\sqrt{10},1]$ in $\mathbb{R}^3$ and $\delta\in(\frac12,1]$ in $\mathbb{R}^2$ under suitable assumptions on $\gamma$. They considered the following two classes of initial density profiles.
 \begin{enumerate}
\item[\rm{(i)}] $\rho_0(\boldsymbol{x})$ is bounded away from zero in $\mathbb{R}^n$ $(n=2,3)$ and tends to a positive constant as $|\boldsymbol{x}|\to\infty$.
\item[\rm{(ii)}] $\rho_0(\boldsymbol{x})$ remains positive in the whole space but decays to zero in the far-field, \textit{i.e.},
\begin{equation*}
\rho_0(\boldsymbol{x}) >0 \quad \text{for $\boldsymbol{x}\in \mathbb{R}^n$} \ (n=2,3),  \qquad\quad\rho_0(\boldsymbol{x}) \to 0 \quad \text{as $|\boldsymbol{x}|\to \infty$}.      
\end{equation*}
\end{enumerate}
Furthermore, for the case    $\delta=1$, even when 
  $\rho_0$ is compactly supported, 
under the setting of the vacuum free boundary problem, 
it is proved in  Chen--Zhang--Zhu \cite{CZZ3} that 
the solutions with large  data of spherical symmetry remain globally regular and unique in two and three spatial dimensions. 
On the other hand,  for   $\gamma \in (1,\, 1+\frac{2}{\sqrt{3}})$ except for at most countably many points,  
Chen--Liu--Zhu \cite{GLZ}  identified  a value $\delta^*(\gamma)<\frac12$, 
such that, 
for every $0<\delta< \delta^*(\gamma)$ in \eqref{fandan}, 
there exists a class of 3-D smooth initial data for which the corresponding  smooth solutions 
 implode     in finite time at the origin.

When we consider the  effects of  the gravitational field or the electric field, many efforts have also been made regarding   the well-posedness of \textbf{NSP}. 
For  \textbf{NSP} with constant viscosity coefficients, some global existence of   weak solutions and local existence of  strong solutions for viscous gaseous stars (\textit{i.e.}, $G>0$) have been obtained in \cite{ Jang, kosu2008, okma1993} and the references  therein; Ducomet \cite{du1999} obtained the   global existence of the unique  classical solutions to the 3-D free boundary problem with  non-vacuum static equilibrium for $G>0$, where the deviations of the initial data need to be small; Cheng--Lin--Wang \cite{Linjfa}  proved that  the turning point principle  holds for 3-D nonrotating viscous gaseous stars in  barotropic motion;   
  Li--Matsumura--Zhang \cite{lmz2010}  established optimal $L^p$-decay rates of the global classical solution to the 3-D Cauchy problem  for plasmas (\textit{i.e.},  $G<0$),  under some smallness assumption away from vacuum in $H^N (N\ge4)$. 
For  the  free boundary problem of the 3-D   spherically symmetric \textbf{NSP}  with degenerate  viscosity coefficients (as shown in \eqref{fandan}), Zhang--Fang \cite{zf2009} obtained a unique global weak solution for  $\gamma > 1$ and  a small perturbation around some steady solution;
%Duan--Li \cite{duanli2015} proved the global existence of  weak solutions   for $G>0$ and $\gamma \in \big(\frac{6}{5},\frac{4}{3}\big]$ with stress free boundary condition and nonzero initial density for arbitrarily large initial data; 
 Luo--Xin--Zeng \cite{lxz2016b} proved the global  existence and large-time stability of smooth solutions with physical vacuum   for a small perturbation around the Lane--Emden solution for $\gamma \in \big(\frac{4}{3},2\big)$ and $G>0$; and recently,   Wang--Zhang--Zhu \cite{deminzhengti} established  the global well-posedness of classical solutions with large  data and  physical vacuum for $\gamma \in \big(\frac{4}{3},6\delta-3\big)$ and $G>0$.
   Some other important developments can be found in \cite{df2004, rs2021, Strauss} and the references therein.
   %(remark $G<0$: \cite{rs2021, sun2021} )

\par\bigskip

The rest of this section is devoted to stating our main theorems on the global existence and uniqueness of spherically symmetric regular solutions
of the Cauchy problem \eqref{eq:1.1}--\eqref{10000} with \eqref{eqs:CauchyInit}--\eqref{e1.3}  for general data in $\mathbb{R}^3$.   
For simplicity, throughout this paper,
for any function space defined on $\mathbb{R}^3$, 
the following conventions are used for any $k\in \mathbb{N}^*$,
unless otherwise specified: 
\begin{equation} \label{eulerspace}
\begin{aligned}
&\|f\|_{L^p}=\|f\|_{L^p(\mathbb{R}^3)},\quad \|f\|_{H^k}=\|f\|_{H^k(\mathbb{R}^3)},\quad  \|f\|_{W^{k,p}}=\|f\|_{W^{k,p}(\mathbb{R}^3)},\\[2pt]
&D^{k,p}(\mathbb{R}^3)
=\big\{f\in L^1_{\mathrm{loc}}(\mathbb{R}^3):\,\|f\|_{D^{k,p}(\mathbb{R}^3)}=\|\nabla^k f\|_{L^p(\mathbb{R}^3)}<\infty\big\},\\[2pt] & D^k(\mathbb{R}^3)=D^{k,2}(\mathbb{R}^3),   \quad \|f\|_{D^{k,p}}=\|f\|_{D^{k,p}(\mathbb{R}^3)},\quad  \|f\|_{D^{k}}=\|f\|_{D^{k}(\mathbb{R}^3)},\\[2pt]
&  H^{-k}(\mathbb{R}^3)=(H^k(\mathbb{R}^3))^*,\quad 
X(\mathbb{R}^3)\cap Y(\mathbb{R}^3)=X \cap Y(\mathbb{R}^3),\ \  \int f\text{d}{\boldsymbol{x}}=\int_{\mathbb{R}^3} f \text{d}{\boldsymbol{x}}.
\end{aligned}
\end{equation}

We first give the definition  of regular solutions to the Cauchy problem \eqref{eq:1.1}--\eqref{10000} with \eqref{eqs:CauchyInit}--\eqref{e1.3}, which is specially designed based on the intrinsic structure of the {\bf{NSP}}.

\begin{definition}\label{d1}
Assume that  $T>0$. The vector function $(\rho, \boldsymbol{U},\Phi)$ is called a regular solution of the Cauchy problem \eqref{eq:1.1}{\rm--}\eqref{10000} with \eqref{eqs:CauchyInit}{\rm--}\eqref{e1.3}  on $[0,T]\times \mathbb{R}^3$, 
if
\begin{align*}
\mathrm{(i)}& \ (\rho, \boldsymbol{U},\Phi) \ \text{solves this problem in the sense of distributions};\\
\mathrm{(ii)}& \ 0<\rho\in C([0,T];L^1(\mathbb{R}^3))\cap L^\infty([0,T]\times\mathbb{R}^3), \quad   \rho^{\gamma-1} \in C([0,T]; D^1 \cap D^3(\mathbb{R}^3)),\\
& \ \nabla\rho^{\delta-1}\in C([0,T]; D^{1,3} \cap D^2(\mathbb{R}^3)),\ \ \nabla\rho^{\frac{\delta-1}{2}}\in C([0,T];L^{6}(\mathbb{R}^3));\\[2pt]
\mathrm{(iii)}& \ \boldsymbol{U}\in C([0,T]; H^3(\mathbb{R}^3))\cap L^2([0,T]; D^{4}(\mathbb{R}^3)),\  \ \rho^\frac{\delta-1}{2}\nabla \boldsymbol{U} \in C([0,T]; L^2(\mathbb{R}^3)),\\[2pt]
&\ \boldsymbol{U}_t\in C([0,T]; H^1(\mathbb{R}^3))\cap L^2([0,T]; D^2(\mathbb{R}^3)),\ \ \boldsymbol{U}_{tt}\in L^2([0,T]; L^2(\mathbb{R}^3)),\\[2pt]  
& \ \rho^\frac{\delta-1}{2}\nabla \boldsymbol{U}_t \in  L^\infty([0,T];L^2(\mathbb{R}^3)),\quad  \rho^{\delta-1}(\nabla^2 \boldsymbol{U},\nabla^3 \boldsymbol{U}) \in C([0,T]; L^2(\mathbb{R}^3)),\\[2pt] 
& \  \rho^{\delta-1}\nabla^4 \boldsymbol{U} \in L^2([0,T]; L^2(\mathbb{R}^3));\\[2pt] 
\mathrm{(iv)}& \  \nabla \Phi\in C([0,T];H^2(\mathbb{R}^3)),\quad \nabla \Phi_t\in L^{\infty}([0,T];H^1(\mathbb{R}^3)).
\end{align*}
\end{definition}

Now we are ready to state the main results in this paper. 

\begin{theorem}\label{th2} Let \eqref{coeff} hold, and the physical  parameters $(G,\delta, \gamma)$ satisfy any one of the following  conditions ${\rm (P1)}$--${\rm (P3)}${\rm :}
\begin{itemize}
\item[\qquad \qquad $(\rm P1)$]
$G>0:\quad   \delta\in (\frac{13}{18}, 1),\quad   \gamma\in (\frac43, 6\delta-3)$; 
\smallskip
\item[\qquad $(\rm P2)$]
$G<0:\quad   \delta \in (\frac{23}{32}, \frac34],\quad   \gamma\in (\frac{21}{16},6\delta-3)$;
\smallskip
\item[\qquad $(\rm P3)$]
$G<0:\quad  \delta\in ( \frac 34,1),\quad    \gamma\in (1,6\delta-3)$.
\end{itemize}
If the initial data $(\rho_0,\boldsymbol{U}_0)$ are spherically symmetric and satisfy
\begin{equation}\label{th78}
\begin{aligned}
&0<\rho_0\in  L^{1} (  \mathbb{R}^3),\quad   \rho^{\gamma-1}_0\in D^1\cap D^3(  \mathbb{R}^3),\quad \nabla \rho^{\delta-1}_0\in D^{1,3} \cap D^2 (  \mathbb{R}^3),\\
&\nabla \rho_0^{\frac{\delta-1}{2}}\in L^{6}(\mathbb{R}^3),\quad \boldsymbol{U}_0\in H^3(\mathbb{R}^3),
\end{aligned}
\end{equation}
and the initial  compatibility conditions
\begin{equation}\label{th78zx}
\displaystyle
 \rho_0^{\frac{\delta-1}{2}}\nabla \boldsymbol{U}_0=g_1, \quad \rho_0^{\delta-1} L\boldsymbol{U}_0=g_2,\quad  \rho_0^{\frac{\delta-1}{2}}\nabla (\rho_0^{\delta-1} L\boldsymbol{U}_0)=g_3
\end{equation}
for  $g_1$, $g_2$, $g_3\in L^2(  \mathbb{R}^3)$, then for any $T>0$,  problem  \eqref{eq:1.1}{\rm--}\eqref{10000} with \eqref{eqs:CauchyInit}{\rm--}\eqref{e1.3} admits a unique global regular solution $(\rho, \boldsymbol{U}, \Phi)$  in $ [0, T]\times   \mathbb{R}^3$
satisfying the following regularities{\rm :}
\begin{equation}\label{reg11}\begin{aligned}
&t^{\frac12}\boldsymbol{U}\in L^\infty([0,T];D^4(\mathbb{R}^3)),\quad t^{\frac12}\boldsymbol{U}_t\in L^\infty([0,T];D^2(\mathbb{R}^3))\cap L^2([0,T];D^3(\mathbb{R}^3)),\\
& t^{\frac12}\boldsymbol{U}_{tt}\in L^\infty([0,T];L^2(\mathbb{R}^3))\cap L^2([0,T];D^1(\mathbb{R}^3)),\\
&t^{\frac{1}{2}}\rho^{\frac{\delta-1}{2}}\boldsymbol{U}_{tt}\in L^2([0,T];D^1(\mathbb{R}^3)),\quad \nabla \Phi_{tt}\in L^\infty([0,T]; L^2(\mathbb{R}^3)).
\end{aligned}
\end{equation}
Moreover, $(\rho, \boldsymbol{U}, \Phi)$ is 
spherically symmetric with the form
\begin{equation}\label{e1.4}
\rho(t,\boldsymbol{x})=\rho(t,r), \quad \boldsymbol{U}(t,\boldsymbol{x})=u(t,r)\frac{\boldsymbol{x}}{r},\quad \Phi(t,\boldsymbol{x})=\Phi(t,r),\quad r=|\boldsymbol{x}|,
\end{equation}
and is a  classical solution to   \eqref{eq:1.1}{\rm--}\eqref{10000} with \eqref{eqs:CauchyInit}{\rm--}\eqref{e1.3} in $(0,T]\times   \mathbb{R}^3$.

%In particular, for the case $G<0$, if we assume additionally:
% $$\max\{\frac32,5-4\delta\}\leqslant \gamma\leqslant 2,\quad  \text{or}\quad  5-4\delta\leqslant \gamma<\frac32,$$
%the following large time behavior holds:
%\begin{equation}\label{largetime}
%\lim_{t\rightarrow \infty} \|\rho(t,\cdot)\|_{L^\infty}=0.  
%\end{equation}

\end{theorem}

\begin{remark}
When the initial data $(\rho_0,\boldsymbol{U}_0)$ are spherically symmetric and satisfy \eqref{th78zx} with $g_1,g_2,g_3\in L^2(\mathbb{R}^2)$ and
\[
\begin{aligned}
&0<\rho_0\in L^1(\mathbb{R}^2),\qquad \nabla \rho_0^{\delta-1}\in  D^{1}\cap D^{2}(\mathbb{R}^2),\qquad \nabla\rho_0^\frac{\delta-1}{2}\in L^{4}(\mathbb{R}^2),\\
& \nabla\rho_0^{\gamma-1}\in H^2(\mathbb{R}^2),\qquad\boldsymbol{U}_0 \in H^3(\mathbb{R}^2), 
\end{aligned}
\]
we expect that, with suitable modifications, the methodology developed in the current paper can be applied to proving the global well-posedness
of regular solutions with large data and far-field vacuum to the corresponding Cauchy problem of the barotropic {\rm\textbf{NSP}} \eqref{eq:1.1} with degenerate viscosity coefficients for plasmas (\textit{i.e.}, $G<0$) in $\mathbb{R}^2$.
Here \eqref{e1.3} and Definition \ref{d1} need to be modified accordingly. Indeed, for positive finite mass, $r\Phi_r(t,r)\to4\pi G\int_0^\infty s\rho(t,s)\,\mathrm ds\neq0$ as $r\to\infty$. Thus $\Phi$ grows logarithmically and $\nabla\Phi\notin L^2(\mathbb R^2)$.
\end{remark}

%\begin{remark}
   %We remark that $\beta=2\alpha (\delta-1)$ is used for the BD-estimates, see {\rm Lemma \ref{dl1}} for details. The restriction $\fr 57< \delta<1$ ensures that $\alpha,\beta$ satisfy both the physical condition $\eqref{10000}_2$ and $\beta=2\alpha (\delta-1)$.
%\end{remark}

\begin{remark}\label{r2}
As an example of initial data satisfying \eqref{th78}--\eqref{th78zx}, one can take
\[
\rho_0(\boldsymbol{x})=\frac{1}{1+r^{2\sigma}},\qquad
\boldsymbol U_0(\boldsymbol{x})=u_0(r)\frac{\boldsymbol x}{r}\in C^\infty_{\rm c}(\mathbb R^3),
\]
where $r=|\boldsymbol x|$ and $\sigma$ is chosen such that
\[
\max\Big\{\frac{1}{4(\gamma-1)},\frac32\Big\}<\sigma<\frac{1}{2(1-\delta)}.
\]
Indeed, for $r\geqslant1$ and $j=1,2,3$, one has
\[
|\nabla^j\rho_0^{\gamma-1}|\leqslant C r^{-2\sigma(\gamma-1)-j},\qquad
|\nabla^j\rho_0^{\delta-1}|\leqslant C r^{2\sigma(1-\delta)-j},\qquad
|\nabla\rho_0^{\frac{\delta-1}{2}}|\leqslant C r^{\sigma(1-\delta)-1}.
\]
Since $2\sigma>3$, the above derivatives are bounded near the origin. Thus \eqref{th78} follows by direct calculations. Moreover, the compatibility conditions \eqref{th78zx} are satisfied due to the smoothness and compact support of $\boldsymbol U_0$. %The above choice of $\sigma$ is only used for this example.
\end{remark}

\begin{remark}\label{rxiangrong}
 The compatibility conditions \eqref{th78zx} are used in the proof of the existence result stated  in {\rm Theorem \ref{th2}}.
In particular,
\begin{itemize}
\item
  $\nabla \boldsymbol{U}_0=\rho^{\frac{1-\delta}{2}}_0 g_1$   plays a key role in the derivation of  $\rho^{\frac{\delta-1}{2}} \nabla \boldsymbol{U} \in L^\infty([0,T];L^2(\mathbb{R}^3))$, which follows from \eqref{eq:fqjie}, \eqref{eq:infinityu}, and Lemmas \ref{im-2} and \ref{dl8} {\rm (}see the proof of Lemma \ref{dl12}{\rm )};
  \item 
 $L\boldsymbol{U}_0= \rho^{1-\delta}_0g_2$   plays a key role in the derivation of $\boldsymbol{U}_t \in L^\infty([0,T];L^2(\mathbb{R}^3))$, which will be used in the  estimates for  $ \boldsymbol{U}\in L^{\infty}([0,T];D^2(\mathbb{R}^3)) $ {\rm (}see {\rm Lemma \ref{dl12}}{\rm )}; 
 \item
  $\nabla (\rho_0^{\delta-1} L\boldsymbol{U}_0)=\rho_0^{\frac{1-\delta}{2}} g_3$ is used to prove $\rho^{\frac{\delta-1}{2}}\nabla\boldsymbol{U}_t \in L^\infty([0,T];L^2(\mathbb{R}^3))$, which can be found in the proof for {\rm Lemma \ref{dl15}}.
  \end{itemize}
\end{remark}
Moreover, the uniform estimates obtained in the proof of Theorem \ref{th2} yield the strong convergence of regular solutions of \textbf{NSP} to those of the compressible Navier--Stokes equations on any finite time interval as $G\to 0$.
Specifically, problem \eqref{eq:1.1}{\rm--}\eqref{10000} with \eqref{eqs:CauchyInit}{\rm--}\eqref{e1.3} and $G=0$ is exactly the Cauchy problem of the   Navier--Stokes equations:
\begin{equation}\label{e1.5-ns}
\begin{cases}
\displaystyle 
\rho_t+\diver (\rho \boldsymbol{U})=0,\\[1pt]
\displaystyle 
(\rho \boldsymbol{U})_t+\diver (\rho \boldsymbol{U}\otimes \boldsymbol{U})
  +\nabla P =\diver \mathbb{T},\\[1pt]
\displaystyle
 (\rho, \boldsymbol{U})(0, \boldsymbol{x})=(\rho_0, 
\boldsymbol{U}_0)(\boldsymbol{x})\quad &\text{for}\ \ \boldsymbol{x}\in \mathbb{R}^3,\\[1pt]
\displaystyle
   (\rho,\boldsymbol{U})(t,\boldsymbol{x}) \to \left(0,\boldsymbol{0}\right)\quad \text{as}\quad  |\boldsymbol{x}|\to \infty & \text{for}\quad   t\geqslant 0.
\displaystyle
\end{cases}
\end{equation}
The  regular solutions $(\rho,\boldsymbol{U})$   of  problem \eqref{e1.5-ns}  can be defined analogously to Definition \ref{d1} 
with  $\Phi\equiv 0$.
We now give the following convergence result as $G\to 0$.

\begin{theorem}\label{CNS}
Let \eqref{coeff}, \eqref{th78}--\eqref{th78zx} hold, and  $(G,\delta, \gamma)$ satisfy any one of the   conditions ${\rm (P1)}$--${\rm (P3)}$ proposed in {\rm Theorem \ref{th2}}.
Fix $(\delta,\gamma)$ and the same spherically symmetric initial data for all $G$ tending to zero through the above range. For any $T>0$, let $(\rho^G, \boldsymbol{U}^G,\Phi^G)(t,\boldsymbol{x})$ be a family of unique regular solutions in $[0,T]\times \mathbb R^3$ to  problem   \eqref{eq:1.1}{\rm--}\eqref{10000} with \eqref{eqs:CauchyInit}{\rm--}\eqref{e1.3} obtained in {\rm Theorem \ref{th2}}. Then there exists a pair of functions $(\rho, \boldsymbol{U})(t,\boldsymbol{x})$ defined  in $[0,T]\times \mathbb R^3$ such that, $(\rho^G, \boldsymbol{U}^G)$ converges to $(\rho, \boldsymbol{U})$ as $G\rightarrow 0$ in the following sense{\rm:}
\begin{equation}\label{convergeG}
(\rho^G,\boldsymbol U^G) \to (\rho, \boldsymbol{U}) \quad \text{in } C([0,T];H^2(\mathbb{R}^3)), \qquad \nabla \Phi^G \to 0 \quad \text{in } C([0,T];H^1(\mathbb{R}^3)).
\end{equation}

Moreover, $(\rho, \boldsymbol{U})(t,\boldsymbol{x})$ is  the unique regular  solution  in $[0,T]\times \mathbb R^3$ to the Cauchy problem \eqref{e1.5-ns} for compressible Navier--Stokes equations, which satisfies  \eqref{reg11}--\eqref{e1.4} with $\Phi=0$.

\end{theorem}

The rest of this paper is organized as follows. 
In \S $2$, we  first present some   notations that are  used frequently  in our analysis,  and then state the desired local existence.
\S $3$--\S $4$ are devoted to proving the upper bound of $\rho$ and the bound of the effective velocity, respectively, on any finite time interval. \S $5$ is devoted to deriving the desired global a priori estimates for regular solutions. In \S $6$, we establish the global existence and uniqueness of regular solutions with far-field vacuum and show that they are classical for positive time. \S $7$ is devoted to proving the local existence and uniqueness of regular solutions. In \S $8$, we give the proof for Theorem \ref{CNS}. Finally, we list some auxiliary lemmas and propositions
in  Appendices \ref{eq:1ap}--\ref{eq:3ap}.

\section{Notations and Reformulations}\label{eq:2sec}

In this section, we first present some notations and conventions in \S\ref{section-notaions} which will be frequently used throughout this paper,  and then state  the desired local existence.

\subsection{Notations}\label{section-notaions}
Throughout the rest of this paper, 
unless otherwise specified, we adopt the notations in \eqref{eulerspace} and the following ones.
\subsubsection{Notations in 3-D Eulerian coordinates} 
\begin{itemize}
\item For any vector function $\boldsymbol{f}: \Omega\subset \mathbb{R}^3 \to \mathbb{R}^3$ ($\Omega$ is a measurable set), its $i$-th component is denoted by $f_i$ ($1\leqslant i\leqslant 3$), and $\boldsymbol{f} = (f_1, \cdots\!, f_3)^\top$.
\item For any function $f$ defined on $\Omega\subset\mathbb{R}^3$ with the independent variable $\boldsymbol{x}$, then 
\begin{align*}
&\qquad \partial^{\boldsymbol{\varsigma}} f=\partial_{x_1}^{\varsigma_1}\cdots\partial_{x_3}^{\varsigma_3} f=f_{\underbrace{\text{\tiny$x_1\cdots x_1$}}_{\text{$\varsigma_1$-times}}\cdots\underbrace{\text{\tiny$x_3\cdots x_3$}}_{\text{$\varsigma_3$-times}}}= \frac{\partial^{\varsigma_1+\cdots+ \varsigma_3}}{\partial x_1^{\varsigma_1}\cdots \partial x_3^{\varsigma_3}}f \quad\ \text{for }\boldsymbol{\varsigma}=(\varsigma_1,\cdots\!,\varsigma_3)\in \mathbb{N}^3,\\[-7pt]
&\qquad \nabla  f=(\partial_{x_1} f,\cdots\!,\partial_{x_3} f)^\top,\qquad \Delta  f=\sum_{i=1}^3 \partial_{x_i}^2 f,\\[-7pt]
&\qquad \nabla^k f \text{ denotes one generic } \partial^{\boldsymbol{\varsigma}} f \text{ with }|\boldsymbol{\varsigma}|=\sum_{i=1}^3 \varsigma_i=k \text{ for integer }k\geqslant 2,\\[-7pt]
&\qquad |\nabla^k f|=\Big(\sum_{|\varsigma|=k}|\partial_{x_1}^{\varsigma_1} \cdots\partial^{\varsigma_3}_{x_3}f|^2\Big)^\frac{1}{2} \quad\text{ for } k\in \mathbb{N}^*.
\end{align*}

\item If $\boldsymbol{f}: \Omega\subset \mathbb{R}^3 \to \mathbb{R}^3$  is a vector function with the independent variable $\boldsymbol{x}$ and $\mathbf{h} \in \{\partial_{x_i}^{\varsigma_i},\partial^\varsigma,\Delta,\nabla, \nabla^k\}$ ($k\geqslant 2$), then $\mathbf{h} \boldsymbol{f}=\big(\mathbf{h} f_1,\cdots\!,\mathbf{h} f_3\big)^\top$,
\begin{align*}
&|\nabla^k \boldsymbol{f}|=\Big(\sum_{i=1}^3\sum_{|\varsigma|=k}|\partial_{x_1}^{\varsigma_1} \cdots\partial^{\varsigma_3}_{x_3}f_{i}|^2\Big)^\frac{1}{2} \quad \text{ for } k\in \mathbb{N}^*,\quad \diver \boldsymbol{f}=\sum_{k=1}^3 \partial_{x_k}f_k.
\end{align*}
\end{itemize}

\subsubsection{Notations in 3-D spherical  coordinates}\label{Nor}
\begin{itemize}
\item  Let $r=|\boldsymbol{x}|$ be the radial distance in spherical coordinates, and let $r\in I:=[0,\infty)$. For $k\in \mathbb{N}^*$, the following conventions are adopted:
\begin{align*}
&\qquad \ |f|_p =\|f\|_{L^p(I)},\ \   \|f\|_k=\|f\|_{H^k(I)},\ \    \int f\text{d}r= \int_{  I }  f \text{d}r,\ \  |f|_{C^k}=\|f\|_{C^k(  I )},\\
&\qquad \ D^{k, l}=\{f\in L^1_{loc}(  I ): |f|_{D^{k,l} (  I )}=|\partial_r^k f|_l<  \infty\},\ \   X([0,T]; Y)=X([0,T]; Y(  I )).
\end{align*}
In particular, for the Sobolev spaces defined on the open interval $(\mathfrak{a},\mathfrak{b})\subset I$, we use the abbreviation $X(\mathfrak{a},\mathfrak{b})=X((\mathfrak{a},\mathfrak{b}))$ for $X=L^p$, $W^{k,p}$, and $H^k$.
\item To simplify the notations, we put $\mathrm{D}_r^0 f=f$ and define the operator $\mathrm{D}_r$ as{\rm:}
\begin{align*}
\mathrm{D}_rf&:=(f_r,\frac{f}{r}),\quad \mathrm{D}_r^2f:=(f_{rr},(\frac{f}{r})_r),\quad 
\mathrm{D}_r^3f:=(f_{rrr},\frac{f_{rr}}{r},(\frac{f}{r})_{rr},\frac{1}{r}(\frac{f}{r})_r),\\
\mathrm{D}_r^4f& :=(f_{rrrr},(\frac{f_{rr}}{r})_r,(\frac{f}{r})_{rrr},(\frac{1}{r}(\frac{f}{r})_r)_r).
\end{align*}
For a vector, $|\cdot|_p$ denotes the $L^p(I)$-norm of its Euclidean length. Besides, the following useful properties will be used later: for $f=f(t,r)$,
\begin{align*}
&(\mathrm{D}_r f)_r=\mathrm{D}_r^2 f,\qquad (\mathrm{D}_r^3 f)_r=\mathrm{D}_r^4 f,\qquad \mathrm{D}_r^j f_t=(\mathrm{D}_r^j f)_t \quad \text{for $j=1,2,3,4$},\\
&|f_r|^2+|\frac{f}{r}|^2=|\mathrm{D}_r f|^2,\qquad |f_{rr}|^2+|(\frac{f}{r})_r|^2=|\mathrm{D}_r^2 f|^2,\\
&|(\mathrm{D}_r^2 f)_r|^2+|\frac{\mathrm{D}_r^2 f}{r}|^2=|\mathrm{D}_r^3 f|^2,\qquad |(\mathrm{D}_r^2 f)_{rr}|^2+|(\frac{\mathrm{D}_r^2 f}{r})_r|^2=|\mathrm{D}_r^4 f|^2.
\end{align*}
\end{itemize}

\subsubsection{Other notations and conventions}\label{othernote}
\begin{itemize}\smallskip
\item $C^\ell(\overline\Omega)$ $(\ell\in \mathbb{N},\,C(\overline\Omega)=C^0(\overline\Omega))$ 
denotes the space of all functions $f$ for which $\nabla^j f$ $(0\leqslant j\leqslant \ell)$ is bounded and uniformly continuous in $\Omega\subset \mathbb{R}^3$, which is equipped with the norm
\begin{equation*}
\|f\|_{C^\ell(\overline{\Omega})}:= \max_{0\leqslant j\leqslant \ell}\|\nabla^j f\|_{L^\infty(\Omega)}.
\end{equation*}
In particular, if $\Omega=\mathbb{R}^3$, $C^\ell(\overline{\mathbb{R}^3})$ denotes the space of all functions $f$ for which $\nabla^j f$ $(0\leqslant j\leqslant \ell)$ is bounded and uniformly continuous in $\mathbb{R}^3$.

\item $C^\infty_{\rm c}(\Omega)$ denotes the space of all functions $f$ for which $\nabla^j f$ $(j\in \mathbb{N})$ is continuous and compactly supported in $\Omega\subset \mathbb{R}^3$.

\item For any function spaces $(X_1,\cdots\!,X_k,X)$ and functions $(f,g,f_1,\cdots\!,f_k)$,
\begin{equation*}
\|f\|_{X_1\cap\cdots\cap X_k}:=\sum_{i=1}^k\|f\|_{X_i},\qquad \|g(f_1,\cdots\!,f_k)\|_{X}:=\sum_{i=1}^k\|gf_i\|_X.
\end{equation*}

In the energy identities, we use
$\|(f_1,\ldots,f_k)\|_{L^2}^2=\sum_{i=1}^k\|f_i\|_{L^2}^2$.
\item $\delta_{ij}$  is the Kronecker symbol satisfying $\delta_{ij} =1$ when $i = j$, 
and $\delta_{ij} =0$ otherwise.
\end{itemize}

\subsection{Local existence in 3-D Eulerian coordinates}\label{subsection-enlarge}
For simplicity, we denote  
\begin{equation}\label{bianliang}
\phi=\frac{A\gamma}{\gamma-1} \rho^{\gamma-1}, \quad h=\phi^{2e}=\frac{1}{a}\rho^{\delta-1},\quad\text{and}\quad \boldsymbol{\psi}=\frac{2\alpha a\delta}{\delta-1} \nabla h=\frac{2\alpha\delta}{\delta-1} \nabla \rho^{\delta-1},
\end{equation}
where $ a=\big(\frac{A\gamma}{\gamma-1}\big)^{\frac{1-\delta}{\gamma-1}},\  e=\frac{\delta-1}{2(\gamma-1)}<0$, 
then by \eqref{fandan},  the Cauchy problem \eqref{eq:1.1}{\rm--}\eqref{10000} with \eqref{eqs:CauchyInit}{\rm--}\eqref{e1.3}  can be rewritten as
\begin{equation}
\begin{cases}
\label{eq:cccq}
\displaystyle
\  \rho_t+\boldsymbol{U}\cdot\nabla\rho+\rho\diver \boldsymbol{U}=0,\\[3pt]
\displaystyle
\ \boldsymbol{U}_t+\boldsymbol{U}\cdot \nabla \boldsymbol{U} + \nabla \phi+a h L\boldsymbol{U}=(2\alpha)^{-1}\boldsymbol{\psi}\cdot Q(\boldsymbol{U})-\nabla \Phi,\\[3pt]
\displaystyle
\ \Delta \Phi =4\pi G   \rho,\\[3pt]
\ (\rho, \boldsymbol{U})(0, \boldsymbol{x})=\big(\rho_0, \boldsymbol{U}_0   \big)(\boldsymbol{x})\quad &\text{for}\ \ \boldsymbol{x}\in \mathbb{R}^3,\\[3pt]
 \  (\rho,\boldsymbol{U}, \Phi )(t,\boldsymbol{x}) \to \left(0,\boldsymbol{0}, 0\right)\quad \text{as}\quad  |\boldsymbol{x}|\to \infty & \text{for}\quad   t\geqslant 0.
 \end{cases}
\end{equation}

Notice that $ah=\rho^{\delta-1}\to\infty$ as $|\boldsymbol{x}|\to\infty$ for $0<\delta<1$. Thus, in addition to $\boldsymbol{\psi}$, we need to estimate the weighted derivatives of $\boldsymbol{U}$.
 \begin{theorem}\label{localthm} Let \eqref{10000} hold, $\gamma>1$, $0<\delta<1$ and $G\in\mathbb R$. Assume  that the initial data $(\rho_{0}, \boldsymbol{U}_0)$ are spherically symmetric and satisfy \eqref{th78}--\eqref{th78zx}.
 Then there exist a  $T_\ast>0$ and  a unique regular solution $(\rho, \boldsymbol{U}, \Phi)$ on $[0,T_\ast]\times \mathbb{R}^3$ to  \eqref{eq:cccq} satisfying \eqref{reg11} with $T$ replaced by $T_*$.
 %moreover,
 %\begin{align*}
   %  &t^{\frac{1}{2}}\boldsymbol{U}\in L^\infty([0,T_\ast];D^4(\mathbb{R}^3)), 
%\quad t^{\frac{1}{2}}\boldsymbol{U}_t\in L^\infty([0,T_\ast];D^2(\mathbb{R}^3))\cap L^2([0,T_\ast]; D^3(\mathbb{R}^3)),\\
%&t^{\frac{1}{2}}\boldsymbol{U}_{tt}\in L^\infty([0,T_\ast];L^2(\mathbb{R}^3)),\quad  t^{\frac{1}{2}}\rho^{\frac{\delta-1}{2}}\boldsymbol{U}_{tt}\in L^2([0,T_\ast];D^1(\mathbb{R}^3)),\\
%& \nabla \Phi_t\in L^\infty([0,T_\ast]; H^1(\mathbb{R}^3)),\quad \nabla \Phi_{tt}\in L^\infty([0,T_\ast]; L^2(\mathbb{R}^3)),
%\end{align*}
Moreover, $(\rho, \boldsymbol{U}, \Phi)$ is spherically symmetric with the form \eqref{e1.4}, and 
\begin{equation*}
(\phi,h)(t, \boldsymbol{x})=\big(\frac{A\gamma}{\gamma-1} \rho^{\gamma-1}, \frac{1}{a}\rho^{\delta-1}\big)(t, \boldsymbol{x})=(\phi,h)(t,r),\ \  \boldsymbol{\psi}=   \frac{2\alpha\delta}{\delta-1} \nabla \rho^{\delta-1}(t,\boldsymbol{x})=\psi(t,r)\frac{\boldsymbol{x}}{r}.
\end{equation*}
\end{theorem}
Here, the definition of regular solutions to problem \eqref{eq:cccq} is similar to Definition \ref{d1}: $(\rho, \boldsymbol{U},\Phi)$ solves  problem \eqref{eq:cccq} in the sense of distributions, and has all the regularities required in Definition \ref{d1}.
The detailed proof for  Theorem \ref{localthm} will be given in \S  \ref{eq:8sec}.

\subsection{Local existence  in the spherical coordinates}
Based on \eqref{coeff} and \eqref{e1.4}, the Cauchy problem \eqref{eq:1.1}{\rm--}\eqref{10000} with \eqref{eqs:CauchyInit}{\rm--}\eqref{e1.3} can be transformed to the following  initial-boundary value problem of $(\rho,u, \Phi)(t,r)$ on $ [0,T]\times I$:
\begin{equation}\label{e1.5}
\begin{cases}
\displaystyle 
\ \rho_t+(\rho u)_r+\frac{ 2\rho u}{r} =0,\\[3pt]
\displaystyle
\ \rho u_t+\rho u u_r+P_r-2\alpha\delta\big(\rho^\delta(u_r+\frac{2u}{r})\big)_r+4\alpha \frac{u}{r}(\rho^\delta)_r   +\rho \Phi_r=0,\\[3pt]
\ (r^2 \Phi_r)_r=4\pi Gr^2\rho,\\[3pt]
\displaystyle
\ (\rho, u)(0,r)=(\rho_0, u_0)(r)\qquad\qquad \qquad  \quad \  \  \text{for}\quad r\in I,\\[3pt]
\displaystyle \ u(t,0)=\Phi_r(t,0)=0 \quad \qquad \qquad\quad\ \ \ \ \ \qquad  \text{for} \quad t\in (0,T],\\[3pt]
\displaystyle
\  \left(\rho,u,\Phi\right)(t,r)\to \left(0,0,0\right)\quad \ \text{as}\quad  r\to \infty\quad \ \text{for}\quad   t\in (0,T].
\end{cases}
\end{equation}
Based on  \eqref{e1.4}, we say that $(\rho, u, \Phi)(t,r)$ is a regular 
solution of  \eqref{e1.5} on $[0,T]\times I$ if 
$(\rho, \boldsymbol{U}, \Phi)(t,\boldsymbol{x})$ is a regular solution  of problem  \eqref{eq:1.1}{\rm--}\eqref{10000} with \eqref{eqs:CauchyInit}{\rm--}\eqref{e1.3}  on $[0,T]\times\mathbb{R}^3$. We now give the following local existence result in spherical coordinates.

\begin{theorem}\label{rth11} Let \eqref{10000} and \eqref{coeff} hold, $\gamma>1$, $0<\delta<1$ and $G\in\mathbb R$.
Assume that the initial data $(\rho_0, u_0)(r)$ satisfy 
\begin{equation}\label{symir}
\begin{aligned}
&0<\rho_0,\quad r^2\rho_0\in L^1(I), \quad   r^{\frac 13}(\rho_0^{\frac{\delta-1}{2}})_r\in L^{6}(I),\quad r^{\frac23} \mathrm{D}_r (\rho_0^{\delta-1})_{r} \in L^3(I),\\
&r\big(\mathrm{D}_r^2(\rho_0^{\delta-1})_{r},(\rho_0^{\gamma-1})_r, \mathrm{D}_r^2(\rho_0^{\gamma-1})_{r},u_0,\mathrm{D}_r u_0, \mathrm{D}_r^2 u_0, \mathrm{D}_r^3 u_0\big)\in L^2(I),
\end{aligned}
\end{equation}
and the initial  compatibility conditions:
\begin{equation}\label{th78zxq}
\begin{aligned}
&r\rho_0^{\frac{\delta-1}{2}}\mathrm{D}_r u_0=\big(\tilde g_1,\tilde g_2\big),\quad r \rho_0^{\frac{\delta-1}{2}}\mathrm{D}_r\big(\rho_0^{\delta-1}\tilde L u_0\big)=\big(\tilde g_3,\tilde g_4\big),\quad r\rho_0^{\delta-1}\tilde Lu_0=\tilde g_5,
\end{aligned}
\end{equation}
for some $\tilde g_i(i=1,\cdots,5)\in L^2(I)$, where  $\tilde Lu_0=\big((u_0)_{r}+\frac{2u_0}{r}\big)_r$ and the operator $\mathrm{D}_r$ is defined in \S \ref{Nor}.
Then there exists $T_*>0$ such that problem \eqref{e1.5} admits a unique regular solution $(\rho, u,\Phi)(t,r)$ on $[0,T_*]\times I$ that satisfies
\begin{align}
&\rho>0,\quad r^2\rho \in C([0,T_*];L^1(I)), \quad (\rho^{\delta-1})_r\in C([0,T_*]\times I),\nonumber\\
&r( (\rho^{\gamma-1})_r,  \mathrm{D}_r^2(\rho^{\gamma-1})_r )\in C([0,T_*];L^2(I)),\quad r^{\frac 13}(\rho^{\frac{\delta-1}{2}})_r\in  L^\infty([0,T_*]; L^{6}(I)),\nonumber\\
&  r^{\frac 23} \mathrm{D}_r (\rho^{\delta-1})_{r}\in C([0,T_*];L^3(I)),\quad r  \mathrm{D}_r^2(\rho^{\delta-1})_{r} \in C([0,T_*];L^2(I)),\nonumber\\
&r (u, \mathrm{D}_ru,  \mathrm{D}_r^2 u,  \mathrm{D}_r^3 u,u_{t},  \mathrm{D}_r u_t)\in C([0,T_*];L^2(I)),\label{spdd}\\
&r\rho^{\frac{\delta-1}{2}} \mathrm{D}_ru\in C([0,T_*];L^2(I)),\quad r \rho^{\frac{\delta-1}{2}}  \mathrm{D}_r u_t\in L^\infty([0,T_*];L^2(I)),\nonumber\\
&r\rho^{ \delta-1}( \mathrm{D}_r^2u, \mathrm{D}_r^3u)\in C([0,T_*];L^2(I)),\quad r ( \mathrm{D}_r^4 u, \mathrm{D}_r^2 u_t,\rho^{\delta-1}\mathrm{D}_r^4u)\in L^2([0,T_*];L^2(I)),\nonumber\\
&t^\frac{1}{2}r(u_{tt},\mathrm{D}_r^2u_{t},\mathrm{D}_r^4u)\in L^\infty([0,T_*];L^2(I)),\quad t^{\frac12}r \mathrm{D}_ru_{tt}\in L^2([0,T_*];L^2(I)), \nonumber\\
&r(\Phi_r, \mathrm{D}_r\Phi_r, \mathrm{D}_r^2\Phi_{r})\in C([0,T_*];L^2(I)),\nonumber
\end{align}    
and 
\begin{equation}\label{spd2}
\begin{aligned}
(\rho,\rho_r,\rho_t,u,\mathrm{D}_r u, \Phi_r)\in C((0,T_*];C(\bar I))\ \ \text{and} \ \ (u_t,\mathrm{D}_r^2 u)\in C((0,T_*];C(\bar I)).
\end{aligned}
\end{equation}
\end{theorem}
\begin{proof}
First, we verify \eqref{th78}--\eqref{th78zx} for the initial data given by \eqref{eqs:CauchyInit}. On any bounded annulus away from the origin, \eqref{symir} gives the local $H^3$-regularity of $\rho_0^{\gamma-1}$, $\rho_0^{\delta-1}$ and $\boldsymbol U_0$. Thus one can use the pointwise relations given after Lemma \ref{lemma-initial} in Appendix B. To deal with the origin, let $f=\rho_0^{\gamma-1}$ or $\rho_0^{\delta-1}$. It follows from \eqref{symir} and the H\"older inequality that, for $0<r<1$,
\[
|f_{rr}(r)|\leqslant |f_{rr}(1)|+
\Big(\int_0^1 s^2|f_{sss}(s)|^2\,\mathrm ds\Big)^{\frac12}
\Big(\frac1r-1\Big)^{\frac12}.
\]
Thus $f_r$ and $f$ have finite limits at $r=0$, and $r\mathrm D_rf_r\in L^2(0,1)$. Since $\gamma>1$ and $\delta<1$, both $\rho_0$ and $\rho_0^{-1}$ are bounded on each bounded ball. In particular, $\rho_0^{\frac{\delta-1}{2}}$ is locally Lipschitz continuous.

By the above and \eqref{symir}, the derivatives of $\rho_0^{\gamma-1}$, $\rho_0^{\delta-1}$ and $\boldsymbol U_0$ up to the second order obtained for $r>0$ are locally square integrable in $\mathbb R^3$. We now show that the derivatives up to the third order agree with the distributional derivatives in $\mathbb R^3$. Indeed, multiplying the test function by a smooth radial cut-off function $\varphi$ vanishing on $B_R$ and equal to one outside $B_{2R}$, with $|\nabla\varphi|\leqslant C/R$, one has
\[
\|\nabla\varphi\|_{L^2}\leqslant C R^{\frac12}.
\]
Hence, in each integration by parts, the term containing $\nabla\varphi$ tends to zero as $R\to0$ by the H\"older inequality. Applying this argument successively up to the third order, one obtains \eqref{th78} from \eqref{symir} and Lemma \ref{lemma-initial}.

Next, since $\nabla\times\boldsymbol U_0=0$, it follows from \eqref{coeff} that
\[
L\boldsymbol U_0=-(2\alpha+\beta)\nabla\diver\boldsymbol U_0
=-2\alpha\delta\,\tilde L u_0\,\frac{\boldsymbol x}{r}.
\]
Notice that $\rho_0^{\delta-1}L\boldsymbol U_0\in H^1(B_R)$ for any $R>0$, since $\rho_0^{\delta-1}$ is locally Lipschitz continuous and $\boldsymbol U_0\in H^3$. Thus Lemma \ref{lemma-initial} and \eqref{th78zxq} yield
\[
\begin{aligned}
&\|\rho_0^{\frac{\delta-1}{2}}\nabla\boldsymbol U_0\|_{L^2}
+\|\rho_0^{\delta-1}L\boldsymbol U_0\|_{L^2}
+\|\rho_0^{\frac{\delta-1}{2}}\nabla(\rho_0^{\delta-1}L\boldsymbol U_0)\|_{L^2}
\leqslant C\sum_{i=1}^5|\tilde g_i|_2.
\end{aligned}
\]
This gives \eqref{th78zx}.

Consequently, Theorem \ref{localthm} yields a unique regular solution of \eqref{eq:cccq} with the form \eqref{e1.4}. Since $\boldsymbol U\in C([0,T_*];C^1(\overline{\mathbb R^3}))$, the continuity equation along the characteristics of $\boldsymbol U$ and the above lower bound of $\rho_0$ on bounded balls imply that $\rho$ is bounded away from zero on $[0,T_*]\times B_R$ for any $R>0$. Thus the continuity equation allows us to pass from the conservative form of the momentum equation to $\eqref{eq:cccq}_2$ and conversely on each bounded ball. This also gives the uniqueness for \eqref{e1.5} in the class of regular solutions. By spherical symmetry and the continuity of $\boldsymbol U$ and $\nabla\Phi$, one has $u(t,0)=\Phi_r(t,0)=0$.

Finally, applying Lemma \ref{lemma-L6} to the difference of $\nabla\rho^{\delta-1}$ at any two times, we obtain from Definition \ref{d1} that
\[
\nabla\rho^{\delta-1}\in C([0,T_*];C(\overline{\mathbb R^3})).
\]
This, together with Definition \ref{d1}, \eqref{reg11} and Lemma \ref{lemma-initial}, yields \eqref{spdd}. Here the pointwise relations in Lemma \ref{lemma-initial} apply also to the differences of the weighted derivatives at two times, since the coefficients relating the derivatives depend only on $\boldsymbol x/r$ and the weights are spherically symmetric. Moreover, from
\[
(\delta-1)\nabla\rho=\rho^{2-\delta}\nabla\rho^{\delta-1},\qquad
\rho_t=-\boldsymbol U\cdot\nabla\rho-\rho\diver\boldsymbol U,
\]
one has $(\nabla\rho,\rho_t)\in L^\infty([0,T_*]\times\mathbb R^3)$. Hence $\rho$ is Lipschitz continuous in space and time, and the above two equalities imply $(\nabla\rho,\rho_t)\in C([0,T_*];C(\overline{\mathbb R^3}))$.

For any $0<\tau<T_*$, Definition \ref{d1} and \eqref{reg11} yield
\[
(\boldsymbol U_t,\nabla^2\boldsymbol U)\in C([\tau,T_*];H^1)\cap L^\infty([\tau,T_*];H^2).
\]
By weak lower semicontinuity, the $H^2$-bound holds at every time in $[\tau,T_*]$. Thus, by interpolation, $(\boldsymbol U_t,\nabla^2\boldsymbol U)\in C([\tau,T_*];H^{s'})$ for $\frac32<s'<2$. Notice that, for $r>0$,
\[
u(t,r)=U_1(t,r,0,0),\quad
\frac{u}{r}(t,r)=\partial_{x_2}U_2(t,r,0,0),\quad
\Big(\frac{u}{r}\Big)_r(t,r)=\partial_{x_1}\partial_{x_2}U_2(t,r,0,0).
\]
Hence, by the Sobolev embedding theorem and $\nabla\Phi\in C([0,T_*];H^2)$, one obtains \eqref{spd2}, including the continuity at $r=0$.
\end{proof}

\section{Uniform Upper Bound of the Density}\label{eq:3sec}

This section is devoted to establishing the uniform upper bound of $\rho$ on any finite time interval.
Let $(\rho, u, \Phi)(t,r)$ be the regular solution of problem \eqref{e1.5} on $[0,T]\times I$ obtained in Theorem \ref{rth11}. 
In \S \ref{eq:3sec}--\S \ref{eq:6sec} and \S \ref{eq:7sec},
 $C_0\in (1,\infty)$ is a generic constant depending only on $(\rho_0,u_0,   A, \alpha,\beta, \gamma,\delta)$, and $C(l_1,\cdots\!,l_k)\in (1,\infty)$ is a generic constant depending on $C_0$ and parameters $(l_1,\cdots\!,l_k)$, 
which may be different at each occurrence, \textit{i.e.},
\begin{equation*}
C_0=C_0(A,\alpha,\beta,\gamma, \delta, \rho_0,u_0),\qquad C(l_1,\cdots\!,l_k)=C(l_1,\cdots\!,l_k,C_0).
\end{equation*}
In particular, $C(G,l_1,\cdots\!,l_k)$ denotes a generic constant, which can be chosen to depend continuously on $|G|$, such that
\begin{equation*}
\lim_{G\to 0}C(G,l_1,\cdots\!,l_k)= C(l_1,\cdots\!,l_k,C_0),\qquad \lim_{|G|\to \infty}C(G,l_1,\cdots\!,l_k)=\infty.
\end{equation*}

\subsection{Upper bound of $\rho$}\label{api1}
Define the characteristic functions $(\chi^\flat_\sigma,\chi^\sharp_\sigma)$ ($\sigma>0$) as
\begin{equation}\label{chi-sigma}
\chi^\flat_\sigma(r):=\begin{cases}
1&r\in[0,\sigma),\\
0&r\in[\sigma,\infty),
\end{cases}\qquad \chi^\sharp_\sigma:=1-\chi^\flat_\sigma.
\end{equation}

Then we first have the basic energy estimates. 
\begin{lemma}\label{dl2}
Assume that the parameters $(G, \delta, \gamma)$ satisfy
%\eqref{canshu}.
\begin{equation}\label{jiashe}
%\begin{aligned}
  \delta\in(\frac23,1)\quad  \gamma>\frac43\quad  \text{if}\quad   G>0;\qquad  \delta\in(\frac23,1)\quad  \gamma>1 \quad  \text{if}\quad G<0.
%\end{aligned}
\end{equation}
Then there exists a constant $C(G)>0$ such that 
%\begin{equation*}
\begin{align*}
\int   r^2\big(\rho+\rho u^2+ \rho^\gamma\big) {\rm{d}}r+  \int_0^t\int r^2 \rho^{\delta} (|  u_r|^2+ |   r^{-1}  u|^2) {\rm{d}}r {\rm{d}}s\leqslant C(G)\quad \text{for\,all\,}\, t\in[0,T].
%&\int   r^2\big(\rho+\rho u^2+ \rho^\gamma\big) {\rm{d}}r+  \int_0^t\int r^2 \rho^{\delta} (|  u_r|^2+ |   r^{-1}  u|^2) {\rm{d}}r {\rm{d}}s\leqslant C(G)\quad &&\text{if $G<0$},
\end{align*}
%\end{equation*}
%for all $t\in[0,T]$.
  
\end{lemma}
\begin{proof}
We divide the proof into two steps.

\textbf{1.} The case for $G>0$. First, integrating $\eqref{e1.5}_1$ with the weight $\tilde r^2$ over $[0,t]\times [0,r]$, one has
\[
 \int_0^r\tilde r^2(\rho(t,\tilde r)-\rho_0(\tilde r))\text{d}\tilde r
 =-\int_0^t r^2(\rho u)(s,r)\text{d}s.
\]
Since $r^2\rho u\in L^1([0,T]\times I)$, letting $r\to\infty$ along a suitable sequence, one obtains
\begin{equation}\label{L1-rho}
|r^2\rho(t)|_1=|r^2\rho_0|_1\leqslant C_0 \qquad \forall \ t\in [0,T].
\end{equation}

Then, according to $\eqref{e1.5}_3$ and the continuity of $\nabla\Phi$ at the origin, one has
\begin{equation}\label{eq:poten}
r^2\Phi_r=4\pi G\int_0^r \tilde r^2\rho(t,\tilde r)\text{d}\tilde r.
\end{equation}
Differentiating \eqref{eq:poten} with respect to $t$ and using $\eqref{e1.5}_1$, one obtains
\begin{equation}\label{eq:miss}
   r^2\Phi_{tr}=-4\pi G r^2\rho u.\end{equation}

Next, multiplying $\eqref{e1.5}_2$ by $r^2 u$ and using \eqref{eq:miss}, one has
\begin{equation}\label{eq:general}
    \begin{aligned}
       &\, r^2 \Big( \frac12 \rho u^2 +\frac{A}{\gamma-1}  \rho^{\gamma}-\frac{1}{8\pi G}   \Phi_r^2\Big)_t  +2\alpha \delta   r^2 \rho^{\delta} \Big(u_r+\frac{\delta-1}{\delta}\frac{2u}{r}\Big)^2+4\alpha\frac{3\delta-2}{\delta} \rho^{\delta}u^2\\
       & =-\Big(r^2\big(\underbrace{\frac{1}{2} \rho u^3+\frac{A\gamma }{\gamma-1} \rho^{\gamma}u-2\alpha  \rho^{\delta} u(\delta u_r+(\delta-1)\frac{2u}{r})}_{:=\mathcal{B}_1}\big)\Big)_r.
    \end{aligned}
    \end{equation}
Integrating the above over $[0,t]\times I$, one obtains
\begin{equation}\label{eq:energy}
\begin{aligned}
&\,\int r^2\big( \frac{\rho u^2}{2}    +\frac{A\rho^{\gamma}}{\gamma-1}  \big)\text{d}r+2\alpha\delta \int_0^t | r \rho^{\frac{\delta}{2}} \big(u_r+\frac{\delta-1}{\delta}\frac{2u}{r}\big)|_2^2\text{d}s +4\alpha  \frac{3\delta-2}{\delta}\int_0^t |  \rho^{\frac{\delta}{2}}  u|_2^2 \text{d}s\\
&\leqslant \frac{1}{8\pi G}| r\Phi_r|_2^2 +C_0(|r^2\rho_0u_0^2|_1+|r^2\rho_0^{\gamma}|_1),
\end{aligned}
\end{equation}
where we have used the fact that $r^2\mathcal{B}_1$ vanishes at $r=0$ and
\begin{align*}
|r^2\mathcal{B}_1|_1
&\leqslant C_0|r^2\rho|_1|u|_\infty\big(|u|_\infty^2+|\rho|_\infty^{\gamma-1}\big)
+C_0|\rho|_\infty^\delta|ru|_2|r\mathrm{D}_ru|_2.
\end{align*}
Indeed, by \eqref{spdd} and the regularity of the solution, the right-hand side is integrable over $[0,T]$. Hence, one can choose a sequence of $\omega\to\infty$ such that
\[
 \int_0^T \omega^2|\mathcal B_1(s,\omega)|\text{d}s\to 0.
\]
Thus one can first integrate \eqref{eq:general} over $[0,t]\times[0,\omega]$ and then let $\omega\to\infty$ along this sequence.

By \eqref{spdd} and Lemma \ref{tuoyuan}, $\nabla\Phi$ coincides with the gradient of the Newtonian potential, since their difference is harmonic and belongs to $L^2$. Thus
\begin{equation}\label{eq:phi}
    \|\nabla \Phi\|_{L^2}\leqslant C_0G\|\rho\|_{L^{\frac65}},
\end{equation}
which, along with the interpolation and Young inequalities, yields 
\begin{equation}\label{xishou}
\begin{aligned}
G^{-1}|r\Phi_r|_2^2
&\leqslant C_0G\|\rho\|_{L^{\frac65}}^2
 \leqslant C_0G\|\rho\|_{L^1}^{\frac{5\gamma-6}{3(\gamma-1)}} \|\rho\|_{L^\gamma}^{\frac{\gamma}{3(\gamma-1)}}\leqslant C(G)+\frac{A}{4(\gamma-1)}|r^2\rho^{\gamma}|_1,
\end{aligned}
\end{equation}
where we have used the condition $\frac{1}{3(\gamma-1)}<1$ (\textit{i.e.}, $\gamma>\frac{4}{3}$).
Then  \eqref{eq:energy}, \eqref{xishou}, and  
    \begin{equation*}
         |r^2\rho_0 u_0^2|_1+|r^2\rho_0^{\gamma}|_1    \leqslant C_0\|\rho_0\|_{L^1}(\|\boldsymbol U_0\|^2_{L^\infty}+ \|\rho_0\|_{L^\infty}^{\gamma-1})\leqslant C_0
    \end{equation*}
complete the proof for the case $G>0$. Additionally,  it follows from \eqref{xishou}  that
\begin{equation}\label{eq:shi1}
    |r\Phi_r|_2^2\leqslant C(G).
\end{equation}

\textbf{2.} The case for $G<0$. Notice that when $G<0$, $-\frac{1}{8\pi G}  r^2 \Phi_r^2$ in \eqref{eq:general} is nonnegative,
thus, integrating \eqref{eq:general} over $[0,t]\times I$ and using Lemma \ref{tuoyuan}, one obtains the desired estimates and \eqref{eq:shi1}, since
\[
 |G|^{-1}|r\Phi_r(0)|_2^2\leqslant C_0 |G|\|\rho_0\|_{L^{\frac65}}^2\leqslant C_0|G|.\qedhere
\]
\end{proof}

Next, we have the BD entropy estimate.
\begin{lemma}\label{dl1}
Assume \eqref{jiashe} holds. Then there exist two constants $C(G,T)>0$ and $C(G)>0$ such that 
\begin{equation*} 
\begin{aligned}
&\int r^2 \big( \rho  v^2+  \rho^{\gamma}+|(\rho^{\delta-\fr12})_r|^2\big){\rm{d}}r   +\int_0^t\int r^2    \rho^{\gamma+\delta-3}\rho_r^2   {\rm{d}}r  {\rm{d}}s\leqslant C(G,T) \quad &\text{if $G>0$}; \\
&\int r^2 \big( \rho  v^2+  \rho^{\gamma}+|(\rho^{\delta-\fr12})_r|^2\big){\rm{d}}r   +\int_0^t\int r^2 \big(   \rho^{\gamma+\delta-3}\rho_r^2-G\rho^{\delta+1}\big)  {\rm{d}}r  {\rm{d}}s\leqslant C(G) \quad &\text{if $G<0$}, 
\end{aligned}
\end{equation*}
for all $t\in[0,T]$,
where $v$ is the effective velocity in spherical coordinates,
\begin{equation}\label{V-expression}
v=u+2\alpha\delta\rho^{\delta-2}\rho_r.
\end{equation}
\end{lemma}

\begin{proof} 
We divide the proof into two steps.

\textbf{1.} The case for $G>0$ with $\delta\in(\frac23,1)$ and  $\gamma>\frac43$. First, it follows from $\eqref{e1.5}_1${\rm--}$\eqref{e1.5}_2$ that the effective velocity $v$ satisfies
\begin{equation}\label{dentropy}
\rho v_t+\rho u v_r+P_r+\rho \Phi_r=0.
\end{equation}

Notice that $v$ is bounded on $[0,T]\times I$ by \eqref{spdd}, \eqref{V-expression} and Lemma \ref{lemma-L6}. Moreover, on any bounded interval away from the origin, $v_r$ and $v_t$ belong to $L^\infty([0,T];L^3)$ by \eqref{spdd} and \eqref{dentropy}. Thus, multiplying \eqref{dentropy} by $r^2 v$, one has
\begin{equation}\label{en2}
    \begin{aligned}
        &\,\Big(\frac12r^2 \rho v^2+\frac{A}{\gamma-1}r^2 \rho^{\gamma}-\frac{1}{8\pi G}r^2 \Phi_r^2\Big)_t+2A\alpha\gamma \delta r^2\rho^{\gamma+\delta-3}\rho_r^2-8\pi \alpha G r^2 \rho^{\delta+1}\\
        &=-\Big(r^2 \big(\underbrace{\frac12  \rho u v^2+\frac{A\gamma}{\gamma-1} \rho^{\gamma}u+2\alpha  \rho^{\delta} \Phi_r}_{:=\mathcal{B}_2}\big)\Big)_r.
    \end{aligned}
\end{equation}
Integrating \eqref{en2} over $[0,t]\times I$, by \eqref{xishou}, one has
\begin{equation}\label{en21}
    \begin{aligned}
        &\,\int\Big(\frac12r^2 \rho v^2+\frac{3A}{4(\gamma-1)}r^2 \rho^{\gamma}\Big)\text{d}r+2A\alpha\gamma \delta \int_0^t |r\rho^{\frac{\gamma+\delta-3}{2}}\rho_r|_2^2\text{d}s\\
        &\leqslant   \underline{8\pi \alpha G \int_0^t \int r^2 \rho^{\delta+1}\text{d}r \text{d}s}_{\mathcal{R}_1}+C(G)(1+|r^2\rho_0|_1|v_0|_\infty^2),
    \end{aligned}
\end{equation}
where the boundary terms have been treated as in Lemma \ref{dl2}. Indeed, it follows from \eqref{spdd} and \eqref{V-expression} that
\begin{align*}
 |r^2\mathcal{B}_2|_1
 &\leqslant C_0 |r^2\rho|_1|u|_\infty \big(|v|_\infty^2+|\rho|_\infty^{\gamma-1}\big)
 +C_0 |r^2\rho|_1^{\frac12}|\rho|_\infty^{\delta-\frac12}|r\Phi_r|_2.
\end{align*}

For $\mathcal{R}_1$,  notice that  $\tilde\theta=\frac{\delta}{3\gamma+3\delta-4}\in(0,\frac13)$ since $\gamma>\frac43$, then one obtains from the H\"older and Sobolev inequalities that
\begin{equation*}
\begin{aligned}
&\,\mathcal{R}_1 \leqslant C(G)\int_0^t  \int  \big(r^2\rho\big)^{1-\tilde{\theta}}\big(r^2\rho^{3(\gamma+\delta-1)}\big)^{\tilde\theta}\text{d}r\text{d}s\\
%&\leqslant C(G)\int_0^t \big|\big(r^2\rho\big)^{1-\tilde{\theta}}\big|_{\frac{1}{\tilde{\theta}}}\big|\big(r^2\rho^{3(\gamma+\delta-1)}\big)^{\tilde\theta}\big|_{\frac{1}{\tilde\theta}}\text{d}s\\
&\leqslant C(G)\int_0^t  |r^2\rho|_1^{1-\tilde\theta}\Big(\int r^2\rho^{3(\gamma+\delta-1)}\text{d}r\Big)^{\tilde\theta}\text{d}s\leqslant C(G) \int_0^t \Big(\int \big(\rho^{\frac{\gamma+\delta-1}{2}}\big)^6 \text{d}{\boldsymbol{x}}\Big)^{\tilde\theta}\text{d}s\\
&\leqslant C(G) \int_0^t  \Big(\int \big|\nabla\rho^{\frac{\gamma+\delta-1}{2}}\big|^2\text{d}{\boldsymbol{x}}\Big)^{3\tilde\theta}\text{d}s\leqslant C(G)  \int_0^t \big|r\rho^{\frac{\gamma+\delta-3}{2}}\rho_r\big|_2^{6\tilde\theta}\text{d}s,
\end{aligned}
\end{equation*}
where we have used the fact that $\rho^{\frac{\gamma+\delta-1}{2}}\to0$ as $r\to\infty$. This, together with $3\tilde\theta<1$, the Young inequality, Lemma \ref{dl2}, \eqref{V-expression} and \eqref{en21}, yields the desired estimates.

\textbf{2.} The case for  $G<0$  with $\delta\in(\frac23,1)$ and  $\gamma>1$. Since $-\frac{1}{8\pi G}  r^2 \Phi_r^2$ and $-8\pi \alpha G r^2 \rho^{\delta+1}$ are nonnegative,  the desired estimates follow from integrating \eqref{en2} over $[0,t]\times I$ and using Lemma \ref{tuoyuan}.
\end{proof}

\subsection{$L^p$-estimates of $\rho$}

Next, we show the $L^p$-estimates ($p\in (1, \infty]$) of $r^2\rho$.
\begin{lemma}\label{far-p-infty}
Let $\omega>0$ and assume \eqref{jiashe} holds. Then, for all $p\in(1,\infty]$ and $t\in[0,T]$, one has
%For any $\delta> \fr 23$, $\gamma> \frac43$, and $\omega>0$, there exists a constant  $C(G,\omega)>0$  such that, for any $\omega$$ and $ $t\in[0,T]$,
\begin{equation*}
\begin{aligned}
&|\chi^\sharp_\omega r^2 \rho(t)|_p\leqslant C(G,T,\omega)\quad\text{if $G>0$}; \qquad|\chi^\sharp_\omega r^2 \rho(t)|_p\leqslant C(G,\omega) \quad \text{if $G<0$}.
\end{aligned}
\end{equation*}

\end{lemma}

\begin{proof}
\textbf{1.} The case for $G>0$.
Let $\omega>0$. Notice that $r^2\rho\in W^{1,1}(\omega,\infty)$ by \eqref{L1-rho} and
\[
 |\chi^\sharp_\omega r^2\rho_r|_1
 \leqslant C_0 |r^2\rho|_1|\rho|_\infty^{1-\delta}|(\rho^{\delta-1})_r|_\infty<\infty.
\]
It follows from \eqref{L1-rho}, Lemmas \ref{dl2}, \ref{dl1}, \ref{calculus} and the H\"older inequality that, for any $t\in [0,T]$,
\begin{align*}
&\,|\chi^\sharp_\omega r^2\rho|_\infty \leqslant |\chi^\sharp_\omega (r^2\rho)_r|_1\leqslant C_0 (|r (\rho^{\delta-\frac12})_r|_2| r\rho^{\frac12}|_2 |\chi_\omega^\sharp  r^2 \rho|_\infty^{1-\delta}|\chi_\omega^\sharp r^{2(\delta-1)}|_\infty+ |\chi_\omega^\sharp r^{-1}|_\infty |r^2\rho|_1 )\\
&\leqslant C(G,T,\omega) (1+|\chi_\omega^\sharp  r^2 \rho|_\infty^{1-\delta} ),
\end{align*}
which, along  with the Young inequality,  yields that 
\begin{equation}\label{yinli4dian22}
|\chi^\sharp_\omega r^2\rho|_\infty\leqslant C(G,T,\omega).
\end{equation}
Moreover, \eqref{L1-rho} and \eqref{yinli4dian22} imply that, 
for any $p\in(1,\infty)$ and $t\in [0,T]$,
\begin{equation*}
|\chi^\sharp_\omega r^2\rho|_p\leqslant |\chi^\sharp_\omega r^2\rho|_\infty^{1-\frac{1}{p}}|r^2\rho|_1^\frac{1}{p} \leqslant C(G,T,\omega).
\end{equation*}

\textbf{2.} The case for $G<0$. Since $|r(\rho^{\delta-\frac12})_r|_2$ is bounded by $C(G)$, the desired estimate can be obtained by the same argument as in the case of $G>0$. 
\end{proof}

The next lemma concerns the $r$-weighted $L^p(0,1)$-estimates of $\rho$ for $p\in [1,\infty]$.

\begin{lemma}\label{l4.3}
Assume \eqref{jiashe} holds. Then there exist four positive constants $C(G,T)$, $C(G,T,p)$, $C(G)$ and $C(G,p)$ such that 
\begin{equation*}
\begin{aligned}
& |\chi_1^\flat r^{\frac{1}{2\delta-1}} \rho(t)|_\infty\leqslant C(G,T), \quad 
 |\chi_1^\flat r^{\frac{1}{2\delta-1}-\frac 1p} \rho(t)|_p\leqslant C(G,T,p),  \,   \, &&\text{if $G>0$}; \\
&|\chi_1^\flat r^{\frac{1}{2\delta-1}} \rho(t)|_\infty\leqslant C(G), \quad 
 |\chi_1^\flat r^{\frac{1}{2\delta-1}-\frac 1p} \rho(t)|_p\leqslant C(G,p),  \,   \, &&\text{if $G<0$},
\end{aligned}
\end{equation*}
for all $\ p\in[1,\infty)$ and all $t\in[0,T].$

\end{lemma}
\begin{proof} 
\textbf{1.} The case for $G>0$.
First,  Lemmas \ref{dl2}{\rm--}\ref{far-p-infty}, and \ref{hardy} imply that, for any $t\in [0,T]$,
\begin{align*}
&\, |\chi_1^\flat r^{\frac{1}{2\delta-1}} \rho|_\infty =|\chi_1^\flat r^{\frac{1}{2(2\delta-1)}} \sqrt{\rho}|_\infty^2\leqslant C_0\big(|\chi_1^\flat r^{\frac{\delta}{2\delta-1}} \sqrt{\rho}|_2^2+|\chi_1^\flat r^{\frac{\delta}{2\delta-1}} (\sqrt{\rho})_r|_2^2\big)\\
&\leqslant  C_0\big( |\chi_1^\flat r^{\frac{2\delta}{2\delta-1}} \rho |_1+ |\chi_1^\flat r^{\frac{2\delta}{2\delta-1}}(\rho^{\delta-\frac12})_r^2\rho^{2(1-\delta)}|_1\big)\\
&\leqslant C_0\big(|\chi_1^\flat r^{\frac{2(1-\delta)}{2\delta-1}}|_\infty|r^2 \rho|_1+  | r (\rho^{\delta-\frac12})_r |_2^2|\chi_1^\flat r^{\frac{1}{2\delta-1}} \rho|_\infty^{2(1-\delta)}\big) \leqslant C(G,T)\big(1+|\chi_1^\flat r^{\frac{1}{2\delta-1}} \rho|_\infty^{2(1-\delta)}\big),
\end{align*}
which, along with  the Young inequality, yields 
\begin{equation}\label{zhenxi}
|\chi_1^\flat r^{\frac{1}{2\delta-1}} \rho|_\infty\leqslant C(G,T).
\end{equation}

Second, denote $\tilde{\mu}=\frac{1}{2\delta-1}-\frac{1}{p}$, then for any $p\in[1,\infty)$, we obtain from \eqref{zhenxi} and Lemma \ref{hardy} that, for all $t\in [0,T]$,
\begin{align*}
&\, |\chi_1^\flat r^{\tilde{\mu}}\rho|_p=|\chi_1^\flat r^{\frac{\tilde{\mu}}{2}}\sqrt{\rho}|_{2p}^2\leqslant C(p)\big(|\chi_1^\flat r^{\frac{\tilde{\mu}+1}{2}+\frac{1}{2p}} \sqrt{\rho}|_2^2+|\chi_1^\flat r^{\frac{\tilde{\mu}+1}{2}+\frac{1}{2p}}(\sqrt{\rho})_r|_2^2\big)\\
%&\leqslant C(p)\big(|r^2\rho|_1|\chi_1^\flat r^{\tilde{\mu}+\frac1p-1}|_\infty+|\chi_1^\flat r^{\frac{\tilde{\mu}+1}{2}+\frac{1}{2p}}(\rho^{\delta-\frac12})_r\rho^{1-\delta}|_2^2\big) \\
&\leqslant C(p)\big(|r^2\rho|_1|\chi_1^\flat r^{\tilde{\mu}+\frac1p-1}|_\infty+|r(\rho^{\delta-\frac12})_r|_2^2|\chi_1^\flat r^{\tilde{\mu}+\frac1p-1}\rho^{2(1-\delta)}|_\infty\big) \\
&\leqslant C(p)\big(|r^2\rho|_1|\chi_1^\flat r^{\frac{1}{2\delta-1}-1}|_\infty+|r(\rho^{\delta-\frac12})_r|_2^2|\chi_1^\flat r^{\frac{1}{2\delta-1}}\rho|_\infty^{2(1-\delta)}\big) \leqslant C(G,T,p).
\end{align*}
\textbf{2.} The case for $G<0$. Since $|r(\rho^{\delta-\frac12})_r|_2$ is bounded by $C(G)$, the desired estimate can be obtained by using the same argument as in the case of $G>0$. 
\end{proof}

\subsection{$L^p$ estimates for $\Phi$}
\begin{lemma}\label{Phies}
Assume \eqref{jiashe} holds. Then there exists a constant $C(G)>0$ such that 
%Let $\delta>\fr23$, $\gamma>\frac43$, then there exists a constant   $C(p)>0$ such that, for all $t\in [0,T]$,
\begin{align*}
    |r^2\Phi_r(t)|_\infty+   |\chi^{\sharp}_1 \Phi_r(t)|_p &\leqslant C(G),\quad \forall \ p\in (1,\infty]\quad \text{for\,all\,}\, t\in[0,T].
     %|\chi_{1}^\flat \Phi_r(t)|_p&\leqslant C(G,p)\qquad \forall \    p\in \Big(1, \frac{2\delta-1}{2-2\delta}\Big].
\end{align*}
\end{lemma}

\begin{proof}
    It follows from $\eqref{e1.5}_3$ that 
\[
|r^2 \Phi_r|_\infty=| 4\pi G\int_0^r \tilde{r}^2\rho\text{d}\tilde{r}|_\infty \leqslant C(G)|r^2 \rho|_1 \leqslant C(G),
\]
and thus, for all $p>1$
    \begin{align*}
|\chi^\sharp_1  \Phi_r|_\infty &\leqslant C(G)|\chi^\sharp_1 r^2  \Phi_r|_\infty |\chi^\sharp_1 r^{-2}|_\infty\leqslant C(G),\\
         |\chi^{\sharp}_1 \Phi_r|_p &=|\chi^{\sharp}_1 4\pi G r^{-2}\int_0^r \tilde{r}^2\rho\text{d}\tilde{r}|_p  \leqslant  C(G)|r^2 \rho|_1  |\chi^{\sharp}_1 r^{-2}|_p\leqslant C(G).\qedhere
    \end{align*}
\end{proof}

\subsection{The $\rho$-weighted estimates on $u,v$}
The following lemma provides the $\rho$-weighted estimates for the velocity $u$ and the effective velocity $v$.

\begin{lemma}\label{dl3}
Assume that $(G,\delta,\gamma)$ satisfy any one of the conditions {\rm (P1)}--{\rm (P3)} proposed in {\rm Theorem \ref{th2}}. Let $p>1$ satisfy
\begin{equation}\label{cang1}
 2(p+1)\delta(2\delta-1)>(p+2)^2(1-\delta)^2
\end{equation}
and
\begin{equation}\label{cang2}
 p+2<\frac{1}{1-\delta},\qquad (p+2)(3-\gamma-2\delta)<6\delta-3.
\end{equation}
Then there exists a constant $C(G,T,p)>0$ such that, for all $t\in[0,T]$,
\begin{align*}
 &\, |(r^2 \rho)^{\frac{1}{p+2}} (u,v)|_{p+2}^{p+2}
 +\int_0^t \big|(r\rho^{\frac{\delta}{2}}|u|^{\frac{p}{2}}u_r,\rho^{\frac{\delta}{2}} |u|^{\frac{p+2}{2}})\big|_2^2\text{d}s\\*
 &\quad+\int_0^t |(r^2\rho^{\gamma-\delta+1})^{\frac{1}{p+2}}v|_{p+2}^{p+2}\text{d}s\leqslant C(G,T,p).
\end{align*}
\end{lemma}

\begin{proof}
First, multiplying $\eqref{e1.5}_2$ by $r^2 |u|^pu$ and \eqref{dentropy} by $r^2 |v|^pv$, respectively, and adding the resulting equalities, one obtains from $\eqref{e1.5}_1$ that
\begin{equation}\label{eq:plk}
\begin{aligned}
 &\, \frac{1}{p+2} r^2 \big(\rho |u|^{p+2}+\rho|v|^{p+2}\big)_t+2\alpha \delta (p+1)r^2 \rho^{\delta} |u|^p u_r^2\\
 &\quad -4\alpha (p+2)(1-\delta) \rho^{\delta} r |u|^p u u_r+4\alpha (2\delta-1)\rho^{\delta} |u|^{p+2}\\
 &=-r^2(P_r+\rho\Phi_r)(|u|^pu+|v|^pv)+(r^2\mathcal{B}_3)_r,
\end{aligned}
\end{equation}
where
\[
\mathcal{B}_3=2\alpha \rho^{\delta} \Big(\delta u_r+(\delta-1)\frac{2u}{r}\Big)|u|^pu
-\frac{1}{p+2}\rho u(|u|^{p+2}+|v|^{p+2}).
\]
Notice that, due to \eqref{cang1}, there exists a constant $c_*>0$, depending only on $(\alpha,p,\delta)$, such that
\begin{equation}\label{eq:ercix}
2\alpha\delta(p+1)r^2u_r^2-4\alpha(p+2)(1-\delta)r u u_r+4\alpha(2\delta-1)u^2 \geqslant c_*(r^2u_r^2+u^2).
\end{equation}
Moreover, by \eqref{V-expression}, one has
\[
 P_r=\frac{A\gamma}{2\alpha\delta}\rho^{\gamma-\delta+1}(v-u).
\]
Thus, integrating \eqref{eq:plk} over $I$ and using \eqref{eq:ercix}, one obtains
\begin{equation}\label{ime}
\begin{aligned}
&\,\frac{1}{p+2}\frac{\text{d}}{\text{d}t}\int r^2\rho(|u|^{p+2}+|v|^{p+2})\text{d}r
 +c_*\int\rho^\delta|u|^p(r^2u_r^2+u^2)\text{d}r\\
&\quad+\frac{A\gamma}{2\alpha\delta}\int r^2\rho^{\gamma-\delta+1}|v|^{p+2}\text{d}r \leqslant\frac{A\gamma}{2\alpha\delta}\int r^2\rho^{\gamma-\delta+1}
 \big((u-v)|u|^p u+u|v|^pv\big)\text{d}r\\
&\quad-\int r^2\rho\Phi_r(|u|^pu+|v|^pv)\text{d}r=:\tI_1+\tI_2,
\end{aligned}
\end{equation}
where the boundary terms have been treated as in Lemma \ref{dl2}, since
\begin{align*}
 |r^2\mathcal B_3|_1
 &\leqslant C(p)\big(|\rho|_\infty^\delta |u|_\infty^p |ru|_2|r\mathrm D_r u|_2
 +|r^2\rho|_1|u|_\infty |(u,v)|_\infty^{p+2}\big).
\end{align*}

For $\tI_1$, it follows from the Young inequality that
\begin{equation}\label{a1-b1}
\tI_1\leqslant \frac{A\gamma}{4\alpha\delta}\int r^2\rho^{\gamma-\delta+1}|v|^{p+2}\text{d}r
 +C(p)\int r^2\rho^{\gamma-\delta+1}|u|^{p+2}\text{d}r.
\end{equation}
Notice that, for any $0<\omega<1$, it follows from Lemma \ref{l4.3} and $\gamma<6\delta-3$ that
\begin{equation}\label{tongxiang}
 |\chi^\flat_\omega r^2\rho^{\gamma-2\delta+1}|_\infty
 \leqslant C(G,T)\omega^{\frac{6\delta-3-\gamma}{2\delta-1}}.
\end{equation}
On the other hand, $|\chi^\sharp_\omega \rho|_\infty\leqslant C(G,T,\omega)$ by Lemma \ref{far-p-infty}. Since $\gamma-2\delta+1>0$ and $6\delta-3-\gamma>0$, we can choose $\omega\in(0,1)$ sufficiently small such that
\[
 C(p)|\chi^\flat_\omega r^2\rho^{\gamma-2\delta+1}|_\infty\leqslant \frac{c_*}{2},
\]
where $C(p)$ is the constant in \eqref{a1-b1}. Thus, splitting the last integral in \eqref{a1-b1} at $r=\omega$, one obtains
\begin{equation}\label{aj-bj}
\begin{aligned}
 \tI_1&\leqslant \frac{A\gamma}{4\alpha\delta}\int r^2\rho^{\gamma-\delta+1}|v|^{p+2}\text{d}r
 +\frac{c_*}{2}\int \rho^\delta|u|^{p+2}\text{d}r+C(G,T,p)\int r^2\rho |u|^{p+2}\text{d}r.
\end{aligned}
\end{equation}

For $\tI_2$, by the H\"older inequality, one has
\begin{equation}\label{g11-po}
 \tI_2\leqslant C(p)|(r^2\rho)^{\frac{1}{p+2}}\Phi_r|_{p+2}
 |(r^2\rho)^{\frac{1}{p+2}}(u,v)|_{p+2}^{p+1}.
\end{equation}
It remains to estimate $|(r^2\rho)^{\frac{1}{p+2}}\Phi_r|_{p+2}$. Since $\rho\to0$ as $r\to\infty$, one obtains from the H\"older inequality that
\begin{equation}\label{635}
\begin{aligned}
 \rho^{\gamma+\delta-1}(t,r)
 &=\Big(\int_r^\infty (\rho^{\frac{\gamma+\delta-1}{2}})_{\tilde r}\text{d}\tilde r\Big)^2
 \leqslant C_0 r^{-1}|r\rho^{\frac{\gamma+\delta-3}{2}}\rho_r|_2^2.
\end{aligned}
\end{equation}
On the other hand, noticing that $\delta-1+\frac{1}{p+2}>0$, one obtains from \eqref{V-expression}, Lemma \ref{far-p-infty} and the H\"older inequality that, for $0<r\leqslant1$,
\begin{align*}
 \rho^{\delta-1+\frac{1}{p+2}}(t,r)
 &\leqslant \rho^{\delta-1+\frac{1}{p+2}}(t,1)
 +\frac{\delta-1+\frac{1}{p+2}}{2\alpha\delta}\int_0^1\rho^{\frac{1}{p+2}}|v-u|\text{d}r\\*
 &\leqslant C(G,T,p)+C(p)\Big(\int_0^1 r^{-\frac{2}{p+1}}\text{d}r\Big)^{\frac{p+1}{p+2}}
 |(r^2\rho)^{\frac{1}{p+2}}(u,v)|_{p+2}\\
 &\leqslant C(G,T,p)\big(1+|(r^2\rho)^{\frac{1}{p+2}}(u,v)|_{p+2}\big),
\end{align*}
where we have used $p>1$. Moreover, by Lemma \ref{l4.3}, for $0<r\leqslant1$,
\[
 \rho\leqslant 1+C(G,T,p)\rho^{\gamma+\delta-1}\rho^{\delta-1+\frac{1}{p+2}}
 \Big(1+r^{-\frac{3-\gamma-2\delta-1/(p+2)}{2\delta-1}}\Big).
\]
Indeed, if $3-\gamma-2\delta-\frac{1}{p+2}>0$, it suffices to apply Lemma \ref{l4.3} to $\rho^{3-\gamma-2\delta-\frac{1}{p+2}}$. Otherwise, $\gamma+2\delta-2+\frac{1}{p+2}\geqslant1$.
Thus, it follows from \eqref{eq:poten}, \eqref{635} and the above two estimates that
\begin{align*}
 |\Phi_r(t,r)|
 &\leqslant C(G,T,p)\big(1+|r\rho^{\frac{\gamma+\delta-3}{2}}\rho_r|_2^2\big)
 \big(1+|(r^2\rho)^{\frac{1}{p+2}}(u,v)|_{p+2}\big)\\
 &\quad\times r^{-2}\int_0^r \tilde r\Big(1+\tilde r^{-\frac{3-\gamma-2\delta-1/(p+2)}{2\delta-1}}\Big)\text{d}\tilde r\\
 &\leqslant C(G,T,p)\big(1+|r\rho^{\frac{\gamma+\delta-3}{2}}\rho_r|_2^2\big)
 \big(1+|(r^2\rho)^{\frac{1}{p+2}}(u,v)|_{p+2}\big)
 \Big(1+r^{-\frac{3-\gamma-2\delta-1/(p+2)}{2\delta-1}}\Big),
\end{align*}
where $\frac{3-\gamma-2\delta-1/(p+2)}{2\delta-1}<\frac{3}{p+2}<1$ by \eqref{cang2}. Furthermore, by Lemma \ref{l4.3} and \eqref{cang2},
\begin{equation}\label{g11-po'}
 \int_0^1 r^{2-\frac{(p+2)(3-\gamma-2\delta)-1}{2\delta-1}}\rho\,\text{d}r
 \leqslant C(G,T)\int_0^1 r^{2-\frac{(p+2)(3-\gamma-2\delta)}{2\delta-1}}\text{d}r
 \leqslant C(G,T,p).
\end{equation}
This, together with Lemmas \ref{dl2} and \ref{Phies}, yields
\begin{equation}\label{g1,1-2}
 |(r^2\rho)^{\frac{1}{p+2}}\Phi_r|_{p+2}
 \leqslant C(G,T,p)\big(1+|r\rho^{\frac{\gamma+\delta-3}{2}}\rho_r|_2^2\big)
 \big(1+|(r^2\rho)^{\frac{1}{p+2}}(u,v)|_{p+2}\big).
\end{equation}
Hence, by \eqref{g11-po} and \eqref{g1,1-2}, we have
\[
 \tI_2\leqslant C(G,T,p)\big(1+|r\rho^{\frac{\gamma+\delta-3}{2}}\rho_r|_2^2\big)
 \Big(1+\int r^2\rho(|u|^{p+2}+|v|^{p+2})\text{d}r\Big).
\]
Finally, noticing that
\[
 \int r^2\rho_0(|u_0|^{p+2}+|v_0|^{p+2})\text{d}r
 \leqslant |r^2\rho_0|_1|(u_0,v_0)|_\infty^{p+2}\leqslant C(p),
\]
we obtain the desired conclusion from \eqref{ime}, \eqref{aj-bj}, the above estimate on $\tI_2$, Lemma \ref{dl1} and the Gr\"onwall inequality.
\end{proof}

\begin{remark}
It is worth pointing out that one can choose $p>1$ sufficiently close to $1$ such that both \eqref{cang1} and \eqref{cang2} hold. Indeed, for $\delta>\frac{23}{32}$,
\[
 4\delta(2\delta-1)-9(1-\delta)^2=14\delta-\delta^2-9>0,\qquad
 3<\frac{1}{1-\delta}.
\]
Moreover, $\gamma+4\delta>4$ under each of the conditions {\rm (P1)}--{\rm (P3)}, since
\[
 \frac43+4\cdot\frac{13}{18}>4,\qquad
 \frac{21}{16}+4\cdot\frac{23}{32}>4,\qquad 1+4\cdot\frac34=4.
\]
Thus $3(3-\gamma-2\delta)<6\delta-3$, which gives the desired assertion by continuity.
\end{remark}

We now show the uniform $L^\infty(I)$-estimate of the density.

\begin{lemma}\label{important2}
Assume $(G,\delta, \gamma)$ satisfy any one of the   conditions {\rm (P1)}--{\rm (P3)} proposed in {\rm Theorem \ref{th2}}. 
Then there exists a constant $C(G,T)>0$ such that
\begin{equation*}
|\rho(t)|_\infty+|\big(r\Phi_r,r\mathrm{D}_r\Phi_r,r\mathrm{D}_r^2\Phi_r\big)(t)|_2\leqslant C(G,T)\quad \text{for\,all\,}\, t\in[0,T].
\end{equation*}
\end{lemma}

\begin{proof}
First, by Lemma \ref{dl3} and the remark following it, we can choose $p>1$ sufficiently close to $1$ such that \eqref{cang1}--\eqref{cang2} hold. Let $p_0=p+2$. Then
\begin{equation}\label{eq:nes}
3<p_0<\frac{1}{1-\delta},\qquad
|(r^2\rho)^\frac{1}{p_0}(u,v)(t)|_{p_0}\leqslant C(G,T).
\end{equation}
Thus, using \eqref{V-expression} as in the proof of Lemma \ref{dl3}, one has
\begin{equation}\label{p0-uv}
|\chi_1^\flat\rho(t)|_\infty^{\delta-1+\frac1{p_0}}
\leqslant C(G,T)\big(1+|(r^2\rho)^\frac1{p_0}(u,v)(t)|_{p_0}\big)\leqslant C(G,T).
\end{equation}
This, together with $\delta-1+\frac1{p_0}>0$ and Lemma \ref{far-p-infty}, gives the desired upper bound of $\rho$.

Moreover, from $\eqref{e1.5}_3$, Lemmas \ref{dl2}{\rm{--}}\ref{dl1},  and \ref{Phies}, we obtain that
\begin{equation}\label{eq:hallo}
\begin{aligned}
   |\Phi_r|_2&\leqslant  |\chi_1^\flat\Phi_r|_2+|\chi_1^\sharp \Phi_r|_2\leqslant C(G)\Big(1+|\chi_1^\flat r^{-2}\int_0^r \tilde{r}^2\rho \text{d}\tilde{r}|_2\Big)\\
   &\leqslant C(G) (1+|\rho|_\infty |\chi_1^\flat r|_2 )\leqslant C(G,T),\\
   |r\Phi_r|_2&\leqslant |\chi_1^\flat r\Phi_r|_2+|\chi_1^\sharp r\Phi_r|_2\leqslant C(G)\Big(|\chi_1^\flat r^{-1}\int_0^r \tilde{r}^2\rho \text{d}\tilde{r}|_2+|r^2\Phi_r|_{\infty}|\chi^{\sharp}_1 r^{-1}|_2\Big)\\
   &\leqslant C(G) (1+|\rho|_\infty |\chi_1^\flat r^2|_2)\leqslant C(G,T), \\
   |\Phi_{rr}|_2&=|4\pi G\rho-2\frac{\Phi_r}{r}|_2\leqslant C(G)\big(|\rho|_2+|\frac{\Phi_r}{r}|_2\big)\leqslant C(G,T),\\
   |r\Phi_{rr}|_2&=|4\pi Gr\rho-2\Phi_r|_2\leqslant C(G)\big(|r\rho^{\frac12}|_2|\rho|_\infty^{\frac12}+|\Phi_r|_2\big)\leqslant C(G,T),\\
   |r\Phi_{rrr}|_2&\leqslant C(G)\big(|r\rho^{\frac32-\delta}\rho^{\delta-\frac32}\rho_r|_2+|\Phi_{rr}|_2+|\frac{\Phi_r}{r}|_2\big)
   \leqslant C(G,T),
\end{aligned}
\end{equation}
where we have used $|\rho|_2^2\leqslant|\rho|_\infty^2+|\rho|_\infty|r^2\rho|_1$ and
\begin{align*}
     |\frac{\Phi_r}{r}|_2&\leqslant  C(G)\big(|\chi_1^\flat r^{-1}\Phi_r|_2+|\chi_1^\sharp \Phi_r|_2|\chi_1^\sharp r^{-1}|_\infty\big)
     \leqslant C(G)\Big(1+|\chi_1^\flat r^{-3}\int_0^r \tilde{r}^2\rho \text{d}\tilde{r}|_2\Big)\\
     &\leqslant C(G) (1+|\chi_1^\flat \rho|_\infty )\leqslant C(G,T).\qedhere
     \end{align*}
\end{proof}

\section{Uniform Bound of the Effective Velocity}\label{eq:4sec}
In this section, we establish the uniform bound of $v$ on any finite time interval. We always assume that $(G,\delta,\gamma)$ satisfy one of the conditions {\rm (P1)}--{\rm (P3)} in Theorem \ref{th2}.
\subsection{The uniform upper bound of $v$}
First, we need the following estimates.

\begin{lemma}\label{pu}
Let $\mathfrak{p}=\frac{3\delta-1}{1-\delta}$. Then there exists a constant $C(G,T)>0$ such that, for all $t\in[0,T]$,
\begin{align*}
 &\,|\rho^\frac{1}{\mathfrak{p}+2}u(t)|_{\mathfrak{p}+2}^{\mathfrak{p}+2}
 +\int_0^t\int\rho^\delta |u|^\mathfrak{p}\Big(u_r^2+\frac{|u|^2}{r^2}\Big)\text{d}r\text{d}s
 \leqslant C(G,T)\Big(1+\big(\sup_{s\in[0,t]}|v(s)|_\infty\big)^2\Big).
\end{align*}
\end{lemma}
\begin{proof}
We divide the proof into two steps.

\textbf{1.} First, we show that
\[
 \int_0^t\int \rho |u|^{\mathfrak{p}+2}\text{d}r\text{d}s\leqslant C(G,T).
\]
Notice that $\mathfrak{p}+2=\frac{1+\delta}{1-\delta}$ and
\[
 2(\mathfrak{p}+1)\delta(2\delta-1)-(\mathfrak{p}+2)^2(1-\delta)^2
 =\frac{9\delta^3-3\delta^2-\delta-1}{1-\delta}>0
 \qquad\text{for }\ \delta>\frac{23}{32}.
\]
Indeed, $9\delta^3-3\delta^2-\delta-1$ is strictly increasing for $\delta>\frac23$ and is equal to $\frac{2399}{32768}$ at $\delta=\frac{23}{32}$. Thus \eqref{eq:ercix} holds with $p$ replaced by $\mathfrak{p}$. Moreover, by \eqref{eq:poten} and Lemmas \ref{Phies} and \ref{important2}, $|\Phi_r|_\infty\leqslant C(G,T)$. Multiplying $\eqref{e1.5}_2$ by $r^2|u|^\mathfrak{p} u$, integrating the resulting equality over $I$ and using \eqref{eq:ercix} as in the proof of Lemma \ref{dl3}, one obtains
\begin{align*}
 &\,\frac{1}{\mathfrak{p}+2}\frac{\text{d}}{\text{d}t}\int r^2\rho|u|^{\mathfrak{p}+2}\text{d}r
 +c_*\int \rho^\delta |u|^\mathfrak{p}(r^2u_r^2+u^2)\text{d}r\\*
 &\leqslant A\int\rho^\gamma |u|^\mathfrak{p}\big((\mathfrak{p}+1)r^2u_r+2ru\big)\text{d}r
 -\int r^2\rho\Phi_r |u|^\mathfrak{p} u\text{d}r\\
 &\leqslant \frac{c_*}{2}\int \rho^\delta |u|^\mathfrak{p}(r^2u_r^2+u^2)\text{d}r
 +C(G,T)\int r^2\big(\rho^{2\gamma-\delta}|u|^\mathfrak{p}+\rho |u|^{\mathfrak{p}+1}\big)\text{d}r\\
 &\leqslant \frac{c_*}{2}\int \rho^\delta |u|^\mathfrak{p}(r^2u_r^2+u^2)\text{d}r
 +C(G,T)\Big(1+\int r^2\rho |u|^{\mathfrak{p}+2}\text{d}r\Big),
\end{align*}
where we have used $2\gamma-\delta>1$ and Lemmas \ref{dl2} and \ref{important2}. Here the additional boundary term arising from the integration by parts of $P_r$ can be treated as in Lemma \ref{dl2}, since
\[
 |r^2\rho^\gamma |u|^{\mathfrak{p}+1}|_1
 \leqslant |r^2\rho|_1|\rho|_\infty^{\gamma-1}|u|_\infty^{\mathfrak{p}+1}.
\]
Then applying the Gr\"onwall inequality, one obtains
\begin{align*}
 \int r^2\rho |u|^{\mathfrak{p}+2}\text{d}r+\int_0^t\int \rho^\delta |u|^{\mathfrak{p}+2}\text{d}r\text{d}s
 \leqslant C(G,T),
\end{align*}
which, along with $\rho\leqslant|\rho|_\infty^{1-\delta}\rho^\delta$ and Lemma \ref{important2}, gives the desired estimate.

\textbf{2.}
    Multiplying $\eqref{e1.5}_2$ by $ |u|^\mathfrak{p} u$, one has
\begin{align*}
       &\, \frac{1}{\mathfrak{p}+2} ( \rho |u|^{\mathfrak{p}+2})_t+2\alpha \delta (\mathfrak{p}+1) \rho^{\delta} |u|^\mathfrak{p} u_r^2+4\alpha   \rho^{\delta}  \frac{|u|^{\mathfrak{p}+2} }{r^2}\\*
        &=  A (\mathfrak{p}+1) \rho^{\gamma} |u|^\mathfrak{p} u_r- \rho \Phi_r  |u|^\mathfrak{p} u 
       +4\alpha\big((\mathfrak{p}+2)-\delta(\mathfrak{p}+1)\big)\rho^\delta\frac{|u|^\mathfrak{p}u u_r}{r} \\*
        &\quad +\Big(2\alpha\delta \rho^{\delta}(u_r+\frac{2u}{r})|u|^\mathfrak{p}u-4\alpha\rho^{\delta} \frac{|u|^{\mathfrak{p}+2}}{r}-A \rho^{\gamma} |u|^\mathfrak{p} u-\frac{\rho u |u|^{\mathfrak{p}+2}}{\mathfrak{p}+2}\Big)_r -\underline{\frac{2\rho u}{\mathfrak{p}+2}\frac{|u|^{\mathfrak{p}+2}}{r}}_{:=\mathcal{R}_2},
    \end{align*}
notice that, for $\mathcal{R}_2$, using \eqref{V-expression}, one has 
    \begin{align*}
     &\, \rho u\frac{|u|^{\mathfrak{p}+2}}{r}=(\rho v-2\alpha(\rho^{\delta})_r)\frac{|u|^{\mathfrak{p}+2}}{r}
      =\rho v\frac{|u|^{\mathfrak{p}+2}}{r}-2\alpha\Big(\rho^\delta\frac{|u|^{\mathfrak{p}+2}}{r}\Big)_r+2\alpha\rho^\delta\Big(\frac{|u|^{\mathfrak{p}+2}}{r}\Big)_r\\
      &=\rho v\frac{|u|^{\mathfrak{p}+2}}{r}-2\alpha\Big(\rho^\delta\frac{|u|^{\mathfrak{p}+2}}{r}\Big)_r+2\alpha(\mathfrak{p}+2)\rho^{\delta}\frac{|u|^{\mathfrak{p}}uu_r}{r}-2\alpha\rho^\delta\frac{|u|^{\mathfrak{p}+2}}{r^2}.
    \end{align*}
Thus the above two equalities yield that 
\begin{equation}\label{esb33}
    \begin{aligned}
       &\, \frac{1}{\mathfrak{p}+2} ( \rho |u|^{\mathfrak{p}+2})_t+2\alpha  (\mathfrak{p}+1) \rho^{\delta} \Big(\delta|u|^\mathfrak{p} u_r^2-2 (1-\delta) \frac{|u|^\mathfrak{p}u u_r}{r}+\frac{2}{\mathfrak{p}+2}     \frac{ |u|^{\mathfrak{p}+2}}{r^2}\Big) \\
        &=  A (\mathfrak{p}+1) \rho^{\gamma} |u|^\mathfrak{p} u_r- \rho \Phi_r  |u|^\mathfrak{p} u  -\frac{2}{\mathfrak{p}+2}\rho v\frac{|u|^{\mathfrak{p}+2}}{r} +(\mathcal{B}_4)_r,
    \end{aligned}
\end{equation}
where $$\mathcal{B}_4=2\alpha\delta \rho^{\delta}u_r|u|^\mathfrak{p}u+4\alpha\frac{\delta(\mathfrak{p}+2)-\mathfrak{p}-1}{\mathfrak{p}+2}\rho^{\delta} \frac{|u|^{\mathfrak{p}+2}}{r}-A \rho^{\gamma} |u|^\mathfrak{p} u-\frac{1}{\mathfrak{p}+2}\rho u |u|^{\mathfrak{p}+2}. $$

Here, $\mathcal{B}_4$ vanishes at $r=0$, since $u(t,0)=0$ and $\mathrm{D}_ru$ is bounded. Moreover, by Lemmas \ref{dl2} and \ref{important2},
\begin{equation}\label{rho1}
|\rho|_1\leqslant |\chi_1^\flat \rho|_1+|\chi_1^{\sharp} r^{-2}|_\infty |r^2 \rho|_1\leqslant C(G,T).
\end{equation}
Thus, using \eqref{spdd} and \eqref{rho1}, one obtains
\begin{align*}
 |\mathcal{B}_4|_1&\leqslant C_0|u|_\infty^\mathfrak{p}
 \big(|u|_2|\mathrm{D}_ru|_2|\rho|_\infty^\delta+|\rho|_1|u|_\infty(|\rho|_\infty^{\gamma-1}+|u|_\infty^2)\big).
\end{align*}
Since $\boldsymbol U\in C([0,T];H^3)$ and
\[
 |u|_2\leqslant |r\mathrm D_r u|_2,\qquad
 |\mathrm D_r u|_2\leqslant |\mathrm D_r u|_\infty+|r\mathrm D_r u|_2,
\]
one has $\mathcal B_4\in L^1([0,T]\times I)$. Thus, the integration of \eqref{esb33} can be justified as in the proof of Lemma \ref{dl2}.

Notice that there exists a constant $c^*>0$, depending only on $(\alpha,\mathfrak{p},\delta)$, such that 
\begin{equation}\label{eq:hunhe}
 \begin{aligned}   
&2\alpha(\mathfrak{p}+1)\rho^\delta\Big(\delta |u|^\mathfrak{p}u_r^2-2(1-\delta)\frac{|u|^\mathfrak{p}uu_r}{r}+\frac{2}{\mathfrak{p}+2}\frac{|u|^{\mathfrak{p}+2}}{r^2}\Big)\geqslant c^* \rho^\delta |u|^\mathfrak{p}\Big(u_r^2+\frac{|u|^{2}}{r^2}\Big)
\end{aligned}
\end{equation}
since
\[
\frac{2\delta}{\mathfrak{p}+2}-(1-\delta)^2
=\frac{(1-\delta)(\delta^2+2\delta-1)}{1+\delta}>0.
\]

Thus, integrating \eqref{esb33} over $I$ and using \eqref{rho1}--\eqref{eq:hunhe}, Lemma \ref{important2} and the Young inequality, we have
\begin{align*}
 &\,\frac{1}{\mathfrak{p}+2}\frac{\text{d}}{\text{d}t}\int \rho|u|^{\mathfrak{p}+2}\text{d}r
 +c^*\int \rho^\delta |u|^\mathfrak{p}\Big(u_r^2+\frac{|u|^2}{r^2}\Big)\text{d}r\\*
 &\leqslant \frac{c^*}{2}\int \rho^\delta |u|^\mathfrak{p}\Big(u_r^2+\frac{|u|^2}{r^2}\Big)\text{d}r+C(G,T)\int\big(\rho^{2\gamma-\delta}|u|^\mathfrak{p}+\rho |u|^{\mathfrak{p}+1}
 +|v|_\infty^2\rho^{2-\delta}|u|^{\mathfrak{p}+2}\big)\text{d}r\\*
 &\leqslant \frac{c^*}{2}\int \rho^\delta |u|^\mathfrak{p}\Big(u_r^2+\frac{|u|^2}{r^2}\Big)\text{d}r
 +C(G,T)\Big(1+(1+|v|_\infty^2)\int \rho|u|^{\mathfrak{p}+2}\text{d}r\Big).
\end{align*}
Finally, it follows from \textbf{Step 1} that
\begin{align*}
 \int_0^t(1+|v|_\infty^2)\int\rho|u|^{\mathfrak{p}+2}\text{d}r\text{d}s
 \leqslant C(G,T)\Big(1+\big(\sup_{s\in[0,t]}|v(s)|_\infty\big)^2\Big).
\end{align*}
Thus, integrating the above differential inequality over $[0,t]$ and using
\[
 \int \rho_0|u_0|^{\mathfrak{p}+2}\text{d}r\leqslant |\rho_0|_1|u_0|_\infty^{\mathfrak{p}+2}\leqslant C_0,
\]
one obtains the desired conclusion.
\end{proof}

\begin{lemma}\label{dl5}
Let $\mathfrak{p}$ be given in Lemma \ref{pu}. Then there exists a constant $C(G,T)>0$ such that for all $t\in[0,T]$,
\begin{equation}\label{lem4.2}
\int_0^t |\rho^{1-\delta} u|_{\infty} {\rm{d}}s\leqslant
 C(G,T)\Big(1+\big(\sup_{s\in[0,t]}|v(s)|_\infty\big)^{\frac{3}{\mathfrak{p}+2}}\Big).
\end{equation}
\end{lemma}
\begin{proof}
Noticing that
\[
 |\rho^{1-\delta}u|^{\mathfrak{p}+2}=\int_{\infty}^r (|\rho^{1-\delta} u|^{\mathfrak{p}+2})_y\text{d}y
\]
and $(\mathfrak{p}+2)(1-\delta)=1+\delta$, we obtain from \eqref{V-expression}, Lemma \ref{important2} and the H\"older inequality that
\begin{align*}
 &\,|\rho^{1-\delta}u|^{\mathfrak{p}+2}_{\infty}
 \leqslant C_0\int \rho^2(|v|+|u|)|u|^{\mathfrak{p}+2}\text{d}r
 +C_0\int\rho^{1+\delta}|u|^{\mathfrak{p}+1}|u_r|\text{d}r\\*
 &\leqslant C(G,T)\big(|v|_\infty+|\rho^{1-\delta}u|_\infty\big)
 |\rho^{\frac1{\mathfrak{p}+2}}u|_{\mathfrak{p}+2}^{\mathfrak{p}+2}+C(G,T)|\rho^{\frac1{\mathfrak{p}+2}}u|_{\mathfrak{p}+2}^{\frac{\mathfrak{p}+2}{2}}
 |\rho^{\frac{\delta}{2}}|u|^{\frac{\mathfrak{p}}{2}}u_r|_2.
\end{align*}
This, together with the Young inequality, yields
\begin{equation}\label{infru1}
\begin{aligned}
 |\rho^{1-\delta}u|^{\mathfrak{p}+2}_\infty
 &\leqslant C(G,T)\Big((1+|v|_\infty)|\rho^{\frac1{\mathfrak{p}+2}}u|_{\mathfrak{p}+2}^{\mathfrak{p}+2}
 +|\rho^{\frac{\delta}{2}}|u|^{\frac{\mathfrak{p}}{2}}u_r|_2^2+|\rho^{\frac1{\mathfrak{p}+2}}u|_{\mathfrak{p}+2}^{\frac{(\mathfrak{p}+2)^2}{\mathfrak{p}+1}}\Big).
\end{aligned}
\end{equation}
Integrating \eqref{infru1} over $[0,t]$, we obtain from Lemma \ref{pu} and $\frac{2(\mathfrak{p}+2)}{\mathfrak{p}+1}<3$ that
\[
 \int_0^t |\rho^{1-\delta}u|^{\mathfrak{p}+2}_\infty\text{d}s
 \leqslant C(G,T)\Big(1+\big(\sup_{s\in[0,t]}|v(s)|_\infty\big)^3\Big),
\]
which, along with the H\"older inequality, yields \eqref{lem4.2}.
\end{proof}

Now, we can deduce the uniform upper bound of $v$.
\begin{lemma}\label{dl6}
There exists a constant $C(G,T)>0$ such that 
\[
|v(t)|_\infty\leqslant C(G,T)\quad \text{for\,all\,}\, t\in[0,T].
\]
\end{lemma}
\begin{proof} Notice that   \eqref{dentropy} yields
\begin{equation}\label{veq}
v_t+u v_r+\frac{A\gamma}{2\alpha\delta} \rho^{\gamma-\delta} (v-u)=-\Phi_r,
\end{equation}
where $u(t,0)=0$ and $|u_r|_\infty$ is bounded on $[0,T]$. Hence the characteristics of $u$ issuing from $r>0$ stay away from the origin. On each compact subinterval of $(0,\infty)$, \eqref{spdd} and \eqref{V-expression} yield $v\in C([0,T];H^2)$. Thus $v_r$ and, by \eqref{veq}, $v_t$ are continuous. Integrating \eqref{veq} along the characteristics, one has
\begin{equation}\label{eq:bds}
    v=\left(v_0+\int_0^t \big(\tfrac{A\gamma}{2\alpha\delta} \rho^{\gamma-\delta} u -\Phi_r\big)\exp\Big(\tfrac{A\gamma}{2\alpha\delta}\int_0^s \rho^{\gamma-\delta}\text{d}\tau\Big)\text{d}s\right)\exp\Big(-\tfrac{A\gamma}{2\alpha\delta}\int_0^t\rho^{\gamma-\delta}\text{d}s\Big).
\end{equation}

For $|\Phi_r|_\infty$, according to \eqref{eq:poten} and Lemmas \ref{Phies} and \ref{important2}, one gets
\begin{equation}\label{eq:aux}
\begin{aligned}
       &\, |\Phi_r|_\infty \leqslant |\chi_1^\flat\Phi_r|_\infty+|\chi_1^\sharp\Phi_r|_\infty
        \leqslant C(G)\Big(1+|\chi_1^\flat r^{-2}\int_0^r \tilde{r}^2\rho\text{d}\tilde{r}|_\infty\Big)\\
        &\leqslant  C(G) (1+|\rho|_\infty|\chi_1^\flat r|_\infty )\leqslant C(G,T).
        \end{aligned}
\end{equation}
Hence, it follows from \eqref{eq:bds}--\eqref{eq:aux} and Lemma \ref{dl5} that
\[
\sup_{s\in[0,t]}|v(s)|_\infty \leqslant C(G,T)\Big(1+\int_0^t|\rho|_\infty^{\gamma-1}|\rho^{1-\delta}u|_\infty\text{d}s\Big) \leqslant C(G,T)\Big(1+\big(\sup_{s\in[0,t]}|v(s)|_\infty\big)^{\frac{3}{\mathfrak{p}+2}}\Big),
\]
which, along with $\mathfrak{p}+2>3$ and the Young inequality, yields the desired estimate.
\end{proof}

\section{Global a Priori Estimates for Regular Solutions}\label{eq:5sec}
This section is devoted to establishing the global  a priori estimates for regular solutions. In this section, we always assume that  $(G,\delta, \gamma)$ satisfy any one of the   conditions {\rm (P1)}--{\rm (P3)} proposed in {\rm Theorem \ref{th2}}.

\subsection{The $L^2(I)${\rm{-}}estimates of $u$} For simplicity of notation, denote
\[
     \mathsf{F} := 2\alpha\delta\rho^{\delta-2}\rho_ru_r-uu_r-A\gamma\rho^{\gamma-2}\rho_r-\Phi_r,\qquad   \mathfrak{F} := \mathsf{F}+uu_r.
\]

First, we  establish the $L^2([0,T];L^\infty(I))$-estimate for $\rho^{\frac{1-\delta}{2}} u$.

\begin{lemma}\label{eq:dlaux}
There exists a constant $C(G,T)>0$ such that
\[
\int_0^t |\rho^{\frac{1-\delta}{2}} u|_{\infty}^2 {\rm{d}}s\leqslant  C(G,T)\quad \text{for\,all\,}\, t\in[0,T].
\]
\end{lemma}

\begin{proof}
Noticing that, for $\mathfrak{p}=\frac{3\delta-1}{1-\delta}$,
\[
|\rho^{\frac{1-\delta}{2}}u|^{\mathfrak{p}+2}=\int_{\infty}^r (\rho^{\frac{(\mathfrak p+2)(1-\delta)}{2}} |u|^{\mathfrak{p}+2})_y\text{d}y, 
\]
thus, by applying the H\"older and Young inequalities, Lemmas \ref{pu} and \ref{dl6}, one has 
\begin{align}
&\,|\rho^{\frac{1-\delta}{2}}u|^{\mathfrak{p}+2}_{\infty}\leqslant C_0\int |\rho^{\frac{(\mathfrak{p}+2)(1-\delta)}{2}-1} \rho_r| |u|^{\mathfrak{p}+2}  \text{d}r +C_0\int \rho^{\frac{(\mathfrak{p}+2)(1-\delta)}{2}} |u|^{\mathfrak{p}+1} |u_r|\text{d}r \nonumber\\*
&\leqslant C_0 \int \rho^{\frac{(\mathfrak{p}+2)(1-\delta)}{2}+1-\delta} (|v|+|u|) |u|^{\mathfrak{p}+2}  \text{d}r+C_0\int \rho^{\frac{(\mathfrak{p}+2)(1-\delta)}{2}} |u|^{\mathfrak{p}+1} |u_r|\text{d}r \nonumber\\*
&\leqslant  C_0\big( |v|_\infty |\rho|_\infty^{\frac{(\mathfrak{p}+2)(1-\delta)}{2}-\delta} +|\rho^{\frac{1-\delta}{2}} u|_\infty  |\rho|^{\frac{(\mathfrak{p}+1)(1-\delta)}{2}-\delta}_\infty\big)|\rho^{\frac{1}{\mathfrak{p}+2}}u|_{\mathfrak{p}+2}^{\mathfrak{p}+2}  \label{eq:lulu} \\*
&\quad+C_0|\rho|_\infty^{\frac{(\mathfrak{p}+2)(1-\delta)}{2}-\frac{1+\delta}{2}} |\rho^{\frac{1}{\mathfrak{p}+2}} u |_{\mathfrak{p}+2}^{\frac{\mathfrak{p}+2}{2}} |\rho^{\frac{\delta}{2}} |u|^{\frac{\mathfrak{p}}{2}} u_r|_2 \nonumber\\*
&\leqslant  C(G,T)\big( |(v,\rho^{\frac{1-\delta}{2}}u)|_\infty|\rho^{\frac{1}{\mathfrak{p}+2}}u|_{\mathfrak{p}+2}^{\mathfrak{p}+2}+ |\rho^{\frac{1}{\mathfrak{p}+2}} u |_{\mathfrak{p}+2}^{\frac{\mathfrak{p}+2}{2}} |\rho^{\frac{\delta}{2}} |u|^{\frac{\mathfrak{p}}{2}} u_r|_2\big)\nonumber\\*
&\leqslant C(G,T) \big(1+|\rho^{\frac{\delta}{2}} |u|^{\frac{\mathfrak{p}}{2}} u_r|_2\big)+\frac12|\rho^{\frac{1-\delta}{2}} u|_\infty^{\mathfrak{p}+2},\nonumber
\end{align}
where we have used $(\mathfrak{p}+2)(1-\delta)=1+\delta$.
Consequently, integrating \eqref{eq:lulu} over $[0,t]$, we obtain from the Young inequality and Lemma \ref{pu} that
\begin{align*}
\int_0^t |\rho^{\frac{1-\delta}{2}}u|_{\infty}^{2}\text{d}s
%&\leqslant C(G,T)\int_0^t\big(1+ |\rho^{\frac{1-\delta}{2}}u|_{\infty}^{\mathfrak{p}+2}\big)\text{d}s\\
&\leqslant C(G,T) \int_0^t\big(1+|\rho^{\frac{\delta}{2}} |u|^{\frac{\mathfrak{p}}{2}} u_r|_2^2\big)\text{d}s\leqslant C(G,T).\qedhere
    \end{align*}
\end{proof}

\begin{lemma}\label{dl7}
There  exists a constant $C(G,T)>0$ such that 
\[
|(\rho^{\gamma-\delta} v,u,\phi_r)(t)|_2^2 +\int_0^t\big(|\rho^{\frac{\delta-1}{2}}\mathrm{D}_r u|_2^2+|u|^4_\infty\big)\,\mathrm{d}s\leqslant C(G,T)\quad \text{for\,all\,}\, t\in[0,T].
\]
\end{lemma}
\begin{proof}
First, according to $\eqref{e1.5}_2$, one has 
\begin{equation}\label{eq:sudu}
     u_t -2\alpha\delta\big(\rho^{\delta-1}(u_r+ \frac{2u}{r})\big)_r=\mathsf{F}.
\end{equation}
Multiplying \eqref{eq:sudu} by $u$, one has
\begin{equation}\label{ues}
\begin{aligned}
&\,\frac12  (u^2 )_t+2\alpha \delta \rho^{\delta-1} u_r^2 +4\alpha \delta  \rho^{\delta-1}\frac{u^2}{r^2}\\
&=4\alpha \delta  \rho^{\delta-1} u_r\frac{u}{r}   -4\alpha\delta (1-\delta)  \rho^{\delta-2}\rho_r \frac{u^2}{ r}+    \mathfrak{F} u    +\Big(\underline{2\alpha\delta \rho^{\delta-1} uu_r-\frac13u^3}_{:=\mathcal{B}_5}\Big)_r.
\end{aligned}
\end{equation}
We need to show that $\mathcal{B}_5\in W^{1,1}(I)$ and $\mathcal{B}_5|_{r=0}=0$ for {\it a.e.} $t\in (0,T)$, which allows us to apply Lemma \ref{calculus} to obtain
$\int  (\mathcal{B}_5)_r\,\mathrm{d}r=-\mathcal{B}_5|_{r=0}=0$. 
In fact, $\mathcal{B}_5\in W^{1,1}(I)$ follows from Theorem \ref{rth11} and the H\"older inequality:
    \begin{align*}
        |\mathcal{B}_5|_1& \leqslant C_0(|u^3|_1+|\rho^{\delta-1} u u_r|_1) \leqslant C_0\big(|u|_\infty |u|_2^2+|\rho^{\frac{\delta-1}{2}} u_r|_2|\rho^{\frac{\delta-1}{2}} u|_2\big)<\infty,\\
         |(\mathcal{B}_5)_r|_1& \leqslant C_0|( \rho^{\delta-2}\rho_r u u_{r}, \rho^{\delta-1}  u_{r}^2,\rho^{\delta-1} u u_{rr},u^2u_r)|_1\\
         &\leqslant C_0\big( |u|_2|u_r|_2|(v,u)|_\infty+|\rho^{\frac{\delta-1}{2}} u_r|_2^2 +|r\rho^{\delta-1}u_{rr}|_2|r^{-1}u|_2\big)<\infty.
    \end{align*}

Integrating \eqref{ues} over $I$ and using \eqref{eq:shi1}{\rm{--}}\eqref{V-expression}, Lemmas \ref{Phies}, \ref{important2}, \ref{pu}, \ref{dl6}, \ref{hardy}, one obtains from the H\"older and Young inequalities 
\begin{align}
&\, \frac12 \frac{\text{d}}{\text{d}t} |u|_2^2 +2\alpha \delta | \rho^{\frac{\delta-1}{2}} u_r|_2^2 +4\alpha \delta  |r^{-1}\rho^{\frac{\delta-1}{2}}u|_2^2\nonumber\\*
&=4\alpha \delta  \int \rho^{\delta-1} u_r \frac{u}{r} \text{d}r- \int (v-u)u (2 (1-\delta)\frac{u}{r}-u_r+\frac{A\gamma}{2\alpha\delta} \rho^{\gamma-\delta})  \text{d}r    - \int \Phi_r u\text{d}r \nonumber\\*
&\leqslant4\alpha \delta |\rho^{\frac{\delta-1}{2} }u_r|_2|r^{-1}\rho^{\frac{\delta-1}{2}}u|_2+C_0|r^{-1}\rho^{\frac{\delta-1}{2}}u|_2\big(|\rho^{\frac{1-\delta}{2}}v|_\infty|u|_2+|\rho^{\frac{1-\delta}{2}}u|_\infty|u|_2 \label{ues11} \\*
&\quad+ |r\Phi_r|_2|\rho|_\infty^{\frac{1-\delta}{2}}\big)+C_0|u|_2 \big(|\rho^{\frac{1-\delta}{2}}v|_\infty |\rho^{\frac{\delta-1}{2}} u_r|_2+|\rho^{\gamma-\delta}v|_2+|\rho|^{\gamma-\delta}_\infty |u|_2\big)\nonumber\\*
&\leqslant\frac{3\alpha \delta}{2} |\rho^{\frac{\delta-1}{2} }u_r|_2^2+\frac{7\alpha \delta }{2}|r^{-1}\rho^{\frac{\delta-1}{2}}u|_2^2+C(G,T)\big(1+(1+|\rho^{\frac{1-\delta}{2}}u|_\infty^2)|u|_2^2+|\rho^{\gamma-\delta}v|_2^2\big),\nonumber
\end{align}
where we have used $\int u^2u_r\,\mathrm{d}r=0$. This implies that
\begin{equation}\label{ues3}
\frac12\frac{\text{d}}{\text{d}t} | u|_2^2 +\frac{\alpha\delta}{2} (|\rho^{\frac{\delta-1}{2}} u_r|_2^2 +  |r^{-1}\rho^{\frac{\delta-1}{2}} u|_2^2)\leqslant C(G,T)\big(1+(1+|\rho^{\frac{1-\delta}{2}}u|_\infty^2)|u|_2^2+|\rho^{\gamma-\delta}v|_2^2\big).
\end{equation}

Next, we continue to estimate $|\rho^{\gamma-\delta}v|_2$.   
Multiplying \eqref{veq} by $\rho^{2(\gamma-\delta)} v$, one has
\begin{equation}\label{ves11}
    \begin{aligned}
\frac12 (\rho^{2(\gamma-\delta)}v^2)_t+\frac{A\gamma}{2\alpha\delta} \rho^{3(\gamma-\delta)}v^2&=-\rho^{2(\gamma-\delta)}v\big(\Phi_r +2(\gamma-\delta) \frac{uv}{r } +(\gamma-\delta-\frac12) u_r v\big)\\
&\quad+\frac{A\gamma}{2\alpha\delta} \rho^{3(\gamma-\delta)} uv -\frac12(\underline{\rho^{2(\gamma-\delta)} uv^2}_{:=\mathcal{B}_6})_r.
    \end{aligned}
\end{equation}
Notice that $\rho^{\gamma-\delta}v=\rho^{\gamma-\delta}u+\frac{2\alpha\delta}{A\gamma}\phi_r$. By Definition \ref{d1} and $\eqref{eq:cccq}_1$, one has
\[
\phi_t=-\boldsymbol U\cdot\nabla\phi-(\gamma-1)\phi\diver\boldsymbol U\in L^\infty([0,T];H^2).
\]
Thus, by \eqref{spdd} and Lemma \ref{lemma-initial}, $(1+r)(u_t,\phi_{tr})\in L^\infty([0,T];L^2(I))$. By $\eqref{e1.5}_1$, \eqref{V-expression} and Lemma \ref{dl6}, $\rho_t/\rho=-\frac{1}{2\alpha\delta}\rho^{1-\delta}u(v-u)-u_r-2u/r$ is bounded. It follows that $(1+r)(\rho^{\gamma-\delta}v)_t\in L^\infty([0,T];L^2(I))$. Hence both $|\rho^{\gamma-\delta}v|_2^2$ and $|r\rho^{\gamma-\delta}v|_2^2$ are absolutely continuous in time.
Moreover, $\mathcal B_6|_{r=0}=0$ and, by Theorem \ref{rth11}, Lemma \ref{hardy} and the H\"older inequality, one has
\begin{align*}
&|\mathcal B_6|_1+|(\mathcal B_6)_r|_1
\leqslant C_0(|u|_\infty+|u_r|_\infty+|u|_\infty|\rho^{-1}\rho_r|_\infty)|\rho^{\gamma-\delta}v|_2^2\\
&\quad+C_0|\rho|_\infty^{2(\gamma-\delta)}|r^{-1}u|_2|r^{\frac23}v_r|_3|r^{\frac13}v|_{L^6(0,1)} +C_0|\rho|_\infty^{\gamma-\delta}|\rho^{\gamma-\delta}v|_2|r^{\frac23}v_r|_3|r^{\frac13}u|_6 <\infty.
\end{align*}

Thus, by Lemma \ref{calculus}, integrating \eqref{ves11} over $I$ yields
\begin{equation}\label{ves1}
\begin{aligned}
&\, \frac12 \frac{\text{d}}{\text{d}t} |\rho^{\gamma-\delta} v|_2^2+\frac{A\gamma}{2\alpha\delta}| \rho^{\frac{3(\gamma-\delta)}{2}} v|_2^2 \\
&=\frac{A\gamma}{2\alpha\delta}\int \rho^{3(\gamma-\delta)} uv\text{d}r-\int  \rho^{2(\gamma-\delta)}v\big(\Phi_r+2(\gamma-\delta)\frac{uv}{r}  + (\gamma-\delta-\frac12)u_r v \big)\text{d}r\\
&\leqslant  C_0 |\rho^{\gamma-\delta} v|_2 \big(|u|_2|\rho|_\infty^{2(\gamma-\delta)}+|\Phi_r|_2|\rho|^{\gamma-\delta}_\infty+(|r^{-1}u|_2+|u_r|_2 ) |\rho^{\gamma-\delta} v|_\infty \big)\\
&\leqslant C(G,T)(1+ |\rho^{\gamma-\delta} v|_2^2+|u|_2^2)+\frac{\alpha\delta}{4}|r^{-1} \rho^{\frac{\delta-1}{2}}u|_2^2+\frac{\alpha\delta}{4}|\rho^{\frac{\delta-1}{2}}u_r|_2^{2}.
\end{aligned}
\end{equation}
Adding \eqref{ues3} and \eqref{ves1} yields 
\begin{align*}
  &\frac{\text{d}}{\text{d}t} | (u, \rho^{\gamma-\delta} v)|_2^2 +  C_0^{-1}|\big( \rho^{\frac{3(\gamma-\delta)}{2}} v,  \rho^{\frac{\delta-1}{2}} u_r, r^{-1}\rho^{\frac{\delta-1}{2}} u \big)|_2^2\\*
  &\leqslant C(G,T)\big(1+(1+|\rho^{\frac{1-\delta}{2}}u|_\infty^2)|u|_2^2+|\rho^{\gamma-\delta}v|_2^2\big),
\end{align*}
which, along with the Gr\"onwall inequality and Lemma \ref{eq:dlaux}, yields that, for all $t\in[0,T]$,
\begin{equation}\label{jl:u}
|(\rho^{\gamma-\delta} v,u)|_2^2 +\int_0^t  | \big(\rho^{\frac{3(\gamma-\delta)}{2}} v, \rho^{\frac{\delta-1}{2}} (u_r,\frac{u}{r} ) \big) |_2^2  \text{d}s\leqslant C(G,T).
\end{equation}

To verify the $L^2(I)$-boundedness of $(\rho_0^{\gamma-\delta} v_0,u_0)$, it follows from Lemmas \ref{ale1} and \ref{hardy} that
\begin{align*}
|u_0|_2&\leqslant |\chi_1^\flat u_0|_2+|\chi_1^\sharp u_0|_2\leqslant |u_0|_\infty+|\chi_1^\sharp r^{-1}|_\infty |ru_0|_2 \leqslant  C_0\|\boldsymbol{U}_0\|_{H^2}\leqslant C_0,\\[1mm]
|\rho_0^{\gamma-\delta} v_0|_2&\leqslant C_0|\rho_0^{\gamma-\delta}(u_0,\rho_0^{\delta-2}(\rho_0)_r)|_2\leqslant C_0\big(|\rho_0|_\infty^{\gamma-\delta}|u_0|_2+ |(\rho_0^{\gamma-1})_r|_2\big) \\
&\leqslant C_0\big(1+|r((\rho_0^{\gamma-1})_r,(\rho_0^{\gamma-1})_{rr})|_2\big)
\leqslant C_0\big(1+\|\nabla (\rho_0^{\gamma-1})\|_{H^1}\big) \leqslant C_0.
\end{align*}
Moreover, it follows from \eqref{V-expression}, \eqref{jl:u}, Lemmas \ref{important2}, \ref{calculus}, and the H\"older inequality that 
\begin{equation}\label{uinfty}
\begin{aligned}
\int_0^t |u|_\infty^4\,\mathrm{d}s&\leqslant \int_0^t |(u^2)_r|_1^2 \,\mathrm{d}s\leqslant 4\int_0^t |u|_2^2|u_r|_2^2 \,\mathrm{d}s\\
&\leqslant 4\Big(\sup_{s\in [0,t]}|u|_2^2\Big)\Big(\sup_{s\in [0,t]}|\rho|_\infty^{1-\delta}\Big)\int_0^t |\rho^\frac{\delta-1}{2}u_r|_2^2 \,\mathrm{d}s\leqslant C(G,T),\\
|\phi_r|_2&\leqslant C_0|\rho^{\gamma-\delta}(u,v)|_2\leqslant C(G,T).
\end{aligned}
\end{equation}
\end{proof}

Based on Lemmas \ref{dl6} and \ref{dl7}, we are now ready to show the pointwise estimates of $\rho$  in the domain containing the origin.

\begin{lemma}\label{lemma-inf-rho}
 Suppose that 
\begin{equation}\label{inf-rho0}
\inf_{z\in[0,r]}\rho_0(z)=\underline{\rho}(r)>0 \qquad\text{for $r>0$},
\end{equation}
with $\underline{\rho}(r)$, defined on $I$, satisfying $\underline{\rho}(r)\to 0$ as $r\to\infty$. 
Then,  for any  $R>0$, there exists a constant $C(G,T)>0$ such that 
\begin{equation*}
\begin{gathered}
\inf_{(t,r)\in [0,T]\times [0,R]} \rho(t,r)\geqslant \min\big\{C(G,T)^{-1},{\mathscr C}(G,T,R)^{-\frac{1}{1-\delta}}\big\}.
\end{gathered}   
\end{equation*}
where ${\mathscr C}(G,T,R)=C(G,T)(1+R^{\frac12})(1+\underline{\rho}(R)^{\delta-1})$. In particular, the cavitation does not form on $[0,T]\times \{\boldsymbol{x}\in\mathbb{R}^3:\,|\boldsymbol{x}|\leqslant R\}$ 
for any  $R>0$.
\end{lemma}

\begin{proof}
    First, it follows from \eqref{V-expression} and Lemmas \ref{dl6} and \ref{dl7} that, for all $t\in [0,T]$,
\begin{equation}\label{323}
|\chi_R^\flat (\rho^{\delta-1})_r |_2\leqslant C_0|\chi_R^\flat (v,u) |_2 \leqslant C_0 (R^{\frac12}|v |_\infty+ |u|_2 ) \leqslant C(G,T)(1+R^{\frac12}).
\end{equation}

Next, for $R\geqslant 1$, applying Lemma \ref{ale1} on subintervals of $[0,R]$ of length one yields
\[
|\chi_R^\flat\rho^{\delta-1}|_\infty
\leqslant C_0\big(|\chi_R^\flat\rho^{\delta-1}|_2+|\chi_R^\flat(\rho^{\delta-1})_r|_2\big).
\]
Thus, it follows from $\eqref{e1.5}_1$, \eqref{323} and the H\"older inequality that
\begin{align*}
|\chi_R^\flat(\rho^{\delta-1})_t|_2
&\leqslant |u|_\infty|\chi_R^\flat(\rho^{\delta-1})_r|_2
+C_0|\chi_R^\flat\rho^{\delta-1}|_\infty^{\frac12}|\rho^{\frac{\delta-1}{2}}\mathrm D_ru|_2\\
&\leqslant C(G,T)\big((1+R^{\frac12})(1+|u|_\infty)
+|\chi_R^\flat\rho^{\delta-1}|_2+|\rho^{\frac{\delta-1}{2}}\mathrm D_ru|_2^2\big).
\end{align*}
Applying the Gr\"onwall inequality to $|\chi_R^\flat\rho^{\delta-1}|_2$ and then squaring the resulting estimate, we obtain from Lemma \ref{dl7} that
\begin{equation}\label{324}
\begin{aligned}
|\chi_R^\flat \rho^{\delta-1} |_2^2 &\leqslant C(G,T)\big(1+R+|\chi_R^\flat\rho_0^{\delta-1}|_2^2\big) \leqslant C(G,T)\big(1+R+R|\chi_R^\flat\rho_0^{\delta-1}|_\infty^2\big).
\end{aligned}
\end{equation}

Combining \eqref{323} with \eqref{324} and taking $R_0=1$, we obtain, for all $t\in[0,T]$ and $R\geqslant R_0$,
\begin{align*}
&\,|\chi_R^\flat\rho^{\delta-1} |_\infty
 \leqslant C_0\big((1+R)^{\frac12}R^{-\frac12} |\chi_R^\flat\rho^{\delta-1}|_2+|\chi_R^\flat(\rho^{\delta-1})_r|_2\big)\\
 &\leqslant C(G,T)(1+R^{\frac12}) (1+|\chi_R^\flat\rho_0^{\delta-1}|_\infty )
%&\leqslant C(G,T)(1+\sqrt{R})\big(1+|\chi_R^\flat\rho_0^{-1}|_{\infty}^{1-\delta}\big)\\
\leqslant C(G,T)(1+R^{\frac12})\big(1+\underline{\rho}(R)^{\delta-1}\big):={\mathscr C}(G,T,R),
\end{align*}    
which implies that, 
for all $(t,r)\in[0,T]\times [0,R]$ and $R\geqslant R_0$, 
\begin{equation*}
 \rho(t,r)\geqslant {\mathscr C}(G,T,R)^{-\frac{1}{1-\delta}}.  
\end{equation*}

Finally, for $R\leqslant R_0$, it follows from Lemma \ref{ale1} and \eqref{323}{\rm--}\eqref{324} that 
\begin{align*}
&\,|\chi_{R}^\flat\rho^{\delta-1} |_\infty\leqslant |\chi_{R_0}^\flat\rho^{\delta-1} |_\infty \leqslant C_0\big((1+R_0)^{\frac12}R_0^{-\frac12} |\chi_{R_0}^\flat\rho^{\delta-1} |_2+|\chi_{R_0}^\flat(\rho^{\delta-1})_r |_2\big)\notag \\
&\leqslant  C(G,T) (1+|\chi_{R_0}^\flat\rho_0^{\delta-1}|_\infty )\leqslant C(G,T),
\end{align*}
which implies that $\rho(t,r)\geqslant C(G,T)^{-1}$ for all $(t,r)\in[0,T]\times [0,R]$ and $R\leqslant R_0$.
\end{proof}

In 3-D spherical coordinates,  we also introduce the $\rho$-related variables 
\begin{equation}\label{eq:sunday}
 \phi=\frac{A\gamma}{\gamma-1}\rho^{\gamma-1}, \quad \psi=\frac{2\alpha\delta}{\delta-1}(\rho^{\delta-1})_r=2\alpha\delta\rho^{\delta-2}\rho_r=v-u,
\end{equation}
then 
\begin{equation}\label{e2.2}
\begin{cases}
\displaystyle \phi_t+u\phi_r+(\gamma-1)\phi\big(u_r+ \frac{2u}{r}\big)=0,\\ 
\displaystyle \psi_t+(\delta-1)\psi(u_r+\frac{2u}{r})+(\psi u)_r+2\alpha\delta\rho^{\delta-1}\big(u_r+ \frac{2u}{r}\big)_r=0. 
\end{cases}
\end{equation}

We will frequently use the following two lemmas, which establish div-curl estimates and weighted div-curl estimates for spherically symmetric functions in spherical coordinates. See also \cite{CZZ3}.

\begin{lemma}\label{im-1}
Let $p\in(1,\infty)$, $j=1,2,3,4$ and $\boldsymbol f(\boldsymbol x)=f(r)\frac{\boldsymbol x}{r}\in W^{j,p}(\mathbb R^3)$. Then
\[
\|\nabla^j\boldsymbol{f}\|_{L^p} \sim \hspace{0.3mm}|r^\frac{2}{p}\mathrm{D}_r^jf|_{p}\sim 
\begin{cases}
|r^\frac{2}{p}\partial_r^{j-1}(f_r+\frac{2f}{r})|_{p}\quad&\text{for $j=1,2$},\\    
 |r^\frac{2}{p}\mathrm{D}_r^{j-2} (f_r+\frac{2f}{r})_r |_p\quad&\text{for $j=3,4$},
\end{cases}
\]
where $F_1\sim F_2$ denotes $C^{-1}F_1\leqslant F_2\leqslant CF_1$ for some constant $C>0$ depending only on $p$. 
\end{lemma}
\begin{proof}
First, let $\boldsymbol f\in C^\infty_{\rm c}(\mathbb R^3)$. Since $\boldsymbol f=\nabla\int_\infty^r f(s)\,\mathrm ds$ and $\Delta\boldsymbol f=\nabla\diver\boldsymbol f$, applying the $L^p$-estimates for the Laplace operator to $\int_\infty^r f(s)\,\mathrm ds$ for $j=1$ and to $\boldsymbol f$ for $j=2,3,4$, one obtains
\[
\|\nabla^j\boldsymbol f\|_{L^p}\leqslant C(p)\|\nabla^{j-1}\diver\boldsymbol f\|_{L^p}.
\]
The reverse inequality follows directly from the definition of $\diver\boldsymbol f$. Thus Lemma \ref{lemma-initial} yields the desired estimates.

Next, for $\boldsymbol f\in W^{j,p}(\mathbb R^3)$, let $\varphi$ be a smooth radial cut-off function equal to one on $B_R$ and vanishing outside $B_{2R}$, with $|\nabla^k\varphi|\leqslant CR^{-k}$ for $1\leqslant k\leqslant j$. Then $\varphi\boldsymbol f\to\boldsymbol f$ in $W^{j,p}$ as $R\to\infty$. For fixed $R$, mollifying $\varphi\boldsymbol f$ with a radial mollifier preserves the spherical symmetry. Thus the conclusion follows by approximation in $W^{j,p}$ and Lemma \ref{lemma-initial}.
\end{proof}

Based on \eqref{eq:sunday}, and Lemmas \ref{important2}, \ref{dl6}, we have
\begin{lemma}\label{im-2}
Let $j=1,2,3,4$. Then there exists a constant $C(G,T)>0$ such that, for any $t\in[0,T]$ and $\boldsymbol f(t,\boldsymbol x)=f(t,r)\frac{\boldsymbol x}{r}\in H^j(\mathbb R^3)$, the following estimates hold whenever the right-hand sides are finite.
\[
|r\rho^{\delta-1}\mathrm{D}_r^j f|_2\leqslant 
\begin{cases}
 C_0|r\rho^{\delta-1}\partial_r^{j-1} (f_r+\frac{2f}{r} ) |_2+C(G,T) (1+|u|_\infty)|r\mathrm{D}_r^{j-1}f|_2\,&\text{for $j=1,2$},\\  C_0 |r\rho^{\delta-1} \mathrm{D}_r^{j-2} (f_r+ \frac{2f}{r} )_{r} |_2+C(G,T)(1+|u|_\infty)|r\mathrm{D}_r^{j-1} f|_2\,&\text{for $j=3,4$}. 
\end{cases}
\]
Moreover, the same estimates hold with $\rho^{\delta-1}$ replaced by $\rho^{\frac{\delta-1}{2}}$.
\end{lemma}
\begin{proof}
First, fix $t\in[0,T]$ and let $\boldsymbol f\in C^\infty_{\rm c}(\mathbb R^3)$. For $j=1$, integrating by parts and using $\partial_i f_k=\partial_k f_i$, one has
\[
\begin{aligned}
&\, \|\rho^{\delta-1}\nabla\boldsymbol f\|_{L^2}^2-\|\rho^{\delta-1}\diver\boldsymbol f\|_{L^2}^2=\sum_{i,k=1}^3\int f_k\big(\partial_k(\rho^{2(\delta-1)})\partial_i f_i
-\partial_i(\rho^{2(\delta-1)})\partial_k f_i\big)\,\mathrm d\boldsymbol x\\
&\leqslant C_0\|\nabla\rho^{\delta-1}\|_{L^\infty}\|\boldsymbol f\|_{L^2}
\|\rho^{\delta-1}\nabla\boldsymbol f\|_{L^2}.
\end{aligned}
\]
For $j=2$, integrating by parts first with respect to $x_i$ and then with respect to $x_l$, one has
\[
\begin{aligned}
&\sum_{i,l=1}^3\int \rho^{2(\delta-1)}|\partial_i\partial_l\boldsymbol f|^2\,\mathrm d\boldsymbol x
-\int \rho^{2(\delta-1)}|\Delta\boldsymbol f|^2\,\mathrm d\boldsymbol x\\
&=\sum_{i,l=1}^3\int\big(\partial_l(\rho^{2(\delta-1)})\partial_i^2\boldsymbol f
-\partial_i(\rho^{2(\delta-1)})\partial_i\partial_l\boldsymbol f\big)\cdot\partial_l\boldsymbol f\,\mathrm d\boldsymbol x.
\end{aligned}
\]
Replacing $\boldsymbol f$ in the above equality by $\partial^{\boldsymbol{\varsigma}}\boldsymbol f$ with $|\boldsymbol{\varsigma}|=j-2$, summing over $|\boldsymbol{\varsigma}|=j-2$ and using the H\"older and Young inequalities, we obtain, for $j=2,3,4$,
\begin{align*}
\|\rho^{\delta-1}\nabla^j\boldsymbol f\|_{L^2}
&\leqslant C_0\big(\|\rho^{\delta-1}\nabla^{j-2}\Delta\boldsymbol f\|_{L^2}
+\|\nabla\rho^{\delta-1}\|_{L^\infty}\|\nabla^{j-1}\boldsymbol f\|_{L^2}\big).
\end{align*}
The same argument applies to $\rho^{\frac{\delta-1}{2}}$. Hence the desired estimates follow from Lemma \ref{lemma-initial}, $\Delta\boldsymbol f=\nabla\diver\boldsymbol f$ and
\[
|(\rho^{\delta-1})_r|_\infty+|(\rho^{\frac{\delta-1}{2}})_r|_\infty\leqslant C(G,T)(1+|u|_\infty).
\]
Here we have used \eqref{eq:sunday}, Lemmas \ref{important2} and \ref{dl6}, and $(\rho^{\frac{\delta-1}{2}})_r=\frac12\rho^{\frac{1-\delta}{2}}(\rho^{\delta-1})_r$. At $t=0$, the left-hand side of the above inequality is bounded by $C_0$ by \eqref{th78} and Lemma \ref{lemma-L6}.

Next, replace the weights by $\min\{\rho^{\delta-1},R\}$ and $\min\{\rho^{\frac{\delta-1}{2}},R\}$, respectively. The above estimates hold with the same constants, since truncation does not increase the bounds of the first order derivatives of the weights. For fixed $R$, the truncated weights are bounded and Lipschitz continuous. Hence, by the approximation in the proof of Lemma \ref{im-1} with $p=2$, one obtains the estimates for $\boldsymbol f\in H^j(\mathbb R^3)$. Finally, letting $R\to\infty$, one concludes the proof by the monotone convergence theorem.
\end{proof}

Notice that, by Definition \ref{d1}, $\boldsymbol U(t)\in H^3\subset W^{2,4}$ and $\boldsymbol U_t(t)\in H^1$ for all $t\in[0,T]$, while $\boldsymbol U(t)\in H^4$ and $\boldsymbol U_t(t)\in H^2$ for {\it a.e.} $t\in(0,T)$. Thus Lemmas \ref{im-1} and \ref{im-2} can be applied at the corresponding times.

\subsection{The zeroth-order estimates of the velocity}
The first lemma gives the estimates of $|r(u,\rho^{\gamma-\delta}v)|_2$.
\begin{lemma}\label{dl8}
There exists a constant $C(G,T)>0$ such that
\[
|r(u,\rho^{\gamma-\delta} v)(t)|_2^2 +\int_0^t \big(| r \rho^{\frac{\delta-1}{2}}  (u_r+\frac{2u}{r} ) |_2^2 + |r\rho^{\frac{3(\gamma-\delta)}{2}} v|_2^2 \big)   {\rm{d}} s\leqslant C(G,T)\quad \text{for\,all\,}\, t\in[0,T].
\]
\end{lemma}
\begin{proof}
First, multiplying \eqref{eq:sudu}  by $r^2u$, one has
\begin{equation}\label{rues01}
    \begin{aligned}
       &\,  \frac12(r^2 u^2)_t+2\alpha \delta r^2  \rho^{\delta-1}(u_r+\frac{2u}{r})^2-\Big(r^2(\underline{2\alpha\delta  \rho^{\delta-1}(u_r+\frac{2u}{r})u- u^3}_{=:\mathcal{B}_7})\Big)_r\\
       &=r^2\big(vu_r-A\gamma \rho^{\gamma-2}\rho_r-\Phi_r+(u_r+\frac{2u}{r})u\big)u.
    \end{aligned}
\end{equation}
Here, we need to show that $r^2\mathrm{D}_r \mathcal{B}_7\in L^1(I)$ and $\mathcal{B}_7|_{r=0}=0$ for {\it a.e.} $t\in (0,T)$, which allows us to apply Lemma \ref{calculus} to obtain
$ \int(r^2\mathcal{B}_7)_r\text{d}r =0$. 
Indeed, since $u(t,0)=0$, one has $\mathcal{B}_7|_{r=0}=0$ by \eqref{spd2}. Moreover, by \eqref{spdd}--\eqref{spd2}, \eqref{eq:sunday} and Lemma \ref{dl6}, one has
\begin{align*}
|r^2\mathrm{D}_r\mathcal{B}_7|_1\leqslant C_0\big(|r\rho^{\frac{\delta-1}{2}}\mathrm{D}_ru|_2^2+|ru|_2 (|r\mathrm{D}_ru|_2|(u,(\rho^{\delta-1})_r)|_\infty+|r\rho^{\delta-1}\mathrm{D}_r^2u|_2)\big)<\infty.
    \end{align*}
Then integrating \eqref{rues01} over $I $ and using \eqref{eq:shi1}{\rm{--}}\eqref{V-expression}, Lemmas \ref{Phies}, \ref{important2}, \ref{dl6}, and \ref{dl7}, one obtains from the H\"older and Young inequalities that
\begin{align*}
&\, \frac12\frac{\text{d}}{\text{d}t}| r u|_2^2  +2\alpha \delta| r \rho^{\frac{\delta-1}{2}} (u_r+\frac{2u}{r})|_2^2 = \int r^2 \big(  v u_r -A\gamma \rho^{\gamma-2}\rho_r- \Phi_r+( u_r+\frac{2u}{r})u\big) u\text{d}r\\
&\leqslant C_0|ru|_2\big(|v|_\infty|ru_r|_2+|r(\rho^{\gamma-\delta}v,\Phi_r)|_2+|\rho|_\infty^{\gamma-\delta}|ru|_2+|\rho|_\infty^{\frac{1-\delta}{2}}|u|_\infty  | r\rho^{\frac{\delta-1}{2}}  (u_r+\frac{2u}{r})|_2\big)\\
&\leqslant \frac{\alpha\delta}{8} | r\rho^{\frac{\delta-1}{2}} (u_r+\frac{2u}{r})|_2^2+C(G,T)\big(1+(1+|u|_\infty^2)|ru|_2^2+|r\rho^{\gamma-\delta}v|_2^2\big),
\end{align*}
which implies that
\begin{equation}\label{rues1}
\frac12\frac{\text{d}}{\text{d}t}  |r u|_2^2  + \frac{9\alpha \delta}{8}| r \rho^{\frac{\delta-1}{2}} (u_r+\frac{2u}{r})|_2^2  \leqslant C(G,T)\big(1+|r \rho^{\gamma-\delta} v|_2^2+(1+|u|_\infty^2)|r u|_2^2\big).
\end{equation}

Second, multiplying \eqref{veq}
by  $r^2\rho^{2(\gamma-\delta)} v$, one has
    \begin{align*}
        \frac12 (r^2 \rho^{2(\gamma-\delta)}v^2)_t+\frac{A\gamma}{2\alpha\delta} r^2\rho^{3(\gamma-\delta)} v^2
        &=r^2 \rho^{2(\gamma-\delta)} v\big(\frac{\mathcal{A}}{2} u_r  v +\mathcal{A} \frac{uv}{r}+\frac{A\gamma}{2\alpha\delta}  \rho^{\gamma-\delta} u-\Phi_r\big)\\
        &\quad  -\frac12 \big(r^2\underline{ \rho^{2(\gamma-\delta) } u v^2}_{=:\mathcal{B}_8}\big)_r,
    \end{align*}
where $\mathcal A=1-2(\gamma-\delta)$. Integrating over $I$ as in the proof of \eqref{ves1}, one has
\begin{equation}\label{rves2}
\medmuskip=3mu\thickmuskip=4mu
\begin{aligned}
&\tfrac12 \frac{\text{d}}{\text{d}t}  |r \rho^{\gamma-\delta} v|_2^2 +\tfrac{A\gamma}{2\alpha\delta}| r \rho^{\frac{3(\gamma-\delta)}{2}} v|_2^2 =\int r^2 \rho^{2(\gamma-\delta)} v\big(\tfrac{\mathcal{A}}{2} u_r  v +\mathcal{A} \tfrac{uv}{r}+\tfrac{A\gamma}{2\alpha\delta}  \rho^{\gamma-\delta} u-\Phi_r\big) \text{d}r\\
&\leqslant  C_0|r \rho^{\gamma-\delta} v|_2|\rho|_\infty^{\gamma-\delta} \big( | v|_\infty( |r \rho^{\frac{\delta-1}{2}} (u_r+\frac{2u}{r})|_2|\rho|_\infty^{ \frac{1-\delta}{2}} 
+|u|_2) +|ru|_2 |\rho|^{\gamma-\delta}_\infty+|r\Phi_r|_2\big)\\
&\leqslant  \frac{\alpha\delta}{8} |r\rho^{\frac{\delta-1}{2}} (u_r+\frac{2u}{r})|_2^2+C(G,T)(1+|r \rho^{\gamma-\delta} v|_2^2+|r u|_2^2),
\end{aligned}
\end{equation}
where, to deal with $\mathcal B_8$, one uses Lemma \ref{calculus} and the same estimates as for $\mathcal B_6$, together with
\[
|r^2\rho^{2(\gamma-\delta)}uvv_r|_1
\leqslant |\rho|_\infty^{\gamma-\delta}|r\rho^{\gamma-\delta}v|_2|r^{\frac13}u|_6|r^{\frac23}v_r|_3.
\]

 Then, combining \eqref{rues1} with \eqref{rves2}, one has
\begin{align*}
 &\frac{\text{d}}{\text{d}t}| r (u,\rho^{\gamma-\delta} v)|_2^2  + C_0^{-1}| r( \rho^{\frac{\delta-1}{2}} (u_r+\frac{2u}{r}), \rho^{\frac{3(\gamma-\delta)}{2}} v)|_2^2\\ &\leqslant C(G,T)\big(1+ (1+|u|_\infty^2)| r (u,\rho^{\gamma-\delta} v)|_2^2\big),
\end{align*}
which, together with the Gr\"onwall inequality and \eqref{uinfty}, yields the desired conclusion. 
\end{proof}

\subsection{The first-order estimates of the velocity}
In order to obtain the $L^2(I)${\rm{-}}estimate of $r\rho^{\frac{\delta-1}{2}}(u_r+\frac{2u}{r})$, we first show the boundedness of $|r(u_r+\frac{2u}{r})|_2$ in the following lemma.

\begin{lemma}\label{dl-9}
There exists a constant $C(G,T)>0$ such that 
\[
 |r(u_r+\frac{2u}{r})(t) |_2^2+\int_0^t \big( |r(\rho^{\frac{1-\delta}{2}}u_t,u_{rr})|_2^2+ |(ru_r, u)|_\infty^2\big) {\rm{d}}s   \leqslant C(G,T)\quad \text{for\,all\,}\, t\in[0,T].
\]
\end{lemma}

\begin{proof}
First, multiplying \eqref{eq:sudu}  by  $r^2\rho^{1-\delta}u_t$, one has
\begin{equation}\label{orut1}
\begin{aligned}
&\, \alpha \delta \big(r^2 (u_r+\frac{2u}{r})^2\big)_t+r^2\rho^{1-\delta}u_t^2-2\alpha \delta \big(r^2\underline{(u_r+\frac{2u}{r})u_t}_{=:\mathcal{B}_9}\big)_r\\
&=r^2\rho^{1-\delta}\mathsf{F} u_t-(1-\delta)r^2\rho^{1-\delta}(v-u)(u_r+\frac{2u}{r})u_t.
\end{aligned}
\end{equation}
Here, we need to show that $r^2\mathrm{D}_r \mathcal{B}_9\in L^1(I)$ and $\mathcal{B}_9|_{r=0}=0$ for {\it a.e.} $t\in (0,T)$, which allows us to apply Lemma \ref{calculus} to obtain
$
    \int(r^2\mathcal{B}_9)_r\text{d}r =0$. 
Indeed, it follows from \eqref{spdd}{\rm{--}}\eqref{spd2} that
\begin{align*}
|r^2\mathrm{D}_r\mathcal{B}_9|_1&\leqslant C_0(|ru_t|_2|r\mathrm{D}_r^2 u|_2+|r\mathrm{D}_r u|_2|r\mathrm{D}_r u_t|_2)<\infty.
\end{align*}

Then integrating \eqref{orut1} over $I$ and using \eqref{eq:shi1}, \eqref{eq:sunday} and Lemmas \ref{important2}, \ref{dl6}, \ref{dl7}, \ref{im-1} and \ref{dl8}, one obtains
\begin{align*}
&\, \alpha \delta \frac{\text{d}}{\text{d}t} |r (u_r+\frac{2u}{r})|_2^2+|r\rho^{\frac{1-\delta}{2}}u_t|_2^2 = \int r^2\rho^{1-\delta}\big(\mathsf{F}-(1-\delta)(v-u) (u_r+\frac{2u}{r})\big)u_t\text{d}r\\*
&\leqslant C_0|r\rho^{\frac{1-\delta}{2}}u_t|_2\big(|(v,u)|_\infty\big(1+|r(u_r+\frac{2u}{r})|_2\big)+|r(\rho^{\gamma-\delta}v,\Phi_r)|_2+|ru|_2|\rho|_\infty^{\gamma- \delta } \big)|\rho|_\infty^{\frac{1-\delta}{2}}\\*
&\leqslant \frac 18|r\rho^{\frac{1-\delta}{2}}u_t|_2^2+C(G,T)(1+|u|_\infty^2)\big(1+|r(u_r+\frac{2u}{r})|_2^2\big),
\end{align*}
which, along with the Gr\"onwall inequality and Lemma \ref{dl7}, yields 
\begin{equation}\label{eq:yubei}
     |r (u_r+\frac{2u}{r})|_2^2+\int_0^t|r\rho^{\frac{1-\delta}{2}}u_t|_2^2 \text{d}s\leqslant C(G,T).
\end{equation}
Moreover, it follows from \eqref{eq:sunday}, \eqref{eq:yubei} and Lemmas \ref{important2}, \ref{im-1} and \ref{dl8} that
\[
\begin{aligned}
|r\phi_r|_2&=\frac{A\gamma}{2\alpha\delta}|r\rho^{\gamma-\delta}(v-u)|_2\leqslant C_0\big(|r\rho^{\gamma-\delta}v|_2+|\rho|_\infty^{\gamma-\delta}|ru|_2\big)\leqslant C(G,T),\\
|r\mathrm{D}_ru|_2&\leqslant C_0|r(u_r+\frac{2u}{r})|_2\leqslant C(G,T).
\end{aligned}
\]

Second, multiplying \eqref{eq:sudu} by $r\rho^{1-\delta}$,
one obtains from \eqref{eq:shi1}, \eqref{eq:yubei} and Lemmas \ref{important2}, \ref{dl6}, \ref{dl7}, \ref{dl8} and \ref{ale1} that
\begin{align*}
&\,| (r(u_r+\frac{2u}{r}))_r|_2
\leqslant C_0\big( |r\rho^{\frac{1-\delta}{2}}u_t|_2|\rho|_\infty^{\frac{1-\delta}{2}} +|\rho|_\infty^{1-\delta} (|r\rho^{\gamma-\delta}v|_2+|ru|_2|\rho|_\infty^{\gamma-\delta}+|r\Phi_r|_2\\
&\qquad \ 
 \ +|(ru_r,u)|_2|(v,u)|_\infty)+|(u_r+\frac{2u}{r}) |_2\big)\leqslant C(G,T)\big(1+|r\rho^{\frac{1-\delta}{2}}u_t|_2+|\mathrm{D}_ru|_2\big).
    \end{align*}
Here, we have used $|u|_\infty\leqslant C_0(|u|_2+|u_r|_2)$. Hence, using Lemma \ref{ale1} in Appendix A, one obtains
\begin{align*}
    |r(u_r+\frac{2u}{r}) |_{\infty}&\leqslant C_0  \|r(u_r+\frac{2u}{r}) \|_1 \leqslant C(G,T)\big(1+|r\rho^{\frac{1-\delta}{2}}u_t|_2+ |\mathrm{D}_ru|_2\big),
    \end{align*}  
which, along with  \eqref{eq:yubei} and Lemma \ref{dl7}, yields  
\[
\int_0^t\big(|r(u_r+\frac{2u}{r}) |_{\infty}^2+|ru_{rr}|_2^2+|ru_r|_\infty^2\big)\text{d}s\leqslant C(G,T).\qedhere
\]
\end{proof}

\begin{lemma}\label{dl9}
There exists a constant $C(G,T)>0$ such that
\[
 |r \rho^{\frac{\delta-1}{2}} (u_r+\frac{2u}{r})(t)|_2^2+\int_0^t \big(|r u_t|_2^2+ |r \rho^{\frac{\delta-1}{2}} (u_r+\frac{2u}{r})_r   |_2^2\big) {\rm{d}}s   \leqslant C(G,T)\quad \text{for\,all\,}\, t\in[0,T].
\]
\end{lemma}
\begin{proof}
First, multiplying \eqref{eq:sudu}  by  $r^2 u_t$, one has
\begin{equation}\label{rut1}
\begin{aligned}
&\ r^2 u_t^2+\alpha \delta \big(r^2\rho^{\delta-1} (u_r+\frac{2u}{r})^2\big)_t-2\alpha \delta \big(r^2\underline{ \rho^{\delta-1}(u_r+\frac{2u}{r})u_t}_{=:\mathcal{B}_{10}}\big)_r\\
&=  \mathsf{F}r^2 u_t-\alpha \delta r^2\big(u (\rho^{\delta-1})_r+(\delta-1) \rho^{\delta-1}(u_r+\frac{2u}{r}) \big) (u_r+\frac{2u}{r})^2.
\end{aligned}
\end{equation}
We need to show that $r^2\mathrm{D}_r \mathcal{B}_{10}\in L^1(I)$ to obtain
$\int(r^2\mathcal{B}_{10})_r\text{d}r =0$.
Indeed, it follows from \eqref{spdd}--\eqref{spd2} that
\begin{align*}
|r^2\mathrm{D}_r\mathcal{B}_{10}|_1&\leqslant C_0(|ru_t|_2 (|r\rho^{\delta-1}\mathrm{D}_r^2 u|_2+|(\rho^{\delta-1})_r|_\infty|r\mathrm{D}_r u|_2)\\* &\quad +|r\rho^{\frac{\delta-1}{2}}\mathrm{D}_r u|_2|r\rho^{\frac{\delta-1}{2}}\mathrm{D}_r u_t|_2)<\infty.
\end{align*}
Thus, integrating \eqref{rut1} over $I $, one has
\begin{align*}
&\, \alpha \delta \frac{\text{d}}{\text{d}t} |r \rho^{\frac{\delta-1}{2}} (u_r+\frac{2u}{r})|_2^2+|r u_t|_2^2 \\
&= \int\mathsf{F}r^2u_t\text{d}r  -\alpha \delta \int \big( u (\rho^{\delta-1})_r+(\delta-1)\rho^{\delta-1}(u_r+\frac{2u}{r})\big)r^2 (u_r+\frac{2u}{r})^2\text{d}r \\
&\leqslant C_0|r u_t|_2 \big(|(u,v)|_\infty| r u_r|_2+|r\rho^{\gamma-\delta} (v, u)|_2+|r \Phi_r|_2\big)\\ &\quad+C_0|r\rho^{\frac{\delta-1}{2}} (u_r+\frac{2u}{r})|_2^2|\rho^{1-\delta}u(v-u)|_\infty\\
&\quad +C_0|r\rho^{\frac{\delta-1}{2}} (u_r+\frac{2u}{r})|_2|r (u_r+\frac{2u}{r})|_\infty|\rho^{\frac{\delta-1}{2}} (u_r+\frac{2u}{r})|_2\\
&\leqslant \frac12|r u_t|_2^2+C(G,T)|r\rho^{\frac{\delta-1}{2}} (u_r+\frac{2u}{r})|_2^2\big(1+|u|_\infty^2+ |\rho^{\frac{\delta-1}{2}}( u_r+\frac{2u}{r})|_2^2\big)\\
&\quad+C(G,T)\big(1+|u|_\infty^2+|\rho^{\frac{\delta-1}{2}}u_r|_2^2+|r (u_r+\frac{2u}{r})|_\infty^2\big).
\end{align*}
Notice that, by \eqref{th78zx} and \eqref{th78zxq}, one has
\[
|r\rho_0^{\frac{\delta-1}{2}}\big((u_0)_r+\frac{2u_0}{r}\big)|_2
=|\tilde g_1+2\tilde g_2|_2\leqslant C_0\|g_1\|_{L^2}.
\]
Thus, by Lemmas \ref{dl7}, \ref{dl8} and \ref{dl-9} and the Gr\"onwall inequality, one obtains
\begin{equation}\label{eq:fqjie}
 |r \rho^{\frac{\delta-1}{2}} (u_r+\frac{2u}{r})|_2^2+\int_0^t |r u_t|_2^2 {\rm{d}}s   \leqslant C(G,T).
 \end{equation}
 
Moreover, using $\eqref{e1.5}_2$, \eqref{eq:shi1}, \eqref{eq:sunday}, Lemmas \ref{important2}, \ref{dl6} and \ref{dl7}, and the estimates of $|r\phi_r|_2$ and $|r\mathrm{D}_ru|_2$ in the proof of Lemma \ref{dl-9}, one has
 \begin{equation}\label{eq:secu}
 \begin{aligned}
 &\, |r \rho^{\frac{\delta-1}{2}} (u_r+\frac{2u}{r})_r |_2
\leqslant C_0 |r \rho^{\frac{1-\delta}{2}} \big(u_t,u u_r,\phi_r, \psi  (u_r+\frac{2u}{r} ), \psi \frac{ 2u}{r},\Phi_r \big)  |_2\\
&\leqslant  C(G,T) \big(|r (u_t,\phi_r,\Phi_r)|_2+|u|_\infty | ru_r|_2  +|\psi|_\infty | r(u_r+\frac{2u}{r})|_2+|\psi|_\infty |u |_2   \big) \\
&  \leqslant  C(G,T)  (1+|ru_t|_2+|u_r|_2 ),
\end{aligned}
\end{equation}
which, together with  \eqref{eq:fqjie} and Lemma \ref{dl7}, gives
\[
\int_0^t  |r \rho^{\frac{\delta-1}{2}} (u_r+\frac{2u}{r})_r   |_2^2\text{d}s\leqslant  C(G,T)\int_0^t \big(1+|ru_t|_2^2+|u_r|_2^2\big)\text{d}s \leqslant  C(G,T).\qedhere
\]
\end{proof}

 \subsection{The second-order estimates of the velocity}

\begin{lemma}\label{dl12}
There exists a constant $C(G,T)>0$ such that, for any $ t\in[0,T]$,
\[
 (|r(\rho^{\delta-1}\mathrm{D}_r^2u,u_t)|_2+|(u,r\mathrm{D}_ru)|_\infty+|r^{\frac13}(\phi,u,\mathrm{D}_r u) |_{6})(t)+\int_0^t |r \rho^{\frac{\delta-1}{2}}\mathrm{D}_r u_t|_2^2  {\rm{d}}s \leqslant C(G,T).
 %\quad \text{for\,all\,}\, t\in[0,T].
\]
\end{lemma}
\begin{proof}
We divide the proof into two steps.

\textbf{1.} First, by Definition \ref{d1} and Lemma \ref{lemma-L6}, $\boldsymbol\psi\in C([0,T];L^\infty)$. Thus all the terms in $\eqref{eq:cccq}_2$ belong to $C([0,T];L^2)$, and we can use $\eqref{eq:cccq}_2$ and its radial form \eqref{eq:sudu} also at $t=0$.

Recall that $|r(\phi_r,\mathrm{D}_ru)|_2\leqslant C(G,T)$ by the proof of Lemma \ref{dl-9}. Then, according to \eqref{eq:shi1}, \eqref{eq:sudu}, \eqref{eq:sunday}, Lemmas \ref{important2}, \ref{dl6}, \ref{im-2}, \ref{lemma-L6} and \ref{hardy}, and the H\"older and Young inequalities, one obtains for all $t\in[0,T]$,
\begin{equation}\label{6.4-d}
\begin{aligned}
 |r \big(\rho^{\delta-1}(u_r+\frac{2u}{r})\big)_r|_2&\leqslant C_0|r(u_t,\mathsf{F})|_2\leqslant C_0(|r( u_t,\phi_r,\Phi_r)|_2+|ru_r|_2|(u,\psi)|_\infty)\\
 &\leqslant C(G,T)(1+|r u_t|_2+|u|_\infty),\\
|r\rho^{\delta-1}\mathrm{D}_r^2 u|_2&\leqslant C(G,T)\big(|r \big(\rho^{\delta-1}(u_r+\frac{2u}{r})\big)_r|_2+(1+|u|_\infty)|r\mathrm{D}_r u|_2\big)\\
%|r (\rho^{1-\delta} \big(u_t,\mathsf{F}, \psi  (u_r+\frac{2u}{r} ) \big)  |_2\\
%&\leqslant  C(G,T) \big(|r( u_t,\phi_r, \Phi_r)|_2 +|r\mathrm{D}_r u|_2|(u,\psi)|_\infty  \big) \\
&  \leqslant  C(G,T)  (1+|ru_t|_2+|u|_\infty ),\\
|r\mathrm{D}_r u|_\infty&\leqslant |\chi_1^\flat r\mathrm{D}_r u|_\infty+ |\chi_1^\sharp r\mathrm{D}_r u|_\infty\\
&\leqslant C_0\big( |\chi_1^\flat r^\frac{3}{2} (\mathrm{D}_r u,\mathrm{D}_r^2 u) |_2 + |\chi_1^\sharp ( r\mathrm{D}_r u, (r\mathrm{D}_r u)_r)|_2\big) \\
&\leqslant C_0 |r(\mathrm{D}_r u,\mathrm{D}_r^2 u) |_2\leqslant C(G,T)\big(1+|ru_t|_2+|u|_\infty\big),\\
|u_t|_2&\leqslant |\chi_1^\flat u_t|_2+|\chi_1^\sharp u_t|_2\leqslant C_0 ( |\chi_1^\flat r( u_t,u_{tr})|_2+|ru_t|_2 )\\
&\leqslant C_0| r(u_t,u_{tr})|_2.
\end{aligned}
\end{equation}

Second, from \eqref{eq:miss}, Lemmas \ref{dl2} and \ref{important2}, one has 
\begin{equation}\label{eq:ski}
    \begin{aligned}
        |r\Phi_{tr}|_2&=4\pi|G||r\rho u|_2\leqslant C(G) |r \rho^{\frac12}u|_2|\rho|_\infty^{\frac12}\leqslant C(G,T).
    \end{aligned}
\end{equation}
Moreover, according to $\eqref{e2.2}_1$, \eqref{eq:yubei}, Lemma \ref{important2} and the above estimate of $|r\phi_r|_2$, we have
\begin{equation}\label{6.6-1}
\begin{aligned}
|r\phi_t|_2
&\leqslant |u|_\infty|r\phi_r|_2+C_0|\phi|_\infty |r (u_{r}+\frac{2u}{r})|_2 \leqslant C(G,T) (1+|u|_\infty ).
\end{aligned}
\end{equation}
Moreover, from \eqref{6.4-d}, Lemmas \ref{dl8}, \ref{GN-ineq} and the Young inequality, one has
\[
|u|_\infty\leqslant C_0|ru|_2^{\frac14}|r\mathrm D_r^2u|_2^{\frac34}
\leqslant C(G,T)(1+|ru_t|_2+|u|_\infty)^{\frac34}
\leqslant \tfrac12 |u|_\infty+C(G,T)(1+|ru_t|_2).
\]
\textbf{2.} Applying $\partial_t$ to both sides of \eqref{eq:sudu} and multiplying the resulting equation by $r^2u_t$, one has
\begin{align}
&\, \frac12 (r^2 u_t^2)_t+2\alpha \delta  r^2 \rho^{\delta-1} (u_r+\frac{2u}{r})_t^2\nonumber\\*
&=  \Big(r^2\underline{ u_t\big(2\alpha\delta  \big(\rho^{\delta-1}(u_r+\frac{2u}{r})\big)_t-\phi_t -\psi u  u_r\big)}_{=:\mathcal{B}_{11}}\Big)_r-r^2 u_t((uu_r)_t+\Phi_{tr}-\psi u_{tr}) \label{ruti1} \\
& \quad  + r^2\phi_t(u_r+\frac{2u}{r})_t-(\delta-1)r^2u_t\psi(u_r+\frac{2u}{r})u_r+r^2\psi u(u_tu_{rr}+u_r(u_r+\frac{2u}{r})_t) \nonumber\\
&\quad -2\alpha\delta r^2\big( \rho^{\delta-1}u_t(u_r+\frac{2u}{r})_ru_r  +(\rho^{\delta-1})_t (u_r+\frac{2u}{r})(u_r+\frac{2u}{r})_t\big).\nonumber
\end{align}
To deal with $\mathcal B_{11}$ at infinity, we first take a smooth cut-off function equal to one on $[0,R]$ and vanishing on $[2R,\infty)$, whose derivative is bounded by $C_0/R$. Indeed, it follows from \eqref{spdd}, \eqref{eq:sunday} and the continuity equation that
\[
\sup_{[0,T]\times I}\left(\frac{\rho^{\delta-1}}{1+r}+\rho^{1-\delta}|(\rho^{\delta-1})_t|\right)<\infty.
\]
Hence, by the H\"older inequality,
\[
\frac1R\int_R^{2R}r^2|\mathcal B_{11}|\,\mathrm{d}r
\leqslant \frac{C}{\sqrt R}|ru_t|_2\big(|r\rho^{\frac{\delta-1}{2}}\mathrm D_r(u,u_t)|_2
+|r(\phi_t,u_r)|_2\big)\to0
\]
as $R\to\infty$, where $C$ may depend on the regular solution. Near $r=0$, we take a smooth cut-off function vanishing on $[0,R]$ and equal to one on $[2R,\infty)$, with the same bound on its derivative. Notice that $|u_t|_2\leqslant |r\mathrm D_ru_t|_2$. Thus, by the above bound, \eqref{spdd}--\eqref{spd2}, \eqref{eq:sunday}--\eqref{e2.2} and the H\"older inequality, one has, for {\it a.e.} $t\in(0,T)$,
\[
\frac1R\int_R^{2R}r^2|\mathcal B_{11}|\,\mathrm{d}r
\leqslant C\|u_t\|_{L^2(R,2R)}
\big(|r\rho^{\frac{\delta-1}{2}}\mathrm D_r(u,u_t)|_2+|r(\phi_t,u_r)|_2\big)\to0
\]
as $R\to0$.
Integrating \eqref{ruti1} over $I $, using \eqref{6.4-d}{\rm{--}}\eqref{6.6-1}, Lemmas \ref{dl-9}{\rm{--}}\ref{dl9}, \ref{hardy}, and the H\"older and Young inequalities, one obtains
\begin{align*}
& \frac12\frac{\text{d}}{\text{d}t} |ru_t|_2^2 +2\alpha\delta|r \rho^{\frac{\delta-1}{2}} (u_r+\frac{2u}{r})_t|_2^2\\
&= -\int  r^2\big(u_t(uu_{tr}+u_r u_t+\Phi_{tr}-\psi u_{tr})-\phi_t(u_r+\frac{2u}{r})_t\big)\text{d}r\\
&\quad -\int \big((\delta-1) r^2u_t\psi(u_r+\frac{2u}{r})u_r -r^2\psi u(u_tu_{rr}+u_r(u_r+\frac{2u}{r})_t)\big)\text{d}r\\
&\quad  -2\alpha\delta\int r^2\big( \rho^{\delta-1}u_t(u_r+\frac{2u}{r})_ru_r+(\rho^{\delta-1})_t (u_r+\frac{2u}{r})(u_r+\frac{2u}{r})_t \big)\text{d}r\\
&\leqslant C(G,T)\big(1+|ru_t|_2\big)^4+C(G,T)|ru_t|_2(1+|ru_t|_2)^2|\rho^{\frac{\delta-1}{2}}\mathrm D_ru|_2\\
&\quad+C(G,T)|r\rho^{\frac{\delta-1}{2}}(u_r+\tfrac{2u}{r})_t|_2
\big(1+|ru_t|_2^2+(1+|ru_t|_2)|\rho^{\frac{\delta-1}{2}}\mathrm D_ru|_2\big)\\
&\leqslant C(G,T)(1+|ru_t|_2^2+|u|_\infty^4+|\rho^{\frac{\delta-1}{2}}\mathrm{D}_ru|_2^2)(1+|ru_t|_2^2)+\frac{\alpha\delta}{8}|r\rho^{\frac{\delta-1}{2}}(u_r+\frac{2u}{r})_t|_2^2,
\end{align*}
where we have used Lemma \ref{im-1} and the facts that
\begin{align*}
&|u_t|_2+|ru_{tr}|_2\leqslant C(G,T)|r\rho^{\frac{\delta-1}{2}}(u_r+\tfrac{2u}{r})_t|_2,\\
&|r\mathrm D_ru|_\infty+|r\rho^{\delta-1}\mathrm D_r^2u|_2+|(u,\psi)|_\infty\leqslant C(G,T)(1+|ru_t|_2),\\
&(\rho^{\delta-1})_t+u(\rho^{\delta-1})_r+(\delta-1)\rho^{\delta-1}(u_r+\tfrac{2u}{r})=0.
\end{align*}
Consequently, one concludes that 
\[
\frac{\text{d}}{\text{d}t} |r u_t|_2^2 + \alpha\delta|r \rho^{\frac{\delta-1}{2}} (u_r+\frac{2u}{r})_t|_2^2 \leqslant C(G,T)(1+|ru_t|_2^2+|u|_\infty^4+|\rho^{\frac{\delta-1}{2}}\mathrm{D}_ru|_2^2)(1+|ru_t|_2^2).
\]
Then integrating the above over $(\tau, t)$, one has
\begin{equation}\label{idutt}
\begin{aligned}
&\,    |r u_t(t)|_2^2 - |r u_t(\tau)|_2^2+\alpha\delta\int_{\tau}^t |r \rho^{\frac{\delta-1}{2}} (u_r+\frac{2u}{r})_t|_2^2\text{d}s\\
&\leqslant    C(G,T)\int_0^t\big(1+|ru_t|_2^2+|u|_\infty^4+|\rho^{\frac{\delta-1}{2}}\mathrm{D}_ru|_2^2\big)(1+|ru_t|_2^2)\text{d}s.
\end{aligned}
\end{equation}
According to \eqref{eq:sudu}, \eqref{th78zxq} and the continuity of $ru_t$ in $L^2(I)$, one gets
\begin{align*}
\lim_{\tau\to0}|ru_t(\tau)|_2
&=|ru_t(0)|_2\leqslant C_0\big(|(u_0,\psi_0)|_\infty|r\mathrm D_ru_0|_2
+|r((\phi_0)_r,\Phi_r(0))|_2+|\tilde g_5|_2\big)\leqslant C(G).
\end{align*}
Letting $\tau\to 0$ in \eqref{idutt}, by the Gr\"onwall inequality, Lemmas \ref{dl7}, \ref{dl-9}, and  \ref{dl9}, one has
\begin{equation}\label{eq:u-t}
 |ru_t|_2^2 +\int_0^t |r \rho^{\frac{\delta-1}{2}} (u_r+\frac{2u}{r})_t|_2^2\text{d}s\leqslant C(G,T).
\end{equation}
This, together with the estimate of $|u|_\infty$ in Step \textbf{1}, yields
\begin{equation}\label{eq:infinityu}
|u(t)|_{\infty} \leqslant C(G,T).
\end{equation}
Moreover, applying Lemma \ref{im-2} with $j=1$ and the weight $\rho^{\frac{\delta-1}{2}}$ to $u$, one obtains from \eqref{eq:fqjie}, \eqref{eq:infinityu} and Lemma \ref{dl8} that
\[
\begin{aligned}
\|\rho^{\frac{\delta-1}{2}}\nabla\boldsymbol{U}\|_{L^2}
&\leqslant C_0|r\rho^{\frac{\delta-1}{2}}\mathrm{D}_ru|_2\\
&\leqslant C_0|r\rho^{\frac{\delta-1}{2}}(u_r+\tfrac{2u}{r})|_2
+C(G,T)(1+|u|_\infty)|ru|_2\leqslant C(G,T).
\end{aligned}
\]

Also,  according to \eqref{6.4-d}, \eqref{eq:u-t}, and \eqref{eq:infinityu}, one gets
\begin{equation}\label{eq:weigw}
\begin{aligned}
&|r\rho^{\delta-1}\mathrm{D}_r^2u|_2+|r\mathrm{D}_ru|_\infty\leqslant C(G,T),\\
 %|r\rho^{\delta-1}\mathrm{D}_r^2u|_2&\leqslant C(G,T),\\
 %\big(|r\rho^{\delta-1} (u_r+\frac{2u}{r})_r |_2+(1+|u|_\infty)|r\mathrm{D}_ru|_2\big)\\
&|r^{\frac13}(\phi,u,\mathrm{D}_r u) |_{6}+|\mathrm{D}_ru|_2 \leqslant C_0(\|(\phi,\boldsymbol{U},\nabla \boldsymbol{U})\|_{L^6}+|\chi_1^\flat \mathrm{D}_ru|_2+|\chi_1^\sharp r\mathrm{D}_ru|_2|\chi_1^\sharp r^{-1}|_\infty)\\ & \leqslant C_0(1+\|(\nabla \phi,\nabla \boldsymbol{U},\nabla^2 \boldsymbol{U})\|_{L^{2}}+|\chi_1^\flat r(\mathrm{D}_ru,(\mathrm{D}_ru)_r)|_2 )\\
&\leqslant C(G,T)(1+|r(\phi_r,\mathrm{D}_ru,\mathrm{D}_r^2 u) |_{2})\leqslant C(G,T).
\end{aligned} 
\end{equation}
Finally, applying Lemma \ref{im-2} with the weight $\rho^{\frac{\delta-1}{2}}$ to $u_t$, one obtains from \eqref{eq:u-t} and \eqref{eq:infinityu} that
\[
\int_0^t |r\rho^{\frac{\delta-1}{2}}\mathrm D_ru_t|_2^2\,\mathrm{d}s
\leqslant C(G,T)\int_0^t\big(|r\rho^{\frac{\delta-1}{2}}(u_r+\tfrac{2u}{r})_t|_2^2+|ru_t|_2^2\big)\,\mathrm{d}s\leqslant C(G,T).\qedhere
\]
\end{proof}

Now, we give high-order estimates on $\phi$ and $\psi$.
\begin{lemma}\label{dl13}
There exists a constant $C(G,T)>0$ such that, for all $t\in [0,T]$,
\begin{equation*}
(|\psi|_\infty+|r^{\frac23}(\mathrm{D}_rv, \mathrm{D}_r\psi) |_3+|r(\psi_t, \mathrm{D}_r \phi_{r},\phi_{tr})|_{2})(t)+\int_{0}^{t}  |r(\mathrm{D}_r^3u,\phi_{tt})|_2^2 \mathrm{d}s\leqslant  C(G,T).
\end{equation*}
\end{lemma}
\begin{proof}
We divide the proof into three steps.

\textbf{1. Estimates on $\psi$.}  First, it follows from $\eqref{V-expression}$, \eqref{eq:infinityu}, and Lemma \ref{dl6} that
\begin{equation}\label{eq:newu}
\begin{aligned}
&|\psi(t)|_\infty\leqslant C_0|(v,u)(t)|_\infty\leqslant C(G,T).
\end{aligned}
\end{equation}
Then, multiplying \eqref{eq:sudu} by $r^\frac{1}{2}$ and then taking the $L^4(I)$-norm of the resulting equality, we obtain from  $\eqref{V-expression}$,  Lemmas \ref{important2}, \ref{dl7}, \ref{im-1}, \ref{GN-ineq}, and \ref{lemma-initial} that
\begin{equation*}
\begin{aligned}
&\,\|\nabla^2 \boldsymbol{U}\|_{L^4}\leqslant  C(G,T)\big(1+  |r^\frac{1}{2} (u_r+\frac{2u}{r})_r |_4\big)\leqslant  C(G,T)\big(1+|r^\frac{1}{2}\rho^{\delta-1}(u_r+\frac{2u}{r})_r|_4\big)\\
&\leqslant C(G,T)\big(1+|r^\frac{1}{2} u_t|_4+|r^{\frac12}(\phi_r,\Phi_r)|_4+ |(u,v)|_\infty|r^\frac{1}{2}\mathrm{D}_r u|_4\big)\\
&\leqslant C(G,T)\big(1+\|(\boldsymbol{U}_t,\nabla\boldsymbol{U})\|_{L^4}+|(\phi_r,\Phi_r)|_\infty^{\frac12}|r(\phi_r,\Phi_r)|_2^{\frac12}\big)\\
&\leqslant C(G,T)\big(1+\|\boldsymbol{U}_t\|_{L^2}^\frac{1}{4}\|\nabla\boldsymbol{U}_t\|_{L^2}^{\frac34}+\|\nabla\boldsymbol{U}\|_{L^2}^{\frac47}\|\nabla^2\boldsymbol{U}\|_{L^4}^{\frac37}\big)\\
&\leqslant C(G,T)\big(1+|ru_t|_2^{\frac14}|r\mathrm{D}_r u_t|_2^{\frac34}+|r\mathrm{D}_r u|_2^{\frac47}\|\nabla^2\boldsymbol{U}\|_{L^4}^{\frac37}\big), 
\end{aligned}
\end{equation*}
which, together with the Young inequality, yields 
$$\|\nabla^2 \boldsymbol{U}\|_{L^4}\leqslant C(G,T)\big(1+|r\mathrm{D}_r u_t|_2^\frac{3}{4}\big).$$

Combining the above with Lemmas \ref{dl12}, \ref{GN-ineq}, and \ref{lemma-initial}, one gets
\begin{equation}\label{ur-infty}
\begin{aligned}
&\,\int_0^t |\mathrm{D}_r u|_\infty^2\text{d}s\leqslant C_0\int_0^t\|\nabla \boldsymbol{U}\|_{L^\infty}^2\text{d}s\leqslant C_0\int_0^t \|\nabla \boldsymbol{U}\|_{L^2}^\frac{2}{7}\|\nabla^2\boldsymbol{U}\|_{L^4}^\frac{12}{7}\text{d}s\\
&\leqslant C(G,T)\int_0^t \big(1+|r\mathrm{D}_r u_t|_2^2\big)\text{d}s\leqslant C(G,T).
\end{aligned}   
\end{equation}

Next, in the $3$-D coordinates, it follows from \eqref{dentropy} that  $\boldsymbol{v}=\boldsymbol{U}+\frac{2\alpha\delta}{\delta-1}\nabla\rho^{\delta-1}$  satisfies 
\begin{equation}\label{eqvecv}
\boldsymbol{v}_t+\boldsymbol{U} \cdot\nabla\boldsymbol{v}+\frac{\gamma-1}{2\alpha a\delta}\phi^{1-2e}(\boldsymbol{v}-\boldsymbol{U} )=-\nabla\Phi.
\end{equation}
Applying $\diver$ to \eqref{eqvecv} and using $\eqref{e1.5}_3$ yield, in the sense of distributions,
\begin{equation}\label{nabla-v}
\begin{aligned}
&(\diver\boldsymbol{v})_t+\diver\big(\boldsymbol{U}  (\diver\boldsymbol{v})\big)=(\diver\boldsymbol{U} )(\diver\boldsymbol{v})-\nabla\boldsymbol{U} ^\top:\nabla\boldsymbol{v}-4\pi G\rho \\
&\quad-\frac{\gamma-1}{2\alpha a\delta}\nabla\phi^{1-2e}\cdot(\boldsymbol{v}-\boldsymbol{U} )-\frac{\gamma-1}{2\alpha a\delta}\phi^{1-2e}(\diver\boldsymbol{v}-\diver\boldsymbol{U} ):=\tilde{\mathcal{G}}.
\end{aligned}
\end{equation}
Thus Definition \ref{d1} and Lemma \ref{ale1} imply
\begin{equation}
\diver\boldsymbol{v}\in C([0,T];L^3(\mathbb{R}^3)),\qquad \boldsymbol{U} \in L^1([0,T];W^{1,\infty}(\mathbb{R}^3)),    
\end{equation}
and $\tilde{\mathcal{G}}\in L^1([0,T];L^3(\mathbb{R}^3))$. 
Applying Lemma \ref{lemma-lions} to \eqref{nabla-v} with $g=\diver\boldsymbol v$ and $p=3$, one obtains that $t\mapsto\|\diver\boldsymbol v(t)\|_{L^3}^3$ is absolutely continuous on $[0,T]$, with initial value $\|\diver\boldsymbol v_0\|_{L^3}^3$ by Definition \ref{d1}. Moreover, for {\it a.e.} $t\in(0,T)$,
\begin{align*}
&\frac{\mathrm{d}}{\mathrm{d}t}\|\diver\boldsymbol{v}\|_{L^3}^{3}+\frac{3(\gamma-1)}{2\alpha a\delta} \|\phi^{\frac{1-2e}{3}}\diver\boldsymbol{v}\|_{L^3}^{3}\notag\\
&=\int   (\diver\boldsymbol{U} ) |\diver\boldsymbol{v}|^3\,\mathrm{d}\boldsymbol{x}-3\int  (\nabla\boldsymbol{U} ^\top:\nabla\boldsymbol{v}+4\pi G\rho)(\diver\boldsymbol{v})|\diver\boldsymbol{v}|\,\mathrm{d}\boldsymbol{x} \\
&\quad + \frac{3(\gamma-1)}{2\alpha a\delta}\int  \big(-\nabla\phi^{1-2e}\cdot(\boldsymbol{v}-\boldsymbol{U} )+\phi^{1-2e}(\diver\boldsymbol{U} )\big)(\diver\boldsymbol{v})|\diver\boldsymbol{v}|\,\mathrm{d}\boldsymbol{x},\notag
\end{align*}
which, together with Lemmas \ref{important2}, \ref{dl12}, the H\"older and Young inequalities, yields
\begin{align*}
&\frac{\mathrm d}{\mathrm dt}\|\diver\boldsymbol v\|_{L^3}^3
\leqslant C_0\|\nabla\boldsymbol U\|_{L^\infty}\|\nabla\boldsymbol v\|_{L^3}^3
+C_0\|\diver\boldsymbol v\|_{L^3}^2\big(|G|\|\rho\|_{L^3}\\*
&\quad{}+\|\phi\|_{L^\infty}^{-2e}\|\nabla\phi\|_{L^3}\|\boldsymbol\psi\|_{L^\infty}
+\|\phi\|_{L^\infty}^{1-2e}\|\nabla\boldsymbol U\|_{L^3}\big) \leqslant C(G,T)(1+|\mathrm D_ru|_\infty)(1+\|\diver\boldsymbol v\|_{L^3}^3).
\end{align*}
\medmuskip=3mu\thickmuskip=4mu
Here, we have used $|\phi_r|_\infty\leqslant C_0|\rho|_\infty^{\gamma-\delta}|\psi|_\infty$ and $\|\nabla\boldsymbol v\|_{L^3}\leqslant C_0\|\diver\boldsymbol v\|_{L^3}$. To justify the latter, let $\varphi$ be a smooth radial cut-off function equal to one on $B_R$ and vanishing outside $B_{2R}$, with $|\nabla^j\varphi|\leqslant C_0 R^{-j}$ for $j=1,2$. By Definition \ref{d1} and Lemma \ref{lemma-L6}, $\varphi\boldsymbol v\in W^{1,3}\cap H^2$. Moreover, it follows from Lemma \ref{lemma-initial} and the H\"older inequality that, as $R\to\infty$,
\[
\begin{aligned}
\||\nabla\varphi||\boldsymbol v|\|_{L^3}^3
&\leqslant C_0\int_R^{2R}r^{-1}|v|^3\,\mathrm dr\to0,\\
\||\nabla\varphi||\nabla\boldsymbol v|\|_{L^2}
+\||\nabla^2\varphi||\boldsymbol v|\|_{L^2}
&\leqslant C_0R^{-\frac12}\big(\|\nabla\boldsymbol v\|_{L^3}+\|\boldsymbol v\|_{L^\infty}\big)\to0,
\end{aligned}
\]
since $r^{\frac23}\mathrm D_r v\in L^3(I)$. Thus, applying Lemma \ref{im-1} to $\varphi\boldsymbol v$ with $(j,p)=(1,3)$ and $(2,2)$, respectively, and letting $R\to\infty$, one obtains
\[
\|\nabla\boldsymbol v\|_{L^3}\leqslant C_0\|\diver\boldsymbol v\|_{L^3},\qquad
\|\nabla^2\boldsymbol v\|_{L^2}\leqslant C_0\|\nabla\diver\boldsymbol v\|_{L^2}.
\]
Combining the above with \eqref{ur-infty} and applying the Gr\"onwall inequality, we have
\begin{equation}\label{v_r}
    |r^{\frac23} \mathrm{D}_r v (t)|_{3} \leqslant C(G,T) (1+|r^{\frac23}( \mathrm{D}_r u_0, \mathrm{D}_r (\rho_0^{\delta-1})_{r} )|_{3})\leqslant C(G,T).
\end{equation}
Thus,  \eqref{V-expression}, \eqref{v_r}, and Lemma \ref{dl12} yield that, for all $t\in [0,T]$,
\begin{equation}\label{psi_r}
|r^{\frac23}\mathrm{D}_r\psi(t)|_{3}\leqslant C_0|r^{\frac23}(\mathrm{D}_r v, \mathrm{D}_r u)(t)|_{3}\leqslant C(G,T).
\end{equation}

Finally, it follows from $\eqref{e2.2}_2$, \eqref{psi_r}, \eqref{eq:newu}, and Lemma \ref{dl12} that
\begin{equation}\label{psi_t}
\begin{split}
&\,|r\psi_t|_2\leqslant C_0\big(|r\psi(u_r+\frac{2u}{r})|_2+ |r(\psi u)_r|_2+|r\rho^{\delta-1} (u_{r}+\frac{2u}{r})_r|_2\big) \\
&\leqslant C(G,T) \big(1+|ru_r|_2|\psi|_\infty+|r^{\frac23}\psi_r|_3|r^{\frac13}u|_6\big) \leqslant C(G,T).
\end{split}
\end{equation}

\textbf{2. Estimates on $\phi$.} 
For the $L^2(I)$-estimates of $r\mathrm{D}_r\phi_{r}$ and $r\phi_{tr}$, it follows from \eqref{6.6-1},  \eqref{psi_r}{\rm{--}}\eqref{psi_t},  and Lemma \ref{important2} that
\begin{equation}\label{phixxl1}
\begin{aligned}
&\,|r\mathrm{D}_r\phi_{r}|_2\leqslant C_0|r\big((\phi^{1-2e}\psi)_r,\frac{\phi^{1-2e}\psi}{r} \big)|_2\\
&\leqslant C_0\big(|\phi^{-2e}\psi|_\infty|r\phi_r|_2+|\phi|_\infty^{-2e}|r^{\frac13}\phi|_6|r^{\frac23}\mathrm{D}_r\psi|_3+|\phi_r|_2\big)\leqslant C(G,T),\\
&\,|r\phi_{tr}|_2\leqslant C_0|r(\phi^{1-2e}\psi)_t|_2 
\leqslant C_0(|\phi^{-2e}\psi|_\infty |r\phi_t|_2+|\phi|_\infty^{1-2e} |r\psi_t|_2 )\leqslant C(G,T).
\end{aligned}
\end{equation}

\textbf{3. Estimates on $u$.} First, it follows from  Lemma \ref{dl12} that
\begin{equation}\label{6028}
|r (u_r+\frac{2u}{r} )_r|_2 \leqslant C_0|\rho|_\infty^{1-\delta} |r \rho^{\delta-1}(u_r+\frac{2u}{r} )_r|_2 \leqslant C(G,T).
\end{equation}

According to \eqref{eq:sudu}, \eqref{eq:hallo}, \eqref{psi_r}, \eqref{phixxl1} and Lemma \ref{dl12}, one has
\begin{equation}\label{eq:phsi}
\medmuskip=3mu\thickmuskip=4mu
\begin{aligned}
 &\, |r(u_r+\frac{2u}{r})_{rr}|_2\leqslant C_0|r\rho^{\delta-1} (u_r+\frac{2u}{r})_{rr}|_2|\rho|_\infty^{1-\delta}\\
&\leqslant C(G,T)\big(1+|ru_{tr}|_2+|r^{\frac23}\mathrm D_r\psi|_3|r^{\frac13}\mathrm D_ru|_6+|r^{\frac12}\mathrm D_ru|_4^2\big)
\leqslant C(G,T)(1+|r\mathrm D_ru_t|_2),
\end{aligned}
\end{equation}
and
\begin{equation*} 
\begin{aligned}
&\, |r\mathrm{D}_r(\rho^{\delta-1}(u_r+ \frac{2u}{r})_{r})|_2 \leqslant C_0  |r (\mathrm{D}_ru_{t},|\mathrm{D}_ru|^2,u\mathrm{D}_r^2u, \mathrm{D}_r\phi_r, \mathrm{D}_r\Phi_r,|\mathrm{D}_r\psi||\mathrm{D}_ru|,\psi \mathrm{D}_r^2u ) |_2\\
&\leqslant C(G,T)\big(1+|r\mathrm{D}_r u_t|_{2}+|\mathrm{D}_r u|_\infty|r\mathrm{D}_ru|_2+ |(u,\psi)|_\infty|r\mathrm{D}_r^2 u|_2+|r^{\frac23}\mathrm{D}_r \psi|_3|r^{\frac13}\mathrm{D}_r u|_6\big)\\
& \leqslant C(G,T)(1+|r \mathrm{D}_ru_t|_{2}+|\mathrm{D}_r u|_\infty ),
\end{aligned}
\end{equation*}
which  implies
\begin{equation}\label{uxxxl1}
\begin{aligned}
&\,|r\rho^{\delta-1}\mathrm{D}_r(u_r+ \frac{2u}{r})_{r}|_2\leqslant C_0 \big(|r\mathrm{D}_r\big(\rho^{\delta-1}(u_r+ \frac{2u}{r})_{r}\big)|_2+|\psi|_\infty |r\mathrm{D}_r^2 u|_2\big)\\
&\leqslant C(G,T)(1+|r\mathrm{D}_r u_t|_{2}+|\mathrm{D}_r u|_\infty).
\end{aligned}
\end{equation}

Hence, from \eqref{ur-infty},  \eqref{6028}--\eqref{uxxxl1}, and  Lemmas \ref{im-2}, \ref{dl-9}, \ref{dl12}, one obtains
\begin{align*}
\int_0^t|r\rho^{\delta-1}\mathrm{D}_r^3 u|_2^2\,\mathrm{d}s \leqslant C(G,T)\int_0^t(1+|r\mathrm{D}_r u_t|_{2}^2+|\mathrm{D}_r u|_\infty^2)\,\mathrm{d}s \leqslant C(G,T).
\end{align*}

Finally,   \eqref{e2.2}, \eqref{ur-infty},  and Lemma \ref{dl12} yield
\begin{align*}
&\,  |r \phi_{tt}|_2\leqslant  C_0 \big( |r(u\phi_r)_t|_2+|r(\phi (u_r+\frac{2u}{r}) )_t|_2\big)\\*
 &\leqslant  C_0\big(|u|_\infty |r \phi_{tr}|_2 +|ru_t|_2| \phi_r|_\infty +|\phi|_\infty |r\mathrm{D}_r u_t |_2+|r\phi_t|_2|\mathrm{D}_r u|_\infty \big),\\*
&\int_0^t   |r \phi_{tt}|_2^2\text{d}s\leqslant C(G,T)\int_0^t   (1+ |r\mathrm{D}_r u_{t} |_2^2 +|\mathrm{D}_r u|_\infty^2)\text{d}s \leqslant C(G,T).\qedhere
 \end{align*}
\end{proof}

Now, we give the higher-order estimates of $u$ and $u_t$.

\begin{lemma}\label{dl15}
There exists a constant $C(G,T)>0$ such that, for all $t\in[0,T]$, 
\[
(|r(\rho^{\frac{\delta-1}{2}} \mathrm{D}_r u_t,\rho^{\delta-1}\mathrm{D}_r^3 u)|_2^2+|\mathrm{D}_r u|_\infty+|r^{\frac13}\mathrm{D}_r^2 u|_6)(t)+\int_0^t  |r(u_{tt},\rho^{\delta-1}\mathrm{D}_r^2 u_t)|_2^2{\rm{d}}s\leqslant C(G,T).
%\quad \text{for\,all\,}\, t\in[0,T].
\]
\end{lemma}
\begin{proof}
First, applying $\partial_t$ to \eqref{eq:sudu} and multiplying the resulting equation by $r^2u_{tt}$, one obtains
\begin{equation}\label{eq:weutr}
\begin{aligned}
&\, \alpha\delta\big(r^2\rho^{\delta-1} (u_r+\frac{2u}{r} )_t^2\big)_t+r^2u_{tt}^2-2\alpha\delta\Big(r^2\underline{\rho^{\delta-1}u_{tt} (u_r+\frac{2u}{r} )_t}_{=:\mathcal{B}_{12}}\Big)_r\\
&=\alpha\delta r^2(\rho^{\delta-1})_t (u_r+\frac{2u}{r} )_t^2  +2\alpha\delta r^2\big((\rho^{\delta-1})_t (u_r+\frac{2u}{r} )\big)_r u_{tt}+r^2{\mathsf{F}}_tu_{tt}.
\end{aligned}
\end{equation}
Here \eqref{eq:weutr} is understood in the sense of distributions. To justify the integration by parts in $\nabla(\rho^{\delta-1}\diver\boldsymbol U_t)\cdot\boldsymbol U_{tt}$, we first mollify $\boldsymbol U_t$ in time. On compact subintervals of $(0,T)$, the mollifications converge in $L^2$ in time with values in $H^2$, and their time derivatives converge in $L^2$ in space and time by Definition \ref{d1}. Thus we can pass to the limit on each ball since $\rho^{\delta-1}$, $\nabla\rho^{\delta-1}$ and $(\rho^{\delta-1})_t$ are locally bounded.
In order to justify the integration of \eqref{eq:weutr} up to $t=0$, we first estimate the initial value. By Lemma \ref{im-2}, \eqref{th78zx} and the Sobolev inequality, one has
\begin{align*}
&\|\rho_0^{\delta-1}\nabla^2\boldsymbol U_0\|_{L^2}
\leqslant C_0(\|g_2\|_{L^2}+\|\nabla\boldsymbol U_0\|_{L^2}),\\
&\|\rho_0^{\frac{\delta-1}{2}}\nabla\boldsymbol U_0\|_{L^6}
\leqslant C_0\big(\|\rho_0^{\frac{\delta-1}{2}}\nabla^2\boldsymbol U_0\|_{L^2}
+\|\nabla\rho_0^{\frac{\delta-1}{2}}\|_{L^6}\|\nabla\boldsymbol U_0\|_{L^3}\big)\leqslant C_0,\\
&\|\rho_0^{\frac{\delta-1}{2}}\nabla^2\phi_0\|_{L^2}
\leqslant C_0\big(\|\phi_0^{-e}\boldsymbol\psi_0\|_{L^\infty}\|\nabla\phi_0\|_{L^2}
+\|\phi_0^{1-e}\|_{L^6}\|\nabla\boldsymbol\psi_0\|_{L^3}\big)\leqslant C_0.
\end{align*}
Here, we have used $\nabla\phi=\frac{\gamma-1}{2\alpha a\delta}\phi^{1-2e}\boldsymbol\psi$.
Moreover, by \eqref{th78}, the Sobolev inequality and Lemma \ref{lemma-L6}, one has
\[
\|\nabla\rho_0^{\delta-1}\|_{L^\infty}\leqslant C_0,\qquad
\|\rho_0^{\frac{\delta-1}{2}}\rho_0\|_{L^2}^2
\leqslant \|\rho_0\|_{L^\infty}^{\delta}\|\rho_0\|_{L^1}\leqslant C_0.
\]
Thus, applying $\nabla$ to $\eqref{eq:cccq}_2$ at $t=0$ in the sense of distributions and multiplying by $\rho_0^{\frac{\delta-1}{2}}$ on $B_R$, we obtain from \eqref{th78zx} and \eqref{weighted-Poisson} with weight $\rho_0^{\delta-1}$, upon letting $R\to\infty$,
\begin{align*}
&\|\rho_0^{\frac{\delta-1}{2}}\nabla\boldsymbol U_t(0)\|_{L^2}\\
&\leqslant C_0\big(1+\|(g_1,g_3)\|_{L^2}
+\|\nabla\boldsymbol\psi_0\|_{L^3}\|\rho_0^{\frac{\delta-1}{2}}\nabla\boldsymbol U_0\|_{L^6}
+\|\rho_0^{\frac{\delta-1}{2}}\nabla^2\Phi(0)\|_{L^2}\big)\leqslant C(G).
\end{align*}
Next, we integrate by parts as above over $[\tau,t]\times\mathbb R^3$ with a smooth radial cut-off function equal to one on $B_R$ and vanishing outside $B_{2R}$, with gradient bounded by $C_0/R$. By spherical symmetry, this gives the integral form of \eqref{eq:weutr} with the same cut-off function. For fixed $R$, letting $\tau\to0$ is justified by $\boldsymbol U_t\in C([0,T];H^1)$ and the local continuity of $\rho^{\delta-1}$. Moreover, from Definition \ref{d1}, $\rho^{\delta-1}\leqslant C(1+r)$, and
\[
\frac1R\int_0^t\!\int_R^{2R}r^2|\mathcal B_{12}|\,\mathrm{d}r\mathrm{d}s
\leqslant \frac{C}{\sqrt R}\int_0^t|ru_{tt}|_2|r\rho^{\frac{\delta-1}{2}}\mathrm D_ru_t|_2\,\mathrm{d}s\to0,
\]
where $C$ may depend on the regular solution. Hence, letting $R\to\infty$, one obtains the following equality in the integral sense, with the initial value estimated above.
\begin{align*}
&\, \alpha\delta  \frac{\text{d}}{\text{d}t}|  r \rho^{\frac{\delta-1}{2}}  (u_r+\frac{2u}{r})_t|^2_2+|ru_{tt}|_2^2\\
&= \alpha \delta  \int r^2 (\rho^{\delta-1})_t  \big( (u_r+\frac{2u}{r})_t\big)^2 \text{d}r+\int r^2u_{tt}\Big({\mathsf{F}}_t+(\delta-1)\psi_t(u_r+\frac{2u}{r}) \\
&\quad+\big((1-\delta)\psi u+2\alpha\delta(1-\delta)\rho^{\delta-1}(u_r+\frac{2u}{r})\big)\big(u_r+\frac{2u}{r}\big)_r\Big)\text{d}r\\
&\leqslant C(G,T)(1+|\mathrm D_ru|_\infty)|r\rho^{\frac{\delta-1}{2}}(u_r+\tfrac{2u}{r})_t|_2^2
+C(G,T)|ru_{tt}|_2\big(|ru_{tr}|_2+|r(\Phi_{tr},\phi_{tr})|_2\\
&\quad+|\mathrm D_ru|_\infty|r(u_t,\psi_t)|_2
+(1+|\mathrm D_ru|_\infty)|r\rho^{\delta-1}(u_r+\tfrac{2u}{r})_r|_2\big)\\
&\leqslant \tfrac12|ru_{tt}|_2^2+C(G,T)(1+|\mathrm D_ru|_\infty^2)
\big(1+|r\rho^{\frac{\delta-1}{2}}(u_r+\tfrac{2u}{r})_t|_2^2\big),
    \end{align*}
where we have used Lemmas \ref{im-1}, \ref{dl-9}--\ref{dl13} and the H\"older and Young inequalities. Thus
\begin{equation}\label{utt2}
\medmuskip=3mu\thickmuskip=4mu
\alpha\delta\frac{\mathrm d}{\mathrm dt}|r\rho^{\frac{\delta-1}{2}}(u_r+\tfrac{2u}{r})_t|_2^2+\tfrac12|ru_{tt}|_2^2\leqslant C(G,T)(1+|\mathrm D_ru|_\infty^2)
\big(1+|r\rho^{\frac{\delta-1}{2}}(u_r+\tfrac{2u}{r})_t|_2^2\big).
\end{equation}
Consequently, applying the Gr\"onwall inequality to \eqref{utt2}, we obtain from \eqref{ur-infty} and Lemma \ref{im-2} that, for all $t\in[0,T]$,
\begin{equation}\label{twes}
|r\rho^{\frac{\delta-1}{2}} \mathrm{D}_r u_t(t)|_2^2+\int_0^t |ru_{tt}|_2^2 \, \mathrm{d}s \leqslant C(G,T).
\end{equation}
Indeed, to obtain \eqref{twes} at every time, one can first restrict the weighted norm of $\nabla\boldsymbol U_t$ to $B_R$ and use the continuity of $\boldsymbol U_t$ in $H^1$ and the local continuity of $\rho^{\frac{\delta-1}{2}}$, and then let $R\to\infty$.

According to the interpolation inequalities used in the proof of \eqref{ur-infty}, \eqref{uxxxl1}, \eqref{twes} and Lemma \ref{im-2}, one has
\begin{align*}
|\mathrm{D}_ru|_\infty&\leqslant C(G,T)\big(1+|r\mathrm{D}_r u_t|_2^2\big)\leqslant C(G,T),\\
|r\rho^{\delta-1}\mathrm{D}_r^3 u|_2&\leqslant C(G,T)(1+|r\mathrm{D}_r u_t|_{2}+|\mathrm{D}_r u|_\infty)\leqslant C(G,T),\\
|r^{\frac13}\mathrm{D}_r^2 u|_6&\leqslant C_0\|\nabla^2 \boldsymbol{U}\|_{L^6}\leqslant  C_0\|\nabla^3 \boldsymbol{U}\|_{L^2}\leqslant  C_0|r\mathrm{D}_r^3 u|_2\leqslant C(G,T).
\end{align*}

Moreover, it follows from \eqref{eq:sudu} and Lemma \ref{im-2} that, for {\it a.e.} $t\in(0,T)$,
\begin{equation}\label{eq:option}
\begin{aligned}
&\,|r\rho^{\delta-1} (u_r+\frac{2u}{r})_{tr}|_2\leqslant  C_0 |r\big( u_{tt},\mathsf{F}_t, \big(\psi (u_r+\frac{2u}{r}) \big)_t,(\rho^{\delta-1})_t  (u_r+\frac{2u}{r})_r\big)|_2 \\
&\leqslant C_0\big(|ru_{tt}|_2+|r(u_t,\psi_t)|_2|\mathrm{D}_ru|_\infty+|ru_{tr}|_2|(u,\psi)|_\infty+|r(\phi_{tr},\Phi_{tr})|_2 \\
&\quad +(|r(u_r+\frac{2u}{r})_t|_2 +|r(u_r+\frac{2u}{r})_r|_2| u|_\infty)|\psi|_\infty+|r\rho^{\delta-1}(u_r+\frac{2u}{r})_r|_2|\mathrm{D}_ru|_\infty\big)\\
& \leqslant C(G,T) (1+|r u_{tt}|_2),\\
&\,|r\rho^{\delta-1}\mathrm{D}_r^2 u_t|_2\leqslant C(G,T)\big(|r\rho^{\delta-1} (u_r+\frac{2u}{r})_{tr}|_2+(1+|u|_\infty)|r\mathrm{D}_r u_t|_2\big)\\
&\leqslant C(G,T) (1+|r u_{tt}|_2),
 \end{aligned}
 \end{equation}
which, along with \eqref{twes}, \eqref{eq:phsi}, and Lemma \ref{im-2}, yields 
\[
\int_0^t |r\rho^{\delta-1}\mathrm{D}_r^2 u_t|_2^2 \text{d}s\leqslant C(G,T).\qedhere
\]
\end{proof}

The following two lemmas show the higher-order estimates for $(\psi,\phi)$.

\begin{lemma}\label{dl16-0}
There exists a constant $C(G,T)>0$ such that
\begin{equation*}
|r ( \mathrm{D}_r^2 \psi, \mathrm{D}_r\psi_{t})(t)|_2\leqslant C(G,T)\quad \text{for\,all\,}\, t\in[0,T].
\end{equation*}
\end{lemma}

\begin{proof} We divide the proof into two steps.

\smallskip
\textbf{1.}
Applying $\partial_l$ ($l=1,2,3)$ to both sides of \eqref{nabla-v} leads to the following equation in the sense of distributions:
\begin{equation}\label{partdivev}
(\partial_l\diver\boldsymbol{v})_t+\diver\big(\boldsymbol{U}  (\partial_l\diver\boldsymbol{v})\big)=\tilde{\mathcal{G}}',    
\end{equation}
where
\begin{align*}
\tilde{\mathcal{G}}'&:=(\diver\boldsymbol{U} )(\partial_l\diver\boldsymbol{v})-\partial_l\boldsymbol{U} \cdot \nabla(\diver\boldsymbol{v})-\partial_l(\nabla\boldsymbol{U} ^\top:\nabla\boldsymbol{v})-4\pi G\partial_l\rho\\
&\quad -\frac{\gamma-1}{2\alpha a\delta}\nabla(\partial_l\phi^{1-2e})\cdot(\boldsymbol{v}-\boldsymbol{U} )-\frac{\gamma-1}{2\alpha a\delta}\nabla\phi^{1-2e}\cdot(\partial_l\boldsymbol{v}-\partial_l\boldsymbol{U} )\\
&\quad  -\frac{\gamma-1}{2\alpha a\delta}\partial_l(\phi^{1-2e})(\diver\boldsymbol{v}-\diver\boldsymbol{U} )-\frac{\gamma-1}{2\alpha a\delta}\phi^{1-2e}(\partial_l\diver\boldsymbol{v}-\partial_l\diver\boldsymbol{U} ).
\end{align*}
It can be checked due to $\boldsymbol{v}=\boldsymbol{U} +\frac{2\alpha\delta}{\delta-1}\nabla\rho^{\delta-1}$,  Definition \ref{d1}, and Lemma \ref{ale1} that 
\begin{equation}
\nabla\diver\boldsymbol{v}\in C([0,T];L^2(\mathbb{R}^3)),\quad \boldsymbol{U} \in L^1([0,T];W^{1,\infty}(\mathbb{R}^3)),
\end{equation}
and $\tilde{\mathcal{G}}'\in L^1([0,T];L^2(\mathbb{R}^3))$. Indeed, it follows from \eqref{eq:sunday}, \eqref{phixxl1} and Lemmas \ref{dl13}--\ref{dl15} that
\begin{align*}
\|\nabla\rho\|_{L^2}
&\leqslant C_0\|\rho^{\frac32-\delta}\boldsymbol\psi\|_{L^\infty}\|\rho^{\frac12}\|_{L^2}\leqslant C(G,T),\\
\|\nabla^2\phi^{1-2e}\|_{L^2}
&\leqslant C_0\big(\|\phi\|_{L^\infty}^{-2e}\|\nabla^2\phi\|_{L^2}
+\|\phi^{-4e}\boldsymbol\psi\|_{L^\infty}\|\nabla\phi\|_{L^2}\big)\leqslant C(G,T).
\end{align*}
Thus, the H\"older inequality yields
\begin{align*}
\|\tilde{\mathcal G}'\|_{L^2}
&\leqslant C(G,T)\big(1+\|\nabla^2\boldsymbol v\|_{L^2}
+\|\nabla^2\boldsymbol U\|_{L^6}\|\nabla\boldsymbol v\|_{L^3}
+\|\nabla\phi^{1-2e}\|_{L^6}\|\nabla(\boldsymbol v,\boldsymbol U)\|_{L^3}\big)\\
&\leqslant C(G,T)(1+\|\nabla^2\boldsymbol v\|_{L^2}).
\end{align*}
Applying Lemma \ref{lemma-lions} to \eqref{partdivev} with $g=\partial_l\diver\boldsymbol v$ and $p=2$, one obtains that $t\mapsto\|\partial_l\diver\boldsymbol v(t)\|_{L^2}^2$ is absolutely continuous on $[0,T]$, with initial value $\|\partial_l\diver\boldsymbol v_0\|_{L^2}^2$ by Definition \ref{d1}. Moreover, for {\it a.e.} $t\in(0,T)$,
\begin{align*}
&\, \frac{\mathrm{d}}{\mathrm{d}t}\|\partial_l\diver\boldsymbol{v}\|_{L^2}^{2}+\frac{2(\gamma-1)}{2\alpha a\delta}\big\|\phi^{\frac{1}{2}-e}\partial_l\diver\boldsymbol{v}\big\|_{L^2}^{2}\\
&=\int  \Big( \diver\boldsymbol{U} (\partial_l\diver\boldsymbol{v})^2 - 2\big(\partial_l\boldsymbol{U} \cdot\nabla\diver\boldsymbol{v}\big)\partial_l\diver\boldsymbol{v}\Big) \,\mathrm{d}\boldsymbol{x}\\
&\quad-2\int  \partial_l(\nabla\boldsymbol{U} ^\top:\nabla\boldsymbol{v}+4\pi G\rho)\partial_l\diver\boldsymbol{v}\,\mathrm{d}\boldsymbol{x}\\
&\quad- \frac{2(\gamma-1)}{2\alpha a\delta}\int  \big(\nabla(\partial_l\phi^{1-2e})\cdot(\boldsymbol{v}-\boldsymbol{U} )- \phi^{1-2e}(\partial_l\diver\boldsymbol{U} ) \big)\partial_l\diver\boldsymbol{v}\,\mathrm{d}\boldsymbol{x}\\
&\quad - \frac{2(\gamma-1)}{2\alpha a\delta}\int  \Big(\nabla\phi^{1-2e}\cdot(\partial_l\boldsymbol{v}-\partial_l\boldsymbol{U} )+\partial_l(\phi^{1-2e})(\diver\boldsymbol{v}-\diver\boldsymbol{U} )\Big)\partial_l\diver\boldsymbol{v}\,\mathrm{d}\boldsymbol{x}.
\end{align*}
Summing the above over $l=1,2,3$ and using the preceding estimates, one has
\[
\frac{\mathrm d}{\mathrm dt}\|\nabla\diver\boldsymbol v\|_{L^2}^2
\leqslant C(G,T)(1+\|\nabla^2\boldsymbol v\|_{L^2}^2)
\leqslant C(G,T)(1+\|\nabla\diver\boldsymbol v\|_{L^2}^2),
\]
where the last inequality follows from the cut-off argument in the proof of Lemma \ref{dl13}.
Then applying the Gr\"onwall inequality to the above, one obtains
\begin{align*}
|r \mathrm{D}_r^2 v (t)|_2^2&\leqslant C(G,T) (1+\|\nabla^2\boldsymbol{v}_0\|_{L^2}^2)\leqslant C(G,T) (1+\|(\nabla^2\boldsymbol{U} _0,\nabla^2\boldsymbol{\psi}_0)\|_{L^2}^2)\leqslant C(G,T).
\end{align*}
 Consequently, it follows from the above estimate, \eqref{V-expression}, and Lemma \ref{dl12} that
\begin{equation}\label{high-psi}
|r \mathrm{D}_r^2\psi (t)|_2\leqslant C_0|r \mathrm{D}_r^2 (v, u )(t)|_2\leqslant C(G,T).
\end{equation}

\textbf{2.} Finally,  applying $r\partial_r$ to $\eqref{e2.2}_2$ and taking the $L^2(I)$-norm of  the resulting equality, we obtain from $\eqref{eq:weigw}_2$, \eqref{eq:phsi}, \eqref{high-psi},  Lemmas \ref{dl12}--\ref{dl15}, and \ref{hardy}   that
\begin{align*}
&\,|r\psi_{tr}|_2\leqslant C_0\big(|r^{\frac23}\mathrm D_r\psi|_3|r^{\frac13}\mathrm D_ru|_6
+|\psi|_\infty|r\mathrm D_r^2u|_2+|u|_\infty|r\mathrm D_r^2\psi|_2
+|r\rho^{\delta-1}\mathrm D_r^3u|_2\big)\leqslant C(G,T),\\
&\,|\psi_t|_2\leqslant |\chi_1^\flat\psi_t|_2+|\chi_1^\sharp\psi_t|_2\leqslant C_0\big(|\chi_1^\flat r(\psi_t,\psi_{tr})|_2+|\chi_1^\sharp r\psi_t|_2|\chi_1^\sharp r^{-1}|_\infty\big)\leqslant C(G,T).
\end{align*}    
\end{proof}

\begin{lemma}\label{dl16-00}
There exists a constant $C(G,T)>0$ such that 
\begin{align*}
&|r (\mathrm{D}_r^2 \phi_{r}, \mathrm{D}_r \phi_{tr} )(t)|_2+\int_0^t\big(|r\rho^{\delta-1}\mathrm{D}_r^4 u|_{2}^2+|\mathrm{D}_r^2u|_\infty^2\big) \mathrm{d}s\leqslant C(G,T)\quad \text{for\,all\,}\, t\in[0,T].
\end{align*}
\end{lemma}
\begin{proof}
First, it follows from $\eqref{e2.2}_1$, Lemmas \ref{important2} and \ref{dl15}{\rm{--}}\ref{dl16-0} that
\begin{equation}\label{eq:biter1}
\begin{aligned}
&\,|\phi_t|_2\leqslant C_0\big(|u|_\infty|\phi_r|_2+|\phi|_\infty|\mathrm{D}
_ru|_2\big)\leqslant C(G,T),\\
&\,|(\log\phi)_t|_\infty\leqslant C_0\big(|u|_\infty|\psi|_\infty|\phi|_\infty^{-2e}+|\mathrm{D}_ru|_\infty\big)\leqslant C(G,T),\\
&\,|r (\frac{\phi_{r}}{r} )_{r}|_2\leqslant C_0|r(\phi^{1-2e}\frac{\psi}{r})_{r}|_2\leqslant  C_0 (|\phi|_\infty^{1-2e}|r (\frac{\psi}{r})_{r}|_2+|\phi^{-2e}\psi|_\infty|\phi_r|_2)\leqslant  C(G,T),\\
 &\,|r\phi_{rrr}|_2\leqslant C_0\big(|r\phi^{-4e}\psi^2\phi_r|_2 +|r\phi^{1-4e}\psi\psi_r|_2+|r\phi^{1-2e}\psi_{rr}|_2\big)\\
&\leqslant C_0 \big((|r\phi_r|_2|\psi|_\infty +|r^{\frac23}\psi_r|_3|r^{\frac13}\phi|_6 )|\psi\phi^{-4e}|_\infty+|r\psi_{rr}|_2|\phi|_\infty^{1-2e} \big)\leqslant C(G,T).
\end{aligned}
\end{equation}
Notice that, from \eqref{eq:biter1}, Lemmas \ref{important2}, \ref{dl16-0}, \ref{GN-ineq}, and \ref{hardy}, one obtains
\begin{equation}\label{eq:biter2}
\begin{aligned}
&\,|r\mathrm{D}_r\phi_{tr}|_2\leqslant C_0|\phi^{-2e} \big( r(\phi^{-2e}\phi_t\psi^2,\phi^{1-2e}\psi\psi_t,\phi_t\psi_r,\phi\psi_{tr}), \phi_t\psi,\phi\psi_t\big)|_2\\
&\leqslant C_0\big(|(\phi^{-4e}\psi^2,\phi^{1-4e}\psi)|_\infty|r(\phi_t,\psi_t)|_2 +|\phi|_\infty^{-2e}|r^{\frac23}\psi_r|_3|r^{\frac13}\phi|_6|(\log\phi)_t|_\infty\\
&\quad+|\phi|_\infty^{1-2e}|r\psi_{tr}|_2+|\phi^{-2e}\psi|_\infty|\phi_t|_2+|\phi|_\infty^{1-2e}|\psi_t|_2\big)\leqslant C(G,T).
%&\leqslant C(G,T)\big(1+|\chi_1^\flat r(\phi_t,\phi_{tr})|_2+|\chi_1^\sharp r(\phi_t,\phi_{tr})|_2|\chi^\sharp r^{-1}|_\infty\\
%&\quad+\chi_1^\flat r(\psi_t,\psi_{tr})|_2+|\chi_1^\sharp r\psi_t|_2|\chi^\sharp r^{-1}|_\infty\big)\leqslant C(G,T).
\end{aligned}
\end{equation}

  %%Second, multiplying \eqref{eq:sudu} by $\frac{1}{r}$, applying $r\partial_r$, and taking the $L^2(I)$-norm of both sides of the resulting equality, we obtain  from \eqref{dl16-0}, \eqref{eq:biter1}{\rm{--}}\eqref{eq:biter2}, and \ref{hardy} that 
%\begin{equation}\label{eq:biter3}
%\begin{aligned}
%&\, |r\big(\frac{1}{r}(\rho^{\delta-1}(u_r+\frac{2u}{r}))_{r}\big)_r|_2\leqslant C_0  |r\big((\frac{u_{t}}{r})_r,(\frac{u}{r}u_r)_{r},(\frac{\phi_{r}}{r})_{r},(\frac{\Phi_r}{r} )_r,(\frac{\psi}{r} u_r)_{r}\big)|_2\\
%&\leqslant C_0\big( |r(\frac{u_{t}}{r}, \frac{\phi_r}{r})_r|_2+|(u,\psi)|_\infty|ru_{rr}|_2+|r(\frac{u}{r}, \frac{\psi}{r})_r|_2|u_r|_\infty+|r(\frac{\Phi_r}{r})_r|_2\big)\\
%&\leqslant C_0|r(\frac{u_{t}}{r})_r|_2 +C(G,T).
%\end{aligned}
%\end{equation}
%Integrating \eqref{eq:biter3} over $[0,t]$ and using Lemma \ref{dl15}, one gets, for all $t\in [0,T]$,
%\begin{equation*}\label{eq:biter3-3}
%\int_0^t|r\big(\frac{1}{r}(\rho^{\delta-1}(u_r+\frac{2u}{r}))_{r}\big)_r|_2^2\,\mathrm{d}s\leqslant C(G,T).
%\end{equation*}

Second, applying $r\mathrm D_r^2$ to \eqref{eq:sudu} and taking the $L^2(I)$-norm, we obtain from \eqref{psi_r}, \eqref{eq:biter1} and Lemmas \ref{important2}, \ref{dl12} and \ref{dl15}--\ref{dl16-0} that, for {\it a.e.} $t\in(0,T)$,
\begin{align*}
&\,|r\mathrm{D}_r^2\big(\rho^{\delta-1}(u_r+\frac{2u}{r})_{r}\big)|_2\\
&\leqslant C_0\big|r\big(\mathrm{D}_r^2u_{t},|\mathrm{D}_r u|| \mathrm{D}_r^2u|,u\mathrm{D}_r^3u,\mathrm{D}_r^2(\phi_{r},\Phi_r),|\mathrm{D}_r^2\psi||\mathrm{D}_r u|,|\mathrm{D}_r\psi||\mathrm{D}_r^2 u|, \psi \mathrm{D}_r^3 u\big)|_2\\
&\leqslant C_0\big(|r(\mathrm{D}_r^2u_{t},\mathrm{D}_r^2\phi_r,\mathrm{D}_r^2\Phi_r)|_2+|(u,\psi)|_\infty |r\mathrm{D}_r^3u|_2 +|r^\frac{2}{3} \mathrm{D}_r\psi|_3|r^\frac{1}{3}\mathrm{D}_r^2 u|_{6} \\
&\quad +|r(\mathrm{D}_r^2 u,\mathrm{D}_r^2\psi)|_2|\mathrm{D}_r u|_\infty\big) \leqslant C(G,T)(1+|r\mathrm{D}_r^2 u_t|_2),
\end{align*}
which implies
\begin{equation}\label{eq:biter4}
\begin{aligned}
&\,|r\rho^{\delta-1}\mathrm{D}_r^2(u_r+\frac{2u}{r})_{r} |_2\\
&\leqslant C_0\big(|r\mathrm{D}_r^2\big(\rho^{\delta-1}(u_r+\frac{2u}{r})_{r}\big)|_2
+|\psi|_\infty|r\mathrm{D}_r^3 u|_2+|r^\frac{2}{3}\mathrm{D}_r\psi|_3|r^\frac{1}{3}\mathrm{D}_r^2 u|_{6}\big)\\
&\leqslant C(G,T) (1+|r\mathrm{D}_r^2 u_t|_2 ).
\end{aligned}
\end{equation}
%\begin{equation}\label{eq:biter4}
%\begin{aligned}
%&\, |r\big(\rho^{\delta-1}(u_r+\frac{2u}{r})\big)_{rrr}|_2\leqslant C_0|r(u_{t},u u_r,\phi_{r},\Phi_{r},\psi u_r )_{rr}|_2\\
%&\leqslant C_0\big(|r(u_{trr},\phi_{rrr},\Phi_{rrr})|_2+|(u,\mathrm{D}_ru,\psi)|_\infty |r(\mathrm{D}_r^3u,\mathrm{D}_r^2u)|_2+|r^{\frac13}\mathrm{D}_r^2u|_6|r^{\frac23}\mathrm{D}_r\psi|_3\big) \\
%&\leqslant C(G,T)\big(1+|ru_{trr}|_2+|\chi_1^\flat (u_r,u_{rr})|_\infty+|\chi_1^\sharp (u_r,u_{rr})|_\infty\big)\\
%&\leqslant C(G,T)\big( 1+|ru_{trr}|_2+|\chi_1^\flat (u_r,u_{rr},u_{rrr})|_2+|\chi_1^\sharp r(u_r,u_{rr},u_{rrr})|_2|\chi_1^\sharp r^{-1}|_\infty\big)\\
%&\leqslant C(G,T)\big(1+|ru_{trr}|_2\big).
%\end{aligned}
%\end{equation}
% together with Lemma \ref{dl15}, yield that, for all $t\in [0,T]$,
%\begin{equation*}\label{eq:biter3-3-3}
%\int_0^t|r\big(\rho^{\delta-1}(u_r+\frac{2u}{r})\big)_{rrr}|_2^2\,\mathrm{d}s\leqslant C(G,T),
%\end{equation*}
This, together with Lemmas \ref{im-2} and \ref{dl15}, yields
\begin{align*}
|r\rho^{\delta-1}\mathrm{D}_r^4 u|_2&\leqslant C(G,T)\big(1+ |r\rho^{\delta-1}\mathrm{D}_r^2 (u_r+\frac{2u}{r} )_{r}  |_2\big)\leqslant C(G,T) (1+|r\mathrm{D}_r^2 u_t|_2 ).
\end{align*}

For the term of $|\mathrm{D}_r^2 u|_\infty$,  from Lemma \ref{GN-ineq}, one has
\begin{align*}
&\,|\mathrm{D}_r^2 u|_\infty\leqslant C_0\|\nabla^2 \boldsymbol{U}\|_{L^\infty}\leqslant C_0\|\nabla^2 \boldsymbol{U}\|_{L^2}^\frac{1}{4}\|\nabla^4 \boldsymbol{U}\|_{L^2}^\frac{3}{4}\\
&\leqslant C_0 |r\mathrm{D}_r^2 u|_{2}^\frac{1}{4}|r\mathrm{D}_r^4 u|_{2}^\frac{3}{4}\leqslant C(G,T)\big|r \rho^{\delta-1}\mathrm{D}_r^4u|_2^{\frac34},
\end{align*}
which, together with the above estimate and Lemma \ref{dl15}, yields
\begin{equation}\label{eq:tfouru}
\int_0^t \big(|r\rho^{\delta-1}\mathrm{D}_r^4 u|_2^2+|\mathrm{D}_r^2 u|_\infty^2\big)\text{d}s\leqslant C(G,T)\int_0^t\big(1+|r\mathrm{D}_r^2 u_t|_2^2\big)\text{d}s\leqslant C(G,T).
\end{equation}
\end{proof}

We now establish the time-weighted estimates for $u_{tt}$.
\begin{lemma}\label{dl16}
There exists a constant $C(G,T)>0$ such that
\begin{equation}\label{lemma513}
t|ru_{tt}(t)|_2^2+\int_0^t s|r\big(u_r+\frac{2u}{r}\big)_{tt}|_2^2\,\mathrm{d}s\leqslant C(G,T)\quad \text{for all } t\in(0,T].
\end{equation}
\end{lemma}

\begin{proof} We divide the proof into three steps.

\textbf{1.} First, recalling that $ah=\rho^{\delta-1}$, one obtains from \eqref{eq:biter1}, \eqref{eq:newu}, Lemmas \ref{important2} and \ref{lemma-inf-rho} that
\[
C(G,T)^{-1}\leqslant h(t,r)\leqslant C(G,T)(1+r),\qquad
|h_t/h|_\infty+|h_r|_\infty\leqslant C(G,T).
\]
In particular, $h(s,r)\leqslant C(G,T)h(t,r)$ for all $s,t\in[0,T]$ and $r\in I$. By the continuity equation,
\[
h_{tt}=-u_t h_r-u h_{tr}-(\delta-1)\Big(h_t(u_r+\frac{2u}{r})+h(u_r+\frac{2u}{r})_t\Big).
\]
Thus it follows from \eqref{eq:sunday} and Lemmas \ref{dl9}, \ref{dl12}--\ref{dl16-0} that
\begin{equation}\label{lem613-1}
\begin{aligned}
&|rh^{-\frac12}h_{tt}|_2
\leqslant C(G,T)\Big(|r(u_t,\psi_t)|_2+|r\sqrt h(u_r+\frac{2u}{r})|_2+|r\sqrt h\mathrm D_ru_t|_2\Big)\leqslant C(G,T),\\
&\Big|rh^{-\frac12}\big(h_t(u_r+\frac{2u}{r})\big)_t\Big|_2
\leqslant C_0\big(|rh^{-\frac12}h_{tt}|_2|\mathrm D_ru|_\infty+|h_t/h|_\infty|r\sqrt h\mathrm D_ru_t|_2\big)\leqslant C(G,T).
\end{aligned}
\end{equation}

Next, by Lemmas \ref{dl12}--\ref{dl16-0} and the Sobolev inequality, one has
\[
\medmuskip=3mu\thickmuskip=4mu
\|\boldsymbol U_t\|_{H^1}+\|\boldsymbol\psi_t\|_{H^1}\leqslant C(G,T), \quad |u_t|_\infty+|r^{\frac23}\mathrm D_ru_t|_3\leqslant C_0\|\boldsymbol U_t\|_{H^2} \leqslant C(G,T)(1+|r\mathrm D_r^2u_t|_2).
\]
Applying $\partial_t$ to $\eqref{e2.2}_2$ and using \eqref{eq:miss}, we obtain
\begin{align*}
|r\psi_{tt}|_2&\leqslant C_0\Big(|r\psi_t|_2|\mathrm D_ru|_\infty+|r\mathrm D_ru_t|_2|\psi|_\infty
+|r\psi_{tr}|_2|u|_\infty+|r^{\frac23}\psi_r|_3|r^{\frac13}u_t|_6\\*
&\quad +|h_t/h|_\infty|rh\mathrm D_r^2u|_2+|rh\mathrm D_r^2u_t|_2\Big)
\leqslant C(G,T)(1+|r\rho^{\delta-1}\mathrm D_r^2u_t|_2),\\
|r\Phi_{ttr}|_2&=4\pi |G||r(\rho u)_t|_2
\leqslant 4\pi|G|\big(|r\rho_t|_2|u|_\infty+|ru_t|_2|\rho|_\infty\big)\leqslant C(G,T),
\end{align*}
where $\rho_t=-u\rho_r-\rho(u_r+2u/r)$ and $2\alpha\delta\rho_r=\rho^{2-\delta}\psi$. Similarly, applying $\partial_r\partial_t$ to $\eqref{e2.2}_1$, by \eqref{eq:biter1}--\eqref{eq:biter2}, we have
\begin{align*}
|r\phi_{ttr}|_2
&\leqslant C_0\Big(|r\mathrm D_ru_t|_2|\phi_r|_\infty+|r\phi_{rr}|_2|u_t|_\infty+|\mathrm D_ru|_\infty|r\phi_{tr}|_2+|u|_\infty|r\phi_{trr}|_2\\
&\quad+|\phi_t|_\infty|r\mathrm D_r^2u|_2+|\phi|_\infty|r\mathrm D_r^2u_t|_2\Big)
\leqslant C(G,T)(1+|r\mathrm D_r^2u_t|_2).
\end{align*}
Consequently, the H\"older inequality yields
\begin{equation}\label{eq:weihe}
\begin{aligned}
&\big|r\big((\psi_t-u_t)u_r-\phi_{tr}-\Phi_{tr}\big)_t\big|_2\\
&\leqslant |r(\psi_{tt}-u_{tt})|_2|u_r|_\infty+|r^{\frac13}(\psi_t-u_t)|_6|r^{\frac23}u_{tr}|_3+|r\phi_{ttr}|_2+|r\Phi_{ttr}|_2\\
&\leqslant C(G,T)\big(1+|ru_{tt}|_2+|r\rho^{\delta-1}\mathrm D_r^2u_t|_2\big).
\end{aligned}
\end{equation}

\textbf{2.} Differentiating \eqref{eq:sudu} with respect to $t$, one has
\begin{align*}
u_{tt}-2\alpha\delta a\big(h(u_r+\tfrac{2u}{r})_t\big)_r
&=(\psi-u)u_{tr}+(\psi_t-u_t)u_r-\phi_{tr}-\Phi_{tr}
+2\alpha\delta a\big(h_t(u_r+\tfrac{2u}{r})\big)_r.
\end{align*}
We now apply the standard time difference quotient argument to the above equation, using $r^2$ times the corresponding difference quotient of $u_t$ as a test function. Indeed, by Step \textbf{1}, Lemma \ref{dl15} and the H\"older inequality, we have, for {\it a.e.} $s,t\in(0,T)$,
\begin{equation}\label{eq:chuanpu2}
\begin{aligned}
&\big|rh(t)^{-\frac12}h_t(s)(u_r+\tfrac{2u}{r})_t(t)\big|_2
+\big|r(\psi_t-u_t)(s)u_{tr}(t)\big|_2\\
&\leqslant C(G,T)|r\sqrt{h(t)}\,\mathrm D_ru_t(t)|_2
+|r^{\frac13}(\psi_t-u_t)(s)|_6\,|r^{\frac23}u_{tr}(t)|_3\\
&\leqslant C(G,T)\big(1+|r\mathrm D_r^2u_t(t)|_2\big).
\end{aligned}
\end{equation}
Here we have used the comparability of $h$ at different times. The integration by parts is justified with a smooth radial cut-off function $\varphi$ as in the proof of Lemma \ref{dl15}, since $|\sqrt h\,\varphi_r|_\infty\leqslant C(G,T)R^{-\frac12}$ for $R\geqslant1$.
\filbreak
\textbf{3.} Multiplying the resulting energy inequality by $t$, integrating in time and changing the order of integration, we obtain a bound independent of the time increment by \eqref{lem613-1}--\eqref{eq:chuanpu2}, Lemmas \ref{im-2} and \ref{dl15}, and the Young inequality. Thus, by weak lower semicontinuity, for {\it a.e.} $t\in(0,T)$,
\begin{equation}\label{etrq2'}
t|ru_{tt}(t)|_2^2+\int_0^t s|r\rho^{\frac{\delta-1}{2}}\mathrm D_ru_{tt}|_2^2\,\mathrm ds
\leqslant C(G,T)\int_0^t\big(1+|r(u_{tt},\rho^{\delta-1}\mathrm D_r^2u_t)(s)|_2^2\big)\,\mathrm ds.
\end{equation}
Finally, differentiating the equation in Step \textbf{2} once more, we see from \eqref{lem613-1}--\eqref{etrq2'} that, for any $0<\tau<T$,
\[
\varphi\boldsymbol U_{tt}\in L^2([\tau,T];H^1),\qquad
\varphi\boldsymbol U_{ttt}\in L^2([\tau,T];H^{-1}).
\]
Thus, by Lemma \ref{triple}, $\varphi\boldsymbol U_{tt}\in C([\tau,T];L^2)$. Hence \eqref{etrq2'} holds for all $t\in(0,T]$ by the same argument as that following \eqref{twes}. This, together with Lemmas \ref{important2} and \ref{dl15}, yields \eqref{lemma513}. Moreover, $t|ru_{tt}(t)|_2^2\to0$ as $t\to0$.
\end{proof}

\begin{lemma}\label{dl17}  
There exists a constant $C(G,T)>0$ such that
\begin{align*}
\sqrt{t}|r\rho^{\delta-1}\big(\mathrm{D}_r^2 u_t, \mathrm{D}_r^4 u \big)(t)|_2\leqslant C(G,T)\quad \text{for\,all\,}\, t\in(0,T].
\end{align*}
\end{lemma}

\begin{proof}
It follows from \eqref{eq:option}, \eqref{eq:biter4}, \eqref{etrq2'} and Lemmas \ref{important2}, \ref{im-2} and \ref{dl15} that, for {\it a.e.} $t\in(0,T)$,
\begin{align*}
\sqrt t|r\rho^{\delta-1}(\mathrm D_r^2u_t,\mathrm D_r^4u)(t)|_2
&\leqslant C(G,T)\sqrt t\big(1+|ru_{tt}(t)|_2\big)\\
&\leqslant C(G,T)\Big(\int_0^t\big(1+|r(u_{tt},\rho^{\delta-1}\mathrm D_r^2u_t)(s)|_2^2\big)\,\mathrm ds\Big)^{\frac12}.
\end{align*}
Since $(\boldsymbol U,\boldsymbol U_t)$ is continuous in $H^3\times H^1$ and $\rho^{\delta-1}$ is locally continuous, the last bound holds for all $t\in(0,T]$ by weak lower semicontinuity on each $B_R$ and then letting $R\to\infty$. Thus, by Lemma \ref{dl15}, the desired estimate follows and the left-hand side tends to zero as $t\to0$.

Moreover, it follows from \eqref{eq:miss}, \eqref{eq:newu} and Lemmas \ref{dl15}--\ref{dl16-00} that
\[
\|\nabla^2\Phi_t\|_{L^2}\leqslant C_0|G|\|\nabla(\rho\boldsymbol U)\|_{L^2}\leqslant C(G,T).
\]
Applying $\nabla\partial_t$ to $\eqref{eq:cccq}_2$ and using \eqref{eq:biter2}, \eqref{etrq2'} and the boundedness of $h^{-1}$ and $\nabla h$, we obtain $\nabla L\boldsymbol U_t\in L^2$ for {\it a.e.} $t\in(0,T)$. Thus, by Lemma \ref{zhenok} with $k=1$, $q=2$ and the H\"older inequality, one has
\begin{align*}
\|\nabla^3\boldsymbol U_t\|_{L^2}
&\leqslant C_0\|\nabla L\boldsymbol U_t\|_{L^2} \leqslant C(G,T)\big(1+\|\nabla\boldsymbol U_{tt}\|_{L^2}
+\|\nabla^2\boldsymbol U_t\|_{L^2}+\|\nabla\boldsymbol\psi_t\|_{L^2}\|\nabla\boldsymbol U\|_{L^\infty}\\
&\quad+\|\boldsymbol\psi_t\|_{L^3}\|\nabla^2\boldsymbol U\|_{L^6}
+\|\nabla\boldsymbol\psi\|_{L^3}\|\nabla\boldsymbol U_t\|_{L^6}
+\|(\log\phi)_t\|_{L^\infty}\|\rho^{\delta-1}\nabla^3\boldsymbol U\|_{L^2}\big)\\
&\leqslant C(G,T)(1+\|\nabla\boldsymbol U_{tt}\|_{L^2}+\|\nabla^2\boldsymbol U_t\|_{L^2}).
\end{align*}
This, together with \eqref{etrq2'}, Lemma \ref{dl15} and the boundedness of $\nabla\rho^{\frac{\delta-1}{2}}$, gives
\[
\int_0^t s\big(\|\nabla^3\boldsymbol U_t\|_{L^2}^2+
\|\nabla(\rho^{\frac{\delta-1}{2}}\boldsymbol U_{tt})\|_{L^2}^2\big)\,\mathrm{d}s\leqslant C(G,T).
\]
Here we have used
\[
\|\nabla h_t L\boldsymbol U\|_{L^2}\leqslant C_0\|\boldsymbol\psi_t\|_{L^3}\|\nabla^2\boldsymbol U\|_{L^6}, \qquad \|h_t\nabla L\boldsymbol U\|_{L^2}\leqslant C_0\|h_t/h\|_{L^\infty}\|h\nabla^3\boldsymbol U\|_{L^2}.\qedhere
\]

\end{proof}

\section{Global Existence and Uniqueness of Regular Solutions with Far-field Vacuum}\label{eq:6sec}

We divide the proof of Theorem \ref{th2} into two steps.

\smallskip
\textbf{1. Global existence and uniqueness of regular solutions.} 
First, according to Theorem \ref{localthm}, there exists a regular solution $(\rho, \boldsymbol{U}, \Phi)$ of the Cauchy problem \eqref{eq:1.1}{\rm--}\eqref{10000} with \eqref{eqs:CauchyInit}{\rm--}\eqref{e1.3}  in $[0,T_*]\times \mathbb{R}^3$ for some $T_*>0$, which takes the form \eqref{e1.4}.
By the pointwise relations given after Lemma \ref{lemma-initial}, \eqref{th78} implies \eqref{symir}. Since $L\boldsymbol U_0=-2\alpha\delta\,\tilde L u_0\frac{\boldsymbol x}{r}$ by \eqref{coeff}, applying the same relations to $\boldsymbol U_0$ and $\rho_0^{\delta-1}L\boldsymbol U_0$, one obtains from \eqref{th78zx} that \eqref{th78zxq} holds with
\[
\sum_{i=1}^5|\tilde g_i|_2\leqslant C_0\big(\|g_1\|_{L^2}+\|g_2\|_{L^2}+\|g_3\|_{L^2}\big).
\]
Thus, by Theorem \ref{rth11} and uniqueness, the estimates in \S\ref{eq:3sec}--\S\ref{eq:5sec} apply.

Second, let $\overline{T}_*>0$ be the life span of the regular solution satisfying \eqref{reg11}, 
and let $T$ be any fixed time satisfying $0<T<\overline{T}_*$.
We first give the estimate for $\nabla\rho^{\frac{\delta-1}{2}}$. It follows from \eqref{bianliang}, the continuity equation and Lemmas \ref{dl15}--\ref{dl16-0} that
\[
\begin{aligned}
\|h_t/h\|_{L^\infty}&\leqslant C_0\big(\|\boldsymbol U\|_{L^\infty}\|\nabla h\|_{L^\infty}\|h^{-1}\|_{L^\infty}+\|\nabla\boldsymbol U\|_{L^\infty}\big)\leqslant C(G,T),\\
\|\partial_t\nabla\sqrt h\|_{L^6}&\leqslant C_0\|h^{-1/2}\|_{L^\infty}\|\nabla\boldsymbol\psi_t\|_{L^2}
+\tfrac12\|h_t/h\|_{L^\infty}\|\nabla\sqrt h\|_{L^6}.
\end{aligned}
\]
Here we have used Lemma \ref{lemma-L6} for $\boldsymbol\psi_t$. Thus the desired estimate follows from Gr\"onwall's inequality and \eqref{th78}. Moreover, by the Poisson equation and the continuity equation, one has
\[
\|\nabla\Phi_{tt}\|_{L^2}\leqslant 4\pi |G|\|(\rho\boldsymbol U)_t\|_{L^2}\leqslant C(G,T),
\]
where we have used $(\delta-1)\nabla\rho=\rho^{2-\delta}\nabla\rho^{\delta-1}$.
Then the uniform {\it a priori} estimates obtained in Lemmas \ref{far-p-infty}, \ref{important2}, and \ref{dl7}--\ref{dl17}, together with \eqref{L1-rho}, \eqref{eq:sunday} and Lemmas \ref{lemma-initial}, \ref{tuoyuan}, yield that, for {\it a.e.} $t\in [0,T]$,
\begin{equation}\label{eq:hongj}
\begin{aligned}
&\big(\|\rho\|_{L^1\cap L^\infty}+\|\rho^{\gamma-1} \|_{D^1\cap D^3}+\|\nabla\rho^{\delta-1} \|_{L^\infty\cap D^{1,3}\cap D^2}+\|\nabla\rho^{\frac{\delta-1}{2}} \|_{L^6}\\
&\,+\|\boldsymbol{U} \|_{H^3}+\|\boldsymbol{U}_t \|_{H^1}+\|\rho^{\frac{\delta-1}{2}}(\nabla \boldsymbol{U},\nabla \boldsymbol{U}_t) \|_{L^2}+\|\rho^{\delta-1}(\nabla^2\boldsymbol{U},\nabla^3\boldsymbol{U}) \|_{L^2}\\
&\,+\|\nabla\Phi \|_{H^2}+\|\nabla\Phi_t \|_{H^1}+\sqrt{t}\|(\nabla^4\boldsymbol{U},\nabla^2\boldsymbol{U}_t,\boldsymbol{U}_{tt})\|_{L^2}\big)(t)\\
&\,+\int_0^t\big(\|(\nabla^4\boldsymbol{U}, \nabla^2\boldsymbol{U}_t, \boldsymbol{U}_{tt}, \rho^{\delta-1}\nabla^4\boldsymbol{U}, \nabla\Phi_{tt})\|_{L^2}^2+s\|\nabla\boldsymbol{U}_{tt}\|_{L^2}^2\big)(s)\,\mathrm{d}s\leqslant C(G,T),
\end{aligned}
\end{equation}
where $C(G,T)$ can be taken uniformly for $0<|G|\leqslant1$ under the corresponding conditions of Theorem \ref{th2}. Indeed, for $G>0$ we use \eqref{xishou}, while for $G<0$ the potential energy is nonnegative and its initial value is bounded by $C_0|G|$. In Lemma \ref{dl1} we retain the dissipation involving $\rho_r$ in both cases. In particular, we do not divide the estimate of the dissipation involving $\rho^{\delta+1}$ by $|G|$. In Lemma \ref{dl3}, $p$ depends only on $(\delta,\gamma)$ and $\omega$ in \eqref{tongxiang} can be fixed for $0<|G|\leqslant1$. In the subsequent estimates we use \eqref{eq:poten}, \eqref{eq:miss} and the Poisson equation, in which the coefficients of $\rho$ and $\rho u$ are bounded uniformly in $G$.
We now show that $\overline T_*=\infty$. Otherwise, let $\overline T_*<\infty$. Since all the constants in the above estimates can be taken with $T$ replaced by $\overline T_*$, it suffices to verify \eqref{th78zx} uniformly for {\it a.e.} $t\in(0,\overline T_*)$. The first two estimates follow directly from \eqref{eq:hongj}.

For the last one, first, by \eqref{bianliang} and the Sobolev inequality, one has
\[
\begin{aligned}
\|\sqrt h\nabla\boldsymbol U\|_{L^6}
&\leqslant C_0\big(\|\nabla\sqrt h\|_{L^6}\|\nabla\boldsymbol U\|_{L^3}+\|\sqrt h\nabla^2\boldsymbol U\|_{L^2}\big),\\
\|\sqrt h\nabla^2\phi\|_{L^2}
&\leqslant C_0\big(\|\phi^{1-e}\|_{L^6}\|\nabla\boldsymbol\psi\|_{L^3}
+\|\phi^{-e}\|_{L^\infty}\|\nabla\phi\|_{L^2}\|\boldsymbol\psi\|_{L^\infty}\big).
\end{aligned}
\]
Indeed, $\nabla\phi=(\delta-1)\phi^{1-2e}\boldsymbol\psi/(4\alpha a\delta e)$ and $\|\phi\|_{L^6}\leqslant C_0\|\nabla\phi\|_{L^2}$. Hence both terms on the left-hand sides are bounded by $C(G,\overline T_*)$. Second, by \eqref{weighted-Poisson} in Appendix \ref{eq:3ap}, we have
\[
\|\sqrt h\nabla^2\Phi\|_{L^2}\leqslant C(G,\overline T_*),
\]
since $ah\rho^2=\rho^{1+\delta}$. Finally, applying $\nabla$ to $\eqref{eq:cccq}_2$ gives
\[
\begin{aligned}
&\|\rho^{\frac{\delta-1}{2}}\nabla(\rho^{\delta-1}L\boldsymbol U)\|_{L^2} \leqslant C_0\big(\|\sqrt h(\nabla\boldsymbol U_t,\nabla^2\phi,\nabla^2\Phi)\|_{L^2}
+\|\nabla\boldsymbol U\|_{L^\infty}\|\sqrt h\nabla\boldsymbol U\|_{L^2}\\
&\quad +(\|\boldsymbol U\|_{L^\infty}+\|\boldsymbol\psi\|_{L^\infty})\|\sqrt h\nabla^2\boldsymbol U\|_{L^2}
+\|\nabla\boldsymbol\psi\|_{L^3}\|\sqrt h\nabla\boldsymbol U\|_{L^6}\big)\leqslant C(G,\overline T_*).
\end{aligned}
\]
Consequently, by the choice of $T_*$ in \S\ref{eq:8sec}, taking $(\rho,\boldsymbol U)(t)$ as initial data, we obtain a regular solution on $[t,t+T_*]$ with $T_*>0$ independent of such $t$. Taking $t$ sufficiently close to $\overline T_*$ and using uniqueness on the common interval, one can extend the solution beyond $\overline T_*$, which is a contradiction. Indeed, on the part of the new interval after the midpoint of $[t,\overline T_*]$, the original time weight is bounded by a constant times the weight measured from $t$. The estimates in \eqref{reg11} follow from \eqref{etrq2'}, the proof of Lemma \ref{dl17} and the above estimate for $\nabla\Phi_{tt}$. For the same $(\delta,\gamma)$ and $G=0$, one starts directly with $\Phi=0$ in \eqref{e1.5} and \eqref{dentropy}. Multiplying these equations as in Lemmas \ref{dl2} and \ref{dl1} gives the corresponding energy and BD estimates without any potential term. All the subsequent estimates and the continuation argument then apply.

\smallskip
\textbf{2. Classical regularity for positive time.}
\par\nopagebreak
First, for any $T>0$, it follows from \eqref{eq:hongj} and $(\delta-1)\nabla\rho=\rho^{2-\delta}\nabla\rho^{\delta-1}$ that, for {\it a.e.} $t\in[0,T]$,
\begin{equation*}
\|\nabla^2\rho\|_{L^2} \leqslant C_0\big(\|\rho\|_{L^{6-4\delta}}^{3-2\delta}\|\nabla\rho^{\delta-1}\|_{L^\infty}^2 +\|\rho\|_{L^{6(2-\delta)}}^{2-\delta}\!\|\nabla^2\rho^{\delta-1}\|_{L^3}\big)\leqslant C(G,T).
\end{equation*}
Since $\rho\in C([0,T];L^1)$, the above bound holds for all $t\in[0,T]$ by weak lower semicontinuity. Thus, by Lemma \ref{GN-ineq}, for any $t_0\in[0,T]$, one has
\begin{equation*} 
\begin{aligned}
\|\rho(t)-\rho(t_0)\|_{L^\infty }&\leqslant C_0\|\rho(t)-\rho(t_0)\|_{L^1 }^\frac{1}{7}\|\nabla^2\rho(t)-\nabla^2\rho(t_0)\|_{L^2 }^\frac{6}{7}\\
&\leqslant  C(G,T)\|\rho(t)-\rho(t_0)\|_{L^1 }^\frac{1}{7}\to 0 \quad \text{as}\,\, t\to t_0. 
\end{aligned}
\end{equation*}
This implies that $\rho\in C([0,T];C(\overline{\mathbb{R}^3}))$. 

Next, since $\nabla\rho^{\delta-1}$ is a spherically symmetric vector function, it follows directly from Lemma \ref{lemma-L6} in Appendix \ref{improve-sobolev} and $\nabla\rho^{\delta-1}\in C([0,T];D^{1,3}(\mathbb{R}^3))$ that $\nabla\rho^{\delta-1}\in C([0,T];C(\overline{\mathbb{R}^3}))$, which thus yields $\nabla\rho\in C([0,T];C(\overline{\mathbb{R}^3}))$ due to  $\rho\in C([0,T];C(\overline{\mathbb{R}^3}))$ and $(\delta-1)\nabla \rho=\rho^{2-\delta} \nabla \rho^{\delta-1}$.  Moreover,  $\rho\in C([0,T];C(\overline{\mathbb{R}^3}))$ and $\nabla\rho^{\delta-1}\in C([0,T];D^{1,3}(\mathbb{R}^3))$ imply that 
$\nabla^2\rho\in C([0,T];L^2(\mathbb{R}^3))$, since the positive powers $\rho^{2-\delta}$ and $\rho^{3-2\delta}$ are continuous in $L^6$ and $L^2$, respectively, by interpolation. This, together with $\rho \in C([0,T];L^1(\mathbb{R}^3))$, yields $\rho \in C([0,T];H^2(\mathbb{R}^3))$. It follows from the Poisson equation and Plancherel's theorem that,  for any $t_0\in [0,T]$,
\[
\|\nabla^2\Phi(t)-\nabla^2\Phi(t_0)\|_{H^2}\leqslant C(G)\|\rho(t)-\rho(t_0)\|_{H^2}\to 0, \quad \text{as}\,\, t\to t_0,
\]
which, along with the fact $H^2(\mathbb R^3)\hookrightarrow C(\overline{\mathbb R^3})$, yields that $\nabla^2\Phi\in C([0,T];C(\overline{\mathbb R^3})).$

Second, $\boldsymbol{U}\in C([0,T];C^1(\overline{\mathbb{R}^3}))$ follows directly from $\boldsymbol{U}\in C([0,T];H^3(\mathbb{R}^3))$ and  Lemma \ref{ale1}, and $\rho_t\in C([0,T];C(\overline{\mathbb{R}^3}))$ since $\rho_t=-\boldsymbol{U}\cdot\nabla \rho -\rho \diver\boldsymbol{U}$ and $(\rho,\boldsymbol{U})\in C([0,T];C^1(\overline{\mathbb{R}^3}))$.

Finally, thanks to \eqref{eq:hongj}, we have 
\begin{equation*}
(t\boldsymbol{U}_t,t\nabla^2\boldsymbol{U})\in L^\infty([0,T];H^2(\mathbb{R}^3)), \qquad
((t\boldsymbol{U}_t)_t,(t\nabla^2\boldsymbol{U})_t)\in L^2([0,T];L^2(\mathbb{R}^3)),
\end{equation*}
which yields continuity in $L^2$ and hence, by interpolation and the Sobolev embedding theorem,
\[
t(\boldsymbol{U}_t,\nabla^2\boldsymbol{U})\in C([0,T];W^{1,4}(\mathbb{R}^3)).
\]
Therefore, by Lemma \ref{ale1}, $(\boldsymbol{U}_t,\nabla^2\boldsymbol{U})\in C((0,T]\times\mathbb{R}^3)$.

%%%%%%%%%%%%%%%%%%%section 3%%%%%%%%%%%%%%%%%%%%%%%%

\section{Local Existence and Uniqueness of Regular Solutions with Far-field Vacuum}\label{eq:8sec}

This section is devoted to proving the local existence and uniqueness of regular solutions stated in Theorem \ref{localthm}.

\subsection{Linearization} To solve the nonlinear problem \eqref{eq:cccq}, 
 we consider the following linearized problem for $(\rho^\eta,\phi^\eta,\boldsymbol{U}^\eta, \Phi^\eta)$:
\begin{equation}\label{li4}\left\{
\begin{aligned}
\displaystyle
&\rho^{\eta}_t+\boldsymbol{V} \cdot \nabla \rho^{\eta} +\rho^{\eta} \diver \boldsymbol{V}=0,\\[3pt]
&\phi^{\eta}_t+\boldsymbol{V} \cdot \nabla \phi^\eta +(\gamma-1)\phi^\eta  \diver \boldsymbol{V}=0,\\[3pt]
\displaystyle
&\boldsymbol{U}^{\eta}_t+\boldsymbol{V}\cdot \nabla \boldsymbol{V}  + \nabla \phi^{\eta} +a h^{\eta}  L \boldsymbol{U}^{\eta} =(2\alpha)^{-1}\boldsymbol{\psi}^{\eta} \cdot Q(\boldsymbol{V} )-\nabla \Phi^{\eta},\\[3pt]
&\Delta\Phi^{\eta} =4\pi G \rho^{\eta},\\
&(\rho^{\eta}, \phi^\eta, \boldsymbol{U}^{\eta})(0,\boldsymbol{x})=(\rho_0^\eta, \phi_0^\eta,\boldsymbol{U}^\eta_0)(\boldsymbol{x}) =  (\rho_0,\frac{A\gamma}{\gamma-1}\rho^{\gamma-1}_0+\eta, \boldsymbol{U}_0   )(\boldsymbol{x})    \ 
 \text{for }   \boldsymbol{x}\in \mathbb{R}^3,\\[3pt]
\displaystyle
&(\rho^{\eta},\phi^\eta, \boldsymbol{U}^{\eta}, \Phi^{\eta})(t,\boldsymbol{x})\rightarrow (0,\eta, \boldsymbol{0}, 0)\quad \text{as}\quad  |\boldsymbol{x}|\rightarrow   \infty\quad \ \text{for} \quad \ t\geqslant 0,
 \end{aligned}\right.
\end{equation}
 where $0<\eta<1$  is a constant, $h^{\eta}=(\phi^\eta)^{2e}, \boldsymbol{\psi}^{\eta}=\frac{2\alpha a\delta}{\delta-1}\nabla h^\eta$, and
$(\boldsymbol{V},g)$ are spherically symmetric functions taking the form $$\boldsymbol{V}(t,\boldsymbol{x})=V(t,|\boldsymbol{x}|)\frac{\boldsymbol{x}}{|\boldsymbol{x}|}, \quad   g(t,\boldsymbol{x})=g(t,|\boldsymbol{x}|),$$ 
and satisfy
 \begin{align*}
&  \boldsymbol{V}(0, \boldsymbol{x}) =\boldsymbol{U}_0, \quad  0<g,\qquad g(0, \boldsymbol{x})=h_0^\eta=(\phi^\eta_0)^{2e},\quad g_t\in L^2([0,T];L^\infty(\mathbb{R}^3)),\\
&  \boldsymbol{V}\in C([0,T]; H^3(\mathbb{R}^3))\cap L^2([0,T]; H^4(\mathbb{R}^3)), \quad g\nabla^2\boldsymbol{V} \in  L^{\infty}([0,T]; H^1(\mathbb{R}^3)),\\
&   t^{\frac{1}{2}}\boldsymbol{V}\in L^\infty([0,T];D^4(\mathbb{R}^3)), \quad   \boldsymbol{V}_t \in C([0,T]; H^1(\mathbb{R}^3))\cap L^2([0,T]; D^2(\mathbb{R}^3)),\\
&t^{\frac{1}{2}}\boldsymbol{V}_t\in L^\infty([0,T];D^2(\mathbb{R}^3))\cap L^2([0,T]; D^3(\mathbb{R}^3)),\quad  \boldsymbol{V}_{tt}\in L^2([0,T];L^2(\mathbb{R}^3)),\\
&t^{\frac{1}{2}}\boldsymbol{V}_{tt}\in L^\infty([0,T];L^2(\mathbb{R}^3)),\quad  t^{\frac{1}{2}}\boldsymbol{V}_{tt}\in L^2([0,T];D^1(\mathbb{R}^3)). 
 \end{align*}

Here $g$ and the condition on $g\nabla^2\boldsymbol{V}$ will be used only in the uniform estimates below. For fixed $0<\eta<1$, we first give the following existence and uniqueness result for \eqref{li4}. By a classical solution we mean that the equations hold pointwise for $t>0$ and the initial data are attained in the indicated spaces.

 \begin{lemma}\label{lem1} Let \eqref{10000} hold, $\gamma>1$, $0<\delta <1$, $G\in\mathbb R$, and $0<\eta<1$. Assume that the spherically symmetric data $(\rho_{0}, \boldsymbol{U}_0)(\boldsymbol{x})$ satisfy \eqref{th78}--\eqref{th78zx}, and let $\boldsymbol{V}$ be given as above. 
 Then, for any $T>0$,  there exists a unique classical solution $(\rho^{\eta}, \phi^\eta,\boldsymbol{U}^{\eta}, \Phi^{\eta})(t,\boldsymbol{x})$ to  (\ref{li4}) on $[0,T]\times \mathbb{R}^3$ such that
\begin{align}
&\rho^\eta>0,\quad \rho^\eta\in C([0,T];L^1\cap H^1),\quad\inf_{[0,T]\times \mathbb{R}^3}\phi^{\eta}(t,\boldsymbol{x})>0,\quad
\phi^\eta\in C([0,T]; D^1\cap D^3(\mathbb{R}^3)),\nonumber\\
& \nabla (\phi^{\eta})^{2e} \in C([0,T];D^{1,3} \cap D^2(\mathbb{R}^3)),\    \boldsymbol{U}^{\eta}\in C([0,T]; H^3(\mathbb{R}^3))\cap L^2([0,T]; H^4(\mathbb{R}^3)),  \nonumber\\
&t^{\frac{1}{2}}\boldsymbol{U}^{\eta}\in L^\infty([0,T];D^4(\mathbb{R}^3)), \quad  \boldsymbol{U}^{\eta}_t \in C([0,T]; H^1(\mathbb{R}^3))\cap L^2([0,T]; D^2(\mathbb{R}^3)), \nonumber\\
&t^{\frac{1}{2}}\boldsymbol{U}^{\eta}_t\in L^\infty([0,T];D^2(\mathbb{R}^3))\cap L^2([0,T]; D^3(\mathbb{R}^3)),\quad   \boldsymbol{U}^{\eta}_{tt}\in L^2([0,T];L^2(\mathbb{R}^3)),\label{reggh} \\
& t^{\frac{1}{2}}\boldsymbol{U}^{\eta}_{tt}\in L^\infty([0,T];L^2(\mathbb{R}^3))\cap  L^2([0,T];D^1(\mathbb{R}^3)),\nonumber\\
& \nabla \Phi^{\eta} \in C([0,T];H^2(\mathbb{R}^3)),\ 
\nabla \Phi^{\eta}_t\in L^\infty([0,T]; H^1(\mathbb{R}^3)),\   \nabla \Phi^{\eta}_{tt}\in L^\infty([0,T]; L^2(\mathbb{R}^3)),\nonumber
\end{align}
and $(\rho^{\eta}, \boldsymbol{U}^{\eta}, \Phi^{\eta},\phi^{\eta},h^{\eta}, \boldsymbol{\psi}^{\eta})(t,\boldsymbol{x})$ is spherically symmetric.
\end{lemma}
\begin{proof}
First, by \eqref{th78}, $\nabla\phi_0\in H^2$ and $\phi_0\in L^6$. Indeed, the Sobolev inequality gives the latter assertion up to an additive constant, which must be zero since $\rho_0\in L^1$. Thus $\phi_0$ is bounded and tends to zero at infinity. Moreover, $\nabla\rho_0^{\delta-1}$ is bounded and continuous by Lemma \ref{lemma-L6}. In particular, $\rho_0^{\delta-1}$ is locally bounded and $\rho_0$ is bounded away from zero on each compact set. Thus
\[
\nabla\rho_0=(\delta-1)^{-1}\rho_0^{2-\delta}\nabla\rho_0^{\delta-1}\in L^2\cap L^\infty.
\]
Solving $\eqref{li4}_1$--$\eqref{li4}_2$ along the particle paths of $\boldsymbol{V}$, one has
\[
\rho^\eta>0,\quad \rho^\eta\in C([0,T];L^1\cap H^1),\quad
\phi^\eta\geqslant\eta\exp\Big(-(\gamma-1)\int_0^T\|\diver \boldsymbol{V}\|_{L^\infty}\text{d}s\Big).
\]
Since $\boldsymbol{V}\in C([0,T];H^3)\cap L^1([0,T];H^4)$, differentiating the formula for $\rho^\eta$ along the particle paths gives the continuity of $\nabla\rho^\eta$ and hence of $\rho^\eta_t$. The far-field conditions follow from those for the initial data and $\boldsymbol{V}$. By the classical energy estimates for the transport equation, $\nabla\phi^\eta\in C([0,T];H^2)$. Thus, for fixed $\eta$, both $h^\eta$ and $(h^\eta)^{-1}$ are bounded, and $\nabla h^\eta\in C([0,T];H^2)$.
Second, by the proof of Lemma \ref{tuoyuan}, solving $\eqref{li4}_4$ with the far-field condition yields $\Phi^\eta\in L^6$ and $\nabla\Phi^\eta\in L^2$ at each time. The remaining regularities follow from the Poisson equation and $\rho_t^\eta=-\diver (\rho^\eta \boldsymbol{V})$ as in Lemma \ref{Phi} below. The continuity of $\nabla^2\Phi^\eta$ also follows from the formula for $\Phi^\eta_r$ in spherical coordinates.

Finally, $\eqref{li4}_3$ is a uniformly parabolic system. For clarity, we give some details on the time derivatives. Dropping the superscript $\eta$ and writing $\boldsymbol{U}_t+ahL\boldsymbol{U}=\mathbb{F}$, one has
\[
\mathbb{F}\in C([0,T];H^2),\quad \mathbb{F}_t\in L^\infty([0,T];L^2)\cap L^2([0,T];H^1),\quad
t^{\frac12}\mathbb{F}_{tt}\in L^2([0,T];L^2)
\]
by the product rule and the two transport equations. In particular $h_t\in L^\infty([0,T];H^2)$ and $h_{tt}\in L^2([0,T];H^1)$ for fixed $\eta$.
For fixed $\eta$, we recall briefly the parabolic argument (cf. \cite{oar}). Multiplying the equation by $L\boldsymbol{U}$, one has
\[
\frac{\text{d}}{\text{d}t}\big(\alpha\|\nabla\boldsymbol{U}\|_{L^2}^2+
(\alpha+\beta)\|\diver \boldsymbol{U}\|_{L^2}^2\big)
+a\int h|L\boldsymbol{U}|^2\text{d}\boldsymbol{x}
\leqslant a^{-1}\int h^{-1}|\mathbb{F}|^2\text{d}\boldsymbol{x}.
\]
For initial data in $H^1$ and a right-hand side in $L^2([0,T];L^2)$, this, together with Lemma \ref{zhenok} and the equation, gives the estimates of
\[
\boldsymbol U\ \text{in}\ C([0,T];H^1)\cap L^2([0,T];H^2),\qquad
\boldsymbol U_t\ \text{in}\ L^2([0,T];L^2).
\] These estimates hold uniformly for all coefficients on the line segment joining $1$ to $ah$, with constants possibly depending on $\eta$. Thus the existence and uniqueness follow from the constant coefficient case by the method of continuity. The same conclusion holds in the presence of a bounded zeroth order term, by testing also with $\boldsymbol{U}$ and using the Gr\"onwall inequality.

To justify the initial value of the time derivative, we first solve for $\boldsymbol{U}_t$ from
\[
\boldsymbol{U}_{tt}+ahL\boldsymbol{U}_t=\mathbb{F}_t+h^{-1}h_t(\boldsymbol{U}_t-\mathbb{F}),\qquad
\boldsymbol{U}_t(0)=\mathbb{F}(0)-ah(0)L\boldsymbol{U}_0\in H^1.
\]
Indeed, putting $\boldsymbol{U}(t)=\boldsymbol{U}_0+\int_0^t\boldsymbol{U}_t(s)\text{d}s$ and integrating
$\partial_t(h^{-1}(\boldsymbol{U}_t-\mathbb{F}))=-aL\boldsymbol{U}_t$
in time, one recovers $\eqref{li4}_3$. It follows that $\boldsymbol{U}_t\in C([0,T];H^1)\cap L^2([0,T];H^2)$ and $\boldsymbol{U}_{tt}\in L^2([0,T];L^2)$. The elliptic estimates for $L$ now give $\boldsymbol{U}\in C([0,T];H^3)\cap L^2([0,T];H^4)$.

For completeness, let $0<\tau<T$ be a Lebesgue point of $\boldsymbol{U}_{tt}$ in $L^2$. Taking forward time difference quotients of \eqref{zhu7} below on $[\tau,T]$, we see that the right-hand side of the equation for the difference quotient of $\boldsymbol{U}_t$ is bounded in $L^2$ in space and time, independently of the increment. In fact,
\[
(\mathbb{F}_t-ah_tL\boldsymbol{U})_t\in L^2([\tau,T];L^2),\qquad
h_t\in L^\infty([0,T];L^\infty),\quad L\boldsymbol{U}_t\in L^2([0,T];L^2).
\]
The initial difference quotient at $\tau$ converges to $\boldsymbol{U}_{tt}(\tau)$ in $L^2$. Multiplying the resulting equation by the difference quotient itself, integrating up to $T$ minus the increment and passing to the limit, one obtains $\boldsymbol{U}_{tt}\in L^2([\tau,T];H^1)$. Hence \eqref{zhu25} below gives $\boldsymbol{U}_{ttt}\in L^2([\tau,T];H^{-1})$. By Lemma \ref{triple}, the multiplication of \eqref{zhu25} by $t\boldsymbol{U}_{tt}$ is justified on $[\tau,T]$. Letting $\tau\to0$ along the sequence of Lebesgue points given by Lemma \ref{bjr} gives the time-weighted estimates as in Lemma \ref{5}, with constants allowed to depend on $\eta$ and $\boldsymbol{V}$. Here one uses $\sqrt t\mathbb{F}_{tt}\in L^2([0,T];L^2)$ and then applies the elliptic estimates to \eqref{zhu7} and $\eqref{li4}_3$ successively.
In particular, on each $[\tau,T]$ with $\tau>0$, interpolation yields the continuity of $\boldsymbol{U}$ in $H^{s'}$ for $3<s'<4$ and of $\boldsymbol{U}_t$ in $H^{s'}$ for $1<s'<2$. Thus $(\nabla^2\boldsymbol{U},\boldsymbol{U}_t)$ is continuous for $t>0$. The uniqueness and the invariance of \eqref{li4} under rotations imply the spherical symmetry.
\end{proof}

We now establish uniform a priori estimates independent of $\eta$  for  the unique solution $(\rho^{\eta}, \phi^{\eta},\boldsymbol{U}^{\eta}, \Phi^{\eta})$ to (\ref{li4}) obtained in Lemma \ref{lem1}.

\subsection{Uniform A Priori Estimates}\label{apri}
In the rest of \S \ref{eq:8sec}, $C\geqslant1$ denotes a generic constant depending only on $(A,\alpha,\beta,\gamma,\delta,T)$ and an upper bound of $|G|$, which may vary from line to line.
We now show some initial estimates independent of $\eta$.
First, due to $\eqref{li4}_5$, \eqref{th78}--\eqref{th78zx}, and the Sobolev embeddings for spherically symmetric functions, 
\begin{align*}
&\rho_0^{\eta}\in  L^{1} (  \mathbb{R}^3),\quad (\rho_0^{\eta},\phi^\eta_0,\boldsymbol{\psi}_0^{\eta},\nabla \ln h_0^\eta)\in L^\infty(\mathbb{R}^3),\quad \boldsymbol{U}^\eta_0\in H^3(\mathbb{R}^3),\\
&   \phi^\eta_0\in D^1\cap D^3(  \mathbb{R}^3),\quad \boldsymbol{\psi}_0^{\eta}\in D^{1,3} \cap D^2 (  \mathbb{R}^3),\quad  \nabla(\phi_0^\eta)^e\in L^{6}(\mathbb{R}^3),\quad \nabla \rho_0^\eta \in L^2(\mathbb{R}^3),
\end{align*}
where we have used $\phi_0^\eta=\phi_0+\eta$, and
\begin{align*}
   \|\nabla \rho_0^\eta\|_{L^2}&=   \|\nabla \rho_0\|_{L^2}\leqslant C\|\boldsymbol{\psi}_0\|_{L^\infty}\|\rho_0\|_{L^2}\|\rho_0\|_{L^\infty}^{1-\delta}\leqslant C\|\boldsymbol{\psi}_0\|_{L^\infty} \|\rho_0\|_{L^1\cap L^\infty}^{2-\delta}, \\
    \| \boldsymbol{\psi}_0^\eta\|_{D^{1,3}}&\leqslant C\|\nabla \big( (\frac{\phi_0}{\phi_0^\eta})^{-2e+1}\nabla \phi_0^{2e}\big)\|_{L^3}\leqslant C(\|\nabla \boldsymbol{\psi}_0\|_{L^3}+\|\nabla \phi_0^e\|^2_{L^6}),\\
      \| \boldsymbol{\psi}_0^\eta\|_{D^{2}}&\leqslant C\|\nabla^2 \big( (\frac{\phi_0}{\phi_0^\eta})^{-2e+1}\nabla \phi_0^{2e}\big)\|_{L^2}\\
      &\leqslant C\big(\|\nabla^2 \boldsymbol{\psi}_0\|_{L^2}+\|\phi_0\|_{L^\infty}^{-e}\|\nabla \phi_0^e\|_{L^6}(\|\nabla \phi_0^{e}\|_{L^6}^2+\|\nabla \boldsymbol{\psi}_0\|_{L^3})\big).
\end{align*}

Next, denote
\[
g_1^\eta= (\phi_0^\eta)^{e}\nabla \boldsymbol{U}^\eta_0,\quad g_2^\eta =(\phi_0^\eta)^{2e} L\boldsymbol{U}_0^\eta,\quad g_3^\eta=(\phi_0^\eta)^{e}\nabla ((\phi_0^\eta)^{2e} L\boldsymbol{U}_0),
\]
then
\begin{align*}
 \|g_1^\eta\|_{L^2}&\leqslant  a^{-1/2}\|g_1\|_{L^2},\qquad
\|g_2^\eta\|_{L^2}\leqslant  a^{-1}\|g_2\|_{L^2},\\
 \|g_3^\eta\|_{L^2}&=\Big\|\big(\frac{\phi_0}{\phi_0^\eta}\big)^{-3e}
 \Big(a^{-3/2}g_3-\frac{\eta \nabla\phi_0^{2e}}{\phi_0+\eta}\phi_0^e L\boldsymbol{U}_0\Big)\Big\|_{L^2}\\
 &\leqslant  C\big(\|g_3\|_{L^2}+\|\boldsymbol{\psi}_0\|_{L^\infty}\|\phi_0\|_{L^\infty}^{-e}\|g_2\|_{L^2}\big),\\
    \|\phi_0^e\nabla^2\phi_0\|_{L^2} &\leqslant C(\|\phi_0\|_{L^6}\|\phi_0\|_{L^\infty}^{-e}\|\nabla \boldsymbol{\psi}_0\|_{L^3}+\|\nabla \phi_0^e\|_{L^6}\|\nabla \phi_0\|_{L^3}),\\
    \|(\phi_0^{\eta})^e\nabla^2\phi_0^\eta\|_{L^2} & \leqslant \| (\frac{\phi_0}{\phi_0^\eta})^{-e}\phi_0^e\nabla^2\phi_0\|_{L^2}\leqslant  \|\phi_0^e\nabla^2\phi_0\|_{L^2},\\
    \|\nabla \Phi_0^\eta\|_{L^2} &\leqslant C\|\rho_0^\eta\|_{L^{\frac65}} =C\|\rho_0\|_{L^{\frac65}},\\
 \|(\phi_0^\eta)^e\nabla^2\Phi_0^\eta\|_{L^2}^2
 &\leqslant  C\big(\|\rho_0\|_{L^1}\|\rho_0\|_{L^\infty}^\delta+
 \|\boldsymbol{\psi}_0\|_{L^\infty}\|\nabla\Phi_0^\eta\|_{L^2}\|\nabla^2\Phi_0^\eta\|_{L^2}\big).
\end{align*}
Here we have used $(\phi_0^\eta)^e\leqslant \phi_0^e$ and \eqref{weighted-Poisson} with weight $\phi_0^{2e}$, since $\|\phi_0^e\rho_0\|_{L^2}^2=a^{-1}\int\rho_0^{1+\delta}\text{d}\boldsymbol{x}$.
Thus there exists a constant $c_0\geqslant 1$, independent of $\eta$, such that
\begin{equation}\label{houmian}\begin{aligned}
2+\eta +\|\rho_0^\eta\|_{L^1 \cap L^\infty}+\|\nabla \rho_0^\eta\|_{L^2}+\|\phi^{\eta}_0\|_{L^\infty\cap D^{1}\cap D^3}+\|\boldsymbol{U}_0^\eta\|_{H^3} 
\\+\|\boldsymbol{\psi}_0^\eta\|_{L^\infty\cap D^{1,3} \cap D^2} +\|((h_0^\eta)^{-1},\nabla \ln h_0^{\eta})\|_{L^\infty}
+\|(g_1^\eta,g_2^\eta,g_3^\eta)\|_{L^2}\\
+\|(\phi_0^\eta)^e\nabla^2(\phi_0^\eta,\Phi_0^\eta)\|_{L^2}
+\|\nabla(\phi_0^\eta)^e\|_{L^6}\leqslant  c_0.
\end{aligned}
\end{equation}
Here $\|\phi_0\|_{L^6}\leqslant C\|\phi_0\|_{D^1}$, $\|\phi_0\|_{L^\infty}\leqslant C\|\phi_0\|_{D^1\cap D^3}$ and $|\nabla(\phi_0^\eta)^e|\leqslant  |\nabla\phi_0^e|$. Hence $c_0$ depends only on the fixed parameters and the norms of the initial data in \eqref{th78}--\eqref{th78zx}.
Now fix $T>0$, and assume that the constants $T^*\in (0,T]$ and $c_i$ ($i=1, \cdots, 4$) satisfy
$$1< c_0\leqslant c_1=c_2=c_3=c_4, $$
and
\begin{align}
  \sup_{0\leqslant t \leqslant T^*} \| \boldsymbol{V}(t)\|^2_{H^1}+\int_{0}^{T^*} \big( \| \boldsymbol{V}\|^2_{D^2}+\|\boldsymbol{V}_t\|^2_{L^2}+\|g_t\|^2_{L^\infty}\big)\text{d}t &\leqslant c^2_1, \nonumber\\
\sup_{0\leqslant t \leqslant T^*}\big(\|\boldsymbol{V}\|^2_{D^2}+\|\boldsymbol{V}_t\|^2_{L^2}+\|g\nabla^2\boldsymbol{V}\|^2_{L^2}\big)(t)+\int_{0}^{T^*} \big( \|\boldsymbol{V}\|^2_{D^3}+\|\boldsymbol{V}_t\|^2_{D^1}\big)\text{d}t &\leqslant c^2_2,\nonumber\\
\sup_{0\leqslant t \leqslant T^*} \|\boldsymbol{V}_t(t)\|^2_{D^1} +\int_{0}^{T^*} \big( \| \boldsymbol{V}\|^2_{D^4}+\|\boldsymbol{V}_t\|^2_{D^2}+\|\boldsymbol{V}_{tt}\|^2_{L^2}\big)\text{d}t & \leqslant c^2_3,\nonumber\\
\sup_{0\leqslant t \leqslant T^*}   \big(\|g\nabla^2 \boldsymbol{V}\|^2_{D^1}+\|\boldsymbol{V}\|^2_{D^3}\big)(t) +\int_{0}^{T^*} \big(\|(g\nabla^2 \boldsymbol{V})_t\|^2_{L^2}+\|g\nabla^2\boldsymbol{V}\|^2_{D^2}\big)\text{d}t &\leqslant c^2_3,\label{jizhu1}\\
\sup_{0\leqslant t \leqslant T^*}t\big(\|\boldsymbol{V}_t\|^2_{D^2}+\|\boldsymbol{V}\|^2_{D^4}+\|\boldsymbol{V}_{tt}\|^2_{L^2}\big)(t)&\leqslant c_4^2,\nonumber\\
\int_{0}^{T^*} t\big(\|\sqrt{g}\nabla \boldsymbol{V}_{tt}\|^2_{L^2}+\|\boldsymbol{V}_{t}\|^2_{D^3}\big)\text{d}t  &\leqslant c^2_4,\nonumber\\
\sup_{0\leqslant  t\leqslant  T^*}\|\nabla g(t)\|_{L^\infty\cap D^{1,3}\cap D^2} &\leqslant  c_4.\nonumber
\end{align}
Here $T^*$ and $c_i$ $(i=1,\ldots,4)$ will be determined later in \eqref{dingyi45}. They depend only on $c_0$ and the fixed parameters. For simplicity, we take the same upper bound in \eqref{jizhu1}.
In the rest of \S \ref{apri}, we simply drop the superscript $\eta$ in $(\rho_0^{\eta}, \phi_0^{\eta},\boldsymbol{U}_0^{\eta},h_0^{\eta}, \boldsymbol{\psi}_0^{\eta})$ and $(\rho^{\eta}, \phi^{\eta},\boldsymbol{U}^{\eta}, \Phi^{\eta},h^{\eta}, \boldsymbol{\psi}^{\eta})$. We keep the superscript in $g_1^\eta,g_2^\eta,g_3^\eta$ to distinguish them from $g_1,g_2,g_3$ in \eqref{th78zx}.

\subsubsection{The estimates for $\rho$ and $\phi$-related variables.} We first provide the estimates for $h$.
\begin{lemma}\label{gh}
There exists $T_1\in(0,T^*]$, obtained by taking the minimum of $T^*$ and a positive constant depending only on $c_4$ and the fixed parameters, such that for $0\leqslant  t\leqslant  T_1$,
\begin{equation*}
\begin{aligned}
	     h (t,\boldsymbol{x})>(2c_0)^{-1},\quad  h^{-1}(t,\boldsymbol{x}) <2c_0,\quad  C^{-1}\leqslant gh^{-1} (t,\boldsymbol{x}) \leqslant  C.
\end{aligned}
\end{equation*}
\end{lemma}
\begin{proof}
We divide the proof into two steps.

 \textbf{1. Lower bound of $h$.} It follows from $\eqref{li4}_2$ and $ h^{-1}=\phi^{-2e}$ that
\begin{equation}\label{eq:sigl}
(h^{-1})_t+\boldsymbol{V}\cdot \nabla h^{-1} +(1-\delta)h^{-1} \diver \boldsymbol{V}=0.
\end{equation}
Then along the particle path  $\mathbb{X}(t;\boldsymbol{x})$,
\begin{equation}
\label{2.34b}
\displaystyle \frac{\text{d}}{\text{d}s}\mathbb{X}(s;\boldsymbol{x})=\boldsymbol{V}(s,\mathbb{X}(s;\boldsymbol{x})),\quad  0\leqslant s\leqslant T,\qquad
\mathbb{X}(0;\boldsymbol{x})=\boldsymbol{x},  \quad    \boldsymbol{x}\in \mathbb{R}^3,
\end{equation}
one has
\begin{align*}
\displaystyle
 h^{-1} (t,\mathbb{X}(t;\boldsymbol{x}))= h^{-1}_0(\boldsymbol{x})\exp\Big((\delta-1)\int_0^t  \diver \boldsymbol{V} (s,\mathbb{X}(s;\boldsymbol{x}))\text{d}s\Big),
\end{align*}
which, together with  \eqref{houmian}--\eqref{jizhu1}, yields that, for $ (t,\boldsymbol{x})\in [0,T_1]\times \mathbb{R}^3,$
\begin{equation}\label{2.34d}
\begin{aligned}
\displaystyle
h^{-1}(t,\boldsymbol{x})<2\|\phi^{-2e}_0\|_{L^\infty}\leqslant 2c_0\quad \textit{i.e.} \quad h(t,\boldsymbol{x})> (2c_0)^{-1}.
\end{aligned}
\end{equation}

\textbf{2. Equivalence of $g$ and $h$.}  
It follows from \eqref{eq:sigl}  that $\nabla \ln h =h^{-1}\nabla h$ satisfies 
\[
(\nabla \ln h)_t +   \boldsymbol{V}\cdot \nabla ( \nabla \ln h) +  (\nabla \boldsymbol{V})^{\top}  \nabla \ln h  +(\delta-1) \nabla \diver \boldsymbol{V}=0,
\]
which, together with \eqref{2.34b} and the Gr\"onwall inequality, gives
\begin{equation}\label{h1p}
\|\nabla\ln h\|_{L^\infty}\leqslant 
\Big(c_0+C\int_0^t\|\boldsymbol{V}\|_{H^4}\text{d}s\Big)
\exp\Big(C\int_0^t\|\boldsymbol{V}\|_{H^3}\text{d}s\Big)\leqslant  Cc_0.
\end{equation}
Next, denoting $gh^{-1}=:y(t,\boldsymbol{x})$, then \eqref{eq:sigl} implies
\begin{equation*}
y_t+y h_t h^{-1} =g_t h^{-1},\quad y(0, \boldsymbol{x})=1,
\end{equation*}
and thus
\begin{equation}\label{eqhg}
y(t,\boldsymbol{x})=\exp\Big(-\int^t_0 h^{-1} h_t  \text{d}s\Big)\Big(1+\int^t_0  h^{-1} g_t \exp\big(\int^s_0 h^{-1}  h_t   \text{d}\tau\big)\text{d}s\Big).
\end{equation}
Moreover, it follows from \eqref{jizhu1}--\eqref{eq:sigl}, and \eqref{h1p}  that 
\begin{equation}\label{mhh1}
\begin{aligned}
&\| h^{-1} h_t \|_{L^\infty} 
\leqslant  C\big( \|\boldsymbol{V}\|_{L^\infty} \|\nabla \ln h\|_{L^\infty} + \|\nabla \boldsymbol{V}\|_{L^\infty}\big)\leqslant Cc_0^2c_3.
\end{aligned}
\end{equation}
By \eqref{jizhu1}, $\|g(t)-h_0\|_{L^\infty}\leqslant  t^{1/2}c_4$. Thus, taking $T_1$ so small that
$T_1^{1/2}c_4^2+T_1 Cc_4^3\leqslant  1/4$, one gets from \eqref{eqhg}--\eqref{mhh1} that
$C^{-1}\leqslant  gh^{-1}\leqslant  C$.
\end{proof} 

Second, we give the estimates for $\rho$ and $\phi$.
\begin{lemma}\label{2}
For any $0\leqslant t\leqslant T_1$,
\begin{align*}
	    \|\rho(t)\|_{L^1\cap L^{\infty}\cap D^1} \leqslant Cc_0, \  (\|\phi\|_{L^\infty \cap D^1\cap D^3}^2 +\|\phi_t\|_{H^2}^2+\|\phi_{tt}\|_{L^2}^2)(t)+\int^t_0\|\phi_{tt}\|^2_{H^1} {\rm{d}}s \leqslant Cc_0^2c_3^4.
	\end{align*}
\end{lemma}
\begin{proof}
We divide the proof into two steps.

{\bf{1. Estimates of $\rho$.}} It follows from $\eqref{li4}_1$, \eqref{houmian}--\eqref{jizhu1}, and \eqref{2.34b}  that 
\begin{align*}
    \|\rho\|_{L^1}&=\|\rho_0\|_{L^1}\leqslant Cc_0,\\
   \|\nabla\rho\|_{L^2}&\leqslant  \Big(\|\nabla\rho_0\|_{L^2}+\int_0^t\|\rho\|_{L^\infty}\|\nabla \diver \boldsymbol{V}\|_{L^2}\text{d}s\Big)
   e^{\int_0^t C\|\boldsymbol{V}\|_{H^3}\text{d}s}\leqslant  Cc_0,\\
\|\rho\|_{L^\infty}&\leqslant\|\rho_0\|_{L^{\infty}}\ e^{C\int_0^t  \| \boldsymbol{V}\|_{H^3} \text{d}s}\leqslant Cc_0.
\end{align*}

{\bf{2. Estimates of $\phi$.}} 
Applying the classical energy estimates to $\eqref{li4}_2$, by \eqref{houmian}--\eqref{jizhu1}, 
\begin{equation}\label{mbphi}
\begin{aligned}
\|\phi\|_{L^\infty\cap D^1\cap D^3}&\leqslant C \|\phi_0\|_{L^\infty\cap D^1\cap D^3}\  e^{\int^t_0C\|\boldsymbol{V}\|_{H^4} \text{d}s}
\leqslant Cc_0,\quad \text{for}\ \ 0\leqslant t\leqslant T_1.
\end{aligned}\end{equation}
Moreover, according to $\eqref{li4}_2$, \eqref{jizhu1}, and \eqref{mbphi},  for $0\leqslant t\leqslant T_1$,
\begin{align*}
&\|\phi_t\|_{L^2}\leqslant C\big(\|\boldsymbol{V}\|_{L^3}\|\nabla\phi\|_{L^6}+\|\phi\|_{L^\infty}\|\nabla \boldsymbol{V}\|_{L^2}\big)\leqslant Cc_0c_1,\\
&\|\phi_t\|_{D^1}\leqslant C\big(\|\boldsymbol{V}\|_{L^\infty}\|\nabla^2\phi\|_{L^2}+\|\nabla\phi\|_{L^6}\|\nabla \boldsymbol{V}\|_{L^3}+\|\phi\|_{L^\infty}\|\nabla^2 \boldsymbol{V}\|_{L^2}\big)\leqslant Cc_0c_2,\\
&\|\phi_t\|_{D^2}\leqslant C\|\boldsymbol{V}\|_{H^3} (\|\nabla\phi\|_{H^2}+\|\phi\|_{L^\infty}) \leqslant Cc_0c_3,
\end{align*}
combining the above together with $\eqref{li4}_2$ and \eqref{jizhu1},  for $0\leqslant t\leqslant T_1$,
\begin{equation*}\begin{aligned}
\|\phi_{tt}\|_{L^2}&\leqslant  C(\|\boldsymbol{V}_t\|_{L^2}\|\nabla\phi\|_{H^2}+\| \boldsymbol{V}\|_{H^3}\|\phi_t\|_{H^1}+\|\phi\|_{L^\infty}\|\nabla \boldsymbol{V}_t\|_{L^2})\leqslant Cc_0c_3^2,\\
\int^t_0 \|\phi_{tt}\|^2_{H^1}\text{d}s &\leqslant C \int_0^t\big( \| (\boldsymbol{V}\cdot\nabla\phi )_t\|_{H^1}^2+\| (\phi\diver \boldsymbol{V})_t\|_{H^1}^2\big)\text{d}s \leqslant  Cc_0^2c_3^4.
\end{aligned}\qedhere\end{equation*}
 \end{proof}

Third, we give the estimates of $\boldsymbol{\psi}$ and $h_t$.
\begin{lemma}\label{psi} For $0\leqslant  t\leqslant  T_1$, one has
\begin{align*}
\|\boldsymbol{\psi}(t)\|_{L^\infty\cap D^{1,3}\cap D^2}&\leqslant  C(c_0)+C(c_4)t^{1/2},\\
\|\boldsymbol{\psi}_t(t)\|_{H^1}^2+\|h_t(t)\|_{L^\infty}^2+
\int_0^t\big(\|\boldsymbol{\psi}_{tt}\|_{L^2}^2+\|h_{tt}\|_{L^6}^2\big)\text{d}s &\leqslant  C(c_4).
\end{align*}
\end{lemma}
\begin{proof} 
We divide the proof into two steps.

{\bf{1. Estimates of $\boldsymbol{\psi}$}.} It follows from the definition of $\boldsymbol{\psi}$ and $\eqref{li4}_2$ that 
\begin{equation}\label{psieq}
\boldsymbol{\psi}_t+\sum_{{\mathbf{k}}=1}^3 A_{\mathbf{k}}(\boldsymbol{V}) \partial_{\mathbf{k}}\boldsymbol{\psi}+ B( \boldsymbol{V}) \boldsymbol{\psi}+2\alpha a\delta h  \nabla  \diver \boldsymbol{V}  =\boldsymbol{0},
\end{equation}
where    $A_{\mathbf{k}}(\boldsymbol{V})=(a^{\mathbf{k}}_{ij})_{3\times 3}$ for  $i$, $j$, ${\mathbf{k}}=1, 2, 3$,
are symmetric  with
$a^{\mathbf{k}}_{ij}=V_{\mathbf{k}}$ for $i=j$, and otherwise   $a^{\mathbf{k}}_{ij}=0$, 
 and $B(\boldsymbol{V})=(\nabla \boldsymbol{V})^\top+(\delta-1)\diver \boldsymbol{V}\mathbb{I}_3$.  
Thus, integrating \eqref{psieq} along the particle path \eqref{2.34b}, one obtains, for $0\leqslant t\leqslant T_1$,
\begin{equation}\label{py1}
    \|\boldsymbol{\psi}\|_{L^{\infty}} \leqslant C\big(\|\boldsymbol{\psi}_0\|_{L^{\infty}}+\int_0^t \|g \nabla^2 \boldsymbol{V}\|_{L^{\infty}} \text{d} s\big) e^{\int_0^t C\|\boldsymbol{V}\|_{H^3} \text{d} s} \leqslant Cc_0.
\end{equation}
Here $\int_0^t\|g\nabla^2\boldsymbol{V}\|_{L^\infty}\text{d}s\leqslant Cc_4t^{1/2}$ follows from \eqref{jizhu1} and $H^2\hookrightarrow L^\infty$. Moreover, expanding $\nabla(g\nabla^2\boldsymbol{V})$ and $\nabla^2(g\nabla^2\boldsymbol{V})$, and using Lemma \ref{gh}, one obtains
\begin{align*}
\|h\nabla^3\boldsymbol{V}\|_{L^2\cap L^3}+\|h\nabla^4\boldsymbol{V}\|_{L^2}
&\leqslant  C\big(\|g\nabla^2\boldsymbol{V}\|_{H^2}+\|\nabla g\|_{L^\infty}\|\nabla^2\boldsymbol{V}\|_{H^1}
+\|\nabla^2g\|_{L^3}\|\nabla^2\boldsymbol{V}\|_{L^6}\big).
\end{align*}
For fixed $\eta$, $\nabla h\in C([0,T];H^2)$ by the proof of Lemma \ref{lem1}. Differentiating \eqref{psieq} once and twice in space, we write the transport terms in divergence form since ${A_{\mathbf{k}}(\boldsymbol{V})=V_{\mathbf{k}}\mathbb{I}_3}$. Applying Lemma \ref{lemma-lions} to each component of $\nabla\boldsymbol{\psi}$ and $\nabla^2\boldsymbol{\psi}$ with $p=3$ and $p=2$, respectively, and using \eqref{houmian}, \eqref{py1}, the above estimate and the H\"older inequality, one obtains
\[
\|\boldsymbol{\psi}(t)\|_{D^{1,3}\cap D^2}
\leqslant C(c_0)+C(c_4)\int_0^t\big(1+\|\boldsymbol{\psi}\|_{D^{1,3}\cap D^2}
+\|g\nabla^2\boldsymbol{V}\|_{H^2}+\|\boldsymbol{V}\|_{H^4}\big)\,\mathrm{d}s.
\]
Here the terms containing $\nabla^2\boldsymbol{V}\nabla\boldsymbol{\psi}$ are bounded in $L^2$ by $\|\nabla^2\boldsymbol{V}\|_{L^6}\|\nabla\boldsymbol{\psi}\|_{L^3}$. Thus, by \eqref{jizhu1} and the Gr\"onwall inequality,
\begin{equation}\label{2.26a}
\|\boldsymbol{\psi}\|_{D^{1,3}\cap D^2}\leqslant  C(c_0)+C(c_4)t^{1/2}.
\end{equation}
Second, \eqref{psieq}, \eqref{jizhu1} and \eqref{py1}--\eqref{2.26a} yield
\begin{align*}
\|\boldsymbol{\psi}_t\|_{H^1}
&\leqslant  C(c_4)\big(1+\|g\nabla^2\boldsymbol{V}\|_{H^1}\big)\leqslant  C(c_4),\\
\|\boldsymbol{\psi}_{tt}\|_{L^2}
&\leqslant  C(c_4)\big(1+\|g\nabla^2\boldsymbol{V}_t\|_{L^2}\big) \leqslant  C(c_4)\big(1+\|(g\nabla^2\boldsymbol{V})_t\|_{L^2}+\|g_t\|_{L^\infty}\big).
\end{align*}
In particular, $\|\boldsymbol{V}_t\cdot\nabla\boldsymbol{\psi}\|_{L^2}\leqslant \|\boldsymbol{V}_t\|_{L^6}\|\nabla\boldsymbol{\psi}\|_{L^3}$. We have also used \eqref{mhh1} and $\|h_t\nabla^2\boldsymbol{V}\|_{L^2}\leqslant \|h^{-1}h_t\|_{L^\infty}\|h\nabla^2\boldsymbol{V}\|_{L^2}$.

{\bf{2. Estimates of $h_t$.}} For fixed $\eta$, $h_t$ and $h_{tt}$ belong to $L^2$ for almost every $t$. Thus, by the Sobolev inequality,
\[
\|h_t\|_{L^\infty}\leqslant  C(\|h_t\|_{L^6}+\|\nabla h_t\|_{L^6})\leqslant  C\|\boldsymbol{\psi}_t\|_{H^1},\qquad
\|h_{tt}\|_{L^6}\leqslant  C\|\boldsymbol{\psi}_{tt}\|_{L^2}.
\]
This, together with \eqref{jizhu1}, completes the proof.
\end{proof}
\subsubsection{The estimates for $\Phi$}
Based on estimates of $\rho$ and $\phi$-related variables $h, \boldsymbol{\psi}$ in Lemmas \ref{gh}-\ref{psi}, 
 we now deduce the estimates of $\Phi$.

 \begin{lemma}\label{Phi}
 For any $0 \leqslant t \leqslant T_1$, 
\begin{align*}
\|\nabla \Phi(t)\|_{H^2}\leqslant Cc_0, \quad \big(\|\nabla \Phi_t\|_{H^1}+ \|\nabla \Phi_{tt}\|_{L^2}\big) (t)  \leqslant Cc_0c_2^2.
\end{align*}
 \end{lemma}
\begin{proof} 
We divide the proof into two steps.

{\textbf{1. Estimates of $\|\nabla \Phi\|_{H^2}$.}} 
Let $\varphi$ be a smooth cut-off function equal to one on $B_R$ and vanishing outside $B_{2R}$, with $|\nabla\varphi|\leqslant C/R$. Since $\Phi\in L^6$ and $\nabla\Phi\in L^2$, one has
\[
\|\Phi\nabla\varphi\|_{L^2}\leqslant C\|\Phi\|_{L^6(B_{2R}\setminus B_R)}\to0\quad\text{as } R\to\infty.
\]
Thus, multiplying $\eqref{li4}_4$ by $\varphi\Phi$, integrating over $\mathbb R^3$ and letting $R\to\infty$, one has
\begin{equation} 
\begin{aligned}
  \|\nabla \Phi\|_{L^2}^2
=&-4\pi G  \int    \rho  \Phi \text{d}\boldsymbol{x}  \leqslant C \|\rho\|_{L^{\frac65}}\| \Phi\|_{L^6}\leqslant C\|\rho\|_{L^1\cap L^\infty} \|\nabla \Phi\|_{L^2},
\end{aligned}
\end{equation}
which, together with Lemma \ref{2}, \eqref{jizhu1},  and the Young inequality, yields
\[
\|\nabla \Phi\|_{L^2}^2\leqslant Cc_0^2.
\]
Then, by the elliptic regularity estimates on $\eqref{li4}_4$, one has
\begin{align*}
 \|\Phi\|_{D^2} &
\leqslant C (\|\rho\|_{L^2}+\| \Phi\|_{D^1})\leqslant C(\|\rho\|_{L^1\cap L^\infty}+\|\nabla \Phi\|_{L^2})\leqslant Cc_0,\\*
 \| \Phi\|_{D^3} &
\leqslant C (\|\rho\|_{H^1}+\|\nabla \Phi\|_{H^1})\leqslant C (\|\rho\|_{L^1\cap L^\infty\cap D^1}+\|\nabla \Phi\|_{H^1})\leqslant Cc_0.
\end{align*}

{\textbf{2. Estimates of  $\|\nabla \Phi_t\|_{H^1}$ and $\|\nabla \Phi_{tt}\|_{L^2}$.}}  
By spherical symmetry, it follows from $\eqref{li4}_1$ and $\eqref{li4}_4$, as in \eqref{eq:miss}, that
\[
\nabla\Phi_t=-4\pi G\rho\boldsymbol V.
\]
Thus, by \eqref{jizhu1} and Lemma \ref{2}, one has
\begin{align*}
\|\nabla\Phi_t\|_{L^2}
&\leqslant C\|\rho\|_{L^\infty}\|\boldsymbol V\|_{L^2}\leqslant Cc_0c_1,\\
\|\nabla^2\Phi_t\|_{L^2}
&\leqslant C\big(\|\rho\|_{L^\infty}\|\nabla\boldsymbol V\|_{L^2}
+\|\nabla\rho\|_{L^2}\|\boldsymbol V\|_{L^\infty}\big)\leqslant Cc_0c_2,\\
\|\nabla\Phi_{tt}\|_{L^2}
&\leqslant C\big(\|\rho\|_{L^\infty}\|\boldsymbol V_t\|_{L^2}
+\|\rho_t\|_{L^2}\|\boldsymbol V\|_{L^\infty}\big)\leqslant Cc_0c_2^2,
\end{align*}
where we have used $\|\rho_t\|_{L^2}=\|\diver(\rho\boldsymbol V)\|_{L^2}\leqslant Cc_0c_2$.
\end{proof}

\subsubsection{The a priori estimates of $\boldsymbol{U}$.}
Based on Lemmas \ref{gh}--\ref{Phi},  we give the estimates of $\boldsymbol{U}$. For simplicity, denote
\[
\mathbb{F}=-\boldsymbol{V}\cdot \nabla \boldsymbol{V} -\nabla \phi +(2\alpha)^{-1}\boldsymbol{\psi} \cdot Q(\boldsymbol{V})-\nabla \Phi,
\]
then by Lemmas \ref{gh}--\ref{Phi}, the product rule and \eqref{jizhu1}, we have
\begin{align*}
&\|\mathbb{F}(t)\|_{H^2}+\|\mathbb{F}_t(t)\|_{L^2}\leqslant  C(c_4), \qquad \|\mathbb{F}_t\|_{H^1}\leqslant  C(c_4)(1+\|\boldsymbol{V}_t\|_{D^2}),\\
&\|\mathbb{F}_{tt}\|_{L^2}\leqslant  C(c_4)\big(1+\|\boldsymbol{V}_t\|_{D^2}+\|\boldsymbol{V}_{tt}\|_{L^2}
+\|\sqrt g\nabla \boldsymbol{V}_{tt}\|_{L^2} +\|\boldsymbol{\psi}_{tt}\|_{L^2}+\|\phi_{tt}\|_{H^1}\big).
\end{align*}
For example,
\[
\|\nabla\boldsymbol{\psi}_t\cdot Q(\boldsymbol{V})\|_{L^2}\leqslant  C\|\nabla\boldsymbol{\psi}_t\|_{L^2}\|\nabla\boldsymbol{V}\|_{L^\infty},\quad \|\boldsymbol{\psi}_t\cdot Q(\boldsymbol{V}_t)\|_{L^2}\leqslant  C\|\boldsymbol{\psi}_t\|_{L^6}\|\nabla\boldsymbol{V}_t\|_{L^3}.
\]
Also, $\|\boldsymbol{V}_t\cdot\nabla\boldsymbol{V}_t\|_{L^2}\leqslant \|\boldsymbol{V}_t\|_{L^6}\|\nabla\boldsymbol{V}_t\|_{L^3}$. The terms involving $\nabla\boldsymbol{V}_{tt}$ are estimated by using $g^{-1}\leqslant Cc_0$ from Lemma \ref{gh}. As $\boldsymbol{V}(0)=\boldsymbol{U}_0$, one has $\|\mathbb{F}(0)\|_{H^1}\leqslant C(c_0)$ by \eqref{houmian}. Thus, integrating $\mathbb{F}_t$ in time and using the Cauchy--Schwarz inequality and \eqref{jizhu1}, one gets
\[
\|\mathbb{F}(t)\|_{H^1}\leqslant  C(c_0)+C(c_4)t^{1/2},\quad
\int_0^t(\|\mathbb{F}_t\|_{H^1}^2+s\|\mathbb{F}_{tt}\|_{L^2}^2)\text{d}s\leqslant  C(c_4).
\]
In the following lemmas we take $T_1\leqslant  1$ and decrease it, if necessary, by a quantity depending only on $c_4$ and the fixed parameters.

\begin{lemma}\label{4}
For $0\leqslant  t\leqslant  T_1$, one has
\begin{align*}
&(\|\boldsymbol{U}\|_{H^2}^2+\|\sqrt h\nabla \boldsymbol{U}\|_{L^2}^2+\|\boldsymbol{U}_t\|_{L^2}^2+\|h\nabla^2\boldsymbol{U}\|_{L^2}^2)(t)\\*
&\quad{}+\int_0^t\|\sqrt h\nabla \boldsymbol{U}_t\|_{L^2}^2\text{d}s \leqslant  C(c_0)+C(c_4)t^{1/2}.
\end{align*}
\end{lemma}
\begin{proof}
We divide the proof into three steps.

\textbf{1. Estimate of $\|\boldsymbol{U}\|_{L^2}$.} Multiplying $\eqref{li4}_3$ by $\boldsymbol{U}$ and integrating over $\mathbb{R}^3$, one gets
\begin{align*}
&\frac12\frac{\text{d}}{\text{d}t}\|\boldsymbol{U}\|_{L^2}^2+
a\alpha\|\sqrt h\nabla \boldsymbol{U}\|_{L^2}^2+a(\alpha+\beta)\|\sqrt h\diver \boldsymbol{U}\|_{L^2}^2\\*
&=\int\big(\mathbb{F}-a\alpha(\nabla h\cdot\nabla)\boldsymbol{U}-a(\alpha+\beta)\nabla h\,\diver \boldsymbol{U}\big)\cdot\boldsymbol{U}\,\text{d}\boldsymbol{x}\\*
&\leqslant  C(c_4)(1+\|\boldsymbol{U}\|_{L^2}^2)+\frac{a\alpha}2\|\sqrt h\nabla \boldsymbol{U}\|_{L^2}^2.
\end{align*}
Thus, by the Gr\"onwall inequality,
\begin{equation}\label{zhu5}
\|\boldsymbol{U}(t)\|_{L^2}^2+\int_0^t\|\sqrt h\nabla \boldsymbol{U}\|_{L^2}^2\text{d}s\leqslant  C(c_0)+C(c_4)t.
\end{equation}

\textbf{2. Estimate of $\|\nabla \boldsymbol{U}\|_{L^2}$.} First, multiplying $\eqref{li4}_3$ by $\boldsymbol{U}_t$ and integrating over $\mathbb{R}^3$, one has
\begin{align*}
&\frac a2\frac{\text{d}}{\text{d}t}
\big(\alpha\|\sqrt h\nabla \boldsymbol{U}\|_{L^2}^2+(\alpha+\beta)\|\sqrt h\diver \boldsymbol{U}\|_{L^2}^2\big)+\|\boldsymbol{U}_t\|_{L^2}^2\\*
&=\int\big(\mathbb{F}-a\alpha(\nabla h\cdot\nabla)\boldsymbol{U}-a(\alpha+\beta)\nabla h\,\diver \boldsymbol{U}\big)\cdot\boldsymbol{U}_t\,\text{d}\boldsymbol{x}\\*
&\quad+\frac a2\int h_t\big(\alpha|\nabla \boldsymbol{U}|^2+(\alpha+\beta)|\diver \boldsymbol{U}|^2\big)\text{d}\boldsymbol{x}\\
&\leqslant  \frac12\|\boldsymbol{U}_t\|_{L^2}^2+C(c_4)(1+\|\sqrt h\nabla \boldsymbol{U}\|_{L^2}^2),
\end{align*}
which, together with \eqref{houmian} and the Gr\"onwall inequality, implies that
\begin{equation}\label{shan1}
\|\sqrt h\nabla \boldsymbol{U}(t)\|_{L^2}^2+\int_0^t\|\boldsymbol{U}_t\|_{L^2}^2\text{d}s \leqslant  C(c_0)+C(c_4)t.
\end{equation}
Second, it follows from the definition of the Lam\'e operator $L$ and $\eqref{li4}_3$ that
\begin{equation}\label{xintuo}
a L(h \boldsymbol{U})
=\mathbb{F}-\boldsymbol{U}_t -\Lambda(\boldsymbol{\psi},\boldsymbol{U}),
\end{equation}
where, by $a\nabla h=\frac{\delta-1}{2\alpha\delta}\boldsymbol{\psi}$,
\[
\Lambda(\boldsymbol{\psi},\boldsymbol{U})=\frac{\delta-1}{2\alpha\delta}\Big(\alpha\big(2(\boldsymbol{\psi}\cdot\nabla)\boldsymbol{U}+\boldsymbol{U}\diver \boldsymbol{\psi}\big) +(\alpha+\beta)\big(\boldsymbol{\psi}\diver \boldsymbol{U}+\nabla(\boldsymbol{\psi}\cdot\boldsymbol{U})\big)\Big).
\]
Thus, by Lemma \ref{zhenok}, the H\"older and Sobolev inequalities,
\begin{equation}\label{gai11}
\begin{aligned}
\|h\boldsymbol{U}\|_{D^2}+\|h\nabla^2\boldsymbol{U}\|_{L^2}
&\leqslant  C\big(\|\mathbb{F}\|_{L^2}+\|\boldsymbol{U}_t\|_{L^2}+\|\boldsymbol{\psi}\|_{L^\infty}\|\nabla \boldsymbol{U}\|_{L^2}
+\|\nabla\boldsymbol{\psi}\|_{L^3}\|\boldsymbol{U}\|_{L^6}\big)\\
&\leqslant  C\|\boldsymbol{U}_t\|_{L^2}+C(c_0)+C(c_4)t^{1/2}.
\end{aligned}
\end{equation}
\textbf{3. Estimate of $\|\boldsymbol{U}\|_{D^2}$.} First, applying $\partial_t$ to $(\ref{li4})_3$ yields
\begin{equation}\label{zhu7}
\boldsymbol{U}_{tt}+a h L\boldsymbol{U}_t=\mathbb{F}_t-a h_t L\boldsymbol{U}.
\end{equation}
Second, multiplying \eqref{zhu7} by $\boldsymbol{U}_t$ and integrating over $\mathbb{R}^3$, one gets from \eqref{mhh1}, \eqref{gai11} and the Young inequality that
\begin{align*}
&\frac12\frac{\text{d}}{\text{d}t}\|\boldsymbol{U}_t\|_{L^2}^2+a\alpha\|\sqrt h\nabla \boldsymbol{U}_t\|_{L^2}^2\\
&\leqslant  C\big(\|\mathbb{F}_t\|_{L^2}+\|h^{-1}h_t\|_{L^\infty}\|h\nabla^2\boldsymbol{U}\|_{L^2}
+\|h^{-1/2}\nabla h\|_{L^\infty}\|\sqrt h\nabla \boldsymbol{U}_t\|_{L^2}\big)\|\boldsymbol{U}_t\|_{L^2}\\
&\leqslant  \frac{a\alpha}2\|\sqrt h\nabla \boldsymbol{U}_t\|_{L^2}^2+C(c_4)(1+\|\boldsymbol{U}_t\|_{L^2}^2).
\end{align*}
Integrating the above over $(\tau,t)$ $(0<\tau<t)$ yields
\begin{equation}\label{zhu13}
\|\boldsymbol{U}_t(t)\|_{L^2}^2+a\alpha\int_\tau^t\|\sqrt h\nabla \boldsymbol{U}_t\|_{L^2}^2\text{d}s
\leqslant  \|\boldsymbol{U}_t(\tau)\|_{L^2}^2+C(c_4)\int_0^t(1+\|\boldsymbol{U}_t\|_{L^2}^2)\text{d}s.
\end{equation}
Notice that, by Lemma \ref{lem1} and \eqref{houmian},
$\lim_{\tau\to0}\|\boldsymbol{U}_t(\tau)\|_{L^2}=\|\mathbb{F}(0)-ag_2^\eta\|_{L^2}\leqslant  C(c_0)$.
Letting $\tau\to0$ in \eqref{zhu13}, one obtains
\begin{equation}\label{zhu14}
\|\boldsymbol{U}_t(t)\|_{L^2}^2+\int_0^t\|\sqrt h\nabla \boldsymbol{U}_t\|_{L^2}^2\text{d}s\leqslant  C(c_0)+C(c_4)t.
\end{equation}
It follows from \eqref{gai11}, \eqref{zhu14} and Lemma \ref{gh} that
\begin{equation}\label{zhu14we}
\|h\boldsymbol{U}\|_{D^2}+\|h\nabla^2\boldsymbol{U}\|_{L^2}+\|\boldsymbol{U}\|_{D^2}\leqslant  C(c_0)+C(c_4)t^{1/2}.
\end{equation}
Moreover, applying one spatial derivative to \eqref{xintuo}, one gets
\begin{equation}\label{jiabiao}
\begin{aligned}
&\|h\boldsymbol{U}\|_{D^3}+\|h\nabla^3\boldsymbol{U}\|_{L^2}+\|h\nabla^2\boldsymbol{U}\|_{D^1}\\
&\leqslant  C\big(\|(\mathbb{F},\boldsymbol{U}_t)\|_{D^1}+\|\boldsymbol{\psi}\|_{L^\infty}\|\boldsymbol{U}\|_{D^2}
+\|\nabla\boldsymbol{\psi}\|_{L^3}\|\nabla \boldsymbol{U}\|_{L^6}+\|\boldsymbol{\psi}\|_{D^2}\|\boldsymbol{U}\|_{L^\infty}\big)\\
&\leqslant  C\|\boldsymbol{U}_t\|_{D^1}+C(c_0)+C(c_4)t^{1/2}.
\end{aligned}
\end{equation}
The proof is completed.
\end{proof}

\begin{lemma}\label{5zx} For $0\leqslant  t\leqslant  T_1$, one has
\begin{align*}
&(\|\boldsymbol{U}\|_{D^3}^2+\|\sqrt h\nabla \boldsymbol{U}_t\|_{L^2}^2+\|h\nabla^2\boldsymbol{U}\|_{D^1}^2)(t)\\
&+\int_0^t\big(\|\boldsymbol{U}_{tt}\|_{L^2}^2+\|h\nabla^2\boldsymbol{U}_t\|_{L^2}^2+
\|(h\nabla^2\boldsymbol{U})_t\|_{L^2}^2+\|h\nabla^2\boldsymbol{U}\|_{D^2}^2+\|\boldsymbol{U}\|_{D^4}^2\big)\text{d}s\\
&\leqslant  C(c_0)+C(c_4)t^{1/2}.
\end{align*}
\end{lemma}
\begin{proof}
We divide the proof into two steps.

\textbf{1. Estimates of $\|\boldsymbol{U}_t\|_{D^1}$.} Multiplying \eqref{zhu7} by $\boldsymbol{U}_{tt}$ and integrating over $\mathbb{R}^3$, one has
\begin{align*}
&\frac a2\frac{\text{d}}{\text{d}t}
\big(\alpha\|\sqrt h\nabla \boldsymbol{U}_t\|_{L^2}^2+(\alpha+\beta)\|\sqrt h\diver \boldsymbol{U}_t\|_{L^2}^2\big)+\|\boldsymbol{U}_{tt}\|_{L^2}^2\\*
&=\int\big(\mathbb{F}_t-ah_tL\boldsymbol{U}-a\alpha(\nabla h\cdot\nabla)\boldsymbol{U}_t-a(\alpha+\beta)\nabla h\,\diver \boldsymbol{U}_t\big)\cdot\boldsymbol{U}_{tt}\,\text{d}\boldsymbol{x}\\*
&\quad+\frac a2\int h_t\big(\alpha|\nabla \boldsymbol{U}_t|^2+(\alpha+\beta)|\diver \boldsymbol{U}_t|^2\big)\text{d}\boldsymbol{x}\\
&\leqslant  \frac12\|\boldsymbol{U}_{tt}\|_{L^2}^2+C(c_4)(1+\|\sqrt h\nabla \boldsymbol{U}_t\|_{L^2}^2).
\end{align*}
Integrating the above over $(\tau,t)$ yields
\begin{equation}\label{zhu22g}
\begin{aligned}
&\|\sqrt h\nabla \boldsymbol{U}_t(t)\|_{L^2}^2+\int_\tau^t\|\boldsymbol{U}_{tt}\|_{L^2}^2\text{d}s\\
&\leqslant  C\|\sqrt h\nabla \boldsymbol{U}_t(\tau)\|_{L^2}^2+C(c_4)\int_0^t(1+\|\sqrt h\nabla \boldsymbol{U}_t\|_{L^2}^2)\text{d}s.
\end{aligned}
\end{equation}
Applying the first inequality of \eqref{gai11} at $t=0$ with $ah_0L\boldsymbol{U}_0=ag_2^\eta$, one has
\[
\|h_0\nabla^2\boldsymbol{U}_0\|_{L^2}+\|\sqrt{h_0}\nabla \boldsymbol{U}_0\|_{L^6}
\leqslant  C(c_0),
\]
where we applied the Sobolev inequality to $\sqrt{h_0}\nabla\boldsymbol{U}_0$ and used $\|\nabla\sqrt{h_0}\|_{L^6}\|\nabla \boldsymbol{U}_0\|_{L^3}\leqslant  C(c_0)$.
Thus, by $\boldsymbol{U}_t\in C([0,T];H^1)$ and $h\in C([0,T];L^\infty)$ for fixed $\eta$, $\boldsymbol{V}(0)=\boldsymbol{U}_0$, and \eqref{houmian},
\begin{equation}\label{zhu15vbwsx}
\begin{aligned}
&\lim_{\tau\to0}\|\sqrt h\nabla \boldsymbol{U}_t(\tau)\|_{L^2}
=\|\sqrt{h_0}\nabla \mathbb{F}(0)-ag_3^\eta\|_{L^2}\\
&\leqslant  C(c_0)+C\|\nabla\boldsymbol{\psi}_0\|_{L^3}\|\sqrt{h_0}\nabla \boldsymbol{U}_0\|_{L^6} +C\|(\boldsymbol{U}_0,\boldsymbol{\psi}_0)\|_{L^\infty}\|\sqrt{h_0}\nabla^2\boldsymbol{U}_0\|_{L^2}\leqslant  C(c_0).
\end{aligned}
\end{equation}
Letting $\tau\to0$ in \eqref{zhu22g} and using the Gr\"onwall inequality, one gets
\begin{equation}\label{zhu22wsx}
\|\sqrt h\nabla \boldsymbol{U}_t(t)\|_{L^2}^2+\int_0^t\|\boldsymbol{U}_{tt}\|_{L^2}^2\text{d}s\leqslant  C(c_0)+C(c_4)t.
\end{equation}
This, together with \eqref{jiabiao}, gives the desired estimates of $\|h\nabla^2\boldsymbol{U}\|_{D^1}$ and $\|\boldsymbol{U}\|_{D^3}$.

\textbf{2. Estimates of $\|\boldsymbol{U}\|_{D^4}$.} By \eqref{zhu7} and the same argument as in \eqref{gai11}, one has
\begin{equation}\label{gaijia1}
\begin{aligned}
\|h\nabla^2\boldsymbol{U}_t\|_{L^2}+\|(h\nabla^2\boldsymbol{U})_t\|_{L^2}
&\leqslant  C\big(\|\boldsymbol{U}_{tt}\|_{L^2}+\|\mathbb{F}_t\|_{L^2}
+\|h^{-1}h_t\|_{L^\infty}\|h\nabla^2\boldsymbol{U}\|_{L^2}\\
&\quad+\|\boldsymbol{\psi}\|_{L^\infty\cap D^{1,3}}\|\boldsymbol{U}_t\|_{D^1}\big)
\leqslant  C\|\boldsymbol{U}_{tt}\|_{L^2}+C(c_4).
\end{aligned}
\end{equation}
For $|\boldsymbol{\varsigma}|=2$, it follows from $\eqref{li4}_3$ that
\[
\begin{aligned}
aL(h\partial^{\boldsymbol{\varsigma}}\boldsymbol{U})
={}&\partial^{\boldsymbol{\varsigma}}(\mathbb{F}-\boldsymbol{U}_t)
-\Lambda(\boldsymbol{\psi},\partial^{\boldsymbol{\varsigma}}\boldsymbol{U})-a\big(\partial^{\boldsymbol{\varsigma}}(hL\boldsymbol{U})-hL\partial^{\boldsymbol{\varsigma}}\boldsymbol{U}\big).
\end{aligned}
\]
The last two terms contain only the products of $\nabla h$ and $\nabla^3\boldsymbol{U}$, or of $\nabla^2h$ and $\nabla^2\boldsymbol{U}$. Hence, by Lemma \ref{zhenok}, \eqref{2.34d} and \eqref{gaijia1}, one obtains
\begin{equation}\label{gaijia1SD}
\begin{aligned}
&\|h\nabla^2\boldsymbol{U}\|_{D^2}+\|h\nabla^4\boldsymbol{U}\|_{L^2} \leqslant  C\big(\|(\mathbb{F},\boldsymbol{U}_t)\|_{D^2}+\|\nabla h\|_{L^\infty}\|\boldsymbol{U}\|_{D^3}\\
&\quad{}+\|\nabla^2h\|_{L^3}\|\nabla^2\boldsymbol{U}\|_{L^6}\big)
\leqslant  C(c_0)\|\boldsymbol{U}_{tt}\|_{L^2}+C(c_4).
\end{aligned}
\end{equation}
Notice that the coefficient of $\|\boldsymbol{U}_{tt}\|_{L^2}$ in \eqref{gaijia1SD} depends only on $c_0$ and the fixed parameters, since $\|\boldsymbol{U}_t\|_{D^2}\leqslant 2c_0\|h\nabla^2\boldsymbol{U}_t\|_{L^2}$. Integrating the squares of \eqref{gaijia1}--\eqref{gaijia1SD} over $(0,t)$ and using \eqref{2.34d} and \eqref{zhu22wsx} complete the proof.
\end{proof}

Now we give the estimates of $t^{1/2}\|\boldsymbol{U}\|_{D^4}$.
\begin{lemma}\label{5} For $0< t\leqslant  T_1$,
\begin{align*}
&t\big(\|\boldsymbol{U}_t\|_{D^2}^2+\|\boldsymbol{U}\|_{D^4}^2+\|\boldsymbol{U}_{tt}\|_{L^2}^2\big)(t)\\*
&\quad{}+\int_0^t s\big(\|\sqrt h\nabla \boldsymbol{U}_{tt}\|_{L^2}^2+\|\boldsymbol{U}_t\|_{D^3}^2\big)\text{d}s \leqslant  C(c_0)+C(c_4)t^{1/2}.
\end{align*}
 \end{lemma}

\begin{proof}
We divide the proof into two steps.

{\textbf{1. Estimates of $\|\boldsymbol{U}_{tt}\|_{L^2}$.}} 
Applying $\partial_t$ to (\ref{zhu7}) yields
\begin{equation}\label{zhu25}
\boldsymbol{U}_{ttt}+a h L\boldsymbol{U}_{tt}=\mathbb{F}_{tt}-ah_{tt}L\boldsymbol{U} -2ah_{t}L\boldsymbol{U}_t.
\end{equation}
By Lemmas \ref{lem1} and \ref{triple}, we may argue first on $[\tau,t]$ with $\tau>0$. Multiplying \eqref{zhu25} by $s\boldsymbol{U}_{tt}$ and integrating over $(\tau,t)\times \mathbb{R}^3$, one has, by the H\"older and Young inequalities,
\begin{align*}
&t\|\boldsymbol{U}_{tt}(t)\|_{L^2}^2+a\alpha\int_\tau^t s\|\sqrt h\nabla \boldsymbol{U}_{tt}\|_{L^2}^2\text{d}s \leqslant  \tau\|\boldsymbol{U}_{tt}(\tau)\|_{L^2}^2+\int_\tau^t(1+C(c_4)s)\|\boldsymbol{U}_{tt}\|_{L^2}^2\text{d}s\\
&\quad+C\int_\tau^t s\big(\|\mathbb{F}_{tt}\|_{L^2}+\|h_{tt}\|_{L^6}\|\nabla^2\boldsymbol{U}\|_{L^3}
+\|h^{-1}h_t\|_{L^\infty}\|h\nabla^2\boldsymbol{U}_t\|_{L^2}\big)\|\boldsymbol{U}_{tt}\|_{L^2}\text{d}s.
\end{align*}
By the Cauchy--Schwarz inequality with weight $s$, it follows from Lemmas \ref{psi} and \ref{5zx} and the estimate of $\mathbb{F}_{tt}$ that the last integral is bounded by
\[
C(c_4)\Big(\int_0^t s\|\boldsymbol{U}_{tt}\|_{L^2}^2\text{d}s\Big)^{1/2}\leqslant  C(c_4)t^{1/2}.
\]
By \eqref{zhu22wsx} and Lemma \ref{bjr}, there exists a sequence $s_k\to0$ such that
$s_k\|\boldsymbol{U}_{tt}(s_k)\|_{L^2}^2\to0$. Letting $\tau=s_k\to0$ in the above inequality yields
\begin{equation}\label{zhu30qq}
t\|\boldsymbol{U}_{tt}(t)\|_{L^2}^2+\int_0^t s\|\sqrt h\nabla \boldsymbol{U}_{tt}\|_{L^2}^2\text{d}s\leqslant  C(c_0)+C(c_4)t^{1/2}.
\end{equation}
\textbf{2. Estimates of $\|\boldsymbol{U}_t\|_{D^2}$.} By \eqref{gaijia1}--\eqref{gaijia1SD} and \eqref{zhu30qq},
\begin{equation}\label{dada}
t\big(\|\boldsymbol{U}_t\|_{D^2}^2+\|\boldsymbol{U}\|_{D^4}^2\big)(t)\leqslant  C(c_0)+C(c_4)t^{1/2}.
\end{equation}
The estimates hold for every $t>0$ by weak lower semicontinuity, since $(\boldsymbol U,\boldsymbol U_t,\boldsymbol U_{tt})$ is continuous in $H^3\times H^1\times L^2$ on each $[\tau,T_1]$ with $\tau>0$. At $t=0$ the time-weighted terms are understood by taking the right limit. Indeed, the integrals on the right-hand side of the energy inequality in Step \textbf{1} tend to zero with $t$, and then we use \eqref{gaijia1}--\eqref{gaijia1SD}.
Similarly, applying \eqref{jiabiao} to \eqref{zhu7}, one gets
\begin{align*}
\|h\nabla^3\boldsymbol{U}_t\|_{L^2}
&\leqslant  C\|\nabla \boldsymbol{U}_{tt}\|_{L^2}
+C(c_4)(1+\|\boldsymbol{V}_t\|_{D^2}+\|\boldsymbol{U}_t\|_{D^2}).
\end{align*}
Here $\|\nabla h_t L\boldsymbol{U}\|_{L^2}\leqslant  C\|\boldsymbol{\psi}_t\|_{L^6}\|\nabla^2\boldsymbol{U}\|_{L^3}$ and $\|h_t\nabla L\boldsymbol{U}\|_{L^2}\leqslant  C\|h_t\|_{L^\infty}\|\boldsymbol{U}\|_{D^3}$. Squaring the above, multiplying by $s$ and integrating over $(0,t)$, the conclusion follows from \eqref{2.34d}, \eqref{jizhu1}, Lemma \ref{5zx} and \eqref{zhu30qq}.
\end{proof}

In particular, $\int_0^t\|h_t\|_{L^\infty}^2\text{d}s\leqslant C(c_4)t$ by Lemma \ref{psi}. Thus, by Lemmas \ref{gh}--\ref{5}, each left-hand side in \eqref{jizhu1}, with $(\boldsymbol{V},g)$ replaced by $(\boldsymbol{U},h)$, is bounded by $C(c_0)+C(c_4)t^{1/2}$ over $[0,t]$, $0<t\leqslant  T_1$.
Including also the bounds for the initial iterate in \eqref{zheng6} below, we first choose $c_4$ large enough, and then take $T^*$ small enough so that $T_1=T^*$ and
\begin{equation}\label{dingyi45}
 c_1=c_2=c_3=c_4,\qquad 4C(c_0)\leqslant  c_4,\qquad C(c_4)(T^*)^{1/2}\leqslant 1.
\end{equation}
Here $C(c_0)$ and $C(c_4)$ are taken large enough to cover all the preceding estimates, with $C(c_0)\geqslant c_0$. Thus \eqref{jizhu1} holds for $(\boldsymbol{U},h)$. Moreover, for $0\leqslant  t\leqslant  T^*$, we have
\begin{align}
(\| \boldsymbol{U}\|^2_{H^1}+\|\sqrt{h}\nabla \boldsymbol{U}\|^2_{L^2})(t)+\int_{0}^{t} \big( \| \boldsymbol{U}\|^2_{D^2}+\|\boldsymbol{U}_t\|^2_{L^2}+\|h_t\|_{L^\infty}^2\big) \text{\rm d}s \leqslant c_1^2,\nonumber\\
\big(\|\boldsymbol{U}\|^2_{D^2}+\|\boldsymbol{U}_t\|^2_{L^2}+\|h \nabla^2 \boldsymbol{U}\|^2_{L^2}\big)(t)+\int_{0}^{t} \big( \|\boldsymbol{U}\|^2_{D^3}+\|\boldsymbol{U}_t\|^2_{D^1}\big)\text{\rm d}s \leqslant c_2^2,\nonumber\\
 (\|\boldsymbol{U}\|^2_{D^3}+\|\boldsymbol{U}_t\|^2_{D^1}+\|h\nabla^2 \boldsymbol{U}\|^2_{D^1})(t)+\int_{0}^{t} (\|\boldsymbol{U}_{tt}\|^2_{L^2}+\|\boldsymbol{U}_t\|^2_{D^{2}})\ \text{\rm d}s\leqslant  c_3^2, \nonumber\\
\int_{0}^{t}\big(\|\boldsymbol{U}\|^2_{D^{4}}+\|h\nabla^2 \boldsymbol{U}\|^2_{D^2}+\|(h\nabla^2 \boldsymbol{U})_t\|^2_{L^2}\big) \text{\rm d}s\leqslant c_3^2,  \nonumber\\
t\big(\|\boldsymbol{U}_t\|^2_{ D^2}+\|\boldsymbol{U}\|^2_{D^4}+\|\boldsymbol{U}_{tt}\|^2_{L^2}\big)(t)+\int_{0}^{t}s\big(\|\sqrt{h}\nabla \boldsymbol{U}_{tt}\|^2_{L^2}+\|\boldsymbol{U}_t\|^2_{D^3}\big)\ \text{\rm d}s\leqslant  c_4^2,\label{jkk}\\
\|\sqrt h\nabla\boldsymbol{U}_t\|_{L^2}^2+\|\nabla h\|_{L^\infty\cap D^{1,3}\cap D^2}^2+
\int_0^t\|h\nabla^2\boldsymbol{U}_t\|_{L^2}^2\text{d}s \leqslant  C(c_4),\nonumber\\
	(\|\phi\|^2_{L^\infty \cap D^1\cap D^3}  +\|\phi_t\|_{H^2}^2  +\|\phi_{tt}\|_{L^2}^2+\| \boldsymbol{\psi}\|^2_{L^\infty\cap D^{1,3}\cap D^{2} }+  \|\boldsymbol{\psi}_t\|^2_{H^1})(t)\leqslant C(c_4),\nonumber\\
	   h^{-1}(t,\boldsymbol{x})<c_1,\quad  C^{-1}\leqslant gh^{-1}(t,\boldsymbol{x})\leqslant  C,\nonumber\\
 \|\rho\|_{L^1\cap L^\infty}^2+\|\nabla \rho\|_{L^2}^2+\|h^{-1}h_t(t) \|_{L^\infty}^2 +\int_0^t  (\|\boldsymbol{\psi}_{tt}\|^2_{L^2} +\|\phi_{tt}\|^2_{H^1} ){\rm{d}}s  \leqslant C(c_4),\nonumber\\
\big(\|\nabla \Phi\|_{H^2}^2  +\|\nabla \Phi_t\|_{H^1}^2+ \|\nabla \Phi_{tt}\|_{L^2}^2\big) (t)  \leqslant C(c_4).\nonumber
\end{align}
\filbreak
\subsection{Nonlinear approximate solutions for fixed $\eta$} 
\begin{samepage}
Taking $\boldsymbol{V}=\boldsymbol{U}^\eta$ in \eqref{li4}, one obtains the following nonlinear problem. For fixed $0<\eta<1$, we now prove the local existence and uniqueness of classical solutions to this problem by using the uniform estimates obtained in \S\ref{apri}.
\begin{equation}\label{noli4}\left\{
\begin{aligned}
\displaystyle
&\rho^{\eta}_t+\boldsymbol{U}^\eta \cdot \nabla \rho^{\eta} +\rho^{\eta} \diver \boldsymbol{U}^\eta=0,\\[3pt]
&\phi^{\eta}_t+\boldsymbol{U}^\eta \cdot \nabla \phi^\eta +(\gamma-1)\phi^\eta  \diver \boldsymbol{U}^\eta=0,\\[3pt]
\displaystyle
&\boldsymbol{U}^{\eta}_t+\boldsymbol{U}^\eta\cdot \nabla \boldsymbol{U}^\eta  + \nabla \phi^{\eta} +a h^{\eta}  L \boldsymbol{U}^{\eta} =(2\alpha)^{-1}\boldsymbol{\psi}^{\eta} \cdot Q(\boldsymbol{U}^\eta )-\nabla \Phi^{\eta},\\[3pt]
&\Delta\Phi^{\eta} =4\pi G \rho^{\eta},\qquad h^{\eta}=(\phi^\eta)^{2e},\quad  \boldsymbol{\psi}^{\eta}=\frac{2\alpha a\delta}{\delta-1}\nabla h^\eta,\\
&(\rho^{\eta}, \phi^\eta, \boldsymbol{U}^{\eta})(0,\boldsymbol{x})=(\rho_0^\eta, \phi_0^\eta,\boldsymbol{U}^\eta_0)(\boldsymbol{x}) =  (\rho_0,\frac{A\gamma}{\gamma-1}\rho^{\gamma-1}_0+\eta, \boldsymbol{U}_0   )(\boldsymbol{x})    \ 
 \text{for }   \boldsymbol{x}\in \mathbb{R}^3,\\[3pt]
\displaystyle
&(\rho^{\eta},\phi^\eta, \boldsymbol{U}^{\eta}, \Phi^{\eta})(t,\boldsymbol{x})\rightarrow (0,\eta, \boldsymbol{0}, 0)\quad \text{as}\quad  |\boldsymbol{x}|\rightarrow   \infty\quad \ \text{for} \quad \ t\geqslant 0.
 \end{aligned}\right.
\end{equation}
\end{samepage}
\begin{theorem}\label{th1zx} Let \eqref{10000} hold, $\gamma>1$, $0<\delta <1$, $G\in\mathbb R$, $0<\eta<1$, and let the spherically symmetric data $(\rho_0,\boldsymbol{U}_0)$ satisfy \eqref{th78}--\eqref{th78zx}. Then there exist a  $T_*>0$ and a unique classical solution
$(\rho^\eta,\phi^\eta,\boldsymbol U^\eta,\Phi^\eta)$ in $[0,T_*]\times\mathbb R^3$ to problem \eqref{noli4} satisfying \eqref{reggh}. Moreover, under \eqref{houmian}, the estimates in \eqref{jkk} hold with $g=h^\eta$ and $T^*$ replaced by $T_*$. Both $T_*$ and the constants in \eqref{jkk} are independent of $\eta$.
\end{theorem}

\begin{proof} We divide the proof into two steps.
For simplicity, we omit the superscript $\eta$ for the solution in the following proof.

{\bf{1. Existence.}} First, set $h^0=h_0^\eta$ and let $\boldsymbol{U}^0$ solve
\begin{equation}\label{zheng6}
\boldsymbol{U}_t^0+ah^0L\boldsymbol{U}^0=\boldsymbol{0},\qquad
\boldsymbol{U}^0(0,\boldsymbol{x})=\boldsymbol{U}_0(\boldsymbol{x}),\qquad \boldsymbol{U}^0\to\boldsymbol{0}\quad\text{as } |\boldsymbol{x}|\to\infty.
\end{equation}
For fixed $\eta$, the existence follows as in Lemma \ref{lem1}. Since
$\boldsymbol{U}^0_t(0)=-ag_2^\eta$ and $\sqrt{h^0}\nabla \boldsymbol{U}_t^0(0)=-ag_3^\eta$, the proofs of Lemmas \ref{4}--\ref{5} apply directly with $\mathbb{F}=0$ and $h_t^0=0$. Thus \eqref{jizhu1} holds for $(\boldsymbol{U}^0,h^0)$ on $[0,T^*]$. Here the constants in \eqref{dingyi45} have been chosen to include these bounds. In particular, the choice of $T^*$ is independent of $\eta$.
Inductively, given $(\boldsymbol{U}^k,h^k)$ for $k\geqslant0$, define $(\rho^{k+1},\phi^{k+1},\boldsymbol{U}^{k+1},\Phi^{k+1})$ by solving
\begin{equation}\label{li6}\left\{
\begin{aligned}
&\rho^{k+1}_t+\boldsymbol{U}^{k}\cdot \nabla \rho^{k+1}+\rho^{k+1}\diver \boldsymbol{U}^{k}=0,\\[3pt]
&\phi^{k+1}_t+\boldsymbol{U}^{k}\cdot \nabla \phi^{k+1}+(\gamma-1)\phi^{k+1}\diver \boldsymbol{U}^{k}=0,\\[3pt]
&\boldsymbol{U}^{k+1}_t+\boldsymbol{U}^{k}\cdot\nabla \boldsymbol{U}^{k} +\nabla \phi^{k+1}+a h^{k+1}L\boldsymbol{U}^{k+1}=(2\alpha)^{-1}\boldsymbol{\psi}^{k+1}\cdot Q(\boldsymbol{U}^{k})-\nabla \Phi^{k+1},\\[3pt]
&\Delta \Phi^{k+1}=4\pi G \rho^{k+1},\\[3pt]
&(\rho^{k+1},\phi^{k+1}, \boldsymbol{U}^{k+1})(0, \boldsymbol{x})=(\rho_0^\eta,\phi_0^\eta, \boldsymbol{U}_0^\eta)(\boldsymbol{x})\qquad\text{for}\quad \boldsymbol{x}\in \mathbb{R}^3,\\[3pt]
&(\rho^{k+1},\phi^{k+1}, \boldsymbol{U}^{k+1}, \Phi^{k+1})(t,\boldsymbol{x})\rightarrow (0,\eta, \boldsymbol{0},  0)\qquad \text{as}\quad  |\boldsymbol{x}|\rightarrow  \infty, \quad t\geq0,
\end{aligned}\right.
\end{equation}
where, for $k\geqslant1$, $h^{k}=(\phi^{k})^{2e}$ and $\boldsymbol{\psi}^{k}=\frac{2\alpha a\delta}{\delta-1}\nabla h^{k}$. Then problem \eqref{li6} admits a classical solution $(\rho^{k+1},\phi^{k+1},\boldsymbol{U}^{k+1}, \Phi^{k+1}, h^{k+1}, \boldsymbol{\psi}^{k+1})$ $(k\geqslant0)$ satisfying the uniform estimates~(\ref{jkk}).

Now we prove the convergence of the whole sequence. Set
\begin{equation*}
\begin{aligned}
\overline{f}^{k+1}=f^{k+1}-f^k\quad \text{for}\quad f=\rho,\phi, \boldsymbol{U}, \Phi, h, \boldsymbol{\psi}.
\end{aligned}
\end{equation*}
In Step \textbf{1}, $C$ may also depend on $c_4$, but is independent of $k$ and $\eta$. For $k\geqslant1$, it follows from \eqref{li6} that
 \begin{equation}
\label{eq:1.2w}
\begin{cases}
  \displaystyle
 \overline{\rho}^{k+1}_t+\boldsymbol{U}^k\cdot \nabla\overline{\rho}^{k+1} +\overline{\boldsymbol{U}}^k\cdot\nabla\rho ^{k}+ \overline{\rho}^{k+1} \diver \boldsymbol{U}^k +\rho ^{k}\diver \overline{\boldsymbol{U}}^k=0,\\[5pt]
  \displaystyle
 \overline{\phi}^{k+1}_t+\boldsymbol{U}^k\cdot \nabla\overline{\phi}^{k+1} +\overline{\boldsymbol{U}}^k\cdot\nabla\phi ^{k}+(\gamma-1)(\overline{\phi}^{k+1} \diver \boldsymbol{U}^k +\phi ^{k}\diver \overline{\boldsymbol{U}}^k)=0,\\[5pt]
  \overline{\boldsymbol{U}}^{k+1}_t+\boldsymbol{U}^k\cdot\nabla \overline{\boldsymbol{U}}^{k} +\overline{\boldsymbol{U}}^{k} \cdot \nabla \boldsymbol{U}^{k-1}+\nabla \overline{\phi}^{k+1}+ah^{k+1} L\overline{\boldsymbol{U}}^{k+1} \\[5pt]
\quad =-a\overline h^{k+1}L\boldsymbol{U}^k +(2\alpha)^{-1}\big(\overline{\boldsymbol{\psi}}^{k+1}\cdot Q(\boldsymbol{U}^k)+\boldsymbol{\psi}^k\cdot Q(\overline{\boldsymbol{U}}^k)\big)-\nabla\overline\Phi^{k+1},\\[5pt]
\displaystyle
  \Delta  \overline{\Phi}^{k+1}=4\pi G\overline{\rho}^{k+1}, \\[5pt]
\displaystyle
(\overline{\rho}^{k+1},\overline{\phi}^{k+1},\overline{\boldsymbol{U}}^{k+1})(0, \boldsymbol{x})=\boldsymbol{0}\qquad\qquad   \text{for}\quad \boldsymbol{x}\in \mathbb{R}^3,\\
(\overline{\rho}^{k+1},\overline{\phi}^{k+1},\overline{\boldsymbol{U}}^{k+1}, \overline{\Phi}^{k+1})(t,\boldsymbol{x}) \rightarrow \boldsymbol{0} \quad \  \text{as} \quad  |\boldsymbol{x}|\rightarrow  \infty,\ \  t\geqslant 0,
\end{cases}
\end{equation}
and 
\begin{equation}\label{lili1}
    \begin{aligned}
&\overline{h}^{k+1}_t+\boldsymbol{U}^k\cdot \nabla\overline{h}^{k+1} +\overline{\boldsymbol{U}}^k\cdot\nabla h ^{k}+(\delta-1)(\overline{h}^{k+1} \diver \boldsymbol{U}^k +h^{k}\diver \overline{\boldsymbol{U}}^k)=0,\\[5pt]
  \displaystyle
&\overline{\boldsymbol{\psi}}^{k+1}_t+\nabla(\boldsymbol{U}^k\cdot\overline{\boldsymbol{\psi}}^{k+1})+2\alpha a\delta\big(\overline h^{k+1}\nabla\diver \boldsymbol{U}^k+h^k\nabla\diver \overline{\boldsymbol{U}}^k\big)\\
&\quad +(\delta-1)\big(\overline{\boldsymbol{\psi}}^{k+1}\diver \boldsymbol{U}^k+\boldsymbol{\psi}^k\diver \overline{\boldsymbol{U}}^k\big)+\nabla(\overline{\boldsymbol{U}}^k\cdot\boldsymbol{\psi}^k)=0.
\end{aligned}
\end{equation}
{\bf{1.1. Estimates for $\overline{\phi}^{k+1},\overline{\rho}^{k+1}$.}}
Since $\overline\phi^{k+1}(0)=0$, \eqref{jkk} gives $\overline\phi^{k+1}\in C([0,T^*];L^2)$. Multiplying $(\ref{eq:1.2w})_2$ by $2\overline{\phi}^{k+1}$ and integrating over $\mathbb{R}^3$, one has
\begin{equation}\label{kaishi1}
\begin{aligned}
\frac{\text{d}}{\text{d}t}\|\overline{\phi}^{k+1}\|^2_{L^2}
\leq& C\| (\overline{\phi}^{k+1}, \overline{\boldsymbol{U}}^k, \sqrt{h^k}\nabla\overline{\boldsymbol{U}}^k)\|_{L^2}\|\overline{\phi}^{k+1}\|_{L^2},
\end{aligned}
\end{equation}
then applying one spatial derivative to $\eqref{eq:1.2w}_2$ and using $\eqref{eq:1.2w}_1$, one obtains, for $0<\sigma<1$,
\[
\medmuskip=3mu\thickmuskip=4mu
\frac{\text{d}}{\text{d}t}\big(\|\overline\phi^{k+1}\|_{H^1}^2+\|\overline\rho^{k+1}\|_{L^2}^2\big) \leqslant C\sigma^{-1}\big(\|\overline\phi^{k+1}\|_{H^1}^2+\|\overline\rho^{k+1}\|_{L^2}^2\big) +\sigma\big(\|\overline{\boldsymbol{U}}^k\|_{H^1}^2+\|h^k\nabla^2\overline{\boldsymbol{U}}^k\|_{L^2}^2\big).
\]
Here we have used $\|\overline{\boldsymbol{U}}^k\cdot\nabla\rho^k\|_{L^2}\leqslant  \|\overline{\boldsymbol{U}}^k\|_{L^\infty}\|\nabla\rho^k\|_{L^2}$ and $H^2\hookrightarrow L^\infty$.

{\bf{1.2. Estimates for $\overline h^{k+1},\overline{\boldsymbol{\psi}}^{k+1},\overline\Phi^{k+1}$.}} First, since $\overline h^{k+1}\to0$ as $|\boldsymbol{x}|\to\infty$, one has
\[
\|\overline h^{k+1}\|_{L^6}\leqslant  C\|\overline{\boldsymbol{\psi}}^{k+1}\|_{L^2}.
\]
Notice that $\overline{\boldsymbol{\psi}}^{k+1}\in L^2$ for fixed $\eta$ by Lemma \ref{lem1} and the positive lower bound of $\phi^k$.
Thus, multiplying $\eqref{lili1}_2$ by $2\overline{\boldsymbol{\psi}}^{k+1}$ and integrating over $\mathbb{R}^3$, one obtains
\begin{align*}
\frac{\text{d}}{\text{d}t}\|\overline{\boldsymbol{\psi}}^{k+1}\|_{L^2}^2
&\leqslant  C\sigma^{-1}\|\overline{\boldsymbol{\psi}}^{k+1}\|_{L^2}^2
+\sigma\big(\|\sqrt{h^k}\nabla\overline{\boldsymbol{U}}^k\|_{L^2}^2+\|h^k\nabla^2\overline{\boldsymbol{U}}^k\|_{L^2}^2\big).
\end{align*}
Indeed, $\|\overline h^{k+1}\nabla\diver \boldsymbol{U}^k\|_{L^2}\leqslant  C\|\overline h^{k+1}\|_{L^6}\|\nabla^2\boldsymbol{U}^k\|_{L^3}$ and
$\|\overline{\boldsymbol{U}}^k\cdot\nabla\boldsymbol{\psi}^k\|_{L^2}\leqslant  \|\overline{\boldsymbol{U}}^k\|_{L^6}\|\nabla\boldsymbol{\psi}^k\|_{L^3}$.

Second, applying $\partial_t$ to $\eqref{eq:1.2w}_4$ and using $\eqref{eq:1.2w}_1$, we have
\[
\Delta\overline\Phi^{k+1}_t=-4\pi G\diver (\overline\rho^{k+1}\boldsymbol{U}^k+\rho^k\overline{\boldsymbol{U}}^k).
\]
Since $\overline\rho^{k+1}\boldsymbol U^k+\rho^k\overline{\boldsymbol U}^k\in L^2$, using the same cut-off function as in the proof of Lemma \ref{Phi}, we obtain by testing the above equation against $\overline\Phi^{k+1}$ that
\[
\frac{\text{d}}{\text{d}t}\|\nabla\overline\Phi^{k+1}\|_{L^2}^2
\leqslant  C\big(\|\nabla\overline\Phi^{k+1}\|_{L^2}^2+\|\overline\rho^{k+1}\|_{L^2}^2+\|\overline{\boldsymbol{U}}^k\|_{L^2}^2\big).
\]

{\bf{1.3. Estimates for $\overline{\boldsymbol{U}}^{k+1}$.}}
Multiplying $\eqref{eq:1.2w}_3$ by $\overline{\boldsymbol{U}}^{k+1}$ and $\overline{\boldsymbol{U}}_t^{k+1}$, respectively, and integrating over $\mathbb{R}^3$, one gets, as in Lemma \ref{4},
\begin{align*}
&\frac{\text{d}}{\text{d}t}\big(\|\overline{\boldsymbol{U}}^{k+1}\|_{L^2}^2+a\alpha\|\sqrt{h^{k+1}}\nabla\overline{\boldsymbol{U}}^{k+1}\|_{L^2}^2
+a(\alpha+\beta)\|\sqrt{h^{k+1}}\diver \overline{\boldsymbol{U}}^{k+1}\|_{L^2}^2\big)
+\|\overline{\boldsymbol{U}}_t^{k+1}\|_{L^2}^2\\
&\leqslant  C\big(\|\overline{\boldsymbol{U}}^{k+1}\|_{L^2}^2+\|\sqrt{h^{k+1}}\nabla\overline{\boldsymbol{U}}^{k+1}\|_{L^2}^2+
\|(\nabla\overline\phi^{k+1},\overline{\boldsymbol{\psi}}^{k+1},\nabla\overline\Phi^{k+1})\|_{L^2}^2\big)\\
&\quad+C\big(\|\overline{\boldsymbol{U}}^k\|_{L^2}^2+\|\sqrt{h^k}\nabla\overline{\boldsymbol{U}}^k\|_{L^2}^2\big).
\end{align*}
Here we have used \eqref{jkk} and
$\|\overline h^{k+1}L\boldsymbol{U}^k\|_{L^2}\leqslant  C\|\overline{\boldsymbol{\psi}}^{k+1}\|_{L^2}\|\nabla^2\boldsymbol{U}^k\|_{L^3}$.
Moreover, by the same argument as in \eqref{gai11},
\begin{align*}
\|h^{k+1}\nabla^2\overline{\boldsymbol{U}}^{k+1}\|_{L^2}
&\leqslant  C\big(\|\overline{\boldsymbol{U}}_t^{k+1}\|_{L^2}+\|\sqrt{h^{k+1}}\nabla\overline{\boldsymbol{U}}^{k+1}\|_{L^2}\\
&\quad+\|(\nabla\overline\phi^{k+1},\overline{\boldsymbol{\psi}}^{k+1},\nabla\overline\Phi^{k+1})\|_{L^2}
+\|\overline{\boldsymbol{U}}^k\|_{H^1}\big).
\end{align*}

{\bf{1.4. Convergence.}} Set
\begin{align*}
\Gamma^{k+1}(t,\nu)=&
\sup_{0\leqslant  s\leqslant  t}\big(\|\overline\phi^{k+1}\|_{H^1}^2+
\|(\overline\rho^{k+1},\overline{\boldsymbol{\psi}}^{k+1},\nabla\overline\Phi^{k+1},\overline{\boldsymbol{U}}^{k+1})\|_{L^2}^2 +\|\sqrt{h^{k+1}}\nabla\overline{\boldsymbol{U}}^{k+1}\|_{L^2}^2\big)(s)\\
&+\int_0^t\big(\|\overline{\boldsymbol{U}}_t^{k+1}\|_{L^2}^2+\nu\|h^{k+1}\nabla^2\overline{\boldsymbol{U}}^{k+1}\|_{L^2}^2\big)\text{d}s.
\end{align*}
Choosing $\nu\in(0,1)$ sufficiently small, one can absorb the term $C\nu\|\overline{\boldsymbol{U}}^{k+1}_t\|_{L^2}^2$ arising from the last estimate in Step \textbf{1.3}. Combining the estimates in Steps \textbf{1.1}--\textbf{1.3} and using the Gr\"onwall inequality, one obtains, for $k\geqslant2$,
\[
\Gamma^{k+1}(t,\nu)\leqslant  C\exp(C\sigma^{-1}t)(t+\sigma\nu^{-1})\Gamma^k(t,\nu).
\]
Here the terms involving $\|\overline{\boldsymbol U}^k\|_{H^1}^2$ are bounded after integration by $Ct\Gamma^k(t,\nu)$, while
$\sigma\int_0^t\|h^k\nabla^2\overline{\boldsymbol U}^k\|_{L^2}^2\,\mathrm ds\leqslant\sigma\nu^{-1}\Gamma^k(t,\nu)$.
Moreover, $\Gamma^2(T^*,\nu)$ is bounded independently of $\eta$. Indeed, since the initial data are the same, we have
\[
\|\overline\phi^2(t)\|_{H^1}+\|\overline{\boldsymbol\psi}^2(t)\|_{L^2}
\leqslant\sum_{k=1}^2\int_0^t\big(\|\phi_t^k\|_{H^1}+\|\boldsymbol\psi_t^k\|_{L^2}\big)\,\mathrm ds\leqslant Ct,
\]
and the remaining terms follow from \eqref{jkk} and the equivalence of $h^1$ and $h^2$.
For this $\nu$, take $\sigma$ small and then $T_*\in(0,T^*]$ such that $C\exp(C\sigma^{-1}T_*)(T_*+\sigma\nu^{-1})\leqslant1/4$. Thus, for $k\geqslant2$, we have
\begin{equation}\label{dingmin1}
\Gamma^{k+1}(T_*,\nu)\leqslant  \frac14\Gamma^k(T_*,\nu),\qquad
\sum_{k=2}^\infty\big(\Gamma^k(T_*,\nu)\big)^{1/2}<\infty.
\end{equation}
For any $s'\in[1,3)$, by \eqref{jkk}, \eqref{dingmin1} and interpolation, the whole sequence converges to a limit $(\rho,\phi,\boldsymbol{U},\Phi,\boldsymbol{\psi})$ satisfying
\begin{equation}\label{str}
\begin{aligned}
&\rho^k\to\rho\quad\text{in }C([0,T_*];L^1\cap L^2),\qquad
\boldsymbol{U}^k\to\boldsymbol{U}\quad\text{in } C([0,T_*];H^{s'}),\\
&\phi^k-\phi\to0\quad\text{in } C([0,T_*];H^{s'}),\qquad
\nabla\Phi^k\to\nabla\Phi\quad\text{in } C([0,T_*];H^{s'-1}),\\
&\boldsymbol{\psi}^k\to\boldsymbol{\psi}\quad\text{in } C([0,T_*];L^\infty).
\end{aligned}
\end{equation}
Indeed, although $\phi^k$ need not belong to $L^2$, $\phi^k-\phi_0^\eta$ is bounded in $L^\infty([0,T_*];H^3)$ by \eqref{jkk}. Similarly we interpolate the differences of $\boldsymbol{\psi}^k$ in $L^2$ and $D^2$. As for the $L^1$ convergence of $\rho^k$, the particle paths move a distance at most $CT_*$, and hence
\[
\sup_{0\leqslant  t\leqslant  T_*}\int_{|\boldsymbol{x}|>R+CT_*}\rho^k(t,\boldsymbol{x})\,\text{d}\boldsymbol{x}\leqslant  \int_{|\boldsymbol{x}|>R}\rho_0(\boldsymbol{x})\,\text{d}\boldsymbol{x}.
\]
Thus the conclusion follows from the $L^2$ convergence on each ball.
By the far-field condition in \eqref{li6} and Lemma \ref{ale1}, $\|\overline\Phi^{k+1}\|_{L^6}\leqslant C\|\nabla\overline\Phi^{k+1}\|_{L^2}$. Thus, by \eqref{dingmin1} and \eqref{str} with $s'=2$, $\Phi^k\to\Phi$ in $C([0,T_*];W^{1,6})$. Hence $\Phi^k\to\Phi$ uniformly and $\Phi\to0$ as $|\boldsymbol x|\to\infty$.
For fixed $\eta$, by the proof of Lemma \ref{lem1}, $\phi^k$ is bounded away from zero uniformly in $k$. Thus $h^k\to h=\phi^{2e}$ uniformly and $\boldsymbol{\psi}=\frac{2\alpha a\delta}{\delta-1}\nabla h$.
By \eqref{jkk} and \eqref{str}, one has
\begin{equation}\label{ming}
\sqrt{h^k}\nabla \boldsymbol{U}^k\stackrel{*}{\rightharpoonup}
\sqrt h\nabla \boldsymbol{U}\quad\text{weakly* in } L^\infty([0,T_*];L^2),
\end{equation}
and
\begin{equation}\label{mingaz}
\begin{aligned}
h^k\nabla^2\boldsymbol{U}^k&\stackrel{*}{\rightharpoonup}h\nabla^2\boldsymbol{U}\qquad\text{weakly* in }L^\infty([0,T_*];H^1),\\
h^k\nabla^2\boldsymbol{U}^k&\rightharpoonup h\nabla^2\boldsymbol{U}\qquad\text{weakly in } L^2([0,T_*];H^2),\\
(h^k\nabla^2\boldsymbol{U}^k)_t&\rightharpoonup(h\nabla^2\boldsymbol{U})_t\qquad\text{weakly in } L^2([0,T_*];L^2),\\
\sqrt{h^k}\nabla \boldsymbol{U}_t^k&\stackrel{*}{\rightharpoonup}\sqrt h\nabla \boldsymbol{U}_t\qquad\text{weakly* in } L^\infty([0,T_*];L^2),\\
t^{1/2}\sqrt{h^k}\nabla \boldsymbol{U}_{tt}^k&\rightharpoonup t^{1/2}\sqrt h\nabla \boldsymbol{U}_{tt}\qquad\text{weakly in }L^2([0,T_*];L^2).
\end{aligned}
\end{equation}
Integrating \eqref{jkk} over any time interval in $(0,T_*)$ and changing the order of integration, one obtains the same integral inequalities for the limit with $g=h$ by weak lower semicontinuity. Here $h_t^k\to h_t$ uniformly by $\eqref{li6}_2$ and \eqref{str} with $5/2<s'<3$, and $h^{-1}\leqslant 2c_0<c_1$ by \eqref{2.34d} and \eqref{dingyi45}. Thus \eqref{jkk} holds for {\it a.e.} $t\in(0,T_*)$ by the Lebesgue differentiation theorem. Passing to the limit in \eqref{li6} yields a solution to \eqref{noli4} in the sense of distributions.

\textbf{2. Uniqueness and time-continuity.} For two solutions to \eqref{noli4}, set $\overline f=f_1-f_2$ for $f=\rho,\phi,\boldsymbol{U},\Phi,h,\boldsymbol{\psi}$. For fixed $\eta$, solving $\eqref{noli4}_2$ along the particle paths and using \eqref{reggh}, we see that $h_i$ and $h_i^{-1}$ are bounded. Since $\overline\phi(0)=0$ and $\overline\phi_t\in L^\infty([0,T_*];L^2)$, one has $\overline\phi\in C([0,T_*];L^2)$. The same estimates as in Steps \textbf{1.1}--\textbf{1.3} apply with $\overline{\boldsymbol{U}}^k$ and $\overline{\boldsymbol{U}}^{k+1}$ both replaced by $\overline{\boldsymbol{U}}$, where $C$ may also depend on $\eta$ and the norms of the two solutions. Since $h_2/h_1$ is bounded, taking $\sigma$ sufficiently small absorbs the term involving $\sigma\|h_2\nabla^2\overline{\boldsymbol{U}}\|_{L^2}^2$. Thus uniqueness follows by the Gr\"onwall inequality.

Next, by \eqref{jkk}, $\boldsymbol U\in L^2([0,T_*];H^4)$, $\boldsymbol U_t\in L^2([0,T_*];H^2)$ and $\boldsymbol U_{tt}\in L^2([0,T_*];L^2)$. Applying Lemma \ref{triple} to $\boldsymbol U$ and $\boldsymbol U_t$ and their spatial derivatives up to orders three and one, respectively, yields
\[
\boldsymbol U\in C([0,T_*];H^3),\qquad \boldsymbol U_t\in C([0,T_*];H^1).
\]
For fixed $\eta$, it follows from \eqref{jkk} and the positive lower bound of $\phi$ that we can take $(\boldsymbol V,g)=(\boldsymbol U,h)$ in \eqref{li4}. We compare the above solution with the one obtained in Lemma \ref{lem1} for the same $(\boldsymbol V,g)$. As above, $\overline\phi\in C([0,T_*];L^2)$. Thus the $L^2$-estimates for the two transport equations give $\overline\rho=\overline\phi=0$. Hence $\overline h=0$, $\overline{\boldsymbol\psi}=\boldsymbol 0$ and, by the Poisson equation and the far-field condition, $\overline\Phi=0$. Multiplying
\[
\overline{\boldsymbol U}_t+ahL\overline{\boldsymbol U}=\boldsymbol 0
\]
by $L\overline{\boldsymbol U}$ and integrating over $\mathbb R^3$ as in the proof of Lemma \ref{lem1}, one obtains $\overline{\boldsymbol U}=\boldsymbol 0$ by \eqref{10000} and the common initial data. Thus the remaining time-continuity and the classical regularity for $t>0$ follow from Lemma \ref{lem1}.
Moreover, by the proof of Lemma \ref{lem1}, $\boldsymbol U_{tt}\in C([\tau,T_*];L^2)$ for any $0<\tau<T_*$. Thus, by weak lower semicontinuity as in the argument following \eqref{dada}, \eqref{jkk} holds for all $t\in[0,T_*]$, with the time-weighted terms at $t=0$ understood as right limits.
\end{proof}
\subsection{Taking the limit as $\eta\to0$}\label{eq:xj7}
We now prove Theorem \ref{localthm}. In Steps \textbf{1}--\textbf{3}, $C$ may also depend on $c_4$, but is independent of $\eta$.

 \textbf{1. The locally uniform positivity of $\phi$.}
For $0<\eta<1$, let $\phi_0^\eta=\phi_0+\eta$. Then \eqref{houmian} holds with $c_0$ independent of $\eta$. By Theorem \ref{th1zx}, problem \eqref{noli4} admits a unique classical solution $(\rho^\eta,\phi^\eta,\boldsymbol U^\eta,\Phi^\eta)$ satisfying \eqref{jkk} on $[0,T_*]$, where $T_*$ is independent of $\eta$.
\begin{proposition}\cite{zz2}\label{yhn}
For $B_{R_0}=\{\boldsymbol x\in\mathbb R^3: |\boldsymbol x|<R_0\}$ with $R_0>0$ and $\eta \in (0,1)$, there exists a constant $a_{R_0}$ independent of $\eta$ such that
\[
\phi^\eta(t,\boldsymbol{x})\geqslant a_{R_0}>0, \quad \forall \ (t,\boldsymbol{x})\in [0,T_*] \times B_{R_0}.
\]
\end{proposition}
\begin{proof}
For $0\leqslant  t\leqslant  T_*$, the particle path of $\boldsymbol{U}^\eta$ ending in $B_{R_0}$ at time $t$ starts from $B_{R_0+CT_*}$, by \eqref{jkk}. Thus, by $\eqref{noli4}_2$,
\[
\inf_{B_{R_0}}\phi^\eta(t,\cdot)\geqslant e^{-CT_*}\min_{\overline{B}_{R_0+CT_*}}\phi_0>0.
\]
This completes the proof.
\end{proof}
 \textbf{2. Existence.}
First, by \eqref{jkk}, one has, up to a subsequence,
\begin{equation}\label{ruojixianas}
\begin{aligned}
\rho^\eta\stackrel{*}{\rightharpoonup}\rho\quad &\text{weakly* in }L^\infty([0,T_*];H^1(\mathbb{R}^3)),\\
(\phi^{\eta}-\eta, \boldsymbol{U}^{\eta},\Phi^{\eta})\stackrel{*}{\rightharpoonup}  (\phi, \boldsymbol{U},\Phi) \quad &\text{weakly* \ in } \ L^\infty([0,T_*];  D^1\cap D^3(\mathbb{R}^3)),\\
\boldsymbol{U}^{\eta} \rightharpoonup  \boldsymbol{U} \quad &\text{weakly \ in } \ L^2([0,T_*];H^4(\mathbb{R}^3)),\\
\boldsymbol{\psi}^{\eta}  \stackrel{*}{\rightharpoonup}  \boldsymbol{\psi} \quad &\text{weakly* \ in } \ L^\infty([0,T_*];  D^{1,3} \cap D^2(\mathbb{R}^3)),\\
\phi^{\eta}_t \stackrel{*}{\rightharpoonup}  \phi_t \quad &\text{weakly* \ in } \ L^\infty([0,T_*];H^2(\mathbb{R}^3)),\\
 (\boldsymbol{U}^{\eta}_t, \nabla \Phi^{\eta}_t,\boldsymbol{\psi}^{\eta}_t)\stackrel{*}{\rightharpoonup}  (\boldsymbol{U}_t,\nabla \Phi_t, \boldsymbol{\psi}_t ) \quad &\text{weakly* \ in } \ L^\infty([0,T_*];H^1(\mathbb{R}^3)).
\end{aligned}
\end{equation}
Here weak$^*$ convergence in the homogeneous spaces is understood for the corresponding spatial derivatives.

Second, by the far-field condition, Lemma \ref{ale1} and \eqref{jkk}, one has, for $0\leqslant s<t\leqslant T_*$,
\begin{align*}
\|(\phi^\eta-\eta,\Phi^\eta)(t)\|_{L^6}
&\leqslant C\|\nabla(\phi^\eta,\Phi^\eta)(t)\|_{L^2}\leqslant C,\\
\|\Phi^\eta(t)-\Phi^\eta(s)\|_{L^6}
&\leqslant C\|\nabla\Phi^\eta(t)-\nabla\Phi^\eta(s)\|_{L^2}\leqslant C(t-s).
\end{align*}
Thus $\Phi_t^\eta$ is bounded in $L^\infty([0,T_*];L^6)$ uniformly in $\eta$. This, together with \eqref{jkk}, $\rho_t^\eta=-\diver(\rho^\eta\boldsymbol U^\eta)$ and Lemma \ref{aubin}, yields, for any $R>0$ and $0<\epsilon<1/2$, up to a subsequence,
\begin{equation}\label{ert}
\begin{aligned}
&(\phi^\eta-\eta,\boldsymbol{U}^\eta,\Phi^\eta)\to(\phi,\boldsymbol{U},\Phi)\quad\text{in } C([0,T_*];H^{3-\epsilon}(B_R)),\\
&\boldsymbol{\psi}^\eta\to\boldsymbol{\psi}\quad\text{in } C([0,T_*];H^{2-\epsilon}(B_R)), \qquad \rho^\eta\to\rho\quad\text{in } C([0,T_*];L^2(B_R)).
\end{aligned}
\end{equation}
The subsequence can be chosen independently of $R$ by a diagonal argument. The $L^1$ convergence of $\rho^\eta$ on $\mathbb{R}^3$ follows from the same argument as that following \eqref{str}. Moreover, by the first two equations of \eqref{noli4}, along the particle paths $\mathbb X$ of $\boldsymbol{U}^\eta$,
\[
\Big(\phi^\eta-\frac{A\gamma}{\gamma-1}(\rho^\eta)^{\gamma-1}\Big)(t,\mathbb X(t;\boldsymbol{x}))
=\eta\exp\Big(-(\gamma-1)\int_0^t\diver \boldsymbol{U}^\eta(s,\mathbb X(s;\boldsymbol{x}))\text{d}s\Big).
\]
The right-hand side is bounded by $C\eta$. Consequently, by Proposition \ref{yhn} and \eqref{ert},
\[
\phi=\frac{A\gamma}{\gamma-1}\rho^{\gamma-1}>0,\qquad
h^\eta\to h=\phi^{2e}\quad\text{locally uniformly},\qquad
\boldsymbol{\psi}=\frac{2\alpha a\delta}{\delta-1}\nabla h.
\]
By \eqref{jkk}, one obtains the weak or weak* convergences in \eqref{ming}--\eqref{mingaz} with $k$ replaced by $\eta$. To identify the limits, we first test against smooth functions of compact support. On each ball the weights $h^\eta$ and $\sqrt{h^\eta}$ converge uniformly, and the corresponding unweighted derivatives converge weakly there. For the last term of \eqref{mingaz} we use $t^{1/2}\nabla\boldsymbol U_{tt}^\eta$ in $L^2([0,T_*];L^2)$, in view of \eqref{2.34d}. For $(h^\eta\nabla^2\boldsymbol U^\eta)_t$ we first integrate by parts in time. This identifies each limit on $\mathbb R^3$. As in the proof of Theorem \ref{th1zx}, \eqref{jkk} holds with $g=h$ for {\it a.e.} $t\in(0,T_*)$. Here $h_t^\eta\to h_t$ uniformly on each $[0,T_*]\times B_R$ by $\eqref{noli4}_2$ and \eqref{ert}. Thus, for the terms involving $h_t$, we first pass to the limit on $B_R$ and then let $R\to\infty$. Passing to the limit in \eqref{noli4} yields a spherically symmetric solution to \eqref{eq:cccq} in the sense of distributions, with the initial data given by \eqref{ert}.

\textbf{3. Time-continuity.} First, by \eqref{jkk}, $\boldsymbol{U}\in L^2([0,T_*];H^4)$, $\boldsymbol{U}_t\in L^2([0,T_*];H^2)$ and $\boldsymbol{U}_{tt}\in L^2([0,T_*];L^2)$. Thus the classical interpolation theorem yields
\begin{equation}\label{zheng1}
\boldsymbol{U}\in C([0,T_*];H^3),\qquad \boldsymbol{U}_t\in C([0,T_*];H^1),\qquad
h\nabla^2\boldsymbol{U}\in C([0,T_*];H^1),
\end{equation}
where we have used $h\nabla^2\boldsymbol{U}\in L^2([0,T_*];H^2)$ and $(h\nabla^2\boldsymbol{U})_t\in L^2([0,T_*];L^2)$.
The classical estimates for the transport equations give $\rho\in C([0,T_*];L^1\cap H^1)$ and $\phi\in C([0,T_*];D^1\cap D^3)$. Indeed, the highest order term in the equation for $\nabla^3\phi$, apart from the transport term, is bounded in $L^1([0,T_*];L^2)$ by the estimate of $\phi\nabla^4\boldsymbol U$. By Lemma \ref{tuoyuan} applied to the difference at two times and the Poisson equation, $\nabla\Phi\in C([0,T_*];H^2)$. The far-field condition for $\Phi$ follows from the Sobolev inequality and the normalization $\Phi\in L^6$ inherited from the approximations.

Next, it follows from \eqref{jkk} that
\[
h\nabla^4\boldsymbol{U}\in L^2([0,T_*];L^2),\qquad
h\nabla^3\boldsymbol{U}\in L^2([0,T_*];L^3).
\]
Indeed, expanding $\nabla^2(h\nabla^2\boldsymbol{U})$, the other terms are bounded in $L^2$ by
$C(\|\nabla h\|_{L^\infty}\|\boldsymbol{U}\|_{D^3}+\|\nabla^2h\|_{L^3}\|\nabla^2\boldsymbol{U}\|_{L^6})$, and we argue similarly for $\nabla(h\nabla^2\boldsymbol{U})$.
Differentiating \eqref{psieq} with $\boldsymbol V=\boldsymbol U$ once and twice in space, we see that all terms except the transport terms belong to $L^1([0,T_*];L^3)$ and $L^1([0,T_*];L^2)$, respectively, as in the proof of \eqref{2.26a}. Thus, applying Lemma \ref{lemma-lions} componentwise as before, one obtains $\boldsymbol\psi\in C([0,T_*];D^{1,3}\cap D^2)$. In particular, $\boldsymbol\psi$ is continuous in $L^\infty$ by Lemma \ref{lemma-L6}. Hence $h\nabla^3\boldsymbol U\in C([0,T_*];L^2)$ by \eqref{zheng1}.

Finally, since $h^{-1}h_t\in L^\infty([0,T_*]\times \mathbb{R}^3)$ and $\boldsymbol{\psi}_t\in L^\infty([0,T_*];H^1)$, the identity
\[
(\nabla\sqrt h)_t=\frac{\delta-1}{4\alpha a\delta}h^{-1/2}\boldsymbol{\psi}_t
-\frac12 h^{-1}h_t\nabla\sqrt h
\]
and $\nabla\sqrt{h_0}\in L^6$ yield $\nabla\sqrt h\in C([0,T_*];L^6)$, as follows. Applying the Gr\"onwall inequality on $B_R$ and using $\|\boldsymbol\psi_t\|_{L^6}\leqslant C\|\nabla\boldsymbol\psi_t\|_{L^2}$, one has
\[
\sup_{0\leqslant t\leqslant T_*}\|\nabla\sqrt h(t)\|_{L^6(B_R)}
\leqslant C\Big(\|\nabla\sqrt{h_0}\|_{L^6}+\int_0^{T_*}\|\boldsymbol\psi_t\|_{L^6}\,\mathrm ds\Big).
\]
Letting $R\to\infty$, we see that the right-hand side of the equation for $\nabla\sqrt h$ belongs to $L^\infty([0,T_*];L^6)$. This gives the desired continuity. Similarly,
$(\sqrt h\nabla \boldsymbol{U})_t=\sqrt h\nabla \boldsymbol{U}_t+\frac12 h^{-1}h_t\sqrt h\nabla \boldsymbol{U}\in L^\infty([0,T_*];L^2)$.
Thus $\sqrt h\nabla \boldsymbol{U}\in C([0,T_*];L^2)$. Moreover,
\[
t^{1/2}\nabla(\sqrt h\boldsymbol{U}_{tt})
=t^{1/2}\sqrt h\nabla \boldsymbol{U}_{tt}+t^{1/2}\boldsymbol{U}_{tt}\otimes\nabla\sqrt h
\in L^2([0,T_*];L^2),
\]
since $\nabla\sqrt h=\frac12h^{-1/2}\nabla h$ is bounded. This proves all the regularities in Definition \ref{d1} and \eqref{reg11}.

\textbf{4. Uniqueness.} Let $(\rho_i,\boldsymbol{U}_i,\Phi_i)$ $(i=1,2)$ be two regular solutions with the same initial data and set $\phi_i,h_i,\boldsymbol{\psi}_i$ as in \eqref{bianliang}. As before, denote $\overline f=f_1-f_2$ for $f=\rho,\phi,\boldsymbol{U},\Phi,h,\boldsymbol{\psi}$. Since $h_i$ may be unbounded, we give some details.

First, $h_i^{-1}$ is bounded. Solving the continuity equation along the particle paths of $\boldsymbol U_i$, we see that $\rho_i$ is bounded away from zero on $[0,T_*]\times B_R$ for any $R>0$. By Definition \ref{d1} and the chain rule, $\nabla\sqrt{h_i}\in L^\infty([0,T_*];L^6)$,
$\nabla^2\sqrt{h_i}\in L^\infty([0,T_*];L^3)$ and $\nabla^3\sqrt{h_i}\in L^\infty([0,T_*];L^2)$. Indeed, differentiating $h_i=(\sqrt{h_i})^2$ twice and three times gives these estimates successively. Thus the Gagliardo--Nirenberg inequality implies
\[
\|\nabla\sqrt{h_i}\|_{L^\infty}+\|h_i^{-1}(h_i)_t\|_{L^\infty}\leqslant  C,\qquad
C^{-1}\leqslant  h_1/h_2\leqslant  C.
\]
Here we used $(h_i)_t=-\boldsymbol{U}_i\cdot\nabla h_i-(\delta-1)h_i\diver \boldsymbol{U}_i$ and integrated $(\ln h_i)_t$ at fixed $\boldsymbol{x}$. In fact, $C^{-1}h_0\leqslant h_i\leqslant Ch_0$, and hence $h_i(t,\boldsymbol x)\leqslant C(1+|\boldsymbol x|)$ by Lemma \ref{lemma-L6} applied to $\nabla h_0$. These constants may depend on the norms in Definition \ref{d1}, the initial data and the length of the time interval.
Also $\nabla\rho_i$ is bounded in $L^2$, by the continuity equation with $\boldsymbol{U}_i\in C([0,T_*];H^3)$ and $\rho_0\in H^1$.

Second, by \eqref{psieq}, $(\boldsymbol{\psi}_i)_t\in L^\infty([0,T_*];L^2)$, where we use
\[
\||\boldsymbol{\psi}_i||\nabla \boldsymbol{U}_i|\|_{L^2}\leqslant  C\|\nabla\sqrt{h_i}\|_{L^\infty}\|\sqrt{h_i}\nabla \boldsymbol{U}_i\|_{L^2}.
\]
Moreover $(h_i)_t\in L^\infty([0,T_*];L^6)$. Indeed, applying the Sobolev inequality to $(h_i)_t$ multiplied by a smooth cut-off function $\varphi$ equal to one on $B_R$ and zero outside $B_{2R}$ with $|\nabla\varphi|\leqslant C/R$ and $|\nabla^2\varphi|\leqslant C/R^2$, the term containing the gradient of the cut-off function is bounded in $L^2$ by
\[
 C\big(\|\boldsymbol{U}_i\|_{L^2(B_{2R}\setminus B_R)}+
\|\sqrt{h_i}\nabla \boldsymbol{U}_i\|_{L^2(B_{2R}\setminus B_R)}\big)
\]
for $R>1$, by the growth bound of $\sqrt{h_i}$. Letting $R\to\infty$ gives the desired estimate. It follows from the common initial data that $\overline h\in L^6$, $\overline{\boldsymbol{\psi}}\in L^2$ and $\|\overline h\|_{L^6}\leqslant  C\|\overline{\boldsymbol{\psi}}\|_{L^2}$. Here $\nabla\overline h=\frac{\delta-1}{2\alpha a\delta}\overline{\boldsymbol\psi}$. Similarly, $(\phi_i)_t\in L^\infty([0,T_*];H^1)$ and $\overline\phi\in H^1$.

Now set
\[
\Psi(t)=\big(\|\overline\phi\|_{H^1}^2+
\|(\overline\rho,\overline{\boldsymbol{\psi}},\overline{\boldsymbol{U}},\sqrt{h_1}\nabla\overline{\boldsymbol{U}})\|_{L^2}^2\big)(t).
\]
By the same argument as in Steps \textbf{1.1}--\textbf{1.3} of the proof of Theorem \ref{th1zx}, we obtain, for $0<\sigma<1$,
\begin{align*}
\frac{\text{d}}{\text{d}t}\big(\|\overline\phi\|_{H^1}^2+\|\overline\rho\|_{L^2}^2+\|\overline{\boldsymbol{\psi}}\|_{L^2}^2\big)
&\leqslant  C\sigma^{-1}\Psi(t)+\sigma\|h_1\nabla^2\overline{\boldsymbol{U}}\|_{L^2}^2,\\
\|h_1\nabla^2\overline{\boldsymbol{U}}\|_{L^2}^2
&\leqslant  C\big(\|\overline{\boldsymbol{U}}_t\|_{L^2}^2+\Psi(t)+\|\nabla\overline\Phi\|_{L^2}^2\big).
\end{align*}
Here, in the equation for $\overline{\boldsymbol\psi}$, we have used
\[
\|h_2\nabla\diver\overline{\boldsymbol U}\|_{L^2} \leqslant C\|h_1\nabla^2\overline{\boldsymbol U}\|_{L^2}, \qquad \|\,|\boldsymbol\psi_2||\nabla\overline{\boldsymbol U}|\,\|_{L^2} \leqslant C\|\nabla\sqrt{h_2}\|_{L^\infty}\|\sqrt{h_1}\nabla\overline{\boldsymbol U}\|_{L^2}.
\]
For the second estimate, we apply Lemma \ref{zhenok} to $\varphi h_1\overline{\boldsymbol U}$ as in \eqref{xintuo}. In fact,
\[
\begin{aligned}
\|\,|\nabla h_1||\nabla\overline{\boldsymbol U}|\,\|_{L^2}
&\leqslant C\|\sqrt{h_1}\nabla\overline{\boldsymbol U}\|_{L^2},\\
\|\,|\nabla^2h_1||\overline{\boldsymbol U}|\,\|_{L^2}
&\leqslant\|\nabla^2h_1\|_{L^3}\|\overline{\boldsymbol U}\|_{L^6},\\
\|\overline h L\boldsymbol U_2\|_{L^2}
&\leqslant C\|\overline{\boldsymbol\psi}\|_{L^2}\|\nabla^2\boldsymbol U_2\|_{L^3}.
\end{aligned}
\]
The terms containing the derivatives of $\varphi$ tend to zero in $L^2$ as $R\to\infty$, since on $B_{2R}\setminus B_R$ one has
\[
\sqrt{h_1}|\nabla\varphi|+|\nabla h_1||\nabla\varphi|+h_1|\nabla^2\varphi|\leqslant CR^{-1/2},\qquad R>1.
\]
Next, multiplying the difference of the momentum equations by $\varphi^2\overline{\boldsymbol U}$ and $\varphi^2\overline{\boldsymbol U}_t$, respectively, integrating by parts and letting $R\to\infty$, we obtain
\[
\begin{aligned}
&\frac{\mathrm d}{\mathrm dt}\Big(\|\overline{\boldsymbol U}\|_{L^2}^2+a\alpha\|\sqrt{h_1}\nabla\overline{\boldsymbol U}\|_{L^2}^2
+a(\alpha+\beta)\|\sqrt{h_1}\diver\overline{\boldsymbol U}\|_{L^2}^2\Big)
+\|\overline{\boldsymbol U}_t\|_{L^2}^2\\
&\quad\leqslant C\big(\Psi(t)+\|\nabla\overline\Phi\|_{L^2}^2\big).
\end{aligned}
\]
Indeed, the terms containing $(h_1)_t$ are estimated by $\|(h_1)_t/h_1\|_{L^\infty}\|\sqrt{h_1}\nabla\overline{\boldsymbol U}\|_{L^2}^2$ up to a constant. The boundary terms tend to zero since $(\sqrt{h_1}\nabla\overline{\boldsymbol U},\overline{\boldsymbol U},\overline{\boldsymbol U}_t)\in L^\infty([0,T_*];L^2)$.
Adding the estimates and taking $\sigma$ sufficiently small, we absorb the term $C\sigma\|\overline{\boldsymbol U}_t\|_{L^2}^2$. Thus, integrating in time and using the elliptic estimate once more, one gets
\begin{equation}\label{gonm}
\Psi(t)+\int_0^t\big(\|\overline{\boldsymbol{U}}_t\|_{L^2}^2+\|h_1\nabla^2\overline{\boldsymbol{U}}\|_{L^2}^2\big)\text{d}s
\leqslant  C\int_0^t\big(\Psi(s)+\|\nabla\overline\Phi\|_{L^2}^2\big)\text{d}s.
\end{equation}
In deriving \eqref{gonm}, we have used the common initial density and velocity to obtain $\overline h\in L^6$, $\overline{\boldsymbol\psi}\in L^2$ and $\Psi(0)=0$. Since $\nabla\overline\Phi$ is kept on the right-hand side, \eqref{gonm} also holds for different values of $G$. Now, for the same $G$, one has $\nabla\overline\Phi(0)=\boldsymbol0$ and
\[
\Delta\overline\Phi_t=-4\pi G\diver(\overline\rho\,\boldsymbol U_1+\rho_2\overline{\boldsymbol U}).
\]
Thus, estimating $\nabla\overline\Phi_t$ in $L^2$ and integrating in time, we have
\[
\|\nabla\overline\Phi(t)\|_{L^2}^2\leqslant  C\int_0^t\Psi(s)\text{d}s.
\]
Therefore the Gr\"onwall inequality implies the uniqueness. This completes the proof of Theorem \ref{localthm}.
\qed

\section{From Navier--Stokes--Poisson Equations to Navier--Stokes Equations}\label{eq:7sec}
 
Based on Theorem \ref{th2} and the corresponding uniform estimates obtained in  \eqref{eq:hongj},  we are now ready to give the proof for Theorem \ref{CNS}.  

Let $(\rho^G, \boldsymbol{U}^G, \Phi^G)$ be the regular solutions given by Theorem \ref{th2} for the \textbf{NSP} problem:
\begin{equation}\label{eq:cccqq}\left\{
\begin{aligned}
&\rho_t^G + \diver (\rho^G \boldsymbol{U}^G)=0,\\[2pt]
&(\rho^G \boldsymbol{U}^G)_t + \diver (\rho^G \boldsymbol{U}^G \otimes \boldsymbol{U}^G)
+ \nabla P(\rho^G)
= \diver \big((\rho^G)^\delta Q(\boldsymbol U^G)\big)- \rho^G \nabla \Phi^G,\\[2pt]
&\Delta \Phi^G = 4\pi G \rho^G,\\[2pt]
&(\rho^G, \boldsymbol{U}^G)(0, \boldsymbol{x})=\big(\rho_0, \boldsymbol{U}_0   \big)(\boldsymbol{x})\quad\text{for}\,\,   \boldsymbol{x}\in \mathbb{R}^3,\\[2pt]
&(\rho^G,\boldsymbol{U}^G, \Phi^G )(t,\boldsymbol{x}) \to \left(0,\boldsymbol{0}, 0\right)\quad \text{as}\quad  |\boldsymbol{x}|\to \infty\quad\text{for}\quad   t\geqslant 0.
\end{aligned}\right.
\end{equation}

First, let $(\rho,\boldsymbol U)$ be the unique regular solution to \eqref{e1.5-ns} obtained in \S\ref{eq:6sec} with $G=0$. According to \eqref{eq:hongj}, the corresponding estimates for $(\rho^G,\boldsymbol U^G,\Phi^G)$ are uniform for $|G|\leqslant 1$ in the range considered in Theorem \ref{th2}. By Lemma \ref{tuoyuan} and the Poisson equation, one has
\[
\|\nabla\Phi^G\|_{H^1}\leqslant C_0 |G|\big(\|\rho^G\|_{L^1}^{\frac23}\|\rho^G\|_{L^2}^{\frac13}+\|\rho^G\|_{L^2}\big)\leqslant C(T)|G|.
\]
Second, in \eqref{gonm} we take
\[
(\rho_1,\boldsymbol U_1,\Phi_1)=(\rho^G,\boldsymbol U^G,\Phi^G),\qquad
(\rho_2,\boldsymbol U_2,\Phi_2)=(\rho,\boldsymbol U,0).
\]
Here $\nabla\overline\Phi(0)=\nabla\Phi^G(0)$ need not vanish. Thus we use the above estimate for $\nabla\Phi^G$ directly in \eqref{gonm}. Indeed, by \eqref{eq:hongj} and \eqref{bianliang},
\[
\sum_{i=1}^2\big(\|h_i^{-1}\|_{L^\infty}+\|\nabla h_i\|_{L^\infty}+
\|(h_i)_t/h_i\|_{L^\infty}\big)\leqslant C(T).
\]
Since $h_1(0)=h_2(0)$, integrating $(\ln h_i)_t$ at fixed $\boldsymbol x$ gives $C(T)^{-1}\leqslant h_1/h_2\leqslant C(T)$. All the remaining norms used in \eqref{gonm} are bounded by \eqref{eq:hongj} and the formula for $\nabla\rho$ in \S\ref{eq:6sec}. Hence \eqref{gonm} holds on the whole interval $[0,T]$ with a constant independent of $G$, since no smallness of the time interval is used in its proof. Applying the Gr\"onwall inequality, one obtains
\[
\sup_{0\leqslant t\leqslant T}\big(\|\rho^G-\rho\|_{L^2}^2+\|\boldsymbol U^G-\boldsymbol U\|_{L^2}^2\big)(t)
\leqslant C(T)\int_0^T\|\nabla\Phi^G\|_{L^2}^2\,\mathrm dt\leqslant C(T)G^2.
\]
Finally, differentiating $(\delta-1)\nabla\rho=\rho^{2-\delta}\nabla\rho^{\delta-1}$ twice gives
\[
\begin{aligned}
\|\nabla^3\rho\|_{L^2}&\leqslant C_0\big(\|\rho^{2-\delta}\|_{L^\infty}\|\nabla^3\rho^{\delta-1}\|_{L^2}
+\|\rho^{4-3\delta}\|_{L^2}\|\nabla\rho^{\delta-1}\|_{L^\infty}^3\\
&\quad+\|\rho^{3-2\delta}\|_{L^6}\|\nabla\rho^{\delta-1}\|_{L^\infty}\|\nabla^2\rho^{\delta-1}\|_{L^3}\big)\leqslant C(T).
\end{aligned}
\]
The same estimate holds for $\rho^G$. Here the positive powers of the density in $L^2$ and $L^6$ are bounded by the $L^1$- and $L^\infty$-estimates. Thus, by interpolation and \eqref{eq:hongj}, we have
\[
\|(\rho^G-\rho,\boldsymbol U^G-\boldsymbol U)\|_{H^2} \leqslant C_0\|(\rho^G-\rho,\boldsymbol U^G-\boldsymbol U)\|_{L^2}^{\frac13} \|(\rho^G-\rho,\boldsymbol U^G-\boldsymbol U)\|_{H^3}^{\frac23} \leqslant C(T)|G|^{\frac13}.
\]
By the time-continuity established in \S\ref{eq:6sec}, the above estimate holds for all $t\in[0,T]$. Consequently, as $G\to0$,
\begin{equation}\label{eq:jx1}
 (\rho^G,\boldsymbol U^G)\to(\rho,\boldsymbol U)\quad\text{in } C([0,T];H^2(\mathbb R^3)),
\end{equation}
and, by the first estimate,
\begin{equation}\label{eq:jx2}
 \nabla\Phi^G\to 0\quad\text{in } C([0,T];H^1(\mathbb R^3)).
\end{equation}
This completes the proof of Theorem \ref{CNS}.

\appendix
 
\section{Basic Lemmas}\label{eq:1ap}
We present some useful lemmas in this appendix, which are used frequently in the previous sections. The first lemma is on the classical  Sobolev embedding  theorem.  

\begin{lemma}[\cite{af,CZZ1}]\label{ale1}
Let $\Omega \subset \mathbb{R}^n$ $(n\in \mathbb{N}^*)$ be the whole space, a bounded smooth domain or a half-space, and $f\in W^{k,p}(\Omega)$ for some $k\in \mathbb{N}^*$ and $p\in [1,\infty]$. 
\begin{itemize}
\item Let $kp\leqslant n$. $W^{k,p}(\Omega)\hookrightarrow L^{\mathsf{s}}(\Omega)$ for all $\mathsf{s}\in\big[p,\frac{np}{n-kp}\big]$ if $kp<n$ and all $\mathsf{s}\in[p,\infty)$ if $kp=n$, and there exists a constant $C_1=C_1(k,p,\mathsf{s},n,\Omega)>0$ such that 
\begin{equation*}
\|f\|_{L^{\mathsf{s}}(\Omega)}\leqslant C_1\|f\|_{W^{k,p}(\Omega)}.
\end{equation*}
In particular, let $\Omega=\mathbb{R}^n$ and $kp<n$. If $f\in D^{k,p}(\mathbb{R}^n)$ and either $f\in L^{\frac{np}{n-kp}}(\mathbb{R}^n)$ or $f\to 0$ as $|\boldsymbol{x}|\to\infty$, then
\begin{equation*} 
\|f\|_{L^{\frac{np}{n-kp}}(\mathbb{R}^n)}\leqslant C_1\|\nabla^k f\|_{L^p(\mathbb{R}^n)}.
\end{equation*}
\item Let $(k,p)=(n,1)$. Then $W^{n,1}(\Omega)\hookrightarrow C(\overline{\Omega})$ and  there exists a constant $C_2=C_2(n,\Omega)>0$ such that
\begin{equation*}
\|f\|_{L^\infty(\Omega)}\leqslant C_2\|f\|_{W^{n,1}(\Omega)}. 
\end{equation*}
\item  Let $kp>n$. Then $W^{k,p}(\Omega)\hookrightarrow C^\ell(\bar\Omega)$ for all $\ell\in \mathbb{N}$ and $0\leqslant \ell<k-n/p$,  and  there exists a  constant $C_3=C_3(k,p,\ell,n,\Omega)>0$ such that
\begin{equation*}
\max_{0\leqslant j\leqslant \ell}\|\nabla ^j f\|_{L^\infty(\Omega)}\leqslant C_3\|f\|_{W^{k,p}(\Omega)}.
\end{equation*}
 In particular, the following inequality holds for $f=f(r)\in H^1(0,R)$ $(R>0)${\rm :}
\begin{equation*} 
\|f\|_{L^\infty(0,R)}^2 \leqslant (1+R^{-1})\|f\|_{L^2(0,R)}^2+\|f_r\|_{L^2(0,R)}^2.
\end{equation*}
\end{itemize}
Moreover, if $\Omega=\mathbb{R}^n$, then the above constants $(C_1,C_2,C_3)$ are independent of $\Omega$.
\end{lemma}

The second lemma concerns the well-known Gagliardo-Nirenberg inequality.  

\begin{lemma}[\cite{galdi}]\label{GN-ineq}
Let $n,\ell\in\mathbb{N}^*$ and $j\in\mathbb{N}$ with $0\leqslant j<\ell$. Assume that $f\in L^p(\mathbb{R}^n)\cap D^{\ell,q}(\mathbb{R}^n)$ for $1\leqslant p,q\leqslant\infty$. Let $\vartheta\in[0,1]$ and $\tilde{s}\in[1,\infty]$ satisfy
\begin{equation*}
\frac{1}{{\tilde{s}}} = \frac{j}{n} + \Big( \frac{1}{q} - \frac{\ell}{n} \Big) \vartheta + \frac{1 - \vartheta}{p}, \qquad \frac{j}{\ell} \leqslant \vartheta \leqslant 1.
\end{equation*}
Here $1/\infty=0$. If $j=0$, $\ell q<n$ and $p=\infty$, we assume in addition that either $f$ tends to zero at infinity or $f\in L^{\tilde p}(\mathbb R^n)$ for some finite $\tilde p>0$. If $1<q<\infty$ and $\ell-j-n/q$ is a non-negative integer, we also assume that $\vartheta\neq 1$. In the case $j=0$, $p=\infty$ and $\ell q=n$, we take $\vartheta=0$.
Then there exists a constant $C>0$ depending only on $(\ell,n,j,p,q,\vartheta)$ such that
\begin{equation*} 
\| \nabla^{j} f \|_{L^{{\tilde{s}}}} \leqslant C \| \nabla^{\ell} f \|_{L^{q}}^{\vartheta} \| f \|_{L^{p}}^{1 - \vartheta}.
\end{equation*}
Here $\nabla^j f=f$ for $j=0$.
\end{lemma}

%The well-known Fatou's lemma can be found in \cite{realrudin} (see Chapter 1, page 23).
%\begin{lemma}[{\cite{realrudin}}]\label{Fatou}
%Given a measure space $(\boldsymbol{V},\mathcal{F},\nu)$ and a set $X\in \mathcal{F}$, let  $\{f_k\}$ be a sequence of $(\mathcal{F} , \mathcal{B}_{\mathbb{R}_{\geqslant 0}} )$-measurable non-negative functions $f_k: X\rightarrow [0,\infty]$. Define the function $f: X\rightarrow [0,\infty]$ by setting 
%$$
%f(\boldsymbol{x})= \liminf_{k\rightarrow \infty} f_k(\boldsymbol{x}),$$
%for every $\boldsymbol{x}\in X$. Then $f$ is $(\mathcal{F},  \mathcal{B}_{\mathbb{R}_{\geqslant 0}})$-measurable, and
%$$
%\int_X f(\boldsymbol{x}) \text{\rm d}\nu \leqslant \liminf_{k\rightarrow \infty} \int_X f_k(\boldsymbol{x}) \text{\rm d}\nu.
%$$
%\end{lemma}

\begin{samepage}
The following lemma is used to obtain the time-weighted estimates of the velocity.
\begin{lemma}[\cite{bjr}]\label{bjr}
If $f(t,\cdot)\in L^2([0,T]; L^2(\mathcal {O}))$ ($\mathcal {O}$ can be any domain in $\mathbb R^n$), then there exists a sequence $\{s_k\}$ such that
$$
s_k\rightarrow 0 \quad \text{and}\quad s_k \|f(s_k,\cdot)\|^2_{L^2(\mathcal {O})}\rightarrow 0 \quad \text{as} \quad k\rightarrow\infty.
$$
\end{lemma}
\end{samepage}

The following lemma is on the evolution triple embedding.
\begin{lemma}[\cite{evans}]\label{triple}
Let $T>0$, $n\in\mathbb{N}$, and $n\geqslant 2$. 
Suppose that $f\in L^2([0,T];H^1(\mathbb{R}^n))$ and  $f_t\in L^2([0,T];H^{-1}(\mathbb{R}^n))$. 
Then $f\in C([0,T];L^2(\mathbb{R}^n))$, and the mapping{\rm :} $t\mapsto \|f(t)\|_{L^2(\mathbb R^n)}^2$ is absolutely continuous 
with
\begin{equation*}
\frac{\mathrm{d}}{\mathrm{d}t} \|f(t)\|_{L^2(\mathbb{R}^n)}^2=2\left<f_t, f\right>_{H^{-1}(\mathbb{R}^n)\times H^1(\mathbb{R}^n)} \qquad \text{for {\it a.e.} $t\in (0,T)$}.
\end{equation*}
Moreover, if additionally $f\in L^\infty([0,T];H^1(\mathbb{R}^n))$, then $f\in C([0,T];L^q(\mathbb{R}^n))$ for $q\in [2,\infty)$ if $n=2$ and for $q\in [2,\frac{2n}{n-2})$ if $n\geqslant 3$.
\end{lemma}

The next lemma gives some compactness results obtained via the Aubin-Lions Lemma.
\begin{lemma}[\cite{jm}]\label{aubin} Let $X_0\subset X\subset X_1$ be three Banach spaces.  Suppose that $X_0$ is compactly embedded in $X$ and $X$ is continuously embedded in $X_1$. Then %the following statements hold.
\begin{itemize}
\item If $J$ is bounded in $L^p([0,T];X_0)$ for $1\leqslant p <   \infty$, and $\frac{\partial J}{\partial t}$ is bounded in $L^1([0,T];X_1)$, then $J$ is relatively compact in $L^p([0,T];X)$.

\item If $J$ is bounded in $L^\infty([0,T];X_0)$  and $\frac{\partial J}{\partial t}$ is bounded in $L^p([0,T];X_1)$ for $p>1$, then $J$ is relatively compact in $C([0,T];X)$.
\end{itemize}
\end{lemma}

For the Lam$\acute{ \text{e}}$ operator we have the following regularity estimates.
\begin{lemma}[\cite{harmo}]\label{zhenok}
Let $k\geqslant0$ be an integer, $\alpha>0$ and $2\alpha+\beta>0$. If $u\in D^{1,q}(\mathbb{R}^3)$ with $1< q<  \infty$ is a weak solution to problem
\begin{equation}
\label{ok}
\begin{cases}
-\alpha\triangle u-(\alpha+\beta)\nabla {\rm{div}} u =Lu, \\[3pt]
 u\rightarrow 0 \quad \text{as} \quad  |\boldsymbol{x}|\rightarrow  \infty,
\end{cases}
\end{equation}
and $Lu\in D^{k,q}(\mathbb R^3)$, then it holds that
$$
\|u\|_{D^{k+2,q}} \leqslant C \|Lu\|_{D^{k,q}},
$$
where the constant $C>0$ depends only on $\alpha$, $\beta$, $q$ and $k$. For $k=0$, $D^{k,q}$ stands for $L^q$.
\end{lemma}

The following lemma is useful to improve weak convergence to strong convergence.
\begin{lemma}\cite{amj}\label{zheng5}
If the function sequence $\{w_n\}^\infty_{n=1}$ converges weakly  to $w$ in a Hilbert space $X$, then it converges strongly to $w$ in $X$ if and only if
$$
\|w\|_X \geqslant \lim  \sup_{n \rightarrow \infty} \|w_n\|_X.
$$
\end{lemma}

Finally, to justify the integration by parts in the $L^p$-estimates for transport equations, we consider the following equation.
\begin{equation}\label{diff}
g_t+\diver(\boldsymbol{w} g)=f.
\end{equation}
\begin{lemma}[\cite{CZZ1,lions}]\label{lemma-lions}
Let $n\in\mathbb{N}^*$ and $T>0$. Assume that
\begin{equation*}
f\in L^1([0,T];L^p(\mathbb{R}^n)),\quad \boldsymbol{w}\in L^1([0,T];W^{1,\infty}(\mathbb{R}^n)),\quad g\in L^\infty([0,T];L^p(\mathbb{R}^n)),
\end{equation*}
for some $p\in[2,\infty)$, satisfying \eqref{diff} in the sense of distributions. Then $g$ has a representative in $C([0,T];L^p(\mathbb R^n))$, the mapping $t\mapsto\|g(t)\|_{L^p}^p$ is absolutely continuous on $[0,T]$ and, for {\it a.e.} $t\in(0,T)$,
\begin{equation}\label{integral-trans2}
\frac{\mathrm{d}}{\mathrm{d}t}\|g\|^p_{L^p}=-(p-1)\int_{\mathbb{R}^n}|g|^p\diver \boldsymbol{w}\,\mathrm{d}\boldsymbol{x}+p\int_{\mathbb{R}^n}|g|^{p-2}gf\,\mathrm{d}\boldsymbol{x}.
\end{equation}
\end{lemma}
\begin{proof}
First, testing \eqref{diff} against $\varphi\in C^\infty_{\rm c}(\mathbb R^n)$, one obtains that $t\mapsto\int_{\mathbb R^n}g(t,\boldsymbol x)\varphi(\boldsymbol x)\,\mathrm d\boldsymbol x$ is absolutely continuous on $[0,T]$. Thus, by the boundedness of $g$ in $L^\infty([0,T];L^p)$ and the density of $C^\infty_{\rm c}(\mathbb R^n)$ in $L^{\frac{p}{p-1}}(\mathbb R^n)$, we can take $g$ to be weakly continuous in $L^p$ on $[0,T]$.

Next, taking $\varphi$ to be a standard mollifier in the space variables, one has $(\varphi*g)_t=\varphi*f-\sum_{i=1}^n(\partial_i\varphi)*(w_i g)$ in the sense of distributions. Thus $\varphi*g\in W^{1,1}([0,T];L^p)$ and its values at every time are given by the convolution of the above weakly continuous representative with $\varphi$. Notice that
\[
\begin{aligned}
&\diver\big(\boldsymbol w(\varphi*g)\big)-\varphi*\diver(\boldsymbol w g)\\
&=(\diver\boldsymbol w)(\varphi*g)+\int_{\mathbb R^n}\nabla\varphi(\boldsymbol y)\cdot
\big(\boldsymbol w(t,\boldsymbol x)-\boldsymbol w(t,\boldsymbol x-\boldsymbol y)\big)g(t,\boldsymbol x-\boldsymbol y)\,\mathrm d\boldsymbol y.
\end{aligned}
\]
Thus, by the Young inequality, for {\it a.e.} $t\in(0,T)$, one has
\[
\big\|\diver\big(\boldsymbol w(\varphi*g)\big)-\varphi*\diver(\boldsymbol w g)\big\|_{L^p}
\leqslant C\|\nabla\boldsymbol w\|_{L^\infty}\|g\|_{L^p},
\]
where $C$ is independent of the scale of the mollifier, since $\||\boldsymbol x|\nabla\varphi\|_{L^1}$ is invariant under the usual rescaling. For $g(t)\in C^\infty_{\rm c}(\mathbb R^n)$, the left-hand side tends to zero as the scale tends to zero, by the product rule. Hence, by approximation of $g(t)$ in $L^p$ and the dominated convergence theorem, one obtains
\[
\diver\big(\boldsymbol w(\varphi*g)\big)-\varphi*\diver(\boldsymbol w g)\to0
\quad\text{in } L^1([0,T];L^p).
\]

Finally, multiplying the mollified equation by $p|\varphi*g|^{p-2}(\varphi*g)$ and integrating over $[s,t]\times\mathbb R^n$ for any $0\leqslant s<t\leqslant T$, we can integrate by parts since $\boldsymbol w|\varphi*g|^p\in L^1([0,T];W^{1,1})$. Letting the scale tend to zero, one obtains from the above convergence and the H\"older inequality that
\[
\|g(t)\|_{L^p}^p-\|g(s)\|_{L^p}^p =-(p-1)\int_s^t\!\int_{\mathbb R^n}|g|^p\diver\boldsymbol w\,\mathrm d\boldsymbol x\mathrm d\tau +p\int_s^t\!\int_{\mathbb R^n}|g|^{p-2}gf\,\mathrm d\boldsymbol x\mathrm d\tau.
\]
Indeed, $\varphi*f\to f$ in $L^1([0,T];L^p)$, and $\varphi*g\to g$ in $L^p$ at every time with $\|\varphi*g\|_{L^p}\leqslant\|g\|_{L^p}$. Thus the passage to the limit in the remaining terms follows from the dominated convergence theorem. Since the right-hand side of \eqref{integral-trans2} belongs to $L^1(0,T)$, the desired absolute continuity and \eqref{integral-trans2} follow. This, together with the weak continuity of $g$ and the uniform convexity of $L^p$, yields $g\in C([0,T];L^p)$.
\end{proof}

\iffalse
The following well-known result, referred to as Barbalat's Lemma, is frequently used in the stability analysis of nonlinear systems.

\begin{lemma}[\cite{barbalat}]\label{bar} Let $f:[0,\infty)\rightarrow\mathbb{R}$ be a uniformly continuous function. If  $
\int_{0}^{\infty} f(t) \text{d}t<\infty$,
 then
\[
\lim_{t\rightarrow\infty}f(t)=0.
\]
 \end{lemma}
\fi
\section{Sobolev Embeddings for Spherically Symmetric Functions}\label{improve-sobolev}

Now, we first show the conversion of some Sobolev spaces between the 3-D Eulerian coordinate $\boldsymbol{x}$ and the spherical coordinate $r$ for spherically symmetric functions, and then give the improved Sobolev embeddings for spherically symmetric functions in 3-D.

\begin{lemma}[\cite{CZZ1}]\label{lemma-initial}
Let $q\in [1,\infty]$, $0\leqslant \mathfrak{a}<\mathfrak{b}\leqslant \infty$, $\Omega:=\{\boldsymbol{x}\in \mathbb{R}^3:\, \mathfrak{a}\leqslant |\boldsymbol{x}|< \mathfrak{b}\}$, and $r\in J:=[\mathfrak{a},\mathfrak{b})$ with $r=|\boldsymbol{x}|$. 
Then
\begin{enumerate}
\item[$\mathrm{(i)}$] for spherically symmetric function $f\in W^{3,q}(\Omega)$ with $f(\boldsymbol{x})=f(r)$,  
\begin{alignat*}{2}
\|f\|_{L^q(\Omega)}&\sim 
\|r^\frac{2}{q}f\|_{L^q(J)},\quad  \|\nabla^j f\|_{L^q(\Omega)}&&\sim 
\|r^\frac{2}{q}\mathrm{D}_r^{j-1}f_r\|_{L^q(J)}\quad \text{for}\ j=1,2,3;
\end{alignat*}
\item[$\mathrm{(ii)}$] for spherically symmetric vector function $\boldsymbol{f}\in W^{4,q}(\Omega)$ with $\boldsymbol{f}(\boldsymbol{x})=f(r)\frac{\boldsymbol{x}}{r}$,
\begin{align*}
 \|\nabla^j \boldsymbol{f}\|_{L^q(\Omega)}\sim 
\|r^\frac{2}{q}\mathrm{D}_r^{j}f\|_{L^q(J)}\quad \text{for}\ j=0,1,2,3,4.
\end{align*}
\end{enumerate}
Here, $E\sim F$ denotes $C^{-1}E\leqslant F\leqslant CE$ for some constant $C\geqslant 1$.
\end{lemma}

Here we give some details concerning the use of Lemma \ref{lemma-initial} for each order of derivatives separately. For a smooth spherically symmetric vector function $\boldsymbol f$, at $\boldsymbol x=(r,0,0)$ with $r>0$, one has
\[
\partial_{x_1}^j f_1=\partial_r^j f,\qquad
\partial_{x_1}^{j-1}\partial_{x_2} f_2=\partial_r^{j-1}\Big(\frac{f}{r}\Big)
\quad (1\leqslant j\leqslant4),
\]
and
\[
\partial_{x_2}^3 f_2=\frac{3}{r}\Big(\frac{f}{r}\Big)_r,\qquad
\partial_{x_1}\partial_{x_2}^3 f_2=3\Big(\frac1r\Big(\frac{f}{r}\Big)_r\Big)_r.
\]
Since $\boldsymbol f$ is a gradient, the indices of its derivatives are symmetric. By spherical symmetry, the components with an odd number of indices equal to $2$ or an odd number equal to $3$ vanish at $(r,0,0)$. The components with two indices equal to $2$ and two equal to $3$ are one third of the corresponding ones with four indices equal to $2$, by a rotation through $\pi/4$ in the $(x_2,x_3)$-plane. Thus, using
\[
\frac{f_{rr}}r=\Big(\frac fr\Big)_{rr}+\frac2r\Big(\frac fr\Big)_r,
\]
one obtains $|\nabla^j\boldsymbol f|\sim|\mathrm D_r^j f|$ for $j=1,2,3,4$, with constants independent of $r$. Applying the same argument to the gradient of a scalar function gives $|\nabla^j f|\sim|\mathrm D_r^{j-1} f_r|$ for $j=1,2,3$. By approximation on bounded annuli away from the origin, these pointwise relations hold {\it a.e.} up to the order of the available weak derivatives, with constants independent of the annuli.

\begin{lemma}[\cite{CZZ1}]\label{lemma-L6}
For spherically symmetric vector function $\boldsymbol{f}(\boldsymbol{x})=f(r)\frac{\boldsymbol{x}}{r}$ in $\mathbb{R}^n$ $(n\geqslant2)$.
\begin{itemize}
\item If $\boldsymbol{f}\in D^{1,p}(\mathbb{R}^n)$ for some $p\in [1,n)$, then $\boldsymbol{f}\in L^\frac{np}{n-p}(\mathbb{R}^n)$, and there exists a constant $C(n,p)>0$ such that 
\begin{equation*}
\|\boldsymbol{f}\|_{L^\frac{np}{n-p}(\mathbb{R}^n)}\leqslant C(n,p)\|\nabla \boldsymbol{f}\|_{L^p(\mathbb{R}^n)}.
\end{equation*}
 
\item  If $\boldsymbol{f}\in D^{1,n}(\mathbb{R}^n)$, then $\boldsymbol{f}\in C(\overline{\mathbb{R}^n})$, and there exists a  constant $C(n)>0$  such that
\begin{equation*}
\|\boldsymbol{f}\|_{L^\infty(\mathbb{R}^n)}\leqslant C(n)\|\nabla\boldsymbol{f}\|_{L^n(\mathbb{R}^n)}.
\end{equation*}
\item  If $\boldsymbol{f}\in W^{3,n}(\mathbb{R}^n)$, then $\boldsymbol{f}\in C^2(\overline{\mathbb{R}^n})$, and there exists a  constant $C(n)>0$ such that
\begin{equation*}
\|\nabla^2\boldsymbol{f}\|_{L^\infty(\mathbb{R}^n)}\leqslant C(n)\|\nabla^3\boldsymbol{f}\|_{L^n(\mathbb{R}^n)}.
\end{equation*}
\end{itemize}
\end{lemma}

\begin{samepage}
Based on Lemma \ref{lemma-L6}, we can obtain the Sobolev embeddings for scalar functions.
\begin{lemma}[\cite{CZZ1}]\label{Hk-Ck-scalar}
For spherically symmetric function $f(\boldsymbol{x})=f(r)$ $(\boldsymbol{x}\in\mathbb{R}^n,n\geqslant 2)$. If $f\in W^{k+2,n}(\mathbb{R}^n)$ $(k=0,2)$, then $f\in C^{k+1}(\overline{\mathbb{R}^n})$, and there exists a uniform constant $C(k,n)>0$ depending only on $(k,n)$ such that
\begin{equation}
\|\nabla^{k+1}f\|_{L^\infty(\mathbb{R}^n)}\leqslant C(k,n)\|\nabla^{k+2}f\|_{L^n(\mathbb{R}^n)}.
\end{equation}
\end{lemma}
\end{samepage}

The next lemma is about the Hardy inequality.
\begin{lemma}[\cite{brown,CZZ1,opic}]\label{hardy}  
The following statements hold{\rm :}
\begin{enumerate}
\item[$\mathrm{(i)}$] Let $q\in [2,\infty)$ and $\mathfrak{b}>0$. Assume that $f=f(r)$ is a function defined on $[0,\mathfrak{b}]$ such that $r^{K +1+\frac{1}{p}-\frac{1}{q}}(f,f_r)\in L^q(0,\mathfrak{b})$ for some $p\in [q,\infty]$ and $K>-\frac{1}{p}$ $(K>0$ if $p=\infty)$. Then $r^K f\in L^p(0,\mathfrak{b})$ and 
\begin{align*}
\|r^K f\|_{L^p(0,\mathfrak{b})}&\leqslant C(K,p,q,\mathfrak{b})\big\|r^{K+1+\frac{1}{p}-\frac{1}{q}}(f,f_r)\big\|_{L^q(0,\mathfrak{b})} \qquad\text{if }p\in [q,\infty),\\
\|r^K f\|_{L^\infty(0,\mathfrak{b})}&\leqslant C(K,q,\mathfrak{b}) \big\|r^{K+1-\frac{1}{q}}(f,f_r)\big\|_{L^q(0,\mathfrak{b})}  \qquad\qquad\text{if }p=\infty,
\end{align*}
where constants $C(K,p,q,\mathfrak{b}), C(K,q,\mathfrak{b})>0$. In particular, if $r^{K +1-\frac{1}{q}}(f,f_r)\in L^q(0,\mathfrak{b})$ for some $K>0$, then $r^K f\in C([0,\mathfrak{b}])$. 
\item[$\mathrm{(ii)}$] Let $f=f(r)\in W^{1,p}(I)$ for some $p\in (1,\infty)$ with $f|_{r=0}=0$. Then $\frac{f}{r}\in L^p(I)$ and 
\begin{equation*}
 \|\frac{f}{r}\|_{L^p(I)}\leqslant C(p)\|f_r\|_{L^p(I)}.
\end{equation*}
\end{enumerate}
\end{lemma}

The fifth lemma is about the fundamental theorem of calculus, which will play an important role in justifying the procedure of integration by parts in spherical coordinates.
\begin{lemma}[\cite{realrudin}]\label{calculus}
The following statements hold{\rm:}
\begin{itemize}
\item  Let $l_1\in (0,\infty)$ and $l_2\in [0,\infty)$. Assume that $f(r)\in W^{1,1}(0,l_1)$ and $g(r)\in L^p(l_2,\infty)\cap D^{1,1}(l_2,\infty)$ for some $p\in [1,\infty)$.  Then, for any $r_0,r_1\in [0,l_1]$ and $r_2\in [l_2,\infty)$,
\begin{equation*}
f(r_1)=f(r_0)+\int_{r_0}^{r_1} f_r\,\mathrm{d}r,\qquad g(r_2)=-\int_{r_2}^{\infty} g_r\,\mathrm{d}r.
\end{equation*}
In particular, $g(r)\to 0$ as $r\to \infty$ and % the following estimates hold{\rm:}
\begin{equation*}
\|f\|_{L^\infty(0,l_1)}\leqslant \|f_r\|_{L^1(0,l_1)} \quad \text{if $f(0)=0$},\qquad \|g\|_{L^\infty(l_2,\infty)}\leqslant \|g_r\|_{L^1(l_2,\infty)}.
\end{equation*}
\item  If $f$ is a function such that $r^2\mathrm{D}_rf \in L^1(I)$, then
\begin{equation*}
\int_0^\infty (r^2 f)_r\,\mathrm{d}r=0.
\end{equation*}
\end{itemize}
\end{lemma}

\filbreak
\section{Properties of the Poisson Term}\label{eq:3ap}
First, we give the Hardy–Littlewood–Sobolev theorem of fractional integration (see Theorem 1 (page 119) of \cite{harmo}).

\begin{lemma}[\cite{harmo}]\label{hlsl}
  Let $0<\mathfrak{d}<n$, and $1<p<q<\infty$ satisfy $\frac1q=\frac1p-\frac{\mathfrak{d}}{n}.$ Define the Riesz potential $I_\mathfrak{d} f$ by $$(I_{\mathfrak{d}} f)(\boldsymbol{x}) = \frac{1}{\gamma(\mathfrak{d})} \int_{\mathbb{R}^n} |\boldsymbol{x} - \boldsymbol{y}|^{-n+\mathfrak{d}} f(\boldsymbol{y}) \, d\boldsymbol{y},
$$
where $
\gamma(\mathfrak{d}) = \frac{\pi^{n/2} 2^{\mathfrak{d}} \Gamma(\mathfrak{d}/2)}{\Gamma((n-\mathfrak{d})/2)}$.
Then there exists a constant $C_{p,q}>0$, depending only on \( p, q, \mathfrak{d}, n \), such that for all \( f \in L^p(\mathbb{R}^n) \),
\[
\|I_{\mathfrak{d}} f\|_{L^q(\mathbb{R}^n)} \leqslant C_{p,q} \|f\|_{L^p(\mathbb{R}^n)}.
\]
\end{lemma}

Based on Lemma \ref{hlsl}, we give a detailed justification for estimate \eqref{eq:phi}.
\begin{lemma}\label{tuoyuan}
    Let $\rho\in L^{\frac65}(\mathbb{R}^3)$ and $\Phi$ be the Newtonian potential. 
Then we have 
\begin{equation*}
\|\nabla \Phi\|_{L^2}\leqslant C_0|G| \|\rho\|_{L^{\frac65}}.
\end{equation*}
\end{lemma}

\begin{proof}
First, let $\rho\in C^\infty_{\rm c}(\mathbb R^3)$. Then
\[
\Phi(\boldsymbol x)=-G\int_{\mathbb R^3}\frac{\rho(\boldsymbol y)}{|\boldsymbol x-\boldsymbol y|}\,\mathrm{d}\boldsymbol y,\qquad
\nabla\Phi(\boldsymbol x)=G\int_{\mathbb R^3}\frac{\boldsymbol x-\boldsymbol y}{|\boldsymbol x-\boldsymbol y|^3}\rho(\boldsymbol y)\,\mathrm{d}\boldsymbol y.
\]
Thus, by Lemma \ref{hlsl} with $\mathfrak d=2$ and $1$, respectively, one has
\[
\|\Phi\|_{L^6}+\|\nabla\Phi\|_{L^2}\leqslant C_0|G|\|\rho\|_{L^{\frac65}}.
\]
For general $\rho\in L^{\frac65}$, we approximate $\rho$ in $L^{\frac65}$ by smooth functions of compact support. By Lemma \ref{hlsl}, the two integrals converge in $L^6$ and $L^2$, respectively. Hence the formula for $\nabla\Phi$ holds in the sense of distributions and the desired estimate follows.
\end{proof}

Moreover, for the weighted estimates used in \S\ref{eq:5sec}--\S\ref{eq:8sec}, we have the following lemma.
\begin{lemma}\label{weighted-lemma}
Let $\rho\in L^{\frac65}\cap L^2(\mathbb R^3)$ and $\Phi$ be the corresponding Newtonian potential as in Lemma \ref{tuoyuan}. Assume that $h>0$, $\nabla h\in L^\infty(\mathbb R^3)$ and $\sqrt h\rho\in L^2(\mathbb R^3)$. Then
\begin{equation}\label{weighted-Poisson}
\|\sqrt h\nabla^2\Phi\|_{L^2}^2\leqslant C_0G^2\|\sqrt h\rho\|_{L^2}^2+C_0\|\nabla h\|_{L^\infty}\|\nabla\Phi\|_{L^2}\|\nabla^2\Phi\|_{L^2}.
\end{equation}
\end{lemma}
\begin{proof}
First, by Lemma \ref{tuoyuan}, $\nabla\Phi\in L^2(\mathbb R^3)$. Since $\Delta\Phi=4\pi G\rho$, it follows from Plancherel's theorem that $\|\nabla^2\Phi\|_{L^2}\leqslant 4\pi|G|\|\rho\|_{L^2}$. Thus $\nabla\Phi\in H^1(\mathbb R^3)$. For bounded $h$, integrating by parts twice yields
\[
\sum_{i,j=1}^3\int h|\partial_{ij}\Phi|^2\,\mathrm d\boldsymbol x =\int h|\Delta\Phi|^2\,\mathrm d\boldsymbol x+\int\nabla h\cdot\nabla\Phi\,\Delta\Phi\,\mathrm d\boldsymbol x -\sum_{i,j=1}^3\int\partial_i h\,\partial_j\Phi\,\partial_{ij}\Phi\,\mathrm d\boldsymbol x.
\]
Here one can first mollify $\nabla\Phi$ and then pass to the limit in $H^1(\mathbb R^3)$. Thus \eqref{weighted-Poisson} follows from the Poisson equation and the H\"older inequality. For general $h$, replacing $h$ by $\min\{h,R\}$ in the above and letting $R\to\infty$, we obtain the desired estimate by the monotone convergence theorem.
\end{proof}

\smallskip
\noindent{\bf Acknowledgment:} The research was supported in part by National Key R\& D Program of China (No. 2022YFA1007300). Cao's research is also supported by National Natural Science Foundation of China under Grant 12401275;
Li's research is also supported by National Natural Science Foundation of China under Grant 12301278; Zhu's research is also supported by  National Natural Science Foundation of China under the Grant 12471212, and the Royal Society (UK)-Newton International Fellowships NF170015.

\end{document}